\documentclass[11pt]{article}
\usepackage[T1]{fontenc}
\usepackage{amsmath,amssymb,amsthm,mathtools}
\usepackage[margin=1in]{geometry}
\usepackage{microtype}\usepackage{longtable,booktabs,array}

\usepackage{enumitem}
\usepackage{xcolor}
\usepackage{graphicx}
\usepackage{capt-of}
\usepackage{needspace}
\usepackage{tikz}
\usepackage[hypertexnames=false,colorlinks=true,linkcolor=black,citecolor=black,
            urlcolor=black]{hyperref}
\usepackage{authblk}

\definecolor{diagramblue}{RGB}{0,72,145}
\definecolor{spectralblue}{RGB}{30,136,229}
\definecolor{spectralorange}{RGB}{239,112,32}
\definecolor{spectralgreen}{RGB}{35,180,95}
\definecolor{spectralgray}{RGB}{125,125,125}
\definecolor{spectralpositive}{RGB}{121,59,157}

\tikzset{
  spectralaxis/.style={->,thin},
  essential/.style={
    color=spectralgreen,
    line width=2.4pt,
    line cap=round
  },
  isolated/.style={
    color=spectralblue,
    fill=spectralblue
  },
  positiveenergy/.style={draw=spectralpositive,fill=white,line width=.95pt},
  negativeenergy/.style={draw=spectralblue,fill=spectralblue},
  abovefold/.style={draw=black!85,line width=1pt},
  atfold/.style={draw=black!75,line width=1pt,densely dashed},
  belowfold/.style={draw=black!70,line width=1pt,densely dotted}
}

\newcommand{\spectralplaneaxes}{%
  \draw[spectralaxis]
    (-1.75,0)--(1.85,0)
    node[below] {{\(\Re\lambda\)}};
  \draw[spectralaxis]
    (0,-0.65)--(0,4.35)
    node[right] {{\(\Im\lambda\)}};
  \draw[essential] (0,-0.50)--(0,1);
  \fill[spectralgreen] (0,1) circle (2.2pt);
  \node[left,text=black] at (-0.08,0.8)
    {{\(kM_n\)}};
}

\newcommand{\isolatedmode}[2]{%
  \fill[isolated] (0,#1) circle (2.4pt);
  \node[right,text=black] at (0.08,#1)
    {\(j=#2\)};
}

\newcommand{\highermode}[2]{%
  \draw[positiveenergy] (0,#1) circle (2.4pt);
  \node[right,text=black] at (0.08,#1)
    {\(j=#2\)};
}

\newcommand{\edgecontact}[2]{%
  \fill[color=#2,fill=#2] (0,1) circle (3.2pt);
  \node[left,text=black] at (-0.21,1.18)
    {\(j=#1\) at the edge};
}

\newcommand{\unstablecount}[1]{%
  \node[anchor=west,text=spectralorange] at (0.36,0.52)
    {\(N_2=#1\)};
}

\numberwithin{equation}{section}
\newtheorem{theorem}{Theorem}[section]
\newtheorem{proposition}[theorem]{Proposition}
\newtheorem{internalproposition}[theorem]{Proposition}
\newtheorem{remark}[theorem]{Remark}
\newtheorem{basiclemma}[theorem]{Lemma}
\newtheorem{maintheorem}[theorem]{Theorem}
\newtheorem{lemma}[theorem]{Lemma}
\newtheorem{corollary}[theorem]{Corollary}
\newtheorem{criticaltheorem}[theorem]{Theorem}
\theoremstyle{definition}

\theoremstyle{plain}
\newcommand{\Sph}{\mathbb S^2}
\newcommand{\cA}{\mathcal A}
\newcommand{\cB}{\mathcal B}
\newcommand{\cJ}{\mathcal J}
\newcommand{\cL}{\mathcal L}

\newcommand{\cY}{\mathcal Y}
\newcommand{\Ran}{\operatorname{Ran}}
\newcommand{\Span}{\operatorname{span}}
\newcommand{\Ker}{\operatorname{ker}}

\newcommand{\sgn}{\operatorname{sgn}}
\newcommand{\dd}{\,\mathrm d}
\newcommand{\eps}{\varepsilon}
\newcommand{\abs}[1]{\lvert#1\rvert}
\newcommand{\norm}[1]{\lVert#1\rVert}
\newcommand{\set}[1]{\left\{#1\right\}}

\usepackage{etoolbox}
\robustify\(
\robustify\)
\newcommand{\cE}{\mathcal E}
\newcommand{\cR}{\mathcal R}
\newcommand{\cT}{\mathcal T}
\newcommand{\one}{\mathbf 1}
\newcommand{\frT}{\mathfrak T}
 \allowdisplaybreaks
\setlist[enumerate]{label=\textup{(\roman*)},leftmargin=2.4em}
\title{Precise Stability Thresholds for \(n\)-Jets on the Rotating Sphere}

\author{Adrian Constantin\textsuperscript{1}\quad
Zhiwu Lin\textsuperscript{2}\quad
Hao Zhu\textsuperscript{3}}

\date{\small
{\textsuperscript{1}Faculty of Mathematics, University of Vienna, Austria}\\
{\textsuperscript{2}School of Mathematical Sciences, Fudan University, Shanghai, China}\\
{\textsuperscript{3}School of Mathematics, Nanjing University, China, and}\\
{Faculty of Mathematics, University of Vienna, Austria}}
\providecommand{\ip}[2]{\langle #1,#2\rangle}
\providecommand{\mathscr}{\mathcal}

\begin{document}
\maketitle
\begin{abstract}
Rayleigh's criterion provides a necessary condition for exponential
linear instability of zonal flows on a rotating sphere. For each
Legendre jet of degree \(n\ge4\), we establish a necessary and sufficient
condition. The stream function of the \(n\)-jet is proportional to
\(P_n(s)\), where \(s\) is the sine of latitude. Together with earlier
results for \(n=1,2,3\), our theorem completes the stability
classification of the individual jets associated with the nonconstant
elements of the orthogonal Legendre basis \(\{P_j\}_{j\ge0}\) of
\(L^2(-1,1)\).

For \(n\ge4\), the \(n\)-jet admits an exponentially growing perturbation
in the full mean-zero vorticity space \(L_0^2(\mathbb S^2)\) if and only
if the normalized rotation rate \(\omega\) satisfies
\(\omega_{\rm cr}^-(n)<\omega<\omega_{\rm cr}^+(n)\). The jet is spectrally
stable at both thresholds and beyond. The thresholds lie strictly
inside the interval allowed by Rayleigh's criterion, where the
meridional gradient of absolute vorticity changes sign. They are given by
\[
 \pm\omega_{\rm cr}^{\pm}(n)
   =\max_{1\le k<n}\ \inf_{r>\max(\pm U_n)}
       \mu_{n-k,k}(r;\pm U_n).
\]
Here \(\mu_{n-k,k}(r;\pm U_n)\) is the \((n-k)\)th eigenvalue, in
increasing order, of the weighted Sturm--Liouville problem obtained
from the Rayleigh equation in Fourier order \(k\) at fixed exterior
phase-speed magnitude \(r\). The zonal angular velocity \(U_n\) is
measured relative to the rotating sphere and is positive westward.

Two main difficulties arise beyond the 3-jet.
First, for the 3-jet, all critical latitudes corresponding to
phase speeds in the interior of the velocity range are simple.
For higher-degree jets, degenerate critical latitudes can occur at
such speeds, and unique continuation across them may fail.
We classify internal resonant modes by deriving the matching
conditions imposed by square-integrability of the vorticity.
For even degrees, only degree-\(n\) spherical harmonics and rotational
modes of order one occur. For odd degrees, two symmetric degenerate
critical latitudes can also trap a neutral mode between them.
Second, for the 3-jet, conservation of angular momentum allows
us to restrict the instability analysis to two parity sectors,
in each of which the energy quadratic form has exactly one negative
direction. For higher-degree jets, a single invariant sector can
have several negative directions. Multiple exterior Rayleigh
branches may then contribute to the Hamiltonian index, and their
ordering at a fixed phase speed does not control how often each
branch meets the neutral level.
We therefore bound the total index contribution of each branch
across all its contacts.
For even jets and for odd jets at negative rotation, a sharp
endpoint estimate for the velocity determines the crossing
direction and hence the index contribution.
For odd jets at positive rotation, we work in the sector of even
harmonic degrees. A phase-speed bound and a quadratic form estimate
at the upper velocity edge exclude exterior neutral modes of
nonnegative energy on the required intervals. Each lower branch
then contributes at most one negative direction. When the terminal
branch has no contact, the neutral modes cannot exhaust the negative
index, forcing exponential instability.

\end{abstract}

\clearpage
\setcounter{tocdepth}{2}
\tableofcontents

\section{Introduction}

\subsection{Why study the stability of banded zonal jets?}
\label{intro:physical}

{Rayleigh's inflection-point criterion~\cite{Rayleigh} is a fundamental
result in hydrodynamic stability. Kuo~\cite{Kuo1949} extended it to
barotropic flow on the \(\beta\)-plane. On a rotating sphere,
exponential instability of a zonal flow requires the meridional
gradient of absolute vorticity to change sign~\cite[Section~4.3]{Taylor2016}.
For a Legendre jet, differentiation with respect to the sine of
latitude gives \(Q'_{\omega,n}=2\omega-\kappa_n U_n\).
Fj{\o}rtoft's criterion~\cite{Fjortoft1950}, in its spherical
form, requires that for every \(a\in\mathbb R\)
the inequality \(Q'_{\omega,n}(U_n-a)<0\) hold somewhere (see, for example, ~\cite{CG2022}).
Since \(Q'_{\omega,n}\) decreases strictly with \(U_n\), both criteria
reduce to \(\min U_n<2\omega/\kappa_n<\max U_n\).

Which rotation rates in this interval admit an exponentially
growing mode?
The Legendre polynomials \(P_n\), \(n\ge0\), form an orthogonal basis
of \(L^2(-1,1)\) in the sine of latitude. For each \(n\ge4\), we give
a necessary and sufficient condition for exponential linear instability
of the zonal flow whose stream function is proportional to \(P_n\).
We allow perturbations in the full mean-zero \(L^2\) vorticity space
on the sphere.

{The cloud-top winds of Jupiter and Saturn alternate between eastward
and westward jets~\cite[Section~2.1, Fig.~2]{Fletcher2020}.
For a survey of zonal jets on the gas giants, see
Chapter~4 of~\cite{GalperinRead2019}.
How strong must a banded zonal current be for a disturbance to grow
exponentially? The answer depends in part on the atmospheric model. For polar and
equatorial jets, Paldor, Shamir and Garfinkel~\cite{PSG2021} compared
growth rates in the nondivergent barotropic, quasigeostrophic and
shallow-water models on the sphere. We study the nondivergent barotropic model, which describes, to
leading order, horizontal motion at a fixed altitude in a strongly
stratified atmosphere~\cite{CG2022}.
Manney, Nathan and Stanford~\cite{MNS1988} studied the barotropic
stability of stratospheric jets on the sphere using wind profiles
derived from observations.}}

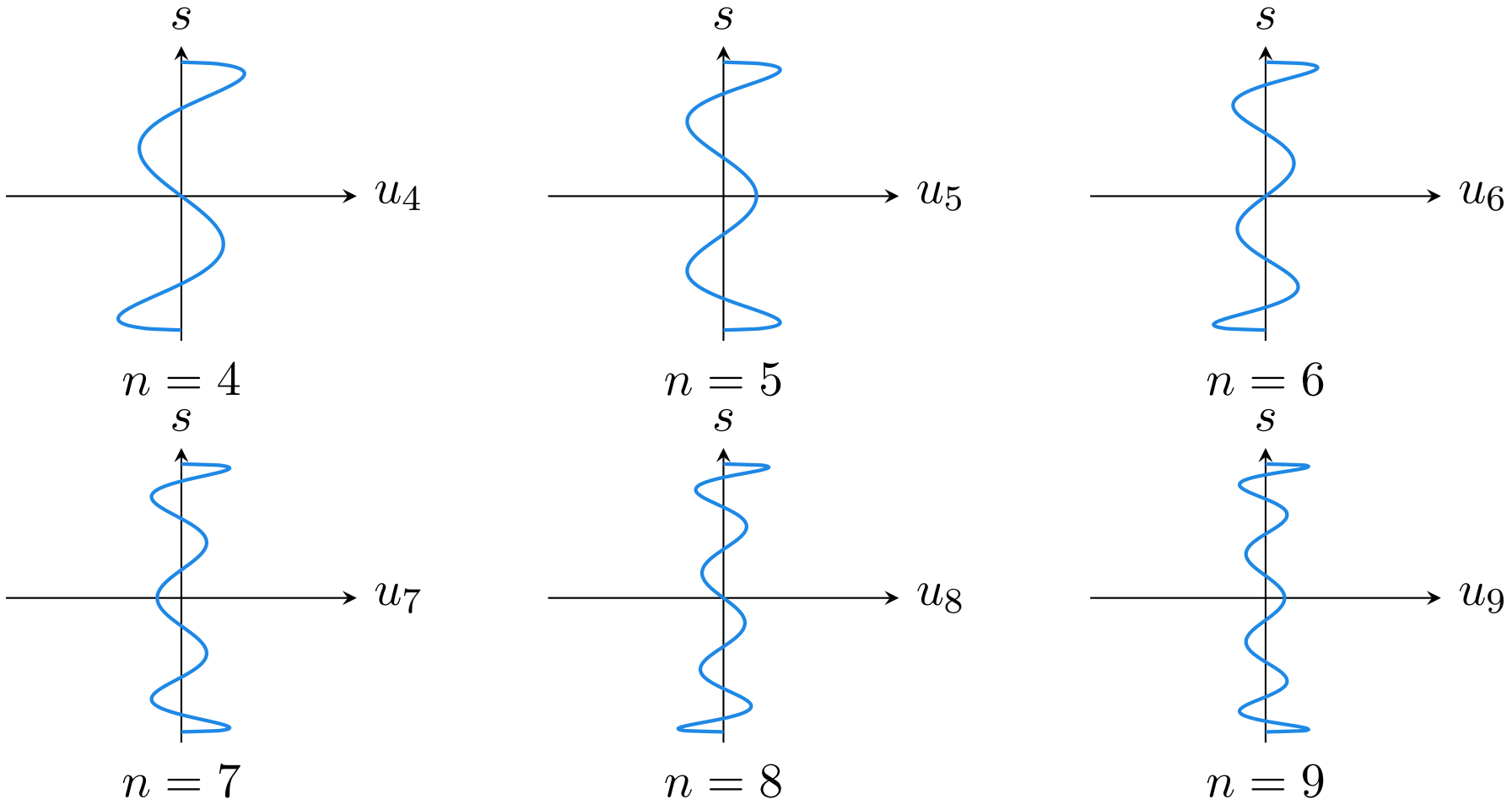
\begin{figure}[!htb]
\centering
\begin{tikzpicture}[x=1.25cm,y=1.05cm,>=stealth]
\newcommand{\jetprofile}[4]{%
 \begin{scope}[shift={(#2,#3)}]
 \draw[->,thin] (-1.10,0)--(1.10,0) node[right] {$u_{#1}$};
 \draw[->,thin] (0,-1.08)--(0,1.12) node[above] {$s$};
 \node[below] at (0,-1.12) {$n=#1$};
 \draw[spectralblue,thick,domain=-1:1,samples=257,
       variable=\t,smooth]
   plot ({sqrt(2*#1+1)/(#1*(#1+1))*sqrt(1-\t*\t)*(#4)},{\t});
 \end{scope}}
\jetprofile{4}{0}{3}{(35*(\t)^3-15*\t)/2}
\jetprofile{5}{3.4}{3}{(315*(\t)^4-210*(\t)^2+15)/8}
\jetprofile{6}{6.8}{3}{(693*(\t)^5-630*(\t)^3+105*\t)/8}
\jetprofile{7}{0}{0}{(3003*(\t)^6-3465*(\t)^4+945*(\t)^2-35)/16}
\jetprofile{8}{3.4}{0}{(6435*(\t)^7-9009*(\t)^5+3465*(\t)^3-315*\t)/16}
\jetprofile{9}{6.8}{0}{17*(50.2734375*(\t)^8-93.84375*(\t)^6+54.140625*(\t)^4-9.84375*(\t)^2+0.2734375)+13*(14.4375*(\t)^6-19.6875*(\t)^4+6.5625*(\t)^2-0.3125)+9*(4.375*(\t)^4-3.75*(\t)^2+0.375)+5*(1.5*(\t)^2-0.5)+1}
\end{tikzpicture}
\caption{Zonal velocity profiles for \(4\le n\le9\).
{The horizontal coordinate is the azimuthal velocity
\(u_n(s)=-\sqrt{1-s^2}\,\Psi_n'(s)\), and the vertical coordinate is
\(s=\sin\theta\), the sine of latitude.} All panels use the same Legendre normalization and horizontal
scale. The velocity vanishes at both poles, \(s=\pm1\).}
\label{fig:intro-jets}
\end{figure}

We consider a horizontal, inviscid, nondivergent fluid on the unit sphere.
Write \(\varphi\) for longitude, \(\theta\) for latitude, \(s=\sin\theta\),
and \(\omega\) for the signed rotation rate. If \(\Psi\) is the stream
function and \(\Upsilon=\Delta\Psi\) the relative vorticity, the Euler
equation transports the absolute vorticity \(Q=\Upsilon+2\omega s\).
\begin{equation*}
{\partial_t Q+\partial_\varphi\Psi\,\partial_s Q
             -\partial_s\Psi\,\partial_\varphi Q=0,}\qquad
 \Delta=\partial_s\big((1-s^2)\partial_s\big)
                  +\frac{\partial_\varphi^2}{1-s^2}.
 \tag{$E_\omega$}
\end{equation*}
Every zonal stream function is steady. We study the pure jets
\[
 \Psi_n(s)=-\frac{\sqrt{2n+1}}{\kappa_n}P_n(s),\qquad
 \kappa_n=n(n+1),\qquad {n\ge4},
\]
where \(P_n(1)=1\) and \(\Delta P_n=-\kappa_nP_n\).
Write \(U_n(s)=\Psi_n'(s)\). The eastward component of the velocity is
\(u_n(s)=-\sqrt{1-s^2}\,U_n(s)\). The \(n\) simple interior zeros of
\(P_n\)~\cite[Theorem~3.3.1]{Szego} give, by Rolle's theorem, at least
one zero of \(P_n'\) between each consecutive pair. These \(n-1\) zeros
account for the full degree of \(P_n'\), so each is simple. They divide
the flow into \(n\) bands of alternating direction.
Its equatorial symmetry is
\(u_n(-s)=(-1)^{n-1}u_n(s)\). Thus the odd degrees represent
the equatorially symmetric part of a zonal wind, one harmonic at a time,
and the even degrees represent the antisymmetric part (Figure~\ref{fig:intro-jets}).
Kaspi~\cite{Kaspi2013} showed how the antisymmetric component
of the winds on Jupiter and Saturn contributes to the odd gravity
harmonics, which can help constrain the depth of the jets.

{The surface winds of Neptune illustrate this decomposition.
Soyuer, Neuenschwander and Helled~\cite[Section~2.4]{SNH2023}
approximate the zonal wind by
\(\sum_{j=1}^{6}c_j\sin((2j-1)\vartheta)\), where
\(\vartheta=\pi/2-\theta\) is colatitude. Dividing by
\(\sin\vartheta\) turns the \(j\)th sine into an even polynomial
of degree \(2j-2\) in \(s=\cos\vartheta\). The six polynomials
\(P'_{2j-1}\), \(1\le j\le6\), have distinct even degrees from zero
to ten, so they span all even polynomials of degree at most ten.
Extending the definition of \(u_n\) to \(n\ge1\), we can therefore
write the fitted wind as a linear combination of \(u_1,u_3,\ldots,u_{11}\).
The degree-one term represents solid rotation and can be absorbed
into the rotation rate. Our thresholds apply to each remaining jet
in isolation. Their superposition has its own linearized equation.}

\paragraph{What the thresholds mean in terms of jet amplitude.}
For a fixed degree and wind direction, how large must the jet
amplitude be for an exponentially growing disturbance to appear? Let \(R\) be the
planetary radius and \(\Omega\) its angular velocity. A solid rotation
of equatorial speed \(a_1\) and a degree-\(n\) jet of signed angular
amplitude \(A\ne0\) give the dimensional wind
\[
 w(s)=a_1\sqrt{1-s^2}+RAu_n(s).
\]
In the frame co-rotating with the solid component, the angular
velocity is \(\Omega_{\rm e}=\Omega+a_1/R\). The normalized rate in
{the theorem is \(\omega=\Omega_{\rm e}/A\). Fix \(n\), \(R\),
\(\Omega\) and \(a_1\), with \(\Omega_{\rm e}>0\), and vary only
the jet amplitude \(A\). For \(A>0\), increasing \(A\) from \(0\) to \(+\infty\)
decreases the normalized rate from \(+\infty\) to \(0\).
For \(A<0\), increasing \(|A|\) makes the normalized rate approach
zero from below. The critical magnitudes in the two directions are
\[
 |A|_{\rm cr}=
 \begin{cases}
   \Omega_{\rm e}/\omega_{\rm cr}^+(n),& A>0,\\[2pt]
   \Omega_{\rm e}/|\omega_{\rm cr}^-(n)|,& A<0.
 \end{cases}
\]
For negative \(A\), the reversal of the time scale interchanges the
growing and decaying members of each off-axis spectral pair.
The jet is spectrally stable for \(0<|A|\le |A|_{\rm cr}\) and admits
an exponentially growing disturbance for \(|A|>|A|_{\rm cr}\).
The peak speed relative to the solid component is
\(R|A|\max_s|u_n(s)|\).}

{\paragraph{Which disturbances can grow?}
For a degree-\(n\) Legendre jet, an exponentially growing mode
must have longitudinal Fourier order \(1\le |k|<n\)
\cite[Appendix~A]{IshiokaYoden1992}, \cite{SkibaAdem1998}.
Skiba~\cite[Proposition~3]{Skiba2000} also showed that its stream
function amplitude \(\psi\) satisfies
\[
 \|\Delta\psi\|_{L^2(\Sph)}^2
    =\kappa_n\|\nabla\psi\|_{L^2(\Sph)}^2 .
\]
P\'erez-Garc\'ia and Skiba~\cite[p.~100]{PerezSkiba2001} used both
conditions to check their numerical computations. In the Hamiltonian
formulation of Section~\ref{sec:r3-hamiltonian}, this identity says that
the conserved quadratic form vanishes on a growing mode. {For
\(1\le |k|<n\), a growing mode exists in order \(k\) if and only if
the sum of the nonpositive indices of \(\cL_{n,k}\) on the imaginary
root spaces of the travelling-frame generator is less than \(n-|k|\).
At zero we take the quotient by \(\ker\cL_{n,k}\).}}

\subsection{The two stability thresholds}
\label{intro:thresholds}

{Hoskins~\cite{Hoskins1973} studied the stability of a
Rossby--Haurwitz wave under a perturbation consisting of another wave
and a zonal flow. Baines~\cite{Baines1976} investigated the stability
of planetary waves on a sphere numerically. For Rossby--Haurwitz
waves, Skiba and P\'erez-Garc\'ia~\cite{SkibaPerez2005} derived a
necessary condition for instability from a conservation law and
estimated the maximum growth rate. B\'enard~\cite{Benard2020}
developed a numerical method based on a factorization of the
linearized barotropic vorticity equation.

For the 3-jet, Ishioka and
Yoden~\cite[Section~3, Fig.~2]{IshiokaYoden1992} found that the
first Fourier order to become unstable depends on the sign of the
amplitude. Their computations gave order one for one sign and order
two for the other. Sasaki, Takehiro and Yamada~\cite{SasakiTakehiroYamada2012}
used a shooting method to determine stability thresholds for zonal
Legendre jets.}
{The shooting values reported by Sasaki~\cite[Table~2.1]{Sasaki2013}
illustrate the effect of reversing the relative rotation}
(Table~\ref{tab:intro-numerical-thresholds}). For \(n=4\) the two
computed thresholds have the same magnitude. For \(n=5\) they are
approximately \(-19.22\) and \(4.022\).
{The five-jet is unstable at \(\omega=-10\) and spectrally
stable at \(\omega=10\), as we verify below.}
{Marzuola and Taylor also studied the four-jet numerically
in the appendix to~\cite{Taylor2016}.} Theorem~\ref{thm:all-integer-global-threshold} determines both
thresholds and classifies the stability of every jet of degree
\(n\ge4\) at every rotation rate.

\begin{table}[htbp]
\centering\small
\begin{tabular}{c|rr|rr|cc}
\hline
&\multicolumn{2}{c|}{Threshold formulae}
&\multicolumn{2}{c|}{Shooting values}
&\multicolumn{2}{c}{critical \(k\)}\\
\(n\)&\(\omega_{\mathrm{cr}}^-(n)\)&\(\omega_{\mathrm{cr}}^+(n)\)
&\(\omega_{\mathrm{cr}}^-(n)\)&\(\omega_{\mathrm{cr}}^+(n)\)
&negative&positive\\ \hline
4&-9.770057&9.770057&-9.7700&9.7700&1&1\\
5&-19.222048&4.021437&-19.22&4.022&1&3\\
6&-28.389865&28.389865&-28.389&28.389&1&1\\
7&-44.445274&7.892941&-44.445&7.8929&1&3\\
8&-59.618114&59.618114&-59.618&59.618&1&1\\
9&-83.340365&13.665933&-83.340&13.665&1&3\\ \hline
\end{tabular}
\caption{Comparison of the analytic threshold formulas with shooting results. {The shooting values and critical orders are from
Sasaki~\cite[Table~2.1]{Sasaki2013}, using the method of Sasaki,
Takehiro and Yamada~\cite{SasakiTakehiroYamada2012}.}
Both computations use the same \(n\)-jet normalization.}
\label{tab:intro-numerical-thresholds}\label{tab:numerical-threshold-comparison}
\end{table}
Appendix~\ref{app:numerical-thresholds} lists the individual modal
values and the fixed-speed formulas used to compute them. We use these
approximations only to compare our thresholds with earlier numerical
results.

We linearize \((E_\omega)\) at the \(n\)-jet on the full mean-zero
vorticity space \(L_0^2(\mathbb S^2)\), using the travelling longitude
\(\varphi+2\omega t/\kappa_n\).

Put
\[
 M_n=\frac{\sqrt{2n+1}}2,\qquad
 b_n=\max_{[-1,1]}\Psi_n',\qquad
 \omega_{\mathrm R}^+(n)=\frac{\kappa_nb_n}{2}.
\]
For even \(n\), \(\Psi_n'\) is odd and
\(\Ran(\Psi_n')=[-M_n,M_n]\), so \(b_n=M_n\).
For odd \(n\), \(\Psi_n'\) is even and
\[
 \Psi_n'(\pm1)=-M_n,\qquad
 \Ran(\Psi_n')=[-M_n,b_n],\qquad 0<b_n<M_n.
\]
{It follows that \(Q'_{\omega,n}\) takes both signs precisely for
\(-\kappa_n M_n/2<\omega<\omega_{\mathrm R}^+(n)\). Rayleigh's criterion
gives spectral stability at and beyond these two bounds. {The modal
bounds in Proposition~\ref{prop:odd-equivalent-thresholds} imply, for
every \(n\ge4\),}
\[
 -\frac{\kappa_n M_n}{2}<\omega_{\rm cr}^-(n)<0
 <\omega_{\rm cr}^+(n)<\omega_{\mathrm R}^+(n).
\]
Thus the jet is spectrally stable on
\((-\kappa_n M_n/2,\,\omega_{\rm cr}^-(n)]\) and
\([\omega_{\rm cr}^+(n),\,\omega_{\mathrm R}^+(n))\), even though the
gradient changes sign throughout both intervals. Between the two sharp
thresholds, Theorem~\ref{thm:all-integer-global-threshold} gives an
exponentially growing mode at every rotation rate.}

{For the five-jet, \(U_5(s)=-\sqrt{11}(21s^4-14s^2+1)/16\)
has maximum \(b_5=\sqrt{11}/12\) at \(s^2=1/3\).
Since \(10>15b_5\), Rayleigh's criterion gives spectral stability
at \(\omega=10\). For the negative threshold in order four,
\eqref{eq:highest-threshold-bound} gives
\[
 \omega_4^-(5)<-15M_5+5(M_5+b_5)
 =-\frac{55\sqrt{11}}{12}<-10<-M_5 .
\]
The first case in the proof of Theorem~\ref{thm:global-negative-instability}
therefore gives a growing mode of order four at \(\omega=-10\).}
{To determine the thresholds, we fix the magnitude of the exterior
phase speed and regard the magnitude of the rotation rate as the
eigenvalue parameter.}

{For \(1\le k<n\), take \(V=U_n\) or \(V=-U_n\), fix
\(r>\max_{[-1,1]}V\), and set \(p(s)=1-s^2\), \(D(s)=r-V(s)\).
Let \(\mu_{j,k}(r;V)\), in increasing order starting at \(j=1\),
be the eigenvalues of
\begin{equation}\label{eq:intro-weighted-rotation}
 -\bigl(p^2D^2w'\bigr)' +(k^2-1)D^2w
       =2(\mu-r)pD\,w,\qquad -1<s<1.
\end{equation}
{For each eigenfunction \(w\), we require that the associated stream
function profile \(\Phi=\sqrt p\,D w\) belong to \(D(A_k)\), where
\(A_k=-\Delta_k\) is the positive spherical Laplacian in order \(k\). Equivalently,
\(\Phi\) has finite spherical Dirichlet integral and
\(\zeta=\Delta_k\Phi\in L^2(-1,1)\), as in
\eqref{eq:stream-strong-space}. The vorticity condition comes from the conserved Hamiltonian form.
At these regular speeds, variational tests may use the larger space
\(\mathcal H_k=D(A_k^{1/2})\) in \eqref{eq:stream-energy-space}.} In the positive and
negative threshold formulas the laboratory phase speeds are
\(c_{\rm phys}=-r\) for \(V=U_n\) and \(c_{\rm phys}=r\) for
\(V=-U_n\), respectively.
\par}

\begin{theorem}[The two stability thresholds for every degree $n\ge4$]
\label{thm:all-integer-global-threshold}
Let \(n\geq4\) be an integer, let
\(\kappa_n=n(n+1)\), and normalize
\(\Psi_n=-\sqrt{2n+1}\,P_n/\kappa_n\).
{With the eigenvalues of \eqref{eq:intro-weighted-rotation}, define
\begin{equation}\label{eq:intro-weighted-thresholds}
 \begin{aligned}
 \omega_{\rm cr}^+(n)&=\max_{1\le k<n}\ \inf_{r>b_n}\mu_{n-k,k}(r;U_n),\\
 \omega_{\rm cr}^-(n)&=-\max_{1\le k<n}\ \inf_{r>M_n}\mu_{n-k,k}(r;-U_n).
 \end{aligned}
\end{equation}
}
These numbers satisfy
\(\omega_{\mathrm{cr}}^-(n)<0<\omega_{\mathrm{cr}}^+(n)\).
{{The \(n\)-jet is spectrally stable on the full mean-zero
vorticity space \(L_0^2(\mathbb S^2)\)} for
\(\omega\le\omega_{\rm cr}^-(n)\) and for \(\omega\ge\omega_{\rm cr}^+(n)\).
For every \(\omega_{\rm cr}^-(n)<\omega<\omega_{\rm cr}^+(n)\), the
linearized equation admits an exponentially growing perturbation.}
If \(n\) is even, then
\(\omega_{\rm cr}^-(n)=-\omega_{\rm cr}^+(n)\).
\end{theorem}

{Spectral stability means that the spectrum of the full linearized
generator lies in \(i\mathbb R\). A Jordan chain can still give rise
to polynomial growth. In fact,
Theorem~\ref{thm:odd-positive-critical-end-bifurcation} gives linear
growth in time at the positive threshold for odd \(n\ge5\).}

\begingroup
\begin{remark}[Scope and interpretation of the thresholds]\label{rem:threshold-interpretation}
\normalfont\leavevmode
\begin{enumerate}[label=\textup{(\roman*)},leftmargin=2.3em,itemsep=4pt]
\item \emph{The 3-jet.}
Together with P.~Germain, we determined the two sharp stability thresholds
for the 3-jet~\cite[Theorems~1.1 and~1.2]{CGLZ}. The formula
\eqref{eq:intro-weighted-thresholds} and the stability classification in
Theorem~\ref{thm:all-integer-global-threshold} extend to \(n=3\).
Indeed, our stream function is \(-\sqrt7/24\) times \(2P_3\) used in
\cite{CGLZ}, so the signs of the rotation rates are interchanged.
In our normalization,
\[
 \omega_{\rm cr}^-(3)=-\frac{33\sqrt7}{16},\qquad
 \omega_{\rm cr}^+(3)=-\frac{\sqrt7}{24}\,g_{\rm old}^{-1}(-12),
\]
where {\(g_{\rm old}\) is the supremum over \(3<y\le183\) for even latitude
profiles of order two. This equals the maximum over \(3\le y\le183\) in
\cite[(1.5)]{CGLZ} with the value at \(y=3\) defined by the one-sided Friedrichs limit.}
We verify the identification with our formula at the end of
Subsection~\ref{intro:threshold-equivalence}.

\item \emph{Three equivalent characterizations.}
Formula~\eqref{eq:intro-weighted-thresholds} takes the infimum over exterior
speeds of a weighted eigenvalue. Equivalently, one can invert the
supremum of the terminal Rayleigh branch as a function of the rotation
rate, or minimize a convex function obtained from the top of the
spectrum of a compressed self-adjoint operator. The equivalence holds
in each Fourier order before taking the maximum
(Proposition~\ref{prop:odd-equivalent-thresholds}).
The second description is useful for counting neutral modes and the
third for comparing different orders.

\item \emph{The first two degrees.}
For \(n=1,2\) the jet is spectrally stable for every
\(\omega\in\mathbb R\)~\cite[Section~4.1]{CG2022},
\cite[Sections~4.3 and~5.1]{Taylor2016}.
For nonlinear stability of degree-two Rossby--Haurwitz waves,
including orbital stability under rotations on the nonrotating
sphere, see \cite{CG2022,CWZ,DM}.

\item \emph{Location of the infimum.}
Let \(n\ge4\) and let \(k\) be any maximizing order in
\eqref{eq:intro-weighted-thresholds} for the sign in question.
For even \(n\) and either sign, and for odd \(n\) and negative
rotation, the infimum is approached only as \(r\downarrow M_n\).
It is a minimum at the boundary after continuous extension
(Remark~\ref{rem:marginalEndpointContact},
Proposition~\ref{prop:odd-threshold-existence} and
Theorem~\ref{thm:signed-crossing-count}).
For odd \(n\) and positive rotation it is attained at a unique interior
point \(r_*>b_n\), where the terminal branch has a quadratic tangency
with the neutral level
(Theorem~\ref{thm:odd-positive-critical-end-bifurcation}).
\end{enumerate}
\end{remark}
\par\endgroup

\subsection[How to prove stability and instability]{{How to prove stability and instability}}
\label{intro:strategy}

\leavevmode\emph{Which Fourier orders must we control?}
At and beyond the two thresholds we must exclude exponential growth
in every longitudinal Fourier order. At each rate strictly between the
thresholds, a growing mode in a single order suffices. That order may
vary with \(\omega\). Proving growth near the two thresholds therefore
leaves open the question of how to cover the intervening rates.

{When the rotation rate lies in the closed velocity range, we obtain
more precise information about individual orders. We state and prove
the corresponding result in Section~\ref{sec:internal-instability}.}

\paragraph{Step 1. Express the two requirements as an index count.}
{In Fourier order \(k\ge1\), the travelling-frame generator
is \((-ikQ'_{\omega,n})\mathcal L_{n,k}\), where
\(\mathcal L_{n,k}=\kappa_n^{-1}+\Delta_k^{-1}\). Its energy coefficient
in harmonic degree \(\ell\ge k\) is
\(\kappa_n^{-1}-[\ell(\ell+1)]^{-1}\). Consequently each degree
\(k\le\ell<n\) contributes one negative direction, and degree \(n\),
when present, is the energy kernel.}
Let \(N_k\) denote the number of eigenvalues with positive real part
in Fourier order \(k\), counted with algebraic multiplicity. The
Hamiltonian index formula~\eqref{eq:complexIndexFormula} gives
\[
               N_k+C_k=\max\{n-k,0\}.
\]
Here \(C_k\) counts the nonpositive energy directions on the
generalized eigenspaces for imaginary eigenvalues, with the zero
root space taken modulo the kernel of the energy operator. {Hence \(N_k=0\) for \(k\ge n\). The zonal block is stationary,
and complex conjugation gives the negative Fourier orders.} The jet is spectrally stable precisely when \(C_k=n-k\)
for every \(1\le k<n\). Instability follows as soon as
\(C_k\le n-k-1\) for one \(k\). We can therefore decide stability by identifying the neutral
modes and computing the energy on their generalized eigenspaces.

On the \(\beta\)-plane, Lin, Yang and Zhu~\cite{LYZ2020}
combined a classification of neutral modes with a Hamiltonian index
formula to determine the sharp stability boundary for sinusoidal
shear flow. Here the number of negative directions in a single Fourier
order can be as large as \(n-1\).

\paragraph{Step 2. Locate neutral modes on the exterior branches.}
\begingroup
In laboratory coordinates, the stream function of a neutral wave
has the form \(e^{ik(\varphi-ct)}\Phi(s)\), where the phase speed \(c\)
is real. Substitution into the linearized equation gives
\[
 (U_n+c)(\Delta_k+\kappa_n)\Phi=(2\omega+\kappa_n c)\Phi,
 {\qquad \Phi\in D(A_k),\quad \zeta=\Delta_k\Phi.}
\]
For \(c<-b_n\) or \(c>M_n\), we may divide by \(U_n+c\) to obtain
the modified Rayleigh operator
\[
 \Delta_k-\frac{2\omega+\kappa_n c}{U_n+c},
 \qquad \Delta_k\Phi=(p\Phi')'-\frac{k^2}{p}\Phi .
\]
Write \(\lambda_{j,k}(c,\omega)\) for its eigenvalues in decreasing
order. Neutral modes occur where a branch meets \(-\kappa_n\).
At fixed \(\omega\), let \(g_{j,k,+}\) and \(g_{j,k,-}\) be the suprema
of this branch over \(c<-b_n\) and \(c>M_n\), respectively.
By Proposition~\ref{prop:odd-equivalent-thresholds}, the modal
threshold is the rotation rate at which the supremum of the
terminal branch \(j=n-k\) equals \(-\kappa_n\).
\par\endgroup
If \(g_{n-k,k,\pm}(\omega)>-\kappa_n\), the first \(n-k\) branches
all lie above the neutral level at some common speed, by branch ordering.
Each lies below the level for sufficiently large speed magnitude, so
each must meet it. On the stable side, the energy signs at these contacts
give at least one index direction per branch. This exhausts the
index and explains why the threshold formula involves the label \(n-k\).
At an endpoint contact we must also verify that the limiting mode has
square-integrable vorticity.

{If \(g_{n-k,k,\pm}(\omega)<-\kappa_n\) for a chosen order \(1\le k<n\),
the terminal branch has no contact on the corresponding exterior side.
In the exterior counts used to prove instability, each remaining
eligible branch in the chosen block or sector contributes
\emph{at most one negative direction over all its contacts}.
Indeed, the crossing direction precludes a second contact on that
branch, and the root space at a contributing contact is a single
negative line
(Lemma~\ref{lem:signatureCrossingCount}, Theorem~\ref{thm:signed-crossing-count},
and Subsection~\ref{ind:core}).
We also include internal and edge neutral modes in the center count
of Step~1, counting a branch contact at the velocity edge only once.
If the resulting full-block index satisfies \(C_k\le n-k-1\),
then \(N_k=n-k-C_k\ge1\), so the jet has a growing mode of order \(k\).
{For odd \(n\), Step~5 applies the same argument to the
invariant sector \(E_k\) spanned by the harmonics of even degree in
order \(k\). Exactly \(d=\lceil(n-k)/2\rceil\) of these degrees lie
below \(n\). The restricted index formula~\eqref{aoStr:index} therefore
gives \(U_E=d-C_E\), so \(C_E\le d-1\) suffices for growth in this sector.}\par}

{The third characterization in Remark~\ref{rem:threshold-interpretation}
allows us to compare Fourier orders in Step~5. For odd \(n\), the terminal
harmonic has even degree \(n-1\), so we may restrict the compressed
operator in \eqref{aoStr:top-formula} to \(E_k\). Testing it on individual
harmonics or their linear combinations gives bounds on the top of its
spectrum.}

\paragraph{{Step 3. Classify internal neutral modes at arbitrary rotation.}}
{Fix \(\omega\in\mathbb R\) and a longitudinal Fourier order \(k\ge1\).
A neutral mode is internal if its phase speed \(c\) belongs to
\((-b_n,M_n)=\operatorname{int}\Ran(-U_n)\). The zeros of
\(q(s)=U_n(s)+c\) determine the critical latitudes. Their locations
and multiplicities depend only on \(c\), whereas the rotation rate
enters the Rayleigh equation through \(A=2\omega+\kappa_n c\).
If \(A=0\), the undivided equation gives
\((\Delta_k+\kappa_n)\Phi=0\) almost everywhere, since \(q\) has
only finitely many zeros. This gives precisely the degree-\(n\)
harmonic for each \(1\le k\le n\).

For \(A\ne0\), square-integrability of the vorticity requires
\(\Phi/q\in L^2\), and \(\Phi\) is locally \(H^2\) away from the
poles. At each simple zero, \(\Phi\) vanishes and the two one-sided
limits of \(\Phi'\) agree. Put \(p=1-s^2\) and \(G=\Phi/(\sqrt p\,q)\)
on each interval where \(q\ne0\). Since \(q\) changes sign at a
simple zero, on one adjacent interval \((c+\omega)q\ge0\).
All terms in the integrated equation for \(G\) are then nonnegative.
If \(k\ge2\) or \(c\ne-\omega\), the profile must vanish on that
interval. The zero Cauchy data then propagate across the simple zero
(Lemma~\ref{lem:simple-layer-elimination}). At a double zero,
both \(\Phi\) and \(\Phi'\) vanish. A profile on one side can
therefore be extended by zero across that latitude if its vorticity
is square integrable up to the layer.

For \(k=1,\ c=-\omega\), the weighted equation instead makes \(G\)
constant on each component. The constants agree across simple zeros
and can be chosen independently across double zeros. These are the
rotational modes. Their only overlap with the degree-\(n\) family is
at \(k=1,\ c=\omega=0\). For even \(n\), the ordering of the critical
values and the estimates at the extremal critical levels exclude
every remaining profile (Theorem~\ref{thm:internalResonantClassification}).

For odd \(n\), two double layers at \(\pm a\) may enclose an interval
on which \(q\) has constant sign. A nonrotational mode with speed \(c_a=-U_n(a)\)
is trapped between these layers precisely when the component
problem~\eqref{eq:paired-component-problem} on \((-a,a)\) has an
eigenvalue \(\mu\) satisfying
\[
 0<\mu<\tfrac58(\kappa_n-2)|c_a|,\qquad
 \omega=-c_a-\tfrac12\sigma_a\mu,\qquad
 \sigma_a=\operatorname{sgn}(U_n+c_a)\ \text{on }(-a,a).
\]
Here \(a\) is an internal paired critical latitude and \(1\le k<n\).
The strict cutoff ensures that extension by zero gives
square-integrable vorticity (Theorem~\ref{thm:complete-internal-classification}).
The five-jet has no such pair. The seven-jet has a trapped mode in
order \(k=2\) (Proposition~\ref{prop:odd-trapped-existence}).
For fixed \(n,k,\omega\), the resonance relation selects at most
one eigenvalue for each pair. Any such eigenvalue is simple, and {the corresponding
root space coincides with the trapped eigenline}, so it contributes at most one direction to
\(C_k\) (Corollary~\ref{cor:fixed-trapped-multiplicity} and
Proposition~\ref{prop:odd-k2-signature-count}).\par}

\noindent{\emph{Application to rotations in the velocity range.}
Now suppose \(\omega\in[-M_n,b_n]=\Ran U_n\).
Lemma~\ref{prop:neutralSpeedScope} places all neutral speeds in the
closed interval spanned by \(\Ran(-U_n)\) and \(-\omega\).
Under this hypothesis the interval is exactly \([-b_n,M_n]\).
The preceding classification therefore covers all speeds except the
two endpoints.}

{For even \(n\), an endpoint mode must be the unsplit
rotational mode (Lemma~\ref{lem:endpointNeutralWithinRange}).
The degree-\(n\) harmonic disappears in the energy-kernel quotient.
In order one the rotational family accounts for one negative
direction, or two at a split rotational level. At \(\omega=0\) the
single contribution comes from a generalized vector.
Thus \(N_k=n-k\) for \(2\le k<n\), and \(N_1=n-2\) except at the
split rotational levels, where \(N_1=n-3\)
(Theorem~\ref{omega-in-Ran-Psinderivative}).}

\begingroup
For odd \(n=2m+1\ge5\), there are \(m-2\) internal pairs.
In orders \(2\le k<n\), both endpoints are excluded and the zero
root has quotient index zero. Thus \(N_k\ge n-k-(m-2)\), which
suffices for \(k\le m+2\). For \(k\ge m+3\), completing a square
in the component form gives \(\mu\ge(k^2-1)|c_a|\)
(Lemma~\ref{lem:trapped-lower}). The bounds on the critical values then imply that a trapped
resonance would require \(|\omega|\ge(k^2+1)|c_a|/2>M_n\).
Thus \(N_k=n-k\) in these higher orders. In order one, at most
three independent rotational pieces and \(m-2\) trapped lines can
contribute. At zero rotation the rotational contribution is replaced
by one direction in the zero root space modulo the energy kernel.
Thus \(N_1\ge m-1\). Theorem~\ref{thm:internal-range-instability}
gives the counts and completes the odd-degree part of
Theorem~\ref{thm:all-orders-velocity}.
\par\endgroup

\paragraph{{Step 4. Count exterior contacts for even jets and for odd jets at negative rotation.}}
{When \(\omega\notin[-M_n,b_n]\), the speed bound also
allows exterior contacts. The internal classification still applies.
For odd \(n\), a trapped mode has \(\sigma_a=\operatorname{sgn}c_a\),
so its rotation rate has magnitude \(|\omega|=|c_a|+\mu/2\).
A rotation rate outside the velocity range may therefore
still admit an internal resonance. We must count its possible
contribution together with those of the exterior contacts.}

For the 3-jet, Constantin, Germain, Lin and Zhu used conservation
of angular momentum to seek unstable modes in the orthogonal complement
of the degree-one harmonics. Each of the two relevant parity sectors
then has one negative direction, and the Hamiltonian index reduces
the problem to finding an extremum of
a principal {Rayleigh eigenvalue in each sector} \cite[Sections 1.4, 3 and 4]{CGLZ}.
{At a singular edge we distinguish the limiting eigenvalue
of the quadratic form from a neutral mode of the Euler equation.
{The latter requires \(\Phi\in D(A_k)\). In particular,
\(\Delta_k\Phi\in L^2(-1,1)\) must be verified separately for a
limiting form eigenfunction.}}
We retain the degree-one harmonics in the perturbation space.
For higher-degree jets, several branches in a single sector can carry
negative energy. Ordering the branches at a fixed \(c\) does not tell
us how often a given branch crosses the neutral level as \(c\) varies.
Even a zero-energy eigenvector at a double contact may belong to a
two-dimensional generalized eigenspace with one negative direction.
We must therefore bound the total index on the root spaces.

For even \(n\), a sharp endpoint barrier fixes the orientation of
exterior contacts. For \(M_n<\omega<\kappa_n M_n/2\) and a contact
\(c\le-M_n\), normalize \(\|\Phi\|_2=1\) and put \(\zeta=\Delta_k\Phi\).
Then \eqref{eq:generalSignatureDerivative} gives
\[
 \langle\cL_{n,k}\zeta,\zeta\rangle
  =(c+2\omega/\kappa_n)D_c^-\lambda_{j,k}(c,\omega)<0 .
\]
{The sharp barrier \(p|U_n'|\le2(M_n-U_n)\) makes the
derivative positive, including its one-sided value at the edge. The
factor \(c+2\omega/\kappa_n\) is negative. Each contact thus carries
one negative direction and is the unique contact of its branch.
The contributing branches are precisely those with labels
\(1\le j\le n-k\) for which \(g_{j,k,+}(\omega)\ge-\kappa_n\).
By branch ordering, the terminal label determines whether all branches
contribute.} Together with the internal
classification this gives the exact count in Theorem~\ref{thm:successiveEdgeCascade}.
Reflection gives the count for the opposite rotation.

Figure~\ref{fig:spectralEdgeCascade} and Table~\ref{tab:six-jet-cascade}
illustrate the count for the six-jet in order \(k=2\). The four rates
\(e_j=\omega^{\mathrm e}_{j,2}\) satisfy
\(M_6<e_1<e_2<e_3<e_4<\Omega_6=\kappa_6M_6/2\).
At \(e_4\), the fourth neutral mode reaches the edge and still
contributes to the index. Just below \(e_4\), the three remaining
modes account for three of the four negative directions, so \(N_2=1\).
The orange labels \(N_2\) give the total algebraic multiplicity in the open
right half-plane.
The spectral coordinates in Figures~\ref{fig:spectralEdgeCascade}
and~\ref{fig:oddInstabilityMechanisms} use the laboratory time eigenvalue
\(\lambda\). A real phase speed \(c\) gives \(\lambda=-ikc\), and the
essential spectrum is \(ik\Ran(U_n)\).

\begin{figure}[p]
\centering


\begin{minipage}[t]{0.31\textwidth}
\centering
\begin{tikzpicture}[
  scale=0.635,
  every node/.style={font=\scriptsize}
]
  \spectralplaneaxes

\isolatedmode{4.00}{1}
\isolatedmode{3.58}{2}
\isolatedmode{3.16}{3}
\isolatedmode{2.74}{4}

\fill[spectralgray] (0,2.32) circle (2.4pt);
\node[right,text=black] at (0.08,2.32) {\(j=5\)};
\highermode{1.90}{6}
\highermode{1.48}{7}

\unstablecount{0}
\end{tikzpicture}

\smallskip
{\footnotesize\textup{(a)}\enspace \(\omega>\Omega_6\). Higher neutral branches \(j=6,7\) are shown when present.}
\end{minipage}
\hfill
\begin{minipage}[t]{0.31\textwidth}
\centering
\begin{tikzpicture}[
  scale=0.635,
  every node/.style={font=\scriptsize}
]
  \spectralplaneaxes

\isolatedmode{3.15}{1}
\isolatedmode{2.62}{2}
\isolatedmode{2.09}{3}
\isolatedmode{1.56}{4}

\edgecontact{5}{spectralgray}
\unstablecount{0}
\end{tikzpicture}

\smallskip
{\footnotesize\textup{(b)}\enspace \(\omega=\Omega_6\). The harmonic \(j=5\) lies at the edge.}
\end{minipage}
\hfill
\begin{minipage}[t]{0.31\textwidth}
\centering
\begin{tikzpicture}[
  scale=0.635,
  every node/.style={font=\scriptsize}
]
 \spectralplaneaxes

\isolatedmode{3.15}{1}
\isolatedmode{2.62}{2}
\isolatedmode{2.09}{3}
\isolatedmode{1.56}{4}
\unstablecount{0}
\end{tikzpicture}

\smallskip
{\footnotesize\textup{(c)}\enspace \(e_4<\omega<\Omega_6\). All four negative-energy modes are isolated.}
\end{minipage}

\par\smallskip


\begin{minipage}[t]{0.40\textwidth}
\centering
\begin{tikzpicture}[
  scale=0.635,
  every node/.style={font=\scriptsize}
]
  \spectralplaneaxes

\isolatedmode{2.65}{1}
\isolatedmode{2.12}{2}
\isolatedmode{1.59}{3}

\edgecontact{4}{spectralblue}
\unstablecount{0}

\end{tikzpicture}

\smallskip
{\footnotesize\textup{(d)}\enspace \(\omega=e_4\). The fourth mode lies at the edge.}
\end{minipage}
\hspace{0.07\textwidth}
\begin{minipage}[t]{0.40\textwidth}
\centering
\begin{tikzpicture}[
  scale=0.635,
  every node/.style={font=\scriptsize}
]
 \spectralplaneaxes

\isolatedmode{2.75}{1}
\isolatedmode{2.20}{2}
\isolatedmode{1.65}{3}

\unstablecount{1}
\end{tikzpicture}

\smallskip
{\footnotesize\textup{(e)}\enspace \(e_3<\omega<e_4\). Three exterior modes carry negative energy.}
\end{minipage}

\par\smallskip


\begin{minipage}[t]{0.40\textwidth}
\centering
\begin{tikzpicture}[
  scale=0.635,
  every node/.style={font=\scriptsize}
]
  \spectralplaneaxes

\isolatedmode{2.35}{1}
\isolatedmode{1.75}{2}

\edgecontact{3}{spectralblue}
\unstablecount{1}
\end{tikzpicture}

\smallskip
{\footnotesize\textup{(f)}\enspace \(\omega=e_3\). The third mode lies at the edge.}
\end{minipage}
\hspace{0.07\textwidth}
\begin{minipage}[t]{0.40\textwidth}
\centering
\begin{tikzpicture}[
  scale=0.635,
  every node/.style={font=\scriptsize}
]
  \spectralplaneaxes

\isolatedmode{2.45}{1}
\isolatedmode{1.82}{2}

\unstablecount{2}
\end{tikzpicture}

\smallskip
{\footnotesize\textup{(g)}\enspace \(e_2<\omega<e_3\). Two exterior modes carry negative energy.}
\end{minipage}

\caption{Evolution of the spectrum in the \(k=2\) block of the six-jet
as \(\omega\) decreases. The green segment represents the upper part
of the essential spectrum.
{Filled blue and open violet circles denote negative and positive
energy, respectively. The gray circle marks the degree-six harmonic
(\(j=5\)), which is stationary in the travelling frame. It reaches the edge in (b)
and is embedded in the essential spectrum in (c)--(g), where it is omitted.}
The modes at the edge in (d) and (f) have negative energy and
still contribute to the neutral index. The number \(N_2\) in orange
counts unstable eigenvalues with algebraic multiplicity. The vertical
positions of the neutral modes are schematic.}
\label{fig:spectralEdgeCascade}

\smallskip
\begin{minipage}{.96\linewidth}
\centering
\captionof{table}{Eigenvalue counts for the six-jet in order \(k=2\).
\(C_2\) is the neutral contribution to the Hamiltonian index.
\(N_2\) counts eigenvalues in \(\Re\lambda>0\) with algebraic multiplicity.
Where listed, the panels illustrate selected rates in the indicated interval.}
\label{tab:six-jet-cascade}
\smallskip
\begin{tabular}{@{}lccc@{}}
\toprule
Rotation rate & Figure~\ref{fig:spectralEdgeCascade} & \(C_2\) & \(N_2\) (unstable)\\
\midrule
\(\omega\ge e_4\)       & (a)--(d) & 4 & 0\\
\(e_3\le\omega<e_4\)    & (e), (f) & 3 & 1\\
\(e_2\le\omega<e_3\)    & (g)      & 2 & 2\\
\(e_1\le\omega<e_2\)    & None shown & 1 & 3\\
\(0\le\omega<e_1\)      & None shown & 0 & 4\\
\bottomrule
\end{tabular}
\end{minipage}
\end{figure}

{For odd \(n\) both poles attain the
minimum \(-M_n\). In the outer transition interval
\(-\kappa_nM_n/2<\omega<-M_n\), the lower-edge barrier
\(p|U_n'|\le2(U_n+M_n)\) gives a negative speed derivative at
every contact on the exterior side \(c\ge M_n\).
The factor \(c+2\omega/\kappa_n\) is now positive, so each such contact
again contributes one negative direction
(Theorem~\ref{thm:signed-crossing-count}). To bound the contribution of trapped modes, we choose the Fourier
order as a function of the rotation rate. For \(\omega_{n-1}^-(n)<\omega<-M_n\) use order \(n-1\), which has no
trapped mode {by Lemma~\ref{lem:no-highest-trapped-mode}}. For
\(\omega_{\rm cr}^-(n)<\omega\le\omega_{n-1}^-(n)\) use an order
attaining the global minimum. All negative rotation rates that admit a trapped mode lie strictly
above the second interval (Lemma~\ref{lem:rate-separation}).
In each interval, the terminal branch of the chosen order has no
exterior contact. Hence \(C_k\le n-k-1\). At and below the global threshold the jet is
spectrally stable in the full space by Theorem~\ref{thm:global-negative-stability}.}

Figure~\ref{fig:oddInstabilityMechanisms}(e) shows the last
neutral contact at the lower edge \(-ikM_n\).

\paragraph{{Step 5. Join the instability intervals for odd jets at positive rotation.}}
{Fix an odd degree \(n\ge5\) and put
\(\Omega=\max_{1\le k<n}\omega_k^+(n)=\omega_{\rm cr}^+(n)\).
Theorem~\ref{aoStr:stable} gives spectral stability in the full
space for \(\omega\ge\Omega\), including the endpoint. To prove growth
throughout \([0,\Omega)\), we first examine how a growing mode appears
in a fixed order. We then choose an order that gives growth at each
rotation rate.}

\begin{figure}[!t]
\centering
\begin{tikzpicture}[x=1cm,y=1cm,>=stealth,font=\small,
  box/.style={draw=diagramblue!35,rounded corners=2pt}]
\draw[box] (0,7.06) rectangle (14.4,10.99);
\node[anchor=west,font=\small\bfseries] at (.26,10.66)
  {{(a) Positive rotation near the modal threshold \(\omega_*=\omega_k^+(n)\)}};
\draw[->] (.44,8.56)--(6.67,8.56) node[below] {{\(x\)}};
\draw[->] (.78,7.34)--(.78,10.08) node[left] {\(F\)};
\draw[densely dashed,gray] (1.40,7.72)--(1.40,9.76);
\node[anchor=north] at (1.40,8.54) {\(b_n\)};
\draw[abovefold,domain=2.10:5.25,samples=54]
  plot (\x,{9.40-.70*(\x-3.67)*(\x-3.67)});
\draw[atfold,domain=2.36:5.00,samples=52]
  plot (\x,{8.56-.70*(\x-3.67)*(\x-3.67)});
\draw[belowfold,domain=2.69:4.65,samples=42]
  plot (\x,{7.97-.70*(\x-3.67)*(\x-3.67)});
\draw[positiveenergy] (2.575,8.56) circle (2.4pt);
\draw[negativeenergy] (4.765,8.56) circle (2.4pt);
\node[anchor=south east,font=\footnotesize] at (2.54,8.58) {{\(x_L\)}};
\node[anchor=south west,font=\footnotesize] at (4.80,8.58) {{\(x_R\)}};
\node[anchor=south,font=\footnotesize] at (3.67,8.58) {{\(x_*\)}};
\node[anchor=west] at (7.04,9.78)
  {{\(F\simeq\beta_*(\omega-\omega_*)-a_*(x-x_*)^2\)}};
\foreach \y/\curve/\lab in {9.16/abovefold/{\(\omega>\omega_*\)},8.58/atfold/{\(\omega=\omega_*\)},8.00/belowfold/{\(\omega<\omega_*\)}}{
 \draw[\curve] (7.10,\y)--(7.75,\y);
 \node[anchor=west] at (7.84,\y) {\lab};
}

\node[anchor=west,font=\small\bfseries] at (.18,6.73)
  {{Laboratory eigenvalues \(\lambda=ikx\) of the colliding pair}};
\foreach \shift/\stage/\rate in {0/b/{\(\omega>\omega_*\)},4.9/c/{\(\omega=\omega_*\)},9.8/d/{\(\omega<\omega_*\)}}{
 \begin{scope}[shift={(\shift,0)}]
   \draw[box] (0,2.94) rectangle (4.60,6.43);
   \node[font=\small\bfseries] at (2.30,6.15) {(\stage) \rate};
   \draw[->] (.31,4.10)--(4.08,4.10) node[right,font=\scriptsize] {\(\Re\lambda\)};
   \draw[->] (2.12,3.52)--(2.12,5.85)
     node[right,font=\scriptsize] {\(\Im\lambda\)};
   \draw[essential] (2.12,3.65)--(2.12,4.47);
 \end{scope}
}
\node[anchor=east,font=\scriptsize] at (2.04,4.49) {\(kb_n\)};
\node[anchor=east,font=\scriptsize] at (2.04,3.65) {\(-kM_n\)};
\draw[positiveenergy] (2.12,4.95) circle (2.6pt)
 node[right=3pt,text=black,font=\scriptsize] {{\(ikx_L,\ E>0\)}};
\draw[negativeenergy] (2.12,5.45) circle (2.6pt)
 node[right=3pt,text=black,font=\scriptsize] {{\(ikx_R,\ E<0\)}};
\node at (2.30,3.18) {{Two neutral modes}};
\draw[draw=black!75,fill=white,line width=1pt] (7.02,5.21) circle (4pt);
\fill[black!75] (7.02,5.21) circle (1.6pt);
\node[right,font=\footnotesize] at (7.15,5.21) {{\(ikx_*,\ E=0\)}};
\node at (7.20,3.18) {{One double eigenvalue}};
\fill[spectralorange] (12.80,5.16) circle (2.6pt);
\fill[gray] (11.04,5.16) circle (2.6pt);
\node[above,font=\footnotesize] at (12.80,5.21) {growth};
\node[above,font=\footnotesize] at (11.04,5.21) {decay};
\node at (12.10,3.18) {{One growing member}};

\draw[box] (0,0) rectangle (14.4,2.70);
\node[anchor=west,font=\small\bfseries] at (.26,2.39)
  {{(e) Negative rotation near the global threshold, in a minimizing Fourier block}};
\draw[->] (.70,1.60)--(13.78,1.60) node[above] {\(\omega\)};
\draw[thick] (7.20,1.48)--(7.20,1.72);
\node[anchor=south,font=\footnotesize] at (7.20,1.73) {\(\omega_{\rm cr}^-(n)\)};
\node[align=center] at (2.62,.75) {{Exterior neutral mode}\\{below the lower edge}};
\node[align=center] at (7.20,.75) {{Neutral mode at \(-ikM_n\)}\\{still counted at equality}};
\node[align=center] at (11.76,.75) {{Neutral index falls short}\\{a growing mode exists}};
\end{tikzpicture}
\caption{Odd jets, \(n\ge5\). In (a) each real zero \(x\) of \(F\) gives a
neutral mode with phase speed \(c=-x\).
{Line styles distinguish the rotation rates. In (a) and (b), as
in Figure~\ref{fig:spectralEdgeCascade}, filled blue and open violet circles
denote negative and positive energy, respectively.}
Panels (b)--(d) track the colliding pair in the laboratory spectrum.
The vertical scales are schematic. The green segment is \(ik[-M_n,b_n]\), and
\(E=\langle\cL_{n,k}\zeta,\zeta\rangle\) is the energy of an eigenvector.
At \(\omega_*\) the two eigenvalues coincide above the upper edge.
Just below \(\omega_*\), they are reflections of one another across
the imaginary axis and give one growing and one decaying mode. In
panel (e) the negative rotation rate increases toward zero. The jet
is spectrally stable at the lower-edge contact. Immediately to the
right of this contact the Hamiltonian index forces growth.}
\label{fig:oddInstabilityMechanisms}
\end{figure}
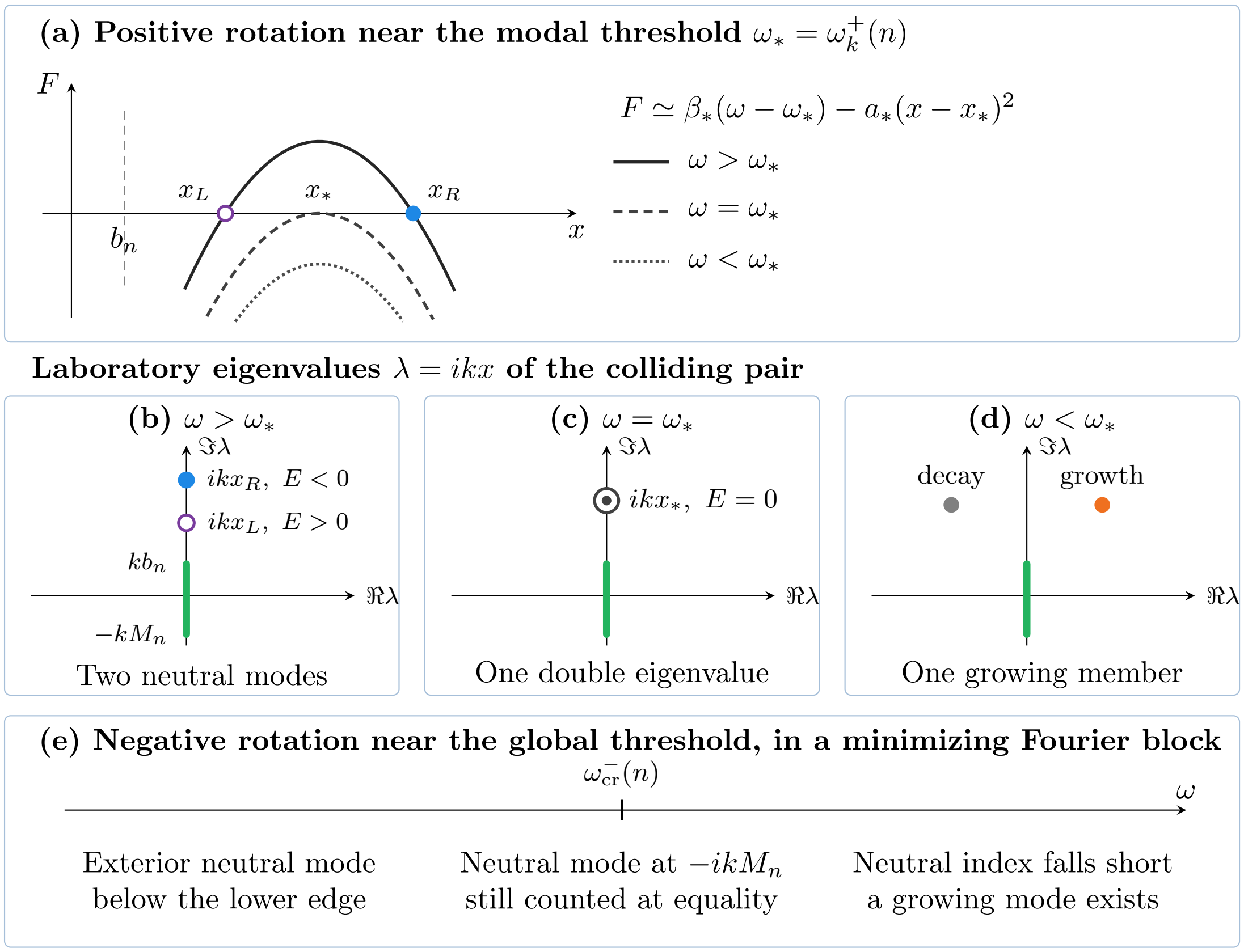

\Needspace{6\baselineskip}
{\emph{Local onset.}
For \(1\le k<n\), put \(x=-c>b_n\) and
\(F(x,\omega)=\lambda_{n-k,k}(-x,\omega)+\kappa_n\).
At \(\omega_*=\omega_k^+(n)\) the terminal branch has a regular
exterior contact \(x_*>b_n\) with}
\[
 F=F_x=0,\qquad a_*=-\tfrac12F_{xx}>0,\qquad
 \beta_*=F_\omega>0 .
\]
Just above \(\omega_*\), the two isolated imaginary eigenvalues
correspond to modes of opposite energy. At equality, the common
eigenvector has zero energy, but the generalized eigenspace still
contains one negative direction.
{If the order attains \(\Omega\), the length-two Jordan chain
gives a solution growing linearly in time at the spectrally stable
rate \(\omega=\Omega\) (Theorem~\ref{thm:odd-positive-critical-end-bifurcation}).}
Just below \(\omega_*\), the growing member of this pair has real part
of order \(\sqrt{\omega_*-\omega}\)
(Figure~\ref{fig:oddInstabilityMechanisms}(a)--(d) and
Theorem~\ref{thm:odd-positive-critical-end-bifurcation}).
{How far does growth persist as \(\omega\) decreases? The local
expansion alone cannot answer this question. We return to the index
formula and apply it at each fixed rate.}

{\emph{Starting at zero.} Set \(B_n=n(n-1)b_n/2\).
{For each \(k\in\{n-2,n-1\}\), the only degree below \(n\)
in \(E_k\) is \(n-1\). Lemma~\ref{oddrev:starter} gives one eigenvalue in the open
right half-plane, counted with algebraic multiplicity in that sector, for
\(0\le\omega<\omega_k^+(n)\). To continue past \(B_n\), choose the
order \(k_0\) for which the unit terminal harmonic satisfies
\(\langle U_ne,e\rangle>0\). By Lemma~\ref{lem:terminal-anchor-means},
\(k_0=n-2\) for \(n\equiv1\pmod4\) and \(k_0=n-1\) for
\(n\equiv3\pmod4\), and \(\omega_{k_0}^+(n)>B_n\).}}

{\emph{Counting contacts at a fixed rate.}
Fix \(1\le k<n\) and \(B_n\le\omega<\omega_k^+(n)\).
Since \(B_n>(5\kappa_n+6)b_n/16\), Lemma~\ref{aoStr:high-exclusions}
leaves only regular exterior contacts in \(E_k\).
Below its threshold the terminal branch has no contact.
The remaining task is to show that the contacts on each of the
\(d-1\) lower branches contribute at most one negative direction
in total.}

{In the notation of Subsection~\ref{ind:core}, put
\[
 h=\frac{\omega-B_n}{b_n},\qquad h_k=\frac{\omega_k^+(n)-B_n}{b_n},
 \qquad g=1-\frac{U_n}{b_n},\qquad K=\bigl((\kappa_n+\Delta_k)|_{E_k}\bigr)^{-1}.
\]
The inverse exists since degree \(n\) is absent.
At \(x=b_n(1+r)\), \(r>0\), the neutral equation for
\(\eta=(\kappa_n+\Delta_k)\Phi\) becomes
\[
 M(r)\eta=0,\qquad M(r)=g+r-\tau_rK,\qquad
 \tau_r=2n-2h+\kappa_n r .
\]
{Testing the variational formula \eqref{aoStr:top-formula} at \(t=b_n\tau_r\)}
shows that \(M(r)\) has a negative direction for \emph{every} \(r>0\),
since \(\omega<\omega_k^+(n)\).}

{The pointwise criterion in Theorem~\ref{thm:midpoint} reduces
this count to the quadratic form estimate at the upper velocity edge
\[
 \langle(g-TK)f,f\rangle\ge0
 \qquad(f\in E_k,\ f\perp e),
\]
together with the two scalar inequalities in \eqref{eq:far}.
These estimates exclude all exterior contacts of nonnegative
energy. Each lower branch can then have at most one contact, whose
root space is a single negative-energy line. Thus \(C_E\le d-1\),
and the restricted index formula gives a growing mode. The proof
rests on the decomposition along \(e\) and \(e^\perp\) in
Subsection~\ref{ind:core}.}

{\emph{Joining the intervals.} Choose any order \(k_*\)
attaining \(\Omega\). For \(n=5\) all eligible orders give growth on
\(0\le h<h_k\). For odd \(n\ge7\) we prove \(h_2<h_3\), so \(k_*\ne2\).
Order one and all orders \(4\le k<n\) give growth on \(0\le h<h_k\).
It remains to treat the case \(k_*=3\).}

{For \(7\le n\le17\), disjoint trials give growth in order three
for \(-1/2\le h<h_3\) (Subsection~\ref{sec:smallshift}).
Thus \(k_*\) covers \([B_n,\Omega)\) for all odd \(5\le n\le17\)
(Proposition~\ref{v21:small}).}

{For odd \(n\ge19\), Proposition~\ref{v21:large} gives
\[
 h_2<\tfrac74 n^{2/3}<h_3,\qquad
 h_4>h_0,\qquad h_0=\tfrac75 n^{2/3}.
\]
The Green function estimate in Appendix~\ref{sec:green-three}
gives growth in order three for \(h_0\le h<h_3\).
Since \(h_4>h_0\), order four covers \(0\le h\le h_0\), including
the common endpoint. Every maximizing order covers
\([B_n+b_nh_0,\Omega)\), even if the maximum is attained in several orders.}

{In Section~\ref{sec:r3-hamiltonian} we prove the equivalence of the
three threshold formulas and derive the Hamiltonian index formula.}
In Sections~\ref{sec:r3-even-neutral}--\ref{sec:positiveCriticalRate}
we treat even jets. For odd degrees,
Sections~\ref{sec:internal-classification}--\ref{sec:odd-negative-threshold}
{classify the internal modes, determine instability in the velocity range,}
and establish the negative threshold.
In Section~\ref{sec:odd-positive-outer} we establish the positive
threshold for odd jets. Appendices~\ref{app:fixed-edge-moments}--\ref{sec:small}
provide the harmonic, profile and modal estimates used in that proof.
{Appendices~\ref{int:counts}, \ref{r3p:modal-onset-appendix}
and~\ref{app:numerical-thresholds} give the exact counts in selected
sectors, the local bifurcation at each positive modal threshold for odd
jets, and the numerical comparisons, respectively.}

\section[Threshold formulas and the Hamiltonian index]{Threshold formulas and the Hamiltonian index}\label{sec:r3-hamiltonian}
\subsection[Three equivalent characterizations of the thresholds]{Three equivalent characterizations of the thresholds}
\label{intro:threshold-equivalence}
\begingroup
For each longitudinal order, we show that the weighted eigenvalue
problem, the generalized inverse of the Rayleigh level function and
the compressed operator yield the same threshold. This equivalence
holds before we compare the orders and extends to \(n=3\).
Fix \(n\ge3\), \(1\le k<n\), and write \(m=n-k\),
\(\kappa=\kappa_n\). In \(X_k=L^2(-1,1)\), let \(A_k=-\Delta_k\)
be the positive spherical Laplacian with orthonormal eigenfunctions
\(\phi_{\ell,k}\) proportional to \(P_\ell^k\), \(\ell\ge k\).
The stream function of a vorticity mode in \(X_k\) belongs to \(D(A_k)\).
For variational arguments we use the larger form domain
\(\mathcal H_k=D(A_k^{1/2})\). Subsection~\ref{sec:hamiltonian-factors} explains how these spaces
arise from the Hamiltonian formulation, and
Proposition~\ref{prop:stream-vorticity-domain} characterizes them explicitly.

\paragraph{The terminal Rayleigh level.}
Write \(\varsigma=+1\) or \(-1\), \(V=\varsigma U_n\),
\(e=\max V\), \(v=\min V\), and \(a=\varsigma\omega\ge0\).
We write the laboratory phase speed as \(c=-\varsigma r\) with \(r>e\).
Thus \(e=b_n\) for the positive sign and \(e=M_n\) for the negative
sign. The neutral equation in the laboratory frame is
\[
 (U_n+c)(\Delta_k+\kappa)\Phi=(2\omega+\kappa c)\Phi .
\]
{Since \(r>e\), multiplication by \((r-V)^{-1}\) is bounded.
The neutral equation is therefore equivalent to
\[
 \begin{aligned}
 S_r(a)\Phi&=0,\qquad 0\ne\Phi\in D(A_k),\\
 S_r(a)&=H-(\kappa r-2a)D^{-1},\qquad
 H=\kappa-A_k,\qquad D=r-V.
 \end{aligned}
\]
In particular, \(D(S_r(a))=D(A_k)\).}
In decreasing order, the eigenvalues of \(S_r(a)\) are
\(\ell_j(r,a)=\lambda_{j,k}(-\varsigma r,\varsigma a)+\kappa\),
where \(\lambda_{j,k}\) are the modified Rayleigh eigenvalues of
Step~2 in Subsection~\ref{intro:strategy}. Only the first \(m\) eigenvalues of \(H\) are positive.
We therefore reserve the term \emph{terminal} for the branch with
label \(m\).

For \(0\le a\le\kappa e/2\) put
\[
 g_{j,k,\varsigma}(\varsigma a)
   =\sup_{r>e}\lambda_{j,k}(-\varsigma r,\varsigma a).
\]
The supremum is unchanged if we include \(r=e\) by taking the
one-sided form limit. Indeed,
\[
 \frac{\kappa r-2a}{r-V}
 =\frac{\kappa e-2a}{r-V}+\frac{\kappa(r-e)}{r-V}.
\]
As \(r\downarrow e\), the first term increases to the endpoint
potential. The second is bounded by \(\kappa\) and tends to zero
almost everywhere. For \(2a<\kappa e\) the limiting form domain is
\(\mathcal H_k\cap L^2((e-V)^{-1}\,ds)\). At \(2a=\kappa e\) the
first term vanishes and the domain is \(\mathcal H_k\).
To prove convergence to the Friedrichs levels, we apply the min--max
principle to \(-S_r(a)\).
On any fixed finite-dimensional trial space in the limiting form
domain, the forms converge uniformly on the unit sphere. This gives
the upper bound. Conversely, the first \(j\) orthonormal eigenfunctions along any
sequence of speeds approaching \(e\) are uniformly bounded in
\(\mathcal H_k\) by the upper bound and the nonnegativity of the potential. After taking a subsequence
they converge weakly there and strongly in \(X_k\), by compactness
of the embedding. For any fixed linear combination, lower
semicontinuity of the Dirichlet integral and Fatou's lemma for the
potential give the reverse bound on the limiting \(j\)-dimensional
space. Compactness follows directly from the eigenvalues
\(\ell(\ell+1)\) of \(A_k\). The form limit alone does not determine whether
the vorticity of an endpoint profile is square integrable.

The generalized inverses in the rotation rate are
\[
 \begin{aligned}
 g_{m,k,+}^{-1}(-\kappa_n)&=\inf\{\omega\in[b_n,\kappa_nb_n/2]:
                                      g_{m,k,+}(\omega)\ge-\kappa_n\},\\
 g_{m,k,-}^{-1}(-\kappa_n)&=\sup\{\omega\in[-\kappa_nM_n/2,-M_n]:
                                      g_{m,k,-}(\omega)\ge-\kappa_n\}.
 \end{aligned}
\]
The infimum on the positive side and the supremum on the negative
side reflect the sign convention for \(\omega\).

\paragraph{Compression away from the degree-\(n\) harmonic.}
Let \(P\) be the orthogonal projection onto
\(F=\{\phi_{n,k}\}^{\perp}\) in \(X_k\). Removing the kernel in this way makes the restriction of \(H\)
to \(F\) invertible. For \(t\ge0\) put
\[
 K_F=(H|_F)^{-1},\qquad
 Y_{k,V}(t)=\sup\sigma(PV|_F+tK_F),\qquad
 W_{k,V}(t)=\tfrac12\bigl(\kappa Y_{k,V}(t)-t\bigr).
\]
Here \(PV|_F\) compresses multiplication by \(V\) to \(F\).

\begin{proposition}[Three modal threshold formulas]\label{prop:odd-equivalent-thresholds}
With the notation above, define
\(\omega_k^\varsigma(n)=g_{m,k,\varsigma}^{-1}(-\kappa)\).
Then
\begin{equation}\label{aoStr:top-formula}
 \begin{aligned}
  \varsigma\omega_k^\varsigma(n)
   &=\inf_{r>e}\mu_{m,k}(r;V)
     =\varsigma g_{m,k,\varsigma}^{-1}(-\kappa)
     =\min_{t\ge0} W_{k,V}(t),\\
  \varsigma\omega_{\rm cr}^\varsigma(n)
   &=\max_{1\le k<n}\varsigma\omega_k^\varsigma(n).
 \end{aligned}
\end{equation}
Moreover, \(e\le\varsigma\omega_k^\varsigma(n)<\kappa e/2\) and
\[
 \operatorname{sgn}\bigl(g_{m,k,\varsigma}(\varsigma a)+\kappa\bigr)
 =\operatorname{sgn}\bigl(a-\varsigma\omega_k^\varsigma(n)\bigr)
 \quad (0\le a\le\kappa e/2).
\]
The function \(W_{k,V}\) is convex. For odd \(n\) the same threshold
is obtained by restricting the compression to the sector \(E_{n,k}\)
spanned by harmonics of even degree, for either sign of rotation.
\end{proposition}
\begin{proof}
\emph{From a fixed speed to the weighted problem.}
For \(f=\sqrt p\,D\), the differentiated Legendre equation
\((pV)''=-\kappa_n V\) gives
 \(-\Delta_1 f=\sqrt p\,(2r-\kappa_n V)\).
{Denote the quadratic form of \(S_r(a)\) by \(\mathfrak s_{r,a}\).
For compactly supported smooth \(w\), integration by parts gives}
\[
 {\mathfrak s_{r,a}[fw]}
 =2(a-r)\int_{-1}^1pD|w|^2\,ds
 -\int_{-1}^1\bigl(p^2D^2|w'|^2+(k^2-1)D^2|w|^2\bigr)\,ds .
\]
Multiplication by \(f\) maps \(C_c^\infty(-1,1)\) onto itself, and
\(\int pD|w|^2=\int D^{-1}|fw|^2\), with \(D\) bounded above and away
from zero at fixed \(r>e\). {By form density
(Proposition~\ref{prop:stream-vorticity-domain}), the identity
extends to all \(w\) with \(fw\in\mathcal H_k\). Indeed, after adding
a sufficiently large multiple of \(\int pD|w|^2\), the negative of
either side defines a squared norm equivalent to
\(\|A_k^{1/2}(fw)\|_2^2\). By polarization a weak eigenfunction
at \(a=\mu\) satisfies
\[
 \Delta_k\Phi=\bigl((\kappa_n r-2\mu)D^{-1}-\kappa_n\bigr)\Phi,
 \qquad \Phi=fw .
\]
The right side belongs to \(L^2\), so every such \(\Phi\) lies in
\(D(A_k)\). Conversely a strong solution gives a weak eigenfunction
by the same identity. This implication uses \(r>e\) and must be
checked separately at a singular edge.}
The compact embedding of \(\mathcal H_k\) gives discrete weighted
eigenvalues. The identity shows that the positive index of \(S_r(a)\)
counts the eigenvalues of \eqref{eq:intro-weighted-rotation} below
\(a\), with the nullity counting those equal to \(a\). Thus
\(\ell_m(r,a)\) has the sign of \(a-\mu_{m,k}(r;V)\), and the
nonnegative integral in the weighted Rayleigh quotient gives
\(\mu_{m,k}(r;V)\ge r\).

\noindent\emph{From the weighted problem to the level inverse.}
Put \(\alpha=\inf_{r>e}\mu_{m,k}(r;V)\). Then \(e\le\alpha<\kappa_ne/2\).
For the strict upper bound, at \(a=\kappa_ne/2\) the potential
subtracted from \(H\) is \(\kappa_n(r-e)/(r-V)\). As \(r\downarrow e\)
it is bounded by \(\kappa_n\) and tends to zero almost everywhere,
since \(V\) is a nonconstant polynomial. Its form tends uniformly to
zero on the unit sphere of the \(m\)-dimensional span of harmonics of
degrees \(k,\ldots,n-1\), where \(H\) is strictly positive. Thus
\(\ell_m(r,\kappa_ne/2)>0\) for some \(r>e\).

For \(a>\alpha\) some regular speed has \(\ell_m(r,a)>0\).
For \(0\le a<\alpha\), use \(D^{-1}\ge(r-v)^{-1}\) and min--max
at the zero \(\ell_m(r,\mu_{m,k}(r;V))=0\) to get
\[
 \ell_m(r,a)\le-2\,\frac{\mu_{m,k}(r;V)-a}{r-v}
            \le-2\,\frac{\alpha-a}{\alpha-v}<0 .
\]
The second bound follows from \(\mu_{m,k}(r;V)\ge\max\{r,\alpha\}\)
and \(a\ge0>v\). It is uniform even as \(r\downarrow e\).
At \(a=\alpha\) each \(\ell_m(r,\alpha)\le0\). To see that their
supremum is zero, choose \(r_i>e\) with
\(u_i=\mu_{m,k}(r_i;V)\to\alpha\). On the span of the first \(m\)
eigenfunctions of \(S_{r_i}(u_i)\) its form is nonnegative. Since
\(H\le\kappa_n I\), every unit vector \(\Phi\) in this span satisfies
\((\kappa_n r_i-2u_i)\langle\Phi,(r_i-V)^{-1}\Phi\rangle\le\kappa_n\).
For all sufficiently large \(i\), \(\kappa_n e-2u_i>0\), giving
\[
 \ell_m(r_i,\alpha)\ge
   -\frac{2\kappa_n(u_i-\alpha)}{\kappa_n e-2u_i}\ \longrightarrow\ 0 .
\]
This proves the sign identity and the equality of the first two
characterizations, including the case \(\alpha=e\).

\smallskip
\noindent\emph{From the fixed-speed problem to the compressed operator.}
Fix \(r>e\) and put \(D_F=PD|_F\). By the first step, the weighted
problem is equivalent to the pencil
\(H\Phi=tD^{-1}\Phi\), where \(t=\kappa r-2\mu\).
It has exactly $m$ positive eigenvalues, because $D$ is bounded and
boundedly invertible and $H$ has positive harmonic degrees $k,\ldots,n-1$.
Its smallest positive eigenvalue is therefore
$t(r)=\kappa r-2\mu_{m,k}(r;V)$.

For $t>0$ the substitution $\eta=H\Phi\in F$ gives
$D_F\eta=tK_F\eta$. Conversely, from a solution of this compressed
equation recover $\Phi=D\eta/t$. Indeed, $P\Phi=K_F\eta$ belongs to
$D(A_k)$, and $(I-P)\Phi$ is a multiple of $\phi_{n,k}$.
Thus $\Phi\in D(A_k)$ and $H\Phi=\eta$.
As $D_F\ge(r-e)I>0$, $t(r)$ is the reciprocal of the largest
positive eigenvalue of the compact {self-adjoint} operator
$D_F^{-1/2}K_FD_F^{-1/2}$. Consequently $D_F-tK_F$ is positive
definite for $0\le t<t(r)$, has bottom zero at $t(r)$, and has a
negative direction for $t>t(r)$. Its bottom is $r-Y_{k,V}(t)$.

The finite-codimension compression leaves the essential upper edge
$e$ unchanged, as does the compact perturbation $tK_F$.
Thus $Y_{k,V}(0)=e$ and $Y_{k,V}\ge e$. This function is convex
and Lipschitz by the Rayleigh quotient. The largest eigenvalue of $K_F$
is $1/(2n)$, attained in degree $n-1$, so
$Y_{k,V}(t)=t/(2n)+O(1)$ as $t\to\infty$.
Hence $\{t\ge0:Y_{k,V}(t)=e\}=[0,t_e]$ for some finite $t_e$.
The sign of the spectral bottom shows that \(Y_{k,V}(t(r))=r\) and that
\(t(r)\) is the unique parameter giving this value. Consequently
\(r=Y_{k,V}(t)\) increases continuously and strictly from \(e\)
to infinity as \(t\) runs through \((t_e,\infty)\).
Along this graph $\mu_{m,k}(r;V)=W_{k,V}(t)$.
On $[0,t_e]$ the function $W_{k,V}$ decreases with slope $-1/2$,
and it tends to infinity as $t\to\infty$. Continuity now gives
\[
 \inf_{r>e}\mu_{m,k}(r;V)
 =\inf_{t>t_e}W_{k,V}(t)=\min_{t\ge0}W_{k,V}(t).
\]
In particular \(\mu_{m,k}(r;V)\) extends continuously to \(r=e\)
with value \(W_{k,V}(t_e)\). Taking the maximum over \(k\) gives the
global identity in \eqref{aoStr:top-formula}.

\smallskip
\noindent\emph{Reduction for odd degrees.}
For odd $n$, $D$ is even. At $a=\mu_{m,k}(r;V)$ the $m$th eigenvalue of $S_r(a)$ is zero.
Since $t(r)/D$ is bounded and positive, the Dirichlet truncation argument following \eqref{eq:endpointFrobenius}
gives $m-1$ interior nodes. By simplicity and reflection the eigenfunction has latitude parity $(-1)^{m-1}=(-1)^k$
and lies in $E_{n,k}$. The restricted pencil therefore has the same smallest positive eigenvalue $t(r)$.
Multiplication by the even profile $V$ on $E_{n,k}$ has the same
essential upper edge $e$, as is seen on the northern half-interval.
Applying the same argument on $E_{n,k}$ gives the same upper curve
above $e$, and on the remaining interval both curves equal $e$.
For even $n$, multiplication by the odd function $U_n$ exchanges
latitude parities, which is why the full-block compression appears
in \eqref{aoStr:top-formula}.
\end{proof}

\paragraph{Where the infimum occurs.}
For \(n\ge4\), any minimizer \(t>t_e\) yields a regular contact on
the terminal branch at \(r=Y_{k,V}(t)>e\). For even \(n\) at either
sign of rotation and for odd \(n\) at negative rotation, the crossing
results cited in Remark~\ref{rem:threshold-interpretation}(iv)
exclude such a contact at the threshold. Since \(W_{k,V}\) decreases strictly up
to \(t_e\), the only minimizer is \(t_e\) and the threshold magnitude
is \((\kappa e-t_e)/2\). For odd \(n\) at positive rotation,
Subsection~\ref{r3p:sectors} and Appendix~\ref{r3p:modal-onset-appendix}
show that the minimum occurs strictly beyond \(t_e\).

\paragraph{The 3-jet in the present normalization.}
We verify the formula in Remark~\ref{rem:threshold-interpretation}(i).
Write \(b=\sqrt7/8\), so \(U_3=b(1-5s^2)\) and \(M_3=4b\).
For \(k=1,2\), degree two is the only degree below three in
\(E_{3,k}\). Thus \(t(r)\) is the maximum of
\[
 \frac{\langle H\Phi,\Phi\rangle}
      {\int_{-1}^1 |\Phi|^2/(r-V)\,ds}
 \qquad(0\ne\Phi\in D(A_k)\cap E_{3,k}),
\]
where \(H=12-A_k\). If a test profile gives a quotient
\(t_0>0\) at \(r=e\), its numerator is positive and its denominator
strictly decreases for \(r>e\). Thus \(t_0<t(r)\) and
\(e\le Y_{k,V}(t_0)<r\) for all \(r>e\), giving \(Y_{k,V}(t_0)=e\).

For \(V=-U_3\), put \(t_0=5b(2k+1)\) and take
\(\Phi=P_3^{k+1}\). This profile is proportional to \(sp\) for
\(k=1\) and to \(p^{3/2}\) for \(k=2\), and belongs to
\(D(A_k)\cap E_{3,k}\). In fact, \(4b-V=5bp\) and
\[
 \eta=H\Phi=(A_{k+1}-A_k)\Phi=\frac{2k+1}{p}\Phi
             =\frac{t_0}{4b-V}\Phi .
\]
Thus \(Y_{k,V}(t_0)=4b\). As \(K_F\eta=\Phi\), testing with \(\eta\)
gives
\[
 Y_{k,V}(t)\ge 4b+(t-t_0)
 \frac{\langle\Phi,\eta\rangle}{\|\eta\|_2^2}.
\]
The quotient equals \(2/15\) for \(k=1\)
and \(4/25\) for \(k=2\) by direct integration of the powers of \(p\).
Both values exceed \(1/12\).
Together with \(Y_{k,V}\ge4b\) this puts the unique minimum of
\(W_{k,V}\) at \(t_0\). The two threshold magnitudes are \(33b/2\)
and \(23b/2\), respectively, so order one gives the negative threshold
at the edge.

For \(V=U_3\) and \(k=1\), the odd profile
\(\Phi=s|s|\sqrt p\) has continuous first derivative at zero and
satisfies \(H\Phi=2\Phi/s^2\in L^2\). Since \(b-V=5bs^2\), the same
test gives \(Y_{1,V}(10b)=b\). Thus \(W_{1,V}(10b)=b\), the lower
bound for this threshold. For \(k=2\) the terminal level is the
principal eigenvalue. Its positive eigenfunction is even by reflection
and simplicity. Set \(\rho=b/3=\sqrt7/24\). On this even sector,
substituting \(r=\rho y\) and \(\omega=-\rho\omega_{\rm old}\)
gives exactly the operator in \cite[(1.4)]{CGLZ} for \(y>3\).
For \(-18\le\omega_{\rm old}\le-3\) and \(y>183\), the potential
subtracted from \(\Delta_2\) is at least \(12(y-3)/(y+12)>6\),
so the principal eigenvalue of the modified Rayleigh operator
stays uniformly below \(-12\) throughout this range. Hence the cutoff in \cite[(1.5)]{CGLZ} leaves the level inverse
unchanged.

\begingroup
At \(y=3\) the principal level is \(-6\) when \(\omega_{\rm old}=-18\).
For \(-18<\omega_{\rm old}\le-3\), the potential subtracted from
\(\Delta_2\) is \(\alpha(\alpha-1)/s^2\), where
\(\alpha(\alpha-1)=(36+2\omega_{\rm old})/15\) and \(\alpha>1\).
Finite form energy forces zero trace at the equator. On each
half-interval the positive profile \(\Phi=p|s|^\alpha\) gives the
principal Friedrichs level \(-(\alpha+2)(\alpha+3)<-12\) by the
ground-state identity. Since \(\Delta_2\Phi\sim
\alpha(\alpha-1)|s|^{\alpha-2}\) at zero, this profile belongs to
\(D(A_2)\) precisely when \(\alpha>3/2\), equivalently
\(\omega_{\rm old}>-99/8\) in this range. Thus the level \(-12\)
can be attained only at \(y>3\), and the inverse requires no strong
eigenfunction at the endpoint.

To compare the two orders, test \(Y_{2,U_3}(t)\) with \(p^2\).
The fractions of its squared norm in degrees two and four are
\(27/28\) and \(1/28\), respectively. Thus
\(Y_{2,U_3}(t)\ge\max\{3\rho,18\rho/11+5t/32\}\).
The two affine functions meet at \(t=96\rho/11\). Minimizing the
resulting lower bound for \(W_{2,U_3}\) and applying
Proposition~\ref{prop:odd-equivalent-thresholds} gives
\[
 b<150\rho/11\le\omega_2^+(3)
 =-\rho g_{\rm old}^{-1}(-12)<18\rho .
\]
Thus order two determines the positive threshold.

\smallskip\noindent
\emph{Stability and instability for the 3-jet.}
For either sign of rotation and \(k=1,2\), set
\(\alpha_k=\min_{t\ge0}W_{k,V}(t)\) and \(x=-\varsigma c_{\rm phys}\).
Both Hamiltonian factors preserve latitude parity, so the proof of
\eqref{eq:complexIndexAbstract} below applies to each sector.
On \(E_{3,k}\), \(K=(H|_{E_{3,k}})^{-1}\) has one positive direction
and \(\cL_{3,k}\) has one negative direction, both in degree two.

Suppose \(a<\alpha_k\). A real-speed mode in \(E_{3,k}\) satisfies
\((x-V)H\Phi=t\Phi\), where \(t=12x-2a\). If \(x\ge e\), then
\(t>0\) and \((V+tK)\eta=x\eta\) for \(\eta=H\Phi\ne0\), even at
\(x=e\). The spectral subspace of \(V+tK\) for \([e,\infty)\) is
\(K\)-positive since \(V<e\) almost everywhere. Its dimension is
at most one, so \(x=Y_{k,V}(t)\) and \(a=W_{k,V}(t)\), a contradiction.

For \(x<e\), the case \(t=0\) would give \(H\Phi=0\) almost everywhere.
For \(t\ne0\), the proofs of
Lemmas~\ref{lem:internal-interface}--\ref{lem:simple-layer-elimination}
apply since \((pV)''=-12V\). If \(x\le v\), the last coefficient
\(2(x-a)p(x-V)\) in the weighted identity is positive on each
component of \(\{x\ne V\}\), forcing vanishing. If \(v<x<e\), both
zeros of \(x-V\) are simple. The only exception to simple-layer
elimination is \(k=1,\ x=a\). Matching the first derivative then gives
a single multiple of \(\sqrt p(x-V)\), which is even in latitude
and thus outside \(E_{3,1}\). The sector has one negative direction and no real-speed
mode to account for it. The index formula therefore forces growth.

For \(a>\alpha_k\), choose a minimizer \(t_0\) of \(W_{k,V}\) and
\(t>t_0\) with \(W_{k,V}(t)=a\). Then \(x=Y_{k,V}(t)>e\).
Testing \(Y_{k,V}(t_0)\) with a unit top eigenvector \(\eta\) at \(t\)
gives
\[
 6\langle K\eta,\eta\rangle-\tfrac12
 \ge\frac{a-\alpha_k}{t-t_0}>0 .
\]
Thus \(\Phi=K\eta\) gives a neutral mode with
\(\zeta=\Delta_k\Phi=\eta-12K\eta\) and \(12\cL_{3,k}\zeta=\eta\).
Its strictly negative energy exhausts the sector index.
Among odd degrees only degree one can contribute a negative direction.
For \(k=1\) and \(\omega\ne0\), the rotational profile
\(\sqrt p(U_3-\omega)\) supplies this direction since its only degrees
are one and three. Orders \(k\ge3\) have zero negative index.
In each fixed Fourier block the generator is a compact perturbation of a bounded skew-adjoint multiplier.
Since both open half-planes meet the resolvent set, the analytic Fredholm alternative implies that any off-axis eigenvalue is isolated.
At \(a=\alpha_k\), norm continuity in \(a\) would preserve the rank of its Riesz projection for slightly larger \(a\), contradicting stability in that block.
The full-space argument of Lemma~\ref{lem:full-modal-spectrum}
then gives the classification in Remark~\ref{rem:threshold-interpretation}(i).
\par\endgroup
\par\endgroup

\subsection{Hamiltonian structure of the linearized equations}\label{sec:hamiltonian-factors}
Swaters~\cite{Swaters2000} gives an introduction to Hamiltonian
methods in hydrodynamic stability. On the rotating sphere, Caprino
and Marchioro~\cite{CaprinoMarchioro1988} adapted Arnold's method to
prove nonlinear stability for a class of stationary Euler flows.
For the jets considered here the conserved quadratic form is
indefinite, and we count its negative directions.

\subsubsection{\texorpdfstring{The rotating Euler equation and the original
\(n\)-jet}{The rotating Euler equation and the original n-jet}}

In \((E_\omega)\) longitude is \(2\pi\)-periodic. For \(n\ge4\),
Rodrigues' formula gives \(P_n(s)=(2^n n!)^{-1}(\mathrm d/\mathrm ds)^n(s^2-1)^n\).
Since \(\int_{-1}^1 (P_n)^2\,\mathrm ds=2/(2n+1)\), the zonal harmonic
\(Y_n^0=\sqrt{2n+1}\,P_n\) satisfies \(\int_{-1}^1|Y_n^0|^2\,\mathrm ds=2\).
With this normalization the stream function and relative vorticity are
\begin{equation}
 \Psi_n=-Y_n^0/\kappa_n,\qquad \Upsilon_n=\Delta\Psi_n=Y_n^0 .
 \label{eq:Psi-definition-full}
\end{equation}
Its absolute vorticity is \(Q_{\omega,n}=Y_n^0+2\omega s\), with
gradient \(Q'_{\omega,n}=2\omega-\kappa_n U_n\).
{We determine the vorticity space by asking when
the Hamiltonian quadratic form is finite. The self-adjoint factor in
\eqref{eq:pureHamiltonian} below is \(\cL_n=\kappa_n^{-1}I+\Delta^{-1}\).
For a finite mean-zero expansion in orthonormal spherical harmonics,
write \(\zeta_{\ell m}\) for the coefficients and
\(\lambda_\ell=\ell(\ell+1)\). Then
\begin{equation}\label{eq:hamiltonian-finite-form}
 \langle\cL_n\zeta,\zeta\rangle
 =\sum_{\ell\ge1}\left(\frac{1}{\kappa_n}-\frac1{\lambda_\ell}\right)
     \sum_{m=-\ell}^{\ell}|\zeta_{\ell m}|^2 .
\end{equation}
Only finitely many weights in this sum are nonpositive.
For \(\ell>n\) the weights lie between \(2/[\kappa_n(n+2)]\)
and \(1/\kappa_n\). Thus the quadratic forms of the harmonic truncations of a
general mean-zero expansion converge to a finite limit precisely when
the coefficients are square summable. The conserved form is indefinite
and vanishes on the entire degree-\(n\) kernel. The resulting real vorticity
space is}
\begin{equation}
  L_0^2(\Sph;\mathbb R)
  :=\left\{\zeta\in L^2(\Sph;\mathbb R):
  \int_{\Sph}\zeta\,dS=0\right\}.
  \label{eq:fullspace}
\end{equation}
The mean-zero condition in \eqref{eq:fullspace} is the Gauss constraint
needed to define \(\Delta^{-1}\). We impose no orthogonality conditions
with respect to the degree-one spherical harmonics \(Y_1^m\), \(m=0,\pm1\).
\subsubsection{Linearization in a travelling frame on the rotating sphere}\label{r3:traveling-frame}
In the travelling coordinate \(\varphi-ct\), write
\(\Upsilon=\Upsilon_n+\zeta\), \(\Psi=\Psi_n+\Delta^{-1}\zeta\).
The original time derivative becomes \(\partial_t-c\partial_\varphi\).
Linearizing \((E_\omega)\) thus gives
\begin{equation}
  \partial_t\zeta-c\partial_\varphi\zeta
  =\left(\Psi_n'\partial_\varphi
   -Q_{\omega,n}'\partial_\varphi\Delta^{-1}\right)\zeta.
  \label{eq:travelingLinearizationGeneralC}
\end{equation}
\begin{proposition}[Hamiltonian system in the travelling frame]
Choose the travelling speed
\begin{equation}
  { c_{\omega,n}^{\mathrm{rot}}
  :=-\frac{2\omega}{\kappa_n}.}
  \label{eq:travelingSpeed}
\end{equation}
Define
\begin{equation*}
  \cJ_{\omega,n}:=-Q_{\omega,n}'(s)\partial_\varphi: X^*\supset D( \cJ_{\omega,n})\to X,
  \qquad
  \cL_n:=\frac{1}{\kappa_n}+\Delta^{-1}:X\to X^*,
\end{equation*}
\begingroup
where \(X:=L_0^2(\Sph;\mathbb R)\) is equipped with its \(L^2\) norm,
and \(X^*\) is identified with \(X\) through the \(L^2\) pairing.
\endgroup
Then \(\cJ_{\omega,n}\) is anti-self-dual, \(\cL_n\) is self-dual, and
\eqref{eq:travelingLinearizationGeneralC} becomes the Hamiltonian system
\begin{equation}
  \partial_t\zeta
  =\cJ_{\omega,n}\cL_n\zeta.
  \label{eq:pureHamiltonian}
\end{equation}
\end{proposition}
\begin{proof}
\begingroup
Since $\Psi_n'+c_{\omega,n}^{\rm rot}=-Q_{\omega,n}'/\kappa_n$,
\eqref{eq:travelingLinearizationGeneralC} factors as
$\partial_t\zeta=-Q_{\omega,n}'\partial_\varphi
(\kappa_n^{-1}+\Delta^{-1})\zeta$.
On the complexified space let $\zeta_k$ denote the Fourier coefficients.
The maximal domain of $\cJ_{\omega,n}$ is
\[
 \left\{\zeta\in X^{\mathbb C}:\
     \sum_{k\in\mathbb Z} k^2\|Q_{\omega,n}'\zeta_k\|_2^2<\infty\right\}.
\]
On this domain it is the direct sum of the skew-adjoint multipliers
$-ikQ_{\omega,n}'$. Its restriction to the real space is therefore
anti-self-dual. The mean-zero inverse Laplacian is bounded and self-adjoint.
The harmonic multipliers of $\partial_\varphi\Delta^{-1}$ have moduli
$|k|/[\ell(\ell+1)]\le1/(\ell+1)$. Truncation in degree therefore
approximates this operator in norm by finite-rank operators. In particular
$Q'_{\omega,n}\partial_\varphi\Delta^{-1}$ is compact. It follows that $D(\cJ_{\omega,n}\cL_n)=D(\cJ_{\omega,n})$,
and the factorization gives \eqref{eq:pureHamiltonian} on this domain.
\endgroup
\end{proof}
{For a classical solution of \eqref{eq:pureHamiltonian},
skew-adjointness gives
\[
 \frac{\mathrm d}{\mathrm dt}\langle\cL_n\zeta,\zeta\rangle
 =2\operatorname{Re}\langle\cJ_{\omega,n}\cL_n\zeta,\cL_n\zeta\rangle=0 .
\]
The generator is the sum of the skew-adjoint operator \(\kappa_n^{-1}\cJ_{\omega,n}\) and the bounded operator
\(\cJ_{\omega,n}\Delta^{-1}\). The bounded perturbation theorem
therefore gives a strongly continuous group on \(X\). By density and boundedness
of \(\cL_n\), conservation extends to every initial datum in \(X\).}

\begin{remark}[Relation to the rotating laboratory coordinates]
Write $U=\Psi_n'$. On finite longitude Fourier sums the two generators obey
\begin{equation}
  \cA_{\omega,n}^{\mathrm{lab}}
  =U\partial_\varphi-Q_{\omega,n}'\partial_\varphi\Delta^{-1}
  =\cJ_{\omega,n}\cL_n+\frac{2\omega}{\kappa_n}\partial_\varphi .
  \label{eq:labRelation}
\end{equation}
The closed laboratory generator has maximal transport domain
$\{\zeta\in X^{\mathbb C}:\sum_k k^2\|U\zeta_k\|_2^2<\infty\}$,
since $Q_{\omega,n}'\partial_\varphi\Delta^{-1}$ is bounded.
Longitude Fourier truncations converge in its graph norm, and likewise in
the graph norm of the travelling generator. Thus \eqref{eq:labRelation}
identifies the laboratory operator after closing the displayed sum on the space of finite Fourier sums in longitude. In each fixed Fourier block the drift is a bounded scalar.
\end{remark}
\subsubsection{Full Fourier spaces}\label{r3:fourier-spaces}
We complexify \( L_0^2(\Sph;\mathbb R)\) and take the Fourier
decomposition in longitude alone.
\begin{equation*}
  X^{\mathbb C}
  =\bigoplus_{k\in\mathbb Z}e^{ik\varphi}X_k,
  \qquad
  {X_k=\overline{\Span\left\{P_\ell^{|k|}(s):
          \ell\geq m_k\right\}}^{\,L^2(-1,1)},}
  \qquad
  m_k:=\max\{1,|k|\}.
\end{equation*}
{For a single Fourier order, \eqref{eq:hamiltonian-finite-form}
gives the same summability condition for \(\ell\ge m_k\).
Thus \(X_k=L^2(-1,1)\) for \(k\ne0\), while \(X_0\) consists of the
mean-zero profiles in \(L^2(-1,1)\).}
{We distinguish the longitudinal Fourier index \(k\in\mathbb Z\)
from its order \(|k|\). Complex conjugation reduces negative indices
to positive ones. The associated Legendre functions always have
order \(|k|\).}
In particular, \(X_{\pm1}\) includes \(P_1^1\). We retain the
full Fourier space in each block. {For odd \(n\ge5\), \(U_n\)
is even and the two latitude parities reduce the linearized operator.
{For \(1\le k<n\), the sector \(E_k=E_{n,k}\) used in Step~5 of
Subsection~\ref{intro:strategy} is the closed span of harmonics of
even degree. Its profiles are even in latitude when \(k\) is even
and odd in latitude when \(k\) is odd, since
\(P_\ell^k(-s)=(-1)^{\ell+k}P_\ell^k(s)\).} This sector excludes the degree-\(n\) kernel of the energy form.
Its last degree below \(n\) is \(n-1\), and its negative index is
\(d=\lceil(n-k)/2\rceil\) by \eqref{aoStr:indices}. The stability results on the full space impose no restriction
on the latitude parity of the perturbation.}
Writing
\begin{equation*}
  \Delta_k f
  :=\bigl((1-s^2)f'\bigr)'-\frac{k^2}{1-s^2}f,
\end{equation*}
we find that the travelling-frame Hamiltonian system
\eqref{eq:pureHamiltonian} restricted to the \(k\)-th Fourier mode is
\begin{equation*}
  \partial_t\zeta_k=\cB_{\omega,n,k}\zeta_k,
  \qquad
  \cB_{\omega,n,k}
  =\cJ_{\omega,n,k}\cL_{n,k},
\end{equation*}
where
\begin{equation*}
  \cJ_{\omega,n,k}=-ikQ_{\omega,n}'(s),
  \qquad
  \cL_{n,k}=\frac{1}{\kappa_n}+\Delta_k^{-1}.
\end{equation*}
If \(\nu\) is an eigenvalue of \(\cB_{\omega,n,k}\), then the
corresponding laboratory-frame eigenvalue is
\begin{equation}
  \lambda
  =\nu-ikc_{\omega,n}^{\mathrm{rot}}
  =\nu+\frac{2ik\omega}{\kappa_n}.
  \label{eq:spectralshift}
\end{equation}
The change of frame preserves the growth rate, since
\(\operatorname{Re}\lambda=\operatorname{Re}\nu\).

Skiba~\cite{Skiba2002} studied the spectrum of the linearized
operator on the rotating sphere, including the case of polynomial
zonal flows. The next lemma relates the spectrum off the imaginary
axis to the individual Fourier blocks.

\begin{lemma}[Full spectrum off the imaginary axis]
\label{lem:full-modal-spectrum}
For either jet parity and every real rotation rate, a point outside
\(i\mathbb R\) belongs to the spectrum of the full generator in a
given frame if and only if it is an eigenvalue of a nonzero longitude
Fourier block in that frame.
\end{lemma}
\begin{proof}
In both frames the generator has the form
\(a(s)\partial_\varphi-Q_{\omega,n}'\partial_\varphi\Delta^{-1}\)
with \(a\) real. On its maximal domain the transport term is the
skew-adjoint direct sum of the multipliers \(ik a(s)\).
The second term is compact by the preceding harmonic estimate.
\begingroup
Write $S=a\partial_\varphi$ for transport and
$C=-Q'_{\omega,n}\partial_\varphi\Delta^{-1}$ for the compact term.
For $\operatorname{Re}z\ne0$ and $f=(f_k)_k$ the transport resolvent acts by
\[
 [(S-z)^{-1}f]_k=\frac{f_k}{ik a-z},\qquad
 \sum_k\left\|\frac{f_k}{ik a-z}\right\|_2^2
 \le\frac{\sum_k\|f_k\|_2^2}{|\operatorname{Re}z|^2}.
\]
The bound is uniform in $k$. The resulting vector belongs to $D(S)$
since $S(S-z)^{-1}f=f+z(S-z)^{-1}f$. On that domain we can factor
\[
 S+C-z=\bigl[I+C(S-z)^{-1}\bigr](S-z).
\]
The bracket is the identity plus a compact operator. If $z$ is in the
spectrum, the Fredholm alternative gives a nonzero $g$ in the kernel
of the bracket. Then $(S-z)^{-1}g$ is a nonzero eigenvector of the
full generator at $z$.
\endgroup{} At least one
of its Fourier projections is nonzero and is a block eigenvector,
since the projections preserve the domain and commute with the generator.
The zonal block vanishes. Conversely a single block eigenvector lifts
to the full domain.
\end{proof}

To apply the real Hamiltonian index formula, we pair the two
Fourier indices of each nonzero order. For \(k\ge1\), write a
real perturbation as
\(\zeta=\cos(k\varphi)u+\sin(k\varphi)v\) with real \(u,v\in X_k\).
Substitution in \eqref{eq:pureHamiltonian} gives
\begin{equation}
 \partial_t
 \begin{pmatrix}u\\v\end{pmatrix}
 =
 \mathbb J_{\omega,n}^k\mathbb L_n^k
 \begin{pmatrix}u\\v\end{pmatrix},
 \qquad
 \mathbb J_{\omega,n}^k
 =
 \begin{pmatrix}
  0&-kQ_{\omega,n}'\\
  kQ_{\omega,n}'&0
 \end{pmatrix},
 \qquad
 \mathbb L_n^k
 =
 \begin{pmatrix}
  \cL_{n,k}&0\\
  0&\cL_{n,k}
 \end{pmatrix}.
 \label{eq:realPair}
\end{equation}
Upon complexification, the coordinates \(z_\pm=u\mp iv\) give
\(\zeta=(e^{ik\varphi}z_++e^{-ik\varphi}z_-)/2\).
Thus the complexification of the real Fourier space \(\cY_k\) splits as
\(e^{ik\varphi}X_k\oplus e^{-ik\varphi}X_{-k}\). In these coordinates
\eqref{eq:realPair} acts diagonally, with generators
\(\cB_{\omega,n,k}\) and \(\cB_{\omega,n,-k}\).

\subsection{Index formulae}\label{subsec-Index formulae}
Kapitula, Kevrekidis and Sandstede~\cite{KKS2004} used Krein
signatures to relate the negative index of the energy Hessian to
the number of potentially unstable eigenvalues. We use the index
theorem of Lin and Zeng~\cite{LinZeng}.
{We first apply the index formula to the real Fourier pair and
then express it in terms of a single complex block. For a symmetric
or Hermitian form \(q\) on a subspace \(E\), we write
\[
 \begin{aligned}
 n^{\le0}(q|_E):=\sup\bigl\{\dim F:\;&F\subset E\text{ is a linear subspace},\\
 &q[f]\le0\text{ for every }f\in F\bigr\}.
 \end{aligned}
\]
Thus the number of nonpositive directions is the maximal
dimension of a subspace on which the form is nonpositive.}

For the real Hamiltonian operator \(\mathbb J_{\omega,n}^k\mathbb L_n^k\),
we use the indices \(\widetilde k_r^k\), \(\widetilde k_c^k\),
\(\widetilde k_i^{\leq0,k}\), and \(\widetilde k_0^{\leq0,k}\) defined as follows.
\begin{itemize}
  \item \(\widetilde k_r^k\) is the sum of the algebraic multiplicities of the
        positive real eigenvalues;
  \item \(\widetilde k_c^k\) is the sum of the algebraic multiplicities of the
        eigenvalues in the first open quadrant;
  \item \(\widetilde k_i^{\leq0,k}\) is the total number of nonpositive directions
        of \(\langle\mathbb L_n^k\cdot,\cdot\rangle\) on the generalized
        eigenspaces of the purely imaginary eigenvalues with positive imaginary part;
  \item \(\widetilde k_0^{\leq0,k}\) is the number of nonpositive directions of
        \(\langle\mathbb L_n^k\cdot,\cdot\rangle\) on the generalized zero
        eigenspace, modulo \(\Ker\mathbb L_n^k\).
\end{itemize}
\begingroup
For each fixed $k\ge1$, $\mathbb J_{\omega,n}^k$ is bounded and
skew-adjoint, and $\mathbb L_n^k$ consists of two copies of the
self-adjoint operator $\cL_{n,k}$. Its harmonic diagonal is
\[
 \cL_{n,k}P_\ell^{k}
 =\left(\kappa_n^{-1}-[\ell(\ell+1)]^{-1}\right)P_\ell^k,
 \qquad \ell\ge k .
\]
Only $k\le\ell<n$ give negative entries. A zero occurs precisely at
$\ell=n$ when $k\le n$, and the positive entries are bounded below by
$\kappa_n^{-1}-[(n+1)(n+2)]^{-1}>0$. This verifies the spectral
splitting (H2) {in the notation of Lin and Zeng
\cite[version~4, pp.~17--18]{LinZeng}}. Bounded skew-adjointness of
$\mathbb J_{\omega,n}^k$ gives (H1), and its full domain gives (H3).
\endgroup
Applying {the index formula of Lin and Zeng
\cite[version~4, Theorem~2.3(iii), (2.13)]{LinZeng}} to the real Hamiltonian
system \eqref{eq:realPair} gives
\begin{equation}
  2\widetilde k_i^{\leq0,k}
  +\widetilde k_0^{\leq0,k}
  +2\widetilde k_c^k
  +\widetilde k_r^k
  =n^-(\mathbb L_n^k)
  =2n^-(\cL_{n,k}).
  \label{eq:realIndexTheorem}
\end{equation}
For the complex Hamiltonian operator
\(\cB_{\omega,n,k}=\cJ_{\omega,n,k}\cL_{n,k}\), the corresponding
indices are \(k_r^k\), \(k_c^k\), \(k_i^{\leq0,k}\), and \(k_0^{\leq0,k}\).
Here \(k_r^k\) counts positive real eigenvalues and \(k_c^k\) counts
eigenvalues in the first and fourth open quadrants, both with algebraic
multiplicity. The index \(k_i^{\leq0,k}\) counts the nonpositive
directions of \(\cL_{n,k}\) on all generalized eigenspaces associated
with nonzero purely imaginary eigenvalues. At zero, \(k_0^{\leq0,k}\)
counts the corresponding directions modulo \(\Ker\cL_{n,k}\).
Conjugation and the direct sum decomposition give $\sigma(\cJ_{\omega,n,k}\cL_{n,k})=\overline{\sigma(\cJ_{\omega,n,-k}\cL_{n,-k})}$ and  $\sigma(\mathbb J_{\omega,n}^k\mathbb L_n^k)=\sigma(\cJ_{\omega,n,k}\cL_{n,k})\cup \sigma(\cJ_{\omega,n,-k}\cL_{n,-k})$.

\begingroup
To track multiplicities, let ${\mathcal G_k(\lambda)}$ be the generalized eigenspace
of $\cB_{\omega,n,k}$ at $\lambda$. Complex conjugation intertwines
every power of $\cB_{\omega,n,k}-\lambda I$ with the corresponding power
of $\cB_{\omega,n,-k}-\bar\lambda I$. Thus
${\mathcal G_{-k}(\lambda)}=\overline{{\mathcal G_k(\bar\lambda)}}$, and conjugation preserves
the inertia of the energy form since $\cL_{n,k}$ is real. For $\tau>0$,
the $i\tau$ root space of the complexified real system is the orthogonal
sum, for the energy form, of ${\mathcal G_k(i\tau)}$ and
$\overline{{\mathcal G_k(-i\tau)}}$. The positive imaginary axis for the pair thus accounts for both signs of
the nonzero imaginary eigenvalues in the single $k$ block, each counted once. Likewise, a first-quadrant eigenvalue of the pair accounts for
the first- and fourth-quadrant contributions at conjugate points of
the $k$ block. A positive real eigenvalue has twice its single-block
algebraic multiplicity. At zero, the two summands have equal inertia
after we quotient each by its copy of $\ker\cL_{n,k}$.
\par\endgroup
We therefore obtain the following relations between the real and
complex indices.
\begin{equation}
  \begin{aligned}
    2k_i^{\leq0,k}&=2\widetilde k_i^{\leq0,k},
    &\qquad
    2k_0^{\leq0,k}&=\widetilde k_0^{\leq0,k},\\
    2k_c^k&=2\widetilde k_c^k,
    &
    2k_r^k&=\widetilde k_r^k.
  \end{aligned}
  \label{eq:realComplexRelations}
\end{equation}
We substitute these relations into \eqref{eq:realIndexTheorem}
and divide by two. Counting the negative diagonal entries in the
harmonic basis then gives the complex index formula
\begin{subequations}\label{eq:complexIndexFormula}
\begin{align}
 k_i^{\leq0,k}+k_0^{\leq0,k}+k_c^k+k_r^k
   &=n^-(\cL_{n,k}),\qquad k\ge1,\label{eq:complexIndexAbstract}\\
 n^-(\cL_{n,k})&=\max\{n-|k|,0\},\qquad k\ne0.\label{eq:modeMorseIndex}
\end{align}
\end{subequations}
For \(1\le|k|\le n\), the kernel is \(\Span\{P_n^{|k|}\}\).
The blocks with negative indices are conjugate to those with
positive indices, and the zonal block is stationary. By
\eqref{eq:spectralshift}, the total algebraic multiplicity of
unstable eigenvalues is the same in both frames. On the full real space,
\(\ker\cL_n=E_n\) has dimension \(2n+1\), while degrees \(1,\ldots,n-1\)
give \(n^-(\cL_n)=(n-1)+2\sum_{k=1}^{n-1}(n-k)=n^2-1\).

\begingroup
\paragraph{Growth of arbitrary perturbations in the stable regime.}
In either frame the transport operator in the proof of
Lemma~\ref{lem:full-modal-spectrum} is skew-adjoint and the remainder
is bounded. The bounded perturbation theorem therefore gives a strongly
continuous group on \(L^2_0(\mathbb S^2)\). If the full spectrum lies
on \(i\mathbb R\), then for every \(\eps>0\) and all \(t\ge0\),
\[
 \|\zeta(t)\|_2\le C_{\eps,n,\omega} e^{\eps t}\|\zeta(0)\|_2 .
\]
We estimate the high and low orders separately. For \(|k|>n\), the
harmonic coefficients give
\[
 \frac{2}{\kappa_n(n+2)}I\le\cL_{n,k}\le\frac1{\kappa_n}I .
\]
The quadratic form is conserved by \(\cB_{\omega,n,k}\) since
\(\cJ_{\omega,n,k}^*=-\cJ_{\omega,n,k}\), and the imaginary scalar
shift in \eqref{eq:spectralshift} preserves it as well. The group
norm on the sum of these blocks is therefore at most
\(\sqrt{(n+2)/2}\). The remaining blocks \(|k|\le n\) form a reducing
subspace with bounded generator \(B_0\) and spectrum in \(i\mathbb R\).
By spectral mapping, \(e^{B_0}\) has spectral radius one. The spectral
radius formula gives \(\|e^{jB_0}\|\le C_\eps e^{\eps j}\) for
integers \(j\ge0\). Writing \(t=j+s\), \(0\le s<1\), and using
\(\|e^{sB_0}\|\le e^{\|B_0\|}\) proves the assertion. In particular, the bound permits polynomial
growth at a threshold.
\par\endgroup

\begin{lemma}[Definite imaginary eigenspaces]
\label{lem:definite-imaginary-mode}
Let \(\nu\in i\mathbb R\) be an eigenvalue of a fixed block \(B=\cB_{\omega,n,k}\).
If the form of \(L=\cL_{n,k}\) is definite on \(\Ker(B-\nu)\), this
kernel is the entire generalized eigenspace at \(\nu\).
\end{lemma}
\begin{proof}
Since \(B=JL\) with \(J^*=-J\) and \(L^*=L\), one has \(B^*L=-LB\).
If \((B-\nu)y=z\in\Ker(B-\nu)\), pairing with \(Lz\) gives
\(\langle Lz,z\rangle=0\) because \(\nu+\overline\nu=0\).
Definiteness forces \(z=0\), excluding the first link of a Jordan chain.
\end{proof}

\begin{lemma}[The zero root in a Fourier block]\label{lem:zero-root-criterion}
For either jet parity and \(k\ge1\),
\begin{equation}
 \ker\cB_{\omega,n,k}=\ker\cL_{n,k}
 =\begin{cases}\Span\{P_n^k\},&k\le n,\\ \{0\},&k>n.\end{cases}
 \label{eq:elementaryZeroKernel}
\end{equation}
For \(k\le n\), a first generalized vector satisfies
\begin{equation}
 \cB_{\omega,n,k}\zeta_1=P_n^k
 \quad\Longleftrightarrow\quad
 \cL_{n,k}\zeta_1=\frac{i}{k}\frac{P_n^k}{Q_{\omega,n}'} .
 \label{eq:zeroJordanEquation}
\end{equation}
It exists precisely when
\begin{equation}
 P_n^k/Q_{\omega,n}'\in L^2(-1,1)
 \quad\text{and}\quad
 \langle P_n^k/Q_{\omega,n}',P_n^k\rangle=0 .
 \label{eq:zeroJordanL2Condition}
\end{equation}
\end{lemma}
\begin{proof}
The polynomial \(Q_{\omega,n}'\) is nonzero almost everywhere, so
multiplication by it is injective. The factorization
\(\cB_{\omega,n,k}=-ikQ_{\omega,n}'\cL_{n,k}\) gives the kernel
and the quotient equation. The nonzero harmonic eigenvalues of
\(\cL_{n,k}\) are bounded away from zero, hence its range is
\((\ker\cL_{n,k})^\perp\). This gives both conditions.
\end{proof}

\subsection{Neutral modes and the range of neutral speeds}

\subsubsection{Stream functions and critical latitudes}

Write \(U_n=\Psi_n'\) and \(p=1-s^2\).
{The vorticity space determined by
\eqref{eq:hamiltonian-finite-form} fixes the regularity of the stream
function independently of the wave speed. If \(\zeta\in L_0^2(\Sph)\), the unique mean-zero
solution of \(\Delta\psi=\zeta\) has harmonic coefficients
\(\psi_{\ell m}=-\zeta_{\ell m}/\lambda_\ell\) for \(\ell\ge1\). Hence}
\[
 \|\zeta\|_2^2=\sum_{\ell,m}\lambda_\ell^2|\psi_{\ell m}|^2,
 \qquad
 \|\nabla\psi\|_2^2
 =\sum_{\ell,m}\frac{|\zeta_{\ell m}|^2}{\lambda_\ell}
 \le\tfrac12\|\zeta\|_2^2 .
\]
Thus the inverse Laplacian maps the vorticity space onto
\(H^2(\Sph)\cap L_0^2(\Sph)\). The sum of the kinetic energy and the squared vorticity
norm is the square of an equivalent norm. Completing the
mean-zero vorticities in the kinetic-energy norm alone yields
\(H^{-1}(\Sph)\) with the constant mode removed. The corresponding
stream functions belong to \(H^1(\Sph)\cap L_0^2(\Sph)\).
{Indeed, for a finite expansion,
\[
 \langle\cL_n\zeta,\zeta\rangle
 =\kappa_n^{-1}\|\zeta\|_2^2-\|\nabla\psi\|_2^2.
\]
Kinetic energy controls only the second term. In each nonzero
Fourier order, this distinction separates the two domains used
above. At regular exterior speeds the trial space is \(\mathcal H_k\).
At a singular edge the limiting potential integral must also be finite.
The stream function of an Euler mode must belong to \(D(A_k)\).}

\begin{proposition}[Stream function domain of a Fourier block]
\label{prop:stream-vorticity-domain}
Fix \(k\ne0\). Let \(A_k=-\Delta_k\) be the positive spherical
Laplacian in this block and \(\phi_{\ell,k}\) the normalized associated
Legendre harmonics in \(X_k\). Its energy form and operator domains are
\begin{align}
 \mathcal H_k=D(A_k^{1/2})
 &=\left\{\Phi\in H^1_{\rm loc}(-1,1):
    \int_{-1}^1\left(p|\Phi'|^2+\frac{k^2}{p}|\Phi|^2\right)\,ds
       <\infty\right\},\label{eq:stream-energy-space}\\
 D(A_k)&=\left\{\Phi\in\mathcal H_k:
                 \Delta_k\Phi\in L^2(-1,1)\right\}
       =\left\{\sum_{\ell\ge |k|}b_\ell\phi_{\ell,k}:
                   \sum_{\ell\ge |k|}\lambda_\ell^2|b_\ell|^2<\infty\right\}.
 \label{eq:stream-strong-space}
\end{align}
Here $\Delta_k\Phi$ is taken in distributions. The map
\(\Phi\mapsto\Delta_k\Phi\) identifies \(D(A_k)\), with
norm \(\|A_k\Phi\|_2\), isometrically with the vorticity block \(X_k\).
Every such \(\Phi\) satisfies \(\Phi\to0\) and \(p\Phi'\to0\) at both poles.
\end{proposition}
\begin{proof}
For compactly supported smooth profiles integration by parts gives
the form in \eqref{eq:stream-energy-space}. Setting \(s=\tanh t\) and
\(F(t)=\Phi(\tanh t)\) changes the form to
\(\int_{\mathbb R}(|F'|^2+k^2|F|^2)\,dt\). Thus the finite-form
profiles are precisely those with \(F\in H^1(\mathbb R)\), and compactly
supported smooth profiles are form-dense. Each associated Legendre
harmonic belongs to this domain and solves
\(A_k\phi_{\ell,k}=\lambda_\ell\phi_{\ell,k}\) weakly, first on
compactly supported tests and then by density. These harmonics form an
orthonormal basis of \(X_k\), so the self-adjoint operator of the closed
form has the spectral domain in \eqref{eq:stream-strong-space}.
Equivalently, its definition by testing the form on \(\mathcal H_k\)
requires exactly that the distribution \(\Delta_k\Phi\) belong to
\(L^2\), again by density. The inverse on \(X_k\) follows by dividing
each coefficient by \(-\lambda_\ell\).

For \(\Phi\in D(A_k)\), the identity
\(F''=k^2F+p\Delta_k\Phi\) gives \(F''\in L^2(\mathbb R,dt)\), since
\(\int |p\Delta_k\Phi|^2\,dt=\int p|\Delta_k\Phi|^2\,ds\).
Both \(F\) and \(F'=p\Phi'\) therefore tend to zero at either end.
In particular \(p\Phi'\overline\Phi\) and \(p^{3/2}\Phi'\) have zero
pole traces. In order one the profile \(\sqrt p\) belongs to \(D(A_1)\)
and satisfies \(A_1\sqrt p=2\sqrt p\), even though its unweighted
derivative fails to lie in \(L^2(-1,1)\).
\end{proof}

{Fix \(k\ne0\).} In the laboratory frame, a normal mode
\(e^{ik(\varphi-ct)}\zeta_k(s)\) has eigenvalue \(-ikc\). By
\eqref{eq:labRelation} and Proposition~\ref{prop:stream-vorticity-domain},
for any real or complex \(c\) the vorticity equation is equivalent to
\begin{equation}
 (U_n+c)\Delta_k\Phi=Q'_{\omega,n}\Phi,\qquad
 \Phi\in D(A_k),\qquad \zeta_k=\Delta_k\Phi .
 \label{eq:generalRayleighEquation}
\end{equation}
Indeed, dividing the laboratory equation by \(ik\) gives
\(-c\zeta_k=U_n\zeta_k-Q'_{\omega,n}\Phi\), and each step is reversible.
Write \(A=2\omega+\kappa_n c\). The undivided equation is
\((U_n+c)(\Delta_k+\kappa_n)\Phi=A\Phi\). At exterior speeds we can divide by the
velocity factor because it is bounded away from zero. At a critical
speed, the same identity in \(L^2\) yields
\[
 \frac{\Phi}{U_n+c}=\frac{(\Delta_k+\kappa_n)\Phi}{A}\in L^2
 \quad(A\ne0).
\]
When \(A=0\), the zero set of \(U_n+c\) is finite, so the equation
reduces to \((\Delta_k+\kappa_n)\Phi=0\) almost everywhere, with no
quotient condition. Since \((p\Phi')'=\Delta_k\Phi+k^2\Phi/p\) locally,
every strong profile belongs to \(H^2_{\rm loc}(-1,1)\). Piecewise
solutions must therefore match both \(\Phi\) and \(p\Phi'\) at interior
critical latitudes. At a velocity edge a limiting Friedrichs eigenfunction
represents an Euler mode precisely when its global profile belongs to
\(D(A_k)\) and satisfies \eqref{eq:generalRayleighEquation}.
The harmonic expansion shows that \(\Delta_k^{-1}\) is compact.
Thus the laboratory generator \(ik(U_n-Q'_{\omega,n}\Delta_k^{-1})\)
has Fredholm essential spectrum \(ik\operatorname{Ran}U_n\). A point
of this set is also an eigenvalue exactly when the corresponding
undivided equation has a nonzero solution in the strong domain.

We call \((c,k,\omega,\Phi)\) a neutral mode when \(c\in\mathbb R\) and
\(0\ne\Phi\in D(A_k)\) satisfies \eqref{eq:generalRayleighEquation}.
An internal resonant neutral mode has \(c\in\operatorname{int}\Ran(-U_n)\).
For real \(c\), the coefficients are real and the equation depends
on the Fourier index only through \(k^2\). We may therefore choose
a nonzero real solution and restrict attention to \(k\ge1\).

\paragraph{Parity-independent interface behavior.}
The square integrability of the quotient imposes different
trace conditions at simple and double critical latitudes.
\begin{lemma}[Interface conditions at an interior critical layer]
\label{lem:internal-interface}
Let \(n\geq4\) be either even or odd, let
\((c,k,\omega,\Phi)\) be a neutral mode, and assume \(A\neq0\).
If \(s_0\in(-1,1)\) is a zero of \(\Psi_n'+c\), then:
\begin{enumerate}[label=\textup{(\arabic*)}]
\item if \(\Psi_n''(s_0)\neq0\), then \(\Phi(s_0)=0\);
\item if \(\Psi_n''(s_0)=0\) and \(\Psi_n'''(s_0)\neq0\), then
      \(\Phi(s_0)=\Phi'(s_0)=0\);
\item if \(\Phi(s_0)=\Phi'(s_0)=0\) at a simple zero of
      \(\Psi_n'+c\), then \(\Phi\) vanishes in a neighborhood of
      \(s_0\).
\end{enumerate}
At a double zero, with \(x=|s-s_0|\) and \(I_x\) the interval joining
\(s_0\) to \(s\), one also has the quantitative estimates
\begin{equation}
 |\Phi'(s)|\leq x^{1/2}\|\Phi''\|_{L^2(I_x)},\qquad
 |\Phi(s)|\leq x^{3/2}\|\Phi''\|_{L^2(I_x)}.
 \label{eq:general-interface-trace-estimates}
\end{equation}
\end{lemma}

\begin{proof}
By \eqref{eq:generalRayleighEquation} and \(A\ne0\),
\(\Phi\in H^2_{\rm loc}(-1,1)\) and \(\Phi/(\Psi_n'+c)\in L^2(-1,1)\).
At a simple zero, a nonzero value of \(\Phi(s_0)\) would make this
quotient nonintegrable, proving \textup{(1)}.  At a double zero,
\[
 \Psi_n'(s)+c
 =\frac12\Psi_n'''(s_0)(s-s_0)^2+O(|s-s_0|^3).
\]
Square integrability first forces \(\Phi(s_0)=0\); if
\(\Phi'(s_0)\neq0\), then \(\Phi/(\Psi_n'+c)\) has a nonzero
\((s-s_0)^{-1}\) leading term and again fails to lie in \(L^2\).
This proves \textup{(2)}.

For the estimates in \eqref{eq:general-interface-trace-estimates}, use
the two zero traces, absolute continuity, and Cauchy--Schwarz on \(I_x\):
\[
 |\Phi'(s)|
 \leq\int_{I_x}|\Phi''(t)|\,\dd t
 \leq x^{1/2}\|\Phi''\|_{L^2(I_x)},
\]
and a second integration gives the stated bound for \(\Phi\).

Finally, near a simple zero, division by \(1-s^2\) puts the equation in
the form
\[
 \Phi''+b_1(s)\Phi'
 +\left(\frac{b_2(s)}{s-s_0}+b_3(s)\right)\Phi=0
\]
with bounded coefficients \(b_j\).  On the right of \(s_0\), let
\(M(x)=\sup_{0\leq t\leq x}|\Phi'(s_0+t)|\).  The zero Cauchy data give
\(|\Phi(s_0+t)|\leq tM(x)\), and the equation then gives
\(|\Phi''(s_0+t)|\leq CM(x)\).  Hence
\(M(x)\leq CxM(x)\), so \(M(x)=0\) for sufficiently small \(x\).
The argument on the left is identical, proving \textup{(3)}.
\end{proof}

\paragraph{Parity-independent weighted reduction.}
The interface conditions determine the admissible traces of a strong
neutral mode. On each nonsingular component, the differentiated
Legendre equation gives a weighted identity in which the signs of
the terms are explicit. The argument applies to either parity of \(n\).

\begin{lemma}[Exact weighted equation]
\label{lem:internal-weighted-equation}
Let \(n\geq4\) be even or odd, let
\((c,k,\omega,\Phi)\) be a neutral mode, and put
\[
 A:=2\omega+\kappa_nc,
 \qquad A_0:=(\kappa_n-2)c.
\]
Assume \(A\neq0\).  On each component \(J\) of
\(\{\Psi_n'+c\neq0\}\), define
\[
 G:=\frac{\Phi}{\sqrt{1-s^2}\,(\Psi_n'+c)}.
\]
Then
\begin{equation}
 -\bigl((1-s^2)^2(\Psi_n'+c)^2G'\bigr)'
 +(k^2-1)(\Psi_n'+c)^2G
 +(A-A_0)(1-s^2)(\Psi_n'+c)G=0.
 \label{eq:internal-weighted-equation}
\end{equation}
At every interior zero of \(\Psi_n'+c\), both the weighted flux
\[
 (1-s^2)^2(\Psi_n'+c)^2G'
\]
and the energy boundary product
\[
 (1-s^2)^2(\Psi_n'+c)^2G'\overline G
\]
tend to zero from either adjacent component.
{Both limits also vanish at either pole, including when
\(\Psi_n'+c=0\) there.}
\end{lemma}

\begin{proof}
\begingroup
Set $q=\Psi_n'+c$, $f=\sqrt p\,q$, $A_k=-\Delta_k$, and
$V=(\kappa_n\Psi_n'-2\omega)/q$. On each component $J$ the
differentiated Legendre equation $p q''-4s q'+(\kappa_n-2)q=A_0$ yields
\[
 \frac{(A_k-V)f}{f}=\frac{k^2-1}{p}+\frac{A-A_0}{q}.
\]
The product rule
\[
 f(A_k-V)(fG)=-(pf^2G')'+f(A_k-V)f\,G
\]
now gives \eqref{eq:internal-weighted-equation}. For any smooth
compactly supported $\phi$ in $J$, the same identity, integrated
against $\overline{\phi/f}$, gives the useful form identity
\[
 \int_J\!\bigl(p|\phi'|^2+(k^2/p-V)|\phi|^2\bigr)\,ds
 =\int_J pf^2 |(\phi/f)'|^2\,ds+
   \int_J \frac{(A_k-V)f}{f}|\phi|^2\,ds .
\]
Both identities hold locally for every real $A$ when $q\ne0$.

The boundary expressions are
\[
 pf^2G'=s\sqrt p\,\Phi q+p^{3/2}(\Phi'q-\Phi q'),\qquad
 pf^2G'\overline G=s|\Phi|^2+p\Phi'\overline\Phi
                         -p(q'/q)|\Phi|^2 .
\]
At an interior zero $s_0$ of the polynomial $q$, put $x=|s-s_0|$.
Since $A\ne0$, $\Phi/q\in L^2$ and continuity give $\Phi(s_0)=0$.
Thus local $C^1$ regularity gives $\Phi=O(x)$ and $\Phi'=O(1)$,
while $q'/q=O(x^{-1})$. Both boundary expressions tend to zero.
This covers double zeros as well, where Lemma~\ref{lem:internal-interface}
also gives $\Phi'(s_0)=0$. {At either pole, \(p q'/q\)
is bounded because \(q\) is a nonzero polynomial and \(p\) vanishes
linearly. Both limits follow from \(\Phi,p\Phi'\to0\)
by Proposition~\ref{prop:stream-vorticity-domain}.}

For integration up to an interior layer, the only potentially singular
part of the derivative square is controlled by
\[
 pf^2|G'|^2=p\left|\Phi'+\frac{s}{p}\Phi-\frac{q'}q\Phi\right|^2=O(1).
\]
Also $q^2|G|^2=|\Phi|^2/p$ is integrable by finite energy, and
$p|q||G|^2=|\Phi|\,|\Phi/q|$ is integrable by Cauchy--Schwarz.
{At either pole we have
\(pf^2|G'|^2\le C(p|\Phi'|^2+|\Phi|^2/p)\), which is integrable
by finite energy.}
These bounds justify passage to the limit from compact subintervals.
\endgroup
\end{proof}

\paragraph{Elimination of simple layers.}
At a simple zero, \(\Psi_n'+c\) changes sign. Under the hypotheses
of the next lemma, the weighted identity forces the solution to
vanish on at least one adjacent component. The interface conditions
then propagate this vanishing across successive simple zeros.

\begin{lemma}[Simple-layer elimination]
\label{lem:simple-layer-elimination}
Under the assumptions of Lemma~\ref{lem:internal-weighted-equation},
suppose either \(k\geq2\) or \(A\neq A_0\).
Let \(I\subset(-1,1)\) be a maximal open interval containing no
multiple zero of \(\Psi_n'+c\). If \(I\) contains a simple zero of
\(\Psi_n'+c\), then \(\Phi\) vanishes identically on \(I\).
\end{lemma}

\begin{proof}
At a simple zero, one of the two adjacent components \(J\) satisfies
\((A-A_0)(\Psi_n'+c)\geq0\).  Multiply
\eqref{eq:internal-weighted-equation} by \(\overline G\), integrate over
\(J\), and use the vanishing energy boundary product from
Lemma~\ref{lem:internal-weighted-equation}.  The result is
\[
 \int_J(1-s^2)^2(\Psi_n'+c)^2|G'|^2\dd s
 +(k^2-1)\int_J(\Psi_n'+c)^2|G|^2\dd s
 +(A-A_0)\int_J(1-s^2)(\Psi_n'+c)|G|^2\dd s=0.
\]
All three terms are nonnegative.  If \(A\neq A_0\), the last term forces
\(G=0\); if \(A=A_0\) and \(k\geq2\), the second term does so.  The zero
solution supplies zero Cauchy data at the simple layer, and
Lemma~\ref{lem:internal-interface}\textup{(3)} propagates the vanishing
through it.  Iteration proves the assertion.
\end{proof}

\subsubsection{Bounds on neutral speeds}

Thuburn and Haynes~\cite{ThuburnHaynes1996} obtained semicircle
bounds on the growth rate and angular phase velocity of unstable
barotropic modes on the sphere. For neutral modes of the \(n\)-jet,
we obtain the following bound on the real phase speed.

\begin{lemma}[Scope of the neutral speeds]
\label{prop:neutralSpeedScope}
Let \(n\geq4\), \(k\neq0\), and let
\((c,k,\omega,\Phi)\) be a neutral mode for the original \(n\)-jet on the rotating
sphere.  Then
\begin{equation}
  c\in\operatorname{conv}\bigl(\Ran(-\Psi_n')\cup\{-\omega\}\bigr).
  \label{eq:neutralSpeedScope}
\end{equation}
\end{lemma}
\begin{proof}
\begingroup
Suppose $c$ lies outside the closed interval spanned by
$\Ran(-\Psi_n')$ and $-\omega$. Then $q=\Psi_n'+c$ is bounded away
from zero and $(c+\omega)/q>0$ everywhere. Apply the form identity
in the proof of Lemma~\ref{lem:internal-weighted-equation} on
$J=(-1,1)$, with $A-A_0=2(c+\omega)$, and discard the derivative
square. For every compactly supported smooth $\phi$ this gives
\[
 \langle(A_k-V)\phi,\phi\rangle
 \ge \int_{-1}^1
 \left(\frac{k^2-1}{p}+\frac{2(c+\omega)}{q}\right)|\phi|^2\,ds .
\]
By the form density in Proposition~\ref{prop:stream-vorticity-domain},
the inequality holds for $\phi=\Phi$: $V$ and $1/q$ are bounded and
the form norm controls $\int|\phi|^2/p$. Its left side vanishes by the
strong equation, while the right side is positive since $|k|\ge1$ and
$\Phi\ne0$. This proves \eqref{eq:neutralSpeedScope}, including when $A=0$.
\endgroup
\end{proof}

\section{\texorpdfstring{Internal resonant neutral modes for the even $n$-jet}{Internal resonant neutral modes for the even n-jet}}\label{sec:r3-even-neutral}
For even degrees, we classify internal resonant neutral modes by examining
the level sets of the velocity profile. We first distinguish simple
crossings from tangencies.
\subsection{\texorpdfstring{Basic properties of the even \(n\)-jet}
{Basic properties of the even n-jet}}

{We order the critical values of \(-\Psi_n'\) to determine which
levels have a simple crossing on each side of a degenerate latitude.
At the two extremal interior critical levels, one side requires a
separate argument, given in Subsection~\ref{subsec:internalResonantClassification}.}
The Legendre equation reads
\begin{equation}
  \bigl((1-s^2)P_n'(s)\bigr)'+\kappa_nP_n(s)=0,
  \label{eq:Legendre-equation-full}
\end{equation}
or, equivalently,
\begin{equation*}
  (1-s^2)P_n''(s)-2sP_n'(s)+\kappa_nP_n(s)=0.
\end{equation*}
The endpoint values are
\begin{equation*}
  P_n(1)=1,
  \qquad P_n(-1)=(-1)^n=1,
\end{equation*}
and
\begin{equation*}
  P_n'(1)=\frac{\kappa_n}{2},
  \qquad
  P_n'(-1)=(-1)^{n+1}\frac{\kappa_n}{2}
  =-\frac{\kappa_n}{2}.
\end{equation*}
Consequently,
\begin{equation}
  -\Psi_n'(-1)=-\frac{\sqrt{2n+1}}{2},
  \qquad
  -\Psi_n'(1)=\frac{\sqrt{2n+1}}{2}.
  \label{eq:Psi-endpoint-derivatives-full}
\end{equation}

Because $n$ is even, $P_n$ and $\Psi_n$ are even, whereas $P_n'$ and
$-\Psi_n'$ are odd.  The roots of $P_n$, $P_n'$, and $P_n''$ in $(-1,1)$
are simple, and the roots of two successive derivatives interlace.  Hence
$P_n''$ has $n-2$ roots in $(-1,1)$, none of which is zero.  We enumerate its
negative roots as
\begin{equation}
  {-1<\alpha_1,\quad \alpha_j<\alpha_{j+1}\ (1\le j<m),\quad \alpha_m<0,}
  \qquad m=\frac{n-2}{2}.
  \label{eq:alpha-list-full}
\end{equation}
Thus $\alpha_1$ is the critical point of $-\Psi_n'$ closest to
$-1$. By symmetry, the positive critical points are
\(-\alpha_m,\ldots,-\alpha_1\).

\paragraph{Strict ordering of the critical values}

\begin{basiclemma}[Sonin monotonicity and critical-value ordering]
\label{lem:Sonin-full} Let $n\geq4$ be even.
The magnitudes of the critical values of $-\Psi_n'$ on $(-1,0)$ satisfy
\begin{equation}
  {\begin{gathered}
   \abs{\Psi_n'(-1)}>\abs{\Psi_n'(\alpha_1)},\qquad
   \abs{\Psi_n'(\alpha_m)}>\abs{\Psi_n'(0)}=0,\\
   \abs{\Psi_n'(\alpha_j)}>\abs{\Psi_n'(\alpha_{j+1})}
     \qquad(1\le j<m).
  \end{gathered}}
  \label{eq:strict-critical-order-full}
\end{equation}
Moreover,
\begin{equation}
  \sgn\bigl(-\Psi_n'(\alpha_j)\bigr)=(-1)^{j+1},
  \qquad 1\leq j\leq m.
  \label{eq:critical-sign-pattern-full}
\end{equation}
The corresponding statements on $(0,1)$ follow by oddness.
\end{basiclemma}

\begin{proof}
Differentiate \eqref{eq:Legendre-equation-full}.  With
\begin{equation*}
  y(s)=P_n'(s),
  \qquad
  \Lambda_n=\kappa_n-2=(n-1)(n+2),
\end{equation*}
one obtains
\begin{equation*}
  (1-s^2)y''(s)-4s y'(s)+\Lambda_n y(s)=0.
\end{equation*}
Introduce the Sonin function
\begin{equation*}
  S_n(s)=y(s)^2+\frac{1-s^2}{\Lambda_n}y'(s)^2.
\end{equation*}
Differentiating gives
\begin{align}
  S_n'(s)
  &=2yy'-\frac{2s}{\Lambda_n}(y')^2
    +\frac{2(1-s^2)}{\Lambda_n}y'y'' \notag\\
  &=2yy'-\frac{2s}{\Lambda_n}(y')^2
    +\frac{2y'}{\Lambda_n}\bigl(4sy'-\Lambda_n y\bigr) \notag\\
  &=\frac{6s}{\Lambda_n}(y'(s))^2.
  \label{eq:Sonin-derivative-full}
\end{align}
{Thus \(S_n'\le0\) on \((-1,0)\), with equality only at the isolated
zeros of \(y'\). Consequently, \(S_n\) is strictly decreasing on
\((-1,0)\).}  Since $y'(\alpha_j)=P_n''(\alpha_j)=0$,
\begin{equation*}
  S_n(\alpha_j)=P_n'(\alpha_j)^2.
\end{equation*}
For $1\leq j<m$, integration of \eqref{eq:Sonin-derivative-full} over
$[\alpha_j,\alpha_{j+1}]$ yields
\begin{equation*}
  P_n'(\alpha_{j+1})^2-P_n'(\alpha_j)^2
  =\frac{6}{\Lambda_n}
   \int_{\alpha_j}^{\alpha_{j+1}}s\bigl(P_n''(s)\bigr)^2\dd s<0.
\end{equation*}
The same argument on $[-1,\alpha_1]$ gives
\begin{equation*}
  P_n'(\alpha_1)^2-S_n(-1)
  =\frac{6}{\Lambda_n}
   \int_{-1}^{\alpha_1}s\bigl(P_n''(s)\bigr)^2\dd s<0.
\end{equation*}
Since $1-s^2=0$ at $s=-1$, $S_n(-1)=P_n'(-1)^2$.
{Interlacing gives \(P_n'(\alpha_m)\ne0\), and \(P_n'(0)=0\)
by parity. Rescaling by \(\sqrt{2n+1}/\kappa_n\) proves
\eqref{eq:strict-critical-order-full}, also when \(n=4\) and there
are no adjacent negative critical points to compare.}

Finally, $-\Psi_n'(-1)<0$.  Between $-1$ and $\alpha_1$ there is exactly
one zero of $-\Psi_n'$, so the first critical value is positive.  The
interlacing of the zeros of $P_n'$ and $P_n''$ implies that the signs at
successive critical points alternate.  This proves
\eqref{eq:critical-sign-pattern-full}.
\end{proof}

\begin{remark}
\label{rem:soninEndpointDominance}
On the negative half-interval, the graph of $-\Psi_n'$ begins at the negative
endpoint value \eqref{eq:Psi-endpoint-derivatives-full}, crosses zero, reaches
the positive maximum at $\alpha_1$, and then has alternating extrema of
strictly decreasing magnitude as it approaches the origin.
\end{remark}

\paragraph{Level sets at nonextremal critical values}

\begin{basiclemma}[Regularity and two-sided crossings]
\label{lem:two-sided-crossings-full}
Let $n\geq4$ be even,  $a=\alpha_{j_0}$ with $2\leq j_0\leq m$, and set
\begin{equation*}
  c_a=-\Psi_n'(a).
\end{equation*}
Then the following assertions hold.
\begin{enumerate}
  \item If $s\neq a$ and $-\Psi_n'(s)=c_a$, then
  $-\Psi_n''(s)\neq0$.
  \item There exist points
\begin{equation*}
    s_L\in(-1,a),
    \qquad s_R\in(a,1),
  \end{equation*}
  such that
\begin{equation*}
    -\Psi_n'(s_L)=c_a=-\Psi_n'(s_R).
  \end{equation*}
\end{enumerate}
\end{basiclemma}

\begin{proof}
\begingroup
Put $V=-\Psi_n'$ and $M=V(\alpha_1)>0$. By
Lemma~\ref{lem:Sonin-full}, among the critical points only $a$ and $-a$
have critical magnitude $|V(a)|$, and $0<|V(a)|<M$. Since $V$ is odd,
$V(-a)=-V(a)\ne V(a)$. Thus every other point of this level is regular.
Moreover
\[
 V(-1)<-M<V(a)<M=V(\alpha_1),\qquad
 V(-\alpha_1)=-M<V(a)<V(1).
\]
The intermediate value theorem gives one crossing in $(-1,\alpha_1)$
and another in $(-\alpha_1,1)$. These lie on opposite sides of $a$.
\endgroup
\end{proof}

\paragraph{The first critical point and associated Legendre functions}

\begin{basiclemma}[The extremal interior critical level]
\label{lem:extremal-level-full}
Let $n\geq4$ be even,  $b=\alpha_1$ and $c_b=-\Psi_n'(b)>0$.  Then
\begin{equation*}
  \set{s\in[-1,1]:-\Psi_n'(s)=c_b}\setminus\set{b}
\end{equation*}
contains exactly one point $s_1$, this point satisfies $s_1>b$, and
\begin{equation*}
  -\Psi_n''(s_1)\neq0.
\end{equation*}
\end{basiclemma}

\begin{proof}
Write $V=-\Psi_n'$. Its first and last critical points are $b$ and
$-b$, with $V(b)=c_b$ and $V(-b)=-c_b$. All critical values strictly
between these points have magnitude less than $c_b$ by
Lemma~\ref{lem:Sonin-full}. Since $V(-1)<0$ and $V$ is strictly
monotone on each interval between extrema, $V<c_b$ on $[-1,b)$ and $(b,-b]$.
Finally $V$ increases from $-c_b$ at $-b$ to $V(1)>c_b$. It crosses
$c_b$ exactly once on $(-b,1)$, where $V'$ is nonzero.
\end{proof}

{The quadratic form argument at the extremal level uses the following
three facts about zeros and signs to the left of the first critical point.}

\begin{basiclemma}[Auxiliary facts at $\alpha_1$]
\label{lem:auxiliary-alpha1-full}
Let $n\geq4$ be even and $b=\alpha_1$.  Then
\begin{enumerate}
  \item $P_n'$ has exactly one zero $s_0$ in $(-1,b)$, and this zero is
  simple.  Equivalently, the associated Legendre function
\begin{equation*}
    P_n^1(s)=-(1-s^2)^{1/2}P_n'(s)
  \end{equation*}
  has exactly one zero in $(-1,b)$.
  \item The function
\begin{equation*}
    Q_n(s)=\Psi_n'(s)-\Psi_n'(b)
  \end{equation*}
  satisfies
\begin{equation*}
    Q_n(s)>0\quad(-1\leq s<b),
    \qquad Q_n(b)=Q_n'(b)=0.
  \end{equation*}
  \item The function
\begin{equation*}
    P_n^2(s)=(1-s^2)P_n''(s)
  \end{equation*}
  has no zeros in $(-1,b)$.
\end{enumerate}
\end{basiclemma}

\begin{proof}
The zeros of $P_n'$ and $P_n''$ interlace.  Since $b$ is the first zero of
$P_n''$ to the right of $-1$, there is exactly one zero $s_0$ of $P_n'$ in
$(-1,b)$; simplicity is standard for the derivatives of $P_n$.  This proves
the first assertion.  The absence of further zeros of $P_n''$ before $b$
proves the third.

For the second assertion, $b$ is the first local minimum of $\Psi_n'$ after
$s=-1$, and endpoint dominance gives
$\Psi_n'(-1)>\Psi_n'(b)$.  There is no other critical point in $(-1,b)$ at
which the difference could reverse sign.  Thus $Q_n>0$ on $[-1,b)$, while
$Q_n(b)=0$ and $Q_n'(b)=\Psi_n''(b)=0$.
\end{proof}

\begin{basiclemma}[Sign of the third derivative]
\label{lem:third-derivative-full}
Let $n\geq4$ be even. For the extremal negative critical point $b=\alpha_1$,
\begin{equation*}
  \Psi_n'''(b)>0.
\end{equation*}
Consequently,
\begin{equation}
  Q_n(s)=\frac{1}{2}\Psi_n'''(b)(s-b)^2+O\bigl(\abs{s-b}^3\bigr)
  \qquad(s\to b).
  \label{eq:Q-quadratic-expansion-full}
\end{equation}
\end{basiclemma}

\begin{proof}
Differentiating the Legendre equation gives
\begin{equation*}
  (1-s^2)P_n'''-4sP_n''+\bigl(\kappa_n-2\bigr)P_n'=0.
\end{equation*}
At $s=b$, $P_n''(b)=0$, and therefore
\begin{equation*}
  P_n'''(b)
  =-\frac{(n+2)(n-1)}{1-b^2}P_n'(b).
\end{equation*}
Since $P_n'(-1)<0$ and $P_n'$ has exactly one zero in $(-1,b)$,
$P_n'(b)>0$.  Thus $P_n'''(b)<0$.  The normalization in
\eqref{eq:Psi-definition-full} has a negative prefactor, so
$\Psi_n'''(b)>0$.  Taylor's theorem gives
\eqref{eq:Q-quadratic-expansion-full}.
\end{proof}

\subsection{\texorpdfstring{Classification of internal resonant neutral modes for the even $n$-jet}{Classification of internal resonant neutral modes for the even n-jet}}
\label{subsec:internalResonantClassification}

We work in the strong domain for neutral modes given by
Proposition~\ref{prop:stream-vorticity-domain} and use the undivided
equation \eqref{eq:generalRayleighEquation}. For an even jet, the
internal speeds fill the open interval between the polar values
$-\Psi_n'(-1)$ and $-\Psi_n'(1)$. Set $A=2\omega+\kappa_n c$.

\begin{maintheorem}[{Classification of internal resonant neutral modes for even $n$}]
\label{thm:internalResonantClassification}
Let $n\geq4$ be even. Then an admissible internal resonant neutral solution exists only in one of the
following two cases.
\begin{enumerate}
  \item  \emph{Spherical-harmonic mode.}
  \[
    c=-\frac{2\omega}{\kappa_n}
    \qquad\Longleftrightarrow\qquad
    A=2\omega+\kappa_nc=0,
  \]
  and {$1\leq \abs{k}\leq n$}. In this case,
  \[
    \Delta_k\Phi=-\kappa_n\Phi,
  \]
  and for each such $k$ the solution space is
  $\Span\{P_n^{\abs{k}}\}$.

  \item \emph{Rotational mode.}
  \[
    c=-\omega
    \qquad\Longleftrightarrow\qquad
    A=2\omega+\kappa_nc
    =2\omega-\kappa_n\omega=(2-\kappa_n)\omega,
  \]
  and {$\abs{k}=1$}.

  In this case, if $\Psi_n''\neq0$ on $\{-\Psi_n'=c\}$, then, up to a
  constant,
  \[
    \Phi(s)=\sqrt{1-s^2}\bigl(\Psi_n'(s)+c\bigr)
  \]
  is the unique nontrivial neutral solution for $c=-\omega$.

  If there exists $s_0\in(-1,1)$ such that
  \[
    \Psi_n''(s_0)=0,
    \qquad -\Psi_n'(s_0)=c,
  \]
  then
  \[
    \{-\Psi_n'=c\}\cap\{\Psi_n''=0\}=\{s_0\},
  \]
  and there are two independent neutral solutions
  \[
    \Phi_{n,1}(s)=
    \begin{cases}
      \sqrt{1-s^2}\bigl(\Psi_n'(s)+c\bigr),&s>s_0,\\
      0,&s\leq s_0,
    \end{cases}
  \]
  and
  \[
    \Phi_{n,2}(s)=
    \begin{cases}
      0,&s\geq s_0,\\
      \sqrt{1-s^2}\bigl(\Psi_n'(s)+c\bigr),&s<s_0.
    \end{cases}
  \]
\end{enumerate}
\end{maintheorem}

\par\medskip\noindent{\emph{Proof of the two explicit families in Theorem~\ref{thm:internalResonantClassification}.}}
We first separate the removable case \(A=0\), so that no later argument
divides by zero.  In that case the equation is
\begin{equation*}
 -\Delta_k\Phi=\kappa_n\Phi.
\end{equation*}
{By Proposition~\ref{prop:stream-vorticity-domain},
\(\Phi\in D(A_k)\) and the associated Legendre functions
\(P_\ell^{|k|}\), \(\ell\ge|k|\), form a complete orthogonal
eigenbasis in \(X_k\) for \(A_k\), with eigenvalues \(\ell(\ell+1)\).}
Hence a nonzero solution exists if and only if
\(1\le\abs{k}\le n\), and then the eigenspace is exactly
\(\Span\{P_n^{\abs{k}}\}\).  This proves both the necessity and the
uniqueness assertion in (i).
If \(A=0\) and simultaneously \(c=-\omega\), then
\((2-\kappa_n)\omega=0\).  Since \(n\ge4\), this forces
\(c=\omega=0\).  For \(\abs{k}=1\), the rotational profile
\(\sqrt{1-s^2}\,\Psi_n'\) is a nonzero constant multiple of \(P_n^1\),
so the overlap produces no additional eigendirection.  We may therefore
assume \(A\ne0\) throughout the quotient argument for alternative~\textup{(ii)}.
For $|k|=1$ and $c=-\omega$ put $q=\Psi_n'+c$ and $f=\sqrt p\,q$,
where $p=1-s^2$. Lemma~\ref{lem:internal-weighted-equation} gives
$(pf^2(\Phi/f)')'=0$ on each component of $\{q\ne0\}$. The same lemma
gives zero limiting flux at an interior resonant point, so
$\Phi=Cf$ on each component. At a simple zero $a$ the two derivatives
are $C_\pm\sqrt{p(a)}\,\Psi_n''(a)$. Since $\Phi\in H^2_{\rm loc}$,
these derivatives agree, and the constants match.

At a double zero $a$, both $f(a)$ and $f'(a)$ vanish. Hence independently
chosen multiples of $f$ on its two sides give a continuous flux $p\Phi'$
and introduce no interface mass in $\Delta_1\Phi$. On each side
$\Delta_1 f=\sqrt p\,Q_{\omega,n}'$ by the differentiated Legendre
equation. This is square integrable up to either pole, and
$p|f'|^2=(-s q+p q')^2$, $|f|^2/p=q^2$ are integrable there.
The strict ordering of the even-jet critical values gives at most one
double zero at this level. We obtain one global rotational mode at a
regular level and two independent cutoffs at a degenerate level.
{To complete the classification we must exclude all other strong
solutions. Propositions~\ref{prop:noncriticalNeutralNonexistence}--\ref{prop:extremalCriticalNeutralNonexistence}
treat regular values, nonextremal critical values and the two extremal
interior critical values, respectively. We conclude the proof after
Lemma~\ref{lem:inverse-square-faithful}.}

The next three propositions share the following hypotheses.
Fix an even degree $n\ge4$, an internal phase speed $c$, and a real
solution $\Phi\in D(A_k)$ of \eqref{eq:generalRayleighEquation}.
Let $k\ge1$ denote the absolute Fourier order. Having already classified the
spherical harmonic modes and the rotational modes, we assume $A\ne0$ and impose the additional condition $c\ne-\omega$
when $k=1$.
\begin{internalproposition}
\label{prop:noncriticalNeutralNonexistence}
If $c$ is a regular value of $-\Psi_n'$, then $\Phi=0$.
\end{internalproposition}

\begin{proof}[Proof of Proposition~\ref{prop:noncriticalNeutralNonexistence}]
The level $c$ lies in the interior of the velocity range. At a regular
value, $\Psi_n'+c$ has at least one zero, and every zero is simple.
The adjoining nonsingular intervals are therefore one chain of the kind
covered by Lemma~\ref{lem:simple-layer-elimination}. Its hypotheses hold
because $A\ne0$ and either $|k|\ge2$ or $c\ne-\omega$. Thus $\Phi=0$
on every interval and at its endpoints by continuity.
\end{proof}

\begin{internalproposition}
\label{prop:nonextremalCriticalNeutralNonexistence}
If $c=-\Psi_n'(\pm\alpha_j)$ with $2\le j\le m$, then $\Phi=0$.
\end{internalproposition}

\begin{proof}
Since $\Psi_n'$ is odd and $\Delta_k$ commutes with latitude
reflection, $(c,\omega,\Phi(s))\mapsto(-c,-\omega,\Phi(-s))$
preserves the neutral equation and its domain, with $A\mapsto-A$.
It suffices to take $c=-\Psi_n'(a)$ with $a=\alpha_j$.
By Lemma~\ref{lem:two-sided-crossings-full} each of $(-1,a)$ and
$(a,1)$ contains a regular crossing, and all crossings there are
simple. Lemma~\ref{lem:simple-layer-elimination} gives vanishing on
both sides and continuity gives $\Phi(a)=0$.
\end{proof}

At an extremal interior critical level, a simple crossing forces the profile
to vanish on one side of the double zero. We use a quadratic form to treat
the other side.
\begin{internalproposition}
\label{prop:extremalCriticalNeutralNonexistence}
If $c=-\Psi_n'(\pm\alpha_1)$, then $\Phi=0$.
\end{internalproposition}
\begin{proof}
By reflection take $b=\alpha_1$ and $c=-\Psi_n'(b)>0$.
Lemma~\ref{lem:extremal-level-full} gives a single simple crossing
in $(b,1)$, so Lemma~\ref{lem:simple-layer-elimination} gives
$\Phi=0$ on $[b,1]$. On $I=(-1,b)$ put $p=1-s^2$,
$S=\Psi_n'+c>0$, and $A_0=(\kappa_n-2)c>0$. There
\begin{equation}
 -\Delta_k\Phi+(A/S)\Phi=\kappa_n\Phi,\qquad
 \Phi/S=(\Delta_k\Phi+\kappa_n\Phi)/A\in L^2(I).
 \label{eq:negativeA-hand}
\end{equation}
For $A>0$ the three cases below use the same form
\begin{equation}
 q_A^k[v]=\int_I\left(p|v'|^2+
       (k^2/p+A/S-\kappa_n)|v|^2\right)\,ds,
 \label{eq:qA-hand}
\end{equation}
on the space $\mathcal V$ of locally $H^1$ functions for which
$\int_I(p|v'|^2+|v|^2/p+|v|^2/S)\,ds<\infty$.
The strong domain and \eqref{eq:negativeA-hand} give $\Phi\in\mathcal V$.
Cutoffs within distance $2\delta$ of the endpoints cost a derivative
weight $O(p/\delta^2)$ in the bands of distances $[\delta,2\delta]$.
This is $O(1/p)$ at $-1$ and $O(1/S)$ at $b$, since $p\asymp s+1$
near $-1$ and $S\asymp(b-s)^2$ near $b$ by Lemma~\ref{lem:third-derivative-full}.
Integrability and interior smoothing therefore give density of
$C_c^\infty(I)$ in $\mathcal V$. Testing \eqref{eq:negativeA-hand} by
density gives $q_A^k[\Phi,v]=0$ for every $v\in\mathcal V$, where
$q_A^k[\cdot,\cdot]$ is the polarized form.

If $h$ is real with no zero on $J\subset I$ and $-(ph')'+Wh=0$, then
integration by parts gives
\begin{equation}
 \int_J (p|v'|^2+W|v|^2)\,ds
       =\int_J p h^2\bigl|(v/h)'\bigr|^2\,ds
       \qquad(v\in C_c^\infty(J)).
 \label{eq:P1-identity-hand}
\end{equation}

\smallskip\noindent\emph{The case $k=1$, $0<A<A_0$.}
By Lemma~\ref{lem:auxiliary-alpha1-full}, $h=P_n^1$ has a single
zero $s_0$ in $I$. Apply \eqref{eq:P1-identity-hand} with
$W=1/p-\kappa_n$ on each side of $s_0$. If $v(s_0)=0$, then
$|v(s)|^2\le 2\delta\int_{|t-s_0|\le2\delta}|v'(t)|^2\,dt$ for
$|s-s_0|\le2\delta$. Thus one can also cut off near $s_0$ in the form
norm. It follows that $q_A^1[v]\ge A\int_I |v|^2/S\,ds>0$ for
every nonzero $v\in\mathcal V$ with $v(s_0)=0$.

The rotational solution $h_0=\sqrt p\,S$ belongs to $\mathcal V$,
as its three energy densities are $(-sS+pS')^2$, $S^2$ and $pS$.
At $A=A_0$ its weak equation gives $q_{A_0}^1[h_0]=0$. Hence
$q_A^1[h_0]=(A-A_0)\int_I h_0^2/S\,ds<0$. \begingroup
Suppose $\Phi\ne0$. Its weak equation gives
$q_A^1[\Phi,v]=0$ for every $v\in\mathcal V$. In particular
$q_A^1[\Phi]=q_A^1[\Phi,h_0]=0$. Since $q_A^1[h_0]<0$, $\Phi$ and
$h_0$ are linearly independent. To apply the positivity just proved
on the subspace $v(s_0)=0$, use $h_0(s_0)>0$ and take
\[
 t=\frac{\Phi(s_0)}{h_0(s_0)},\qquad v=\Phi-th_0 .
\]
Then $v\ne0$ by independence, $v(s_0)=0$, and the mixed terms vanish
in $q_A^1[v]$. We have simultaneously
\[
 q_A^1[v]=|t|^2q_A^1[h_0]\le0,\qquad
 q_A^1[v]\ge A\int_I |v|^2/S\,ds>0 .
\]
This contradiction rules out the proposed solution.
\endgroup{}

\smallskip\noindent\emph{The case $k=1$, $A>A_0$.}
Since $h_0>0$ on $I$, \eqref{eq:P1-identity-hand} with $h=h_0$
gives $q_{A_0}^1\ge0$ by density. Thus
$0=q_A^1[\Phi]\ge(A-A_0)\int_I|\Phi|^2/S\,ds$, giving $\Phi=0$.
The equality $A=A_0$ is the previously classified speed $c=-\omega$.

\smallskip\noindent\emph{The case $k\ge2$, $A>0$.}
The solution $h=P_n^2=pP_n''$ has no zero on $I$ by
Lemma~\ref{lem:auxiliary-alpha1-full}. Apply \eqref{eq:P1-identity-hand}
with $W=4/p-\kappa_n$ to obtain $q_0^2\ge0$ on $\mathcal V$. Hence
\[
 0=q_A^k[\Phi]\ge (k^2-4)\int_I|\Phi|^2/p\,ds
                      +A\int_I|\Phi|^2/S\,ds ,
\]
which again forces $\Phi=0$.

\smallskip\noindent\emph{The case $A<0$, every $k\ge1$.}
Set $x=b-s$ and $U(x)=(\sqrt p\,\Phi)(b-x)$. The identity
$\Delta_1(u/\sqrt p)=\sqrt p\,u''$ transforms
\eqref{eq:negativeA-hand} into $U''+V(x)U=0$, where
\[
 V(x)=\left(\frac{\kappa_n}{p}-\frac{k^2-1}{p^2}
                   -\frac{A}{pS}\right)\!(b-x).
\]
By \eqref{eq:Q-quadratic-expansion-full},
$S(b-x)=\tfrac12\Psi_n'''(b)x^2+O(x^3)$ with $\Psi_n'''(b)>0$.
Hence $x^2V(x)\to-2A/[p(b)\Psi_n'''(b)]>0$, and
$\Phi/S\in L^2(I)$ gives $U/x^2\in L^2$ near zero.
Lemma~\ref{lem:inverse-square-faithful} below gives $U=0$ there.
Ordinary uniqueness extends this vanishing throughout $I$.
\end{proof}

\begin{lemma}[Inverse-square uniqueness]
\label{lem:inverse-square-faithful}
Let $\varepsilon>0$, and let the real-valued functions $U$ and $V$ satisfy
\[
    U\in H_{\mathrm{loc}}^2(0,\varepsilon),
    \qquad
    V\in C(0,\varepsilon),
\]
and suppose that
\begin{equation}
    U''(x)+V(x)U(x)=0,
    \qquad 0<x<\varepsilon.
    \label{eq:singular-ode}
\end{equation}
Assume that
\begin{equation}
    x^2V(x)\longrightarrow a>-\frac34
    \qquad\text{as }x\to0^+,
    \label{eq:inverse-square-limit}
\end{equation}
and that
\begin{equation}
    \frac{U}{x^2}\in L^2(0,\varepsilon).
    \label{eq:weighted-integrability}
\end{equation}
Then
\[
    U\equiv0
    \qquad\text{on }(0,\varepsilon).
\]
\end{lemma}

\begin{proof}
\begingroup
Set $t=-\log x$, $\eta(t)=e^{t/2}U(e^{-t})$. The equation and the
weighted hypothesis become
\[
 \eta''+q(t)\eta=0,\qquad q(t)=e^{-2t}V(e^{-t})-\tfrac14
       \longrightarrow q_\infty=a-\tfrac14>-1,
 \qquad \int_{-\log\varepsilon}^\infty e^{2t}|\eta(t)|^2\,dt<\infty .
\]
On any tail where $q$ is bounded, $e^t\eta''=-q e^t\eta$ also belongs
to $L^2$. Taylor's integral identity gives
\[
 \eta'(t)=\eta(t+1)-\eta(t)-\int_0^1(1-u)\eta''(t+u)\,du .
\]
For $0\le u\le1$, the $L^2(T,\infty)$ norm of $e^t f(t+u)$ is at most
that of $e^t f(t)$. Applying this to the right-hand side shows
$e^t\eta'\in L^2(T,\infty)$ as well.

Choose $\alpha=\sqrt{q_\infty+2}>1$ and $1/\alpha<\beta<1$.
Since $\alpha^2-q_\infty=2$, on a sufficiently late tail
$|\alpha^2-q(t)|\le2\alpha\beta$. The energy
$E=|\eta'|^2+\alpha^2|\eta|^2$ consequently satisfies
\[
 |E'|=2|\alpha^2-q|\,|\eta\eta'|\le2\beta E.
\]
For a nonzero solution $E(T)>0$ by ODE uniqueness. It follows that
$E(t)\ge E(T)e^{-2\beta(t-T)}$ for all $t\ge T$, contradicting
$\int_T^\infty e^{2t}E(t)\,dt<\infty$ because $\beta<1$.
\endgroup
\end{proof}

\begin{proof}[Completion of Theorem~\ref{thm:internalResonantClassification}]
It remains only to assemble the classification.  Every speed in
\(\Ran(-\Psi_n')^\circ\) is either a regular value, a nonextremal critical
value, or one of the two extremal interior critical values.  The three
nonexistence propositions (Propositions~\ref{prop:noncriticalNeutralNonexistence},
\ref{prop:nonextremalCriticalNeutralNonexistence}, and
\ref{prop:extremalCriticalNeutralNonexistence}) exclude all such modes under \(A\ne0\), except
the rotational case \(c=-\omega\) when \(\abs{k}=1\).  The case \(A=0\)
was classified spectrally at the start of the theorem proof.  The matching
argument gives one rotational solution at a regular level and two cutoff
solutions when the level contains its unique degenerate point.  These are
exactly the alternatives stated in
Theorem~\ref{thm:internalResonantClassification}.
\end{proof}

\section{\texorpdfstring{Instability in the velocity range for the even $n$-jet}{Instability in the velocity range for the even n-jet}}\label{sec:r3-even-internal}
We now use the classification of internal modes to count unstable
eigenvalues in each Fourier block for rotation rates in the velocity
range. Throughout this section, \(n\geq4\) is even and we use the
normalization \eqref{eq:Psi-definition-full}. Thus
\[
  \Psi_n=a_nP_n,
  \qquad
  a_n=-\frac{\sqrt{2n+1}}{\kappa_n}.
\]
Define
\[
  M_n:=(\Psi_n')_{\max}=\frac{\sqrt{2n+1}}2.
\]
A degenerate critical latitude can split a rotational mode into two
independent modes. For each rotation rate, we therefore introduce the
set of degenerate rotational critical layers
\begin{equation*}
  \mathcal D_{n,\omega}
  :=\left\{s\in(-1,1):
  \Psi_n'(s)=\omega,\quad \Psi_n''(s)=0\right\}.
\end{equation*}
The strict ordering of the critical values in Lemma~\ref{lem:Sonin-full} gives
\[
  \#\mathcal D_{n,\omega}\in\{0,1\}.
\]
This set is a singleton precisely when \(\omega\) is an interior critical
value of \(\Psi_n'\). It is empty at every regular value and at both
endpoints of \(\Ran(\Psi_n')\). To complete the count, we must also
identify the neutral modes whose speeds lie at these endpoints.

\begin{lemma}[Endpoint neutral speeds inside the rotation range]
\label{lem:endpointNeutralWithinRange}
Let $n\geq4$ be even, \(\omega\in\Ran(\Psi_n')\), \(c\in\{-M_n,M_n\}\), and suppose that
\((c,k,\omega,\Phi)\) is an admissible neutral mode.  Then necessarily
\begin{equation*}
 c=-\omega,\qquad \abs{k}=1,
\end{equation*}
and the solution is a constant multiple of
\begin{equation*}
 \sqrt{1-s^2}\,(\Psi_n'(s)+c).
\end{equation*}
\end{lemma}
\begin{proof}
\begingroup
Put \(p=1-s^2\), \(G=\Psi_n'+c\), \(f=\sqrt p\,G\), and
\(V=(\kappa_n\Psi_n'-2\omega)/G\). By Lemma~\ref{lem:Sonin-full},
\(G\) vanishes only at one pole. This zero is simple since
\(P_n''(\pm1)=\kappa_n(\kappa_n-2)/8\) for even \(n\), by
differentiating \eqref{eq:Legendre-equation-full}.
Thus \(|V|+|G|^{-1}\le C/p\), and the neutral equation gives
\(\int(p|\Phi'|^2+(k^2/p-V)|\Phi|^2)\,ds=0\).
The ground-state identity in the proof of Lemma~\ref{lem:internal-weighted-equation},
applied first to compactly supported tests and then by form approximation, gives
\[
 0\ \ge\ \int_{-1}^1 p|f|^2|(\Phi/f)'|^2\,ds
 +\int_{-1}^1\left(\frac{k^2-1}{p}+\frac{2(c+\omega)}{G}\right)|\Phi|^2\,ds .
\]
Indeed the potential terms converge in the form norm, and the square
converges on every compact subinterval, which suffices by exhaustion.
The same inequality holds for either endpoint \(c\) at any rotation rate.
Here \((c+\omega)/G\ge0\) because \(|\omega|\le M_n\) and
\(c=\pm M_n\). A nonzero solution therefore requires \(|k|=1\)
and \(c=-\omega\); vanishing of the square then gives \(\Phi=Cf\).
\endgroup
\end{proof}

\begin{maintheorem}[{Exact instability count in the velocity range}]
\label{omega-in-Ran-Psinderivative}
Let \(n\geq4\) be even. If
\[
  \omega\in\Ran(-\Psi_n')=\Ran(\Psi_n'),
\]
then, for every positive Fourier mode \(1\leq k\leq n-1\), the number of
unstable eigenvalues, counted with algebraic
multiplicity, is
\begin{equation}
  k_c^k+k_r^k
  =
  \begin{cases}
    n-2-\#\mathcal D_{n,\omega},
      &k=1,\ \omega\neq0,\\
    n-2,
      &k=1,\ \omega=0,\\
    n-k,
      &2\leq k\leq n-1.
  \end{cases}
  \label{eq:computedUnstableIndex}
\end{equation}
In particular, each of these numbers is positive, so the \(n\)-jet is {linearly unstable in every Fourier block of order \(1\leq k\leq n-1\)}.
\end{maintheorem}

\begin{proof}
We compute separately the imaginary-axis index and the zero-eigenvalue index in
\eqref{eq:complexIndexFormula}.

\medskip

\noindent
\emph{Step 1: computation of \(k_i^{\leq0,k}\).}

\begingroup
By Lemma~\ref{prop:neutralSpeedScope}, Theorem~\ref{thm:internalResonantClassification},
and the endpoint Lemma~\ref{lem:endpointNeutralWithinRange}, the only
speeds are \(c=c_{\omega,n}^{\mathrm{rot}}=-2\omega/\kappa_n\) for
\(1\le k\le n\), and \(c=-\omega\) for \(k=1\). The former gives zero
in the travelling frame. For \(\omega\ne0\) the latter gives
{\(\nu_\omega=i(\kappa_n-2)\omega/\kappa_n\) in the travelling frame
and \(\lambda_\omega=\nu_\omega+2i\omega/\kappa_n=i\omega\) in the laboratory frame.}
\endgroup
We next compute its energy signature.  Put \(p=1-s^2\).  If
\(\mathcal D_{n,\omega}=\varnothing\), set \(I_0=(-1,1)\).  If
\(\mathcal D_{n,\omega}=\{d\}\), set
\(I_0=(-1,d)\) and \(I_1=(d,1)\).  The classified rotational solutions and
their vorticities are
\[
  \Phi_j
  =\mathbf1_{I_j}\sqrt p\,(\Psi_n'-\omega),
  \qquad
  \zeta_j=\Delta_1\Phi_j
  =\mathbf1_{I_j}\sqrt p\,Q_{\omega,n}',
  \qquad
  0\leq j\leq\#\mathcal D_{n,\omega}.
\]
At a degenerate layer, both \(\Phi_j\) and \(\Phi_j'\) vanish, so these
identities hold distributionally without an interface delta term.  Moreover,
\begin{equation*}
  \cL_{n,1}\zeta_j
  =-\frac{\kappa_n-2}{\kappa_n}\omega\,
   \mathbf1_{I_j}\sqrt p.
\end{equation*}
\begingroup
At both endpoints of each interval \(I_j\), \(p^2\Psi_n''=0\).
Integrating \((p^2\Psi_n'')'=-(\kappa_n-2)p\Psi_n'\) therefore gives
\(\int_{I_j}p\Psi_n'\,ds=0\), including when \(I_j=(-1,1)\).
Since the intervals are disjoint and \(Q_{\omega,n}'=2\omega-\kappa_n\Psi_n'\),
\[
 \langle\cL_{n,1}\zeta_j,\zeta_\ell\rangle
 =-\delta_{j\ell}\frac{2(\kappa_n-2)}{\kappa_n}\omega^2
         \int_{I_j}p\,ds .
\]
For \(\omega\ne0\) the form is negative definite. Hence the eigenspace
is its entire generalized eigenspace by Lemma~\ref{lem:definite-imaginary-mode}.
Each interval contributes one negative direction, giving
\endgroup
\begin{equation}
  k_i^{\leq0,k}
  =
  \begin{cases}
    1+\#\mathcal D_{n,\omega},&k=1,\ \omega\neq0,\\
    0,&k=1,\ \omega=0,\\
    0,&k\geq2.
  \end{cases}
  \label{eq:computedImaginaryIndex}
\end{equation}
\medskip
\noindent

\emph{Step 2: computation of \(k_0^{\leq0,k}\).}

Lemma~\ref{lem:zero-root-criterion} reduces a first Jordan vector
to the quotient in \eqref{eq:zeroJordanL2Condition}.

\begingroup
Let \(\beta_1<\cdots<\beta_{n-1}\) be the simple zeros of \(P_n'\).
For \(2\le k\le n\), successive Rolle interlacing gives
\begin{align}
 \{s:P_n^{(k)}(s)=0\}&\subset(\beta_1,\beta_{n-1}),
 \label{zero-pn-derivative-k}\\
 P_n^k(s)=(-1)^kp^{k/2}P_n^{(k)}(s)&\ne0
 \quad\bigl(s\in(-1,\beta_1]\cup[\beta_{n-1},1)\bigr).
 \label{eq:outerRootNonvanishing}
\end{align}
Set \(h=2\omega/(\kappa_n a_n)\), so that \(Q_{\omega,n}'\) vanishes
where \(P_n'=h\). The following argument applies throughout
\(|\omega|<\kappa_n M_n/2\), equivalently \(|h|<\kappa_n/2\), and
thus includes \(|\omega|\le M_n\). For \(h\ge0\), take a
root \(s_0\in[\beta_{n-1},1)\); for \(h<0\) take a root
\(s_0\in(-1,\beta_1)\). These roots exist since
\(P_n'(\pm1)=\pm\kappa_n/2\). For \(k\ge2\), interlacing ensures
\(P_n^k(s_0)\ne0\). For \(k=1\) the numerator at \(s_0\) is
\(-\sqrt{p(s_0)}\,h\), again nonzero unless \(\omega=0\).
In every such case the quotient in \eqref{eq:zeroJordanL2Condition}
has a pole. Only \((k,\omega)=(1,0)\) remains, where \(P_n'\) cancels.
\endgroup
This produces one genuine generalized vector.  More explicitly, put
\[
 \zeta_0=P_n^1,
 \qquad
 \zeta_1=\frac{2i}{a_n(\kappa_n-2)}P_1^1.
\]
Using
\[
 \cL_{n,1}P_1^1
 =\left(\frac1{\kappa_n}-\frac12\right)P_1^1,
 \qquad P_1^1=-\sqrt{1-s^2},
\]
one checks directly that
\[
 \cB_{0,n,1}\zeta_1=\zeta_0.
\]
Moreover,
\begin{equation}
 \left\langle\cL_{n,1}\zeta_1,\zeta_1\right\rangle
 =\left(\frac1{\kappa_n}-\frac12\right)
  \left|\frac{2}{a_n(\kappa_n-2)}\right|^2
  \|P_1^1\|_{L^2}^2<0.
 \label{eq:elementaryZeroNegativeDirection}
\end{equation}
\begingroup
To see that this accounts for the whole zero-root contribution, write
$B=\cB_{0,n,1}$, $L=\cL_{n,1}$ and
$C=2i/[a_n(\kappa_n-2)]$, so that $\zeta_1=CP_1^1$.
Every solution of $By=\zeta_0$ has the form
$y=\zeta_1+\alpha\zeta_0$, since $\ker B=\mathbb C\zeta_0$.
If a chain of length three existed, its first vector could be
normalized to $\zeta_0$. Its third vector $z$ would then satisfy
$Bz=CP_1^1+\alpha P_n^1$. At $\omega=0$ we have
$B=-iQ'_{0,n}L$ and $Q'_{0,n}=-\kappa_n a_n P_n'$, which forces
\[
 Lz=-\frac{i}{\kappa_n a_n}
       \left(C\,\frac{P_1^1}{P_n'}+
                   \alpha\,\frac{P_n^1}{P_n'}\right).
\]
The first quotient has a simple pole at each interior zero of $P_n'$
because $P_1^1=-\sqrt p$ is nonzero there. The second quotient is
$-\sqrt p$, so the displayed expression fails to belong to $L^2$.
This contradicts boundedness of $L$. Hence the root space is
$\Span\{\zeta_0,\zeta_1\}$. The quotient by $\ker L=\mathbb C\zeta_0$
is one-dimensional, and the preceding energy calculation makes its
generator $[\zeta_1]$ strictly negative.
\endgroup{}

\begingroup
The zero-index count is therefore
\endgroup
\begin{equation}
 k_0^{\leq0,k}
 =
 \begin{cases}
  1,&k=1,\ \omega=0,\\
  0,&\text{otherwise}.
 \end{cases}
 \label{eq:computedZeroIndex}
\end{equation}
The exceptional value at \((k,\omega)=(1,0)\) is precisely the negative
degree-one Jordan direction that remains in the full perturbation space.
\medskip

\noindent
\emph{Step 3: conclusion from the index formula.}

Substituting \eqref{eq:computedImaginaryIndex} and
\eqref{eq:computedZeroIndex} into \eqref{eq:complexIndexFormula} yields
\eqref{eq:computedUnstableIndex}.
Since \(n\geq4\) is even and
\(\#\mathcal D_{n,\omega}\leq1\), every number on the right-hand side of
\eqref{eq:computedUnstableIndex} is strictly positive.  Thus every Fourier
mode \(1\leq k\leq n-1\) has an eigenvalue with positive real part.  The
imaginary shift \eqref{eq:spectralshift} does not change real parts, so the
original linearized rotating-sphere equation is linearly unstable.
\end{proof}
\section{%
{\texorpdfstring{The exact stability threshold for the even $n$-jet}{The exact stability threshold for the even n-jet}}}
\label{sec:positiveCriticalRate}
To find the stability threshold for an even jet, we count the
negative directions contributed by neutral modes in each Fourier block.
We first reduce the problem outside the velocity range to the modified
Rayleigh equation and follow its eigenvalue branches up to the singular
endpoint. In the transition interval, transversality makes each contact
unique on its branch at a fixed rate. The resulting count determines
the threshold in each Fourier order and hence the global threshold.

We use the normalization \eqref{eq:Psi-definition-full} and assume
that \(n\ge4\) is even unless otherwise stated.
Theorem~\ref{thm:outsideRangeNonexistence} and
Remark~\ref{rem:outsideAZero} treat the two parities separately.
Lemmas~\ref{lem:dominated-modal-forms},
\ref{lem:sharpVelocityBarrier} and~\ref{lem:rotational-endpoint-signs}
apply to both. For even \(n\), recall that
$
  M_n=(\Psi_n')_{\max}=\frac{\sqrt{2n+1}}2.
$
Since \(\Delta\Psi_n=-\kappa_n\Psi_n\),
\begin{equation*}
  -\frac12(\Delta\Psi_n)'
  =\frac{\kappa_n}{2}\Psi_n',
  \qquad
  \Omega_n:=
  \left(-\frac12(\Delta\Psi_n)'\right)_{\max}
  =\frac{\kappa_n}{2}M_n.
\end{equation*}
For positive rotation, the remaining interval is \(M_n<\omega<\Omega_n\).
Indeed, if \(\omega\geq\Omega_n\), then
\[
 Q_{\omega,n}'=2\omega-\kappa_n\Psi_n'\geq0
 \qquad\text{on }[-1,1].
\]
At equality the gradient vanishes only at the pole where \(\Psi_n'=M_n\).
By Rayleigh's criterion, a nonzero Fourier mode can have an eigenvalue
off the imaginary axis only if \(Q_{\omega,n}'\) changes sign in the
open interval. Hence the jet is spectrally stable for
\(\omega\geq\Omega_n\). We now locate the exact positive threshold
in \((M_n,\Omega_n)\).

\subsection{Reduction to the outside-range neutral problem}
\label{subsec:outsideRangeReduction}
For \(k\in\mathbb Z\setminus\{0\}\), the speed of an admissible
internal resonant neutral mode \((c,k,\omega,\Phi)\) satisfies
\begin{equation}
  c\in\Ran(-\Psi_n')^\circ.
  \label{eq:outsideInternalCondition}
\end{equation}
For even \(n\ge4\), write \(A=2\omega+\kappa_n c\).
By Theorem~\ref{thm:internalResonantClassification}, every such mode satisfies at least one of the two conditions
\begin{align}
  &A=0,\qquad 1\leq\abs{k}\leq n,
  \label{eq:outsideClassA}\\
  &c=-\omega,\qquad \abs{k}=1.\notag
\end{align}
For every even \(n\geq4\),
\begin{align}\label{Range-Psi-derivative-interior}
  \Ran(\Psi_n')=\Ran(-\Psi_n')=[-M_n,M_n],\qquad
  \Ran(-\Psi_n')^\circ=(-M_n,M_n).
\end{align}
Part~(i) of the next result reduces the internal neutral problem for even jets to the removable case.
{For odd \(n\ge5\), part \textup{(ii)} characterizes the
trapped modes that can occur at exterior rotation rates. In
Section~\ref{sec:odd-negative-threshold} we bound their contribution
at negative rates. For positive rates,
Lemma~\ref{aoStr:high-exclusions} places every trapped resonance
strictly below \(B_n=n(n-1)b_n/2\).} For odd \(n\ge5\) the
internal speeds lie in \((-b_n,M_n)\). We use the notation of
Section~\ref{sec:internal-classification} for the paired levels
\(c_a=-\Psi_n'(a)\) and the component problem
\eqref{eq:paired-component-problem} on \((-a,a)\).

\Needspace{13\baselineskip}
\begin{criticaltheorem}[Internal modes at exterior rotation rates]
\label{thm:outsideRangeNonexistence}
Let \(n\ge4\), \(k\in\mathbb Z\setminus\{0\}\),
\(\omega\notin\Ran(\Psi_n')\) and \(c\in\Ran(-\Psi_n')^\circ\).
Suppose \(A=2\omega+\kappa_n c\ne0\).
\begin{enumerate}[label=\textup{(\roman*)}]
\item If \(n\ge4\) is even, there is no nonzero admissible internal
neutral mode at \(c\).
\item If \(n\ge5\) is odd, such a mode exists if and only if
there is an internal pair \(\{-a,a\}\), \(a\in\mathcal A_n\), with
\[
 c=c_a,\qquad
 -2\operatorname{sgn}(c_a)(\omega+c_a)\in\Sigma_{a,|k|}^{\rm str}.
\]
Here \(\Sigma_{a,|k|}^{\rm str}\) consists of the eigenvalues of
\eqref{eq:paired-component-problem} strictly between \(0\) and
\(5(\kappa_n-2)|c_a|/8\). The mode is supported on \([-a,a]\).
For fixed \(n,k\) only finitely many rotation rates are exceptional.
The {\hyperref[par:seven-trapped-outer]{seven-jet example in
Subsection~\ref*{subsec:odd-complete-classification}}} realizes this
alternative for \(n=7\) and \(|k|=5\).
\end{enumerate}
\end{criticaltheorem}
\begin{proof}
The condition on \(\omega\) rules out \(c=-\omega\) by
\eqref{eq:outsideInternalCondition}. Since \(A\ne0\), this exhausts
the even case by Theorem~\ref{thm:internalResonantClassification}.

For odd \(n\) we use Theorem~\ref{thm:complete-internal-classification},
whose proof is independent of the present section. The first two
alternatives are excluded as above. In the third,
\eqref{eq:odd-paired-layer-sign} and
\eqref{eq:component-mu-omega-relation} give precisely the displayed
condition. Conversely, \eqref{eq:trapped-reconstruction} reconstructs
the mode, with square-integrable vorticity by
Lemma~\ref{lem:strong-component-spectrum}. The profile equation depends on \(k\) only through \(k^2\). There are finitely
many paired levels, and for each one the strong spectrum is finite
and each of its eigenvalues determines a single \(\omega\).
\end{proof}
\begin{remark}[The removable \(A=0\) family]
\label{rem:outsideAZero}
For either parity let \(n\ge4\), \(b_n=\max\Psi_n'\), and
\(\omega\notin[-M_n,b_n]\). When \(A=0\), the speed
\(c=-2\omega/\kappa_n\) is internal precisely for
\[
  \omega\in(-\kappa_n M_n/2,-M_n)\ \cup\ (b_n,\kappa_n b_n/2).
\]
Indeed, the internal-speed condition is \(-b_n<c<M_n\).
The undivided equation then gives
\(-\Delta_k\Phi=\kappa_n\Phi\) almost everywhere. For
\(1\le |k|\le n\) the profiles are multiples of \(P_n^{|k|}\),
and no nonzero profile occurs for \(|k|>n\). These are the
removable zero modes in the travelling frame. For even \(n\),
\(b_n=M_n\) and the condition reduces to
\(M_n<|\omega|<\Omega_n\).
\end{remark}

Returning to even \(n\ge4\), we first rule out neutral modes at the
upper velocity endpoint.

\begin{lemma}[Exclusion of the upper endpoint for $\omega\in (M_n,\Omega_n)$]
\label{lem:outsideUpperEndpoint}
Let $n\geq4$ be even, \(M_n<\omega<\Omega_n\), \(k\in\mathbb Z\setminus\{0\}\), and
\(c=M_n\).  Then the neutral equation
\eqref{eq:generalRayleighEquation} has no nonzero admissible solution.
\end{lemma}
\begingroup
\begin{proof}
Apply the endpoint form inequality from the proof of
Lemma~\ref{lem:endpointNeutralWithinRange} at \(c=M_n\).
Here \(G=\Psi_n'+M_n>0\) in \((-1,1)\) and \(M_n+\omega>0\).
Thus its last integral is strictly positive for any nonzero solution,
whereas the neutral equation makes the form zero.
\end{proof}
\endgroup

\subsection{The modified Rayleigh family and its \texorpdfstring{$j$}{j}-th eigenvalue branches}
\label{subsec:variationalBranches}
Fix \(1\leq k\leq n-1\) and
\[
  M_n<\omega<\Omega_n.
\]
By Lemma~\ref{prop:neutralSpeedScope},
Theorem~\ref{thm:outsideRangeNonexistence}\textup{(i)} and
Lemma~\ref{lem:outsideUpperEndpoint}, the speed of every neutral mode
that contributes to the nonzero imaginary-axis index satisfies
\[
  c\leq(-\Psi_n')_{\min}=-M_n.
\]
For speeds strictly below this bound, the exterior problem is regular.
At equality, only strong neutral modes enter the index.
The zero eigenvalue corresponds to
$c=c_{\omega,n}^{\mathrm{rot}}\in(-M_n,0)$ and is treated separately.
We use the form domain $\mathcal H_k$ from \eqref{eq:stream-energy-space}.

For \(c<-M_n\) {and any \(\omega\in\mathbb R\)}, define the self-adjoint operator
\(\mathcal R_k(c,\omega)\) by
\begin{equation*}
  \mathcal R_k(c,\omega)\Phi
  :=\Delta_k\Phi
  -\frac{2\omega+\kappa_nc}{\Psi_n'(s)+c}\Phi,
  \qquad
  \mathcal D(\mathcal R_k)
   {=D(A_k).}
\end{equation*}
Its eigenvalue equation is
\begin{equation}
  \left((1-s^2)\Phi'\right)'
  -\frac{k^2}{1-s^2}\Phi
  -\frac{2\omega+\kappa_nc}{\Psi_n'(s)+c}\Phi
  =\lambda\Phi,\quad {\Phi\in D(A_k).}
  \label{eq:modifiedRayleighGeneral}
\end{equation}
{At each regular speed the potential is bounded. Hence the
form is closed and bounded above, and the operator has compact
resolvent. The sign condition
\[
  \frac{2\omega+\kappa_nc}{\Psi_n'+c}\ge0
  \qquad(c\le-M_n,\ M_n\le\omega\le\Omega_n)
\]
holds throughout the indicated range, with the quotient evaluated on \((-1,1)\).
At regular speeds the} eigenvalues are simple and are ordered as
\[
  \lambda_{1,k}(c,\omega)
  \geq\lambda_{2,k}(c,\omega)
  \geq\cdots\longrightarrow-\infty.
\]
Equivalently, if
\begin{equation*}
  \mathfrak r_{c,\omega}^k[\Phi]
  :=
  -\int_{-1}^{1}\left(
    (1-s^2)\abs{\Phi'}^2+
    \frac{k^2}{1-s^2}\abs{\Phi}^2+
    \frac{2\omega+\kappa_nc}{\Psi_n'+c}\abs{\Phi}^2
  \right)\dd s,
\end{equation*}
then
\begin{equation}
  \lambda_{j,k}(c,\omega)
  =
  \sup_{\substack{E\subset\mathcal H_k\\ \dim E=j}}
  \ \inf_{\substack{\Phi\in E\\ \Phi\neq0}}
  \frac{\mathfrak r_{c,\omega}^k[\Phi]}
       {\norm{\Phi}_{L^2}^2}.
  \label{eq:modifiedRayleighMinMax}
\end{equation}
The eigenfunction associated with \(\lambda_{j,k}\) has exactly \(j-1\)
zeros in \((-1,1)\).

At a polar velocity edge the potential may become singular.
To prove convergence of the eigenvalues, we use a form estimate
that applies at either polar edge, independently of the jet degree.
Write \(p=1-s^2\) and denote the free energy by
\(\mathcal E_k[u]=\|A_k^{1/2}u\|_2^2\), as in \eqref{eq:stream-energy-space}.

\begin{lemma}[Continuity under a common potential bound]\label{lem:dominated-modal-forms}
For either parity of $n\ge4$, fix $k\ge1$. Suppose $0\le V_m\le C/p$ and $V_m\to V$ almost
everywhere. On $\mathcal H_k$ let $\Lambda_j(W)$ be the $j$th decreasing
eigenvalue of the operator with form $-\mathcal E_k[u]-\int W|u|^2$.
Then $\Lambda_j(V_m)\to\Lambda_j(V)$ for every $j$.
\end{lemma}
\begin{proof}
For $W=V_m$ or $V$, the positive potential term is bounded by
$(C/k^2)\mathcal E_k[u]$, so the positive form has an equivalent
closed form norm. The harmonic expansion $u=\sum b_\ell\phi_{\ell,k}$
of Proposition~\ref{prop:stream-vorticity-domain} gives
\begin{equation}
 \sum_{\ell>N}|b_\ell|^2\le
 \frac{\mathcal E_k[u]}{(N+1)(N+2)},\qquad N\ge k .
 \label{eq:HkCompactTail}
\end{equation}
Consequently $\mathcal H_k$ embeds compactly in $L^2$, and the form
operators have compact resolvent. For $u,v\in\mathcal H_k$,
$|uv|/p$ is integrable by Cauchy--Schwarz. Thus
\begin{equation}
 \int V_m u\overline v\longrightarrow\int V u\overline v .
 \label{eq:endpointFixedFunctionConvergence}
\end{equation}
Convergence of the form matrices on the first $j$ limiting
eigenfunctions is uniform on the unit sphere of their span.
Max--min on this space gives
\begin{equation}
 \liminf_m\Lambda_j(V_m)\ge\Lambda_j(V).
 \label{eq:endpointEigenvalueLiminf}
\end{equation}
On a subsequence realizing the upper limit, take the first $j$
orthonormal eigenfunctions of each operator. Their free energies
are bounded by $-\Lambda_j(V_m)$. By \eqref{eq:HkCompactTail},
a further common subsequence converges weakly in $\mathcal H_k$,
strongly in $L^2$, and almost everywhere to $j$ orthonormal vectors.
For a unit linear combination $u$ of these limits and the corresponding
combinations $u_m$, weak lower semicontinuity and Fatou's lemma give
\[
 -\mathcal E_k[u]-\int V|u|^2
 \ge\limsup_m\left(-\mathcal E_k[u_m]-\int V_m|u_m|^2\right)
 \ge\limsup_m\Lambda_j(V_m).
\]
Max--min on the limiting span gives the reverse bound
\begin{equation}
 \Lambda_j(V)\ge\limsup_m\Lambda_j(V_m).\label{eq:endpointEigenvalueLimsup}
\end{equation}
\end{proof}

To describe the form at \(c=-M_n\), {we restrict to \(0\le\omega\le\Omega_n\)}
and put \(d_n=M_n-\Psi_n'\) and
\(A_\omega=\kappa_nM_n-2\omega{\ge0}\).
The endpoint form is
\begin{equation}
 \mathfrak r_{-M_n,\omega}^k[\Phi]=-\mathcal E_k[\Phi]
              -\int_{-1}^1\frac{A_\omega}{d_n}|\Phi|^2\,ds .
 \label{eq:endpointModifiedRayleighForm}
\end{equation}
The potential vanishes at $\omega=\Omega_n$. The only zero of $d_n$
is at $s=-1$, with $d_1=d_n'(-1)=\sqrt{2n+1}(n-1)(n+2)/8>0$.
Thus $d_n/p\to d_1/2$ at $-1$ and $d_n/p\to+\infty$ at $1$, giving
\begin{equation}
 d_n\ge C_np\qquad(-1<s<1),\qquad C_n>0 .
 \label{eq:endpointDenominatorBound}
\end{equation}
{The closed form \(-\mathfrak r^k_{-M_n,\omega}\) on
\(\mathcal H_k\) is bounded below and defines the Friedrichs realization
of the negative of the differential expression in
\eqref{eq:modifiedRayleighGeneral} \cite[Chapter~VI, \S2]{Kato}.
Reversing the sign gives the endpoint operator and turns the
min--max formula into \eqref{eq:modifiedRayleighMinMax}.}
Near the pole $x=1+s=0$, we have $p=2x+O(x^2)$
and $d_n=d_1x+O(x^2)$. Substituting $x^\alpha$ into the eigenvalue
equation gives $2\alpha^2=k^2/2+A_\omega/d_1$. The finite-energy
branch therefore has the Frobenius expansion
\begin{equation}
 \Phi(-1+x)=x^\rho(a_0+O(x)),\qquad
 \rho=\sqrt{k^2/4+A_\omega/(2d_1)},\qquad a_0\ne0 .
 \label{eq:endpointFrobenius}
\end{equation}
{At \(s=1\) the exponents are \(\pm k/2\).
At either pole let \(x\) denote the distance to the pole and let
\(y\sim Cx^\alpha\) be the solution with positive exponent.
Since \(p\sim2x\), a second solution
\(y\int (py^2)^{-1}\,ds\) is asymptotic to a nonzero multiple
of \(x^{-\alpha}\). Since \(\alpha\ge1/2\), the second solution does not belong to
\(L^2\). Both poles are therefore limit-point. The admissible solution
space is one-dimensional at each pole, so every eigenvalue is
simple. To count the interior zeros, impose}
Dirichlet conditions at \(\pm(1-\varepsilon)\) and extend the form
vectors by zero. Density in the form norm and the min--max principle
give convergence of the \(j\)th eigenvalue. Compactness and simplicity
then give convergence of the normalized eigenfunctions, up to sign,
in \(L^2\). The equation gives local convergence in
\(C^1\). No interior zero can escape through a pole.
Indeed, the endpoint potential is nonnegative, so it suffices to choose the cap so that
\(k^2/p\) exceeds a uniform bound on the absolute values of the truncated \(j\)th eigenvalues.
At a fixed regular speed and arbitrary \(\omega\), increase this bound by the sup norm of the potential.
A zero in the cap and the Dirichlet endpoint would contradict the integrated equation between them.
{The \(j\)th eigenfunction of the regular Dirichlet problem
has \(j-1\) interior zeros. Since the zeros of the limiting eigenfunction
are simple, local \(C^1\) convergence gives exactly one zero of the
approximating eigenfunction near each limiting zero. Uniform convergence
excludes further zeros on the rest of the compact interval between the
caps. Thus the limiting eigenfunction has exactly \(j-1\) interior zeros.}

To determine whether a branch reaches the neutral level, we take its
supremum over the exterior speeds and the endpoint. Define
\begin{equation}
  g_{j,k,+}(\omega)
  :=
  \sup_{c\in(-\infty,(-\Psi_n')_{\min}]}
  \lambda_{j,k}(c,\omega)
  =
  \sup_{c\leq-M_n}\lambda_{j,k}(c,\omega),
  \qquad
  0\leq\omega\leq\Omega_n.
  \label{eq:gDefinition}
\end{equation}

In general, the supremum need not be attained at \(c=-M_n\).
For example, take \(n=4\), \(k=1\) and \(\omega=M_4\). Since
\(d_4/M_4=(1+s)(7s^2-7s+4)/4\le9(1+s)/2\), the endpoint operator
\(-\mathcal R_1\) dominates \(B=-\Delta_1+4/(1+s)\) in form sense.
For \(w=(1+s)\sqrt{1-s^2}\),
\(w^{-1}B(wf)=-(1-s^2)f''+(6s-2)f'+6f\).
This action on polynomials is triangular with distinct diagonal
entries \((j+1)(j+2)\) in degree \(j-1\), \(j\ge1\). Since \(w\) times
the polynomials lie in \(D(B)\) and span a dense subspace of \(L^2\),
min--max gives \(\lambda_{10,1}(-M_4,M_4)\le-132\), whereas
\eqref{eq:lambdaMinusInfinity} gives the limit \(-130\) as \(c\to-\infty\).

We show that it is attained there at each edge-transition rate,
including the stability threshold for the given Fourier order
(Theorem~\ref{thm:successiveEdgeCascade}).

\begin{lemma}[Properties of the $j$-th eigenvalue]
\label{lem:gBranchProperties}
Let $n\geq4$ be even.
For every \(j\geq1\) and \(1\leq k\leq n-1\), the following hold.
\begin{enumerate}
  \item The eigenvalues $\lambda_{j,k}$ are continuous on
  \((-\infty,-M_n]\times[0,\Omega_n]\).
  {For every \(c<-M_n\) and every \(\omega\in\mathbb R\),}
  they are differentiable in each parameter, and for an \(L^2\)-normalized
  eigenfunction \(\Phi_{j,k}^{c,\omega}\),
  \begin{equation}
    {\partial_\omega\lambda_{j,k}(c,\omega)
    =
    -2\int_{-1}^{1}
    \frac{\abs{\Phi_{j,k}^{c,\omega}(s)}^2}
         {\Psi_n'(s)+c}\dd s>0,}
    \label{eq:lambdaOmegaDerivative}
  \end{equation}
  and
  \begin{equation}
    \partial_c\lambda_{j,k}(c,\omega)
    =
    \int_{-1}^{1}
    \frac{Q_{\omega,n}'(s)}{(\Psi_n'(s)+c)^2}
    \abs{\Phi_{j,k}^{c,\omega}(s)}^2\dd s.
    \label{eq:lambdaMuDerivative}
  \end{equation}
  \item With \(\ell_{j,k}=k+j-1\),
  \begin{equation}
    {\lim_{c\to-\infty}\lambda_{j,k}(c,\omega)
    =-\ell_{j,k}(\ell_{j,k}+1)-\kappa_n,}
    \label{eq:lambdaMinusInfinity}
  \end{equation}
  uniformly for \(\omega\in[M_n,\Omega_n]\).
  \item The functions \(g_{j,k,+}\) are continuous and nondecreasing on \([0,\Omega_n]\), and
  \[
    g_{1,k,+}\geq g_{2,k,+}\geq\cdots.
  \]
  For \(j=n-k\),
  \begin{equation}
    g_{n-k,k,+}(M_n)<-\kappa_n,
    \qquad
    g_{n-k,k,+}(\Omega_n)>-\kappa_n.
    \label{eq:gEndpointSigns}
  \end{equation}
\end{enumerate}
\end{lemma}
\begin{proof}
With $V_{c,\omega}=(2\omega+\kappa_nc)/(\Psi_n'+c)$, the form is
\begin{equation}
 \mathfrak r_{c,\omega}^k[\Phi]=-\mathcal E_k[\Phi]
                   -\int_{-1}^1V_{c,\omega}|\Phi|^2\,ds .
 \label{eq:branchFormDecomposition}
\end{equation}

\medskip\noindent
\emph{Step 1: continuity and differentiation for \(c<-M_n\).}

\begingroup
{Near each \((c,\omega)\in(-\infty,-M_n)\times\mathbb R\),
the denominator stays uniformly away from zero. Thus \(V_{c,\omega}\)
depends smoothly on both parameters in \(L^\infty\) on a fixed form
domain. The max--min formula gives continuity of each eigenvalue.
At either pole the indicial exponents are \(\pm k/2\), so finite
energy selects a single local solution up to scale. This gives
simplicity for all real \(\omega\).} Write \(\Phi\) for a real normalized eigenfunction and
\(\Phi_h\) for the corresponding eigenfunction after an increment \(h\)
in either parameter. {The form identity bounds the spherical
energy of each normalized eigenfunction by
\(|\lambda_{j,k}|+\|V_{c,\omega}\|_\infty\) at the corresponding
parameters. Thus \eqref{eq:HkCompactTail} gives \(L^2\)-compactness.}
Each limit satisfies the unperturbed weak equation,
so simplicity and the choice \(\langle\Phi_h,\Phi\rangle>0\) give
\begin{equation}
 \Phi_h\to\Phi\ \text{in }L^2,\qquad\langle\Phi_h,\Phi\rangle\to1 .
 \label{eq:interiorEigenfunctionContinuity}
\end{equation}
Subtract the two weak eigenvalue equations after testing with the
opposite eigenfunctions. For increments in \(\omega\) and \(c\),
respectively, the resulting right-hand sides are
\begin{align}
 {\bigl[\lambda_{j,k}(c,\omega+h)-\lambda_{j,k}(c,\omega)\bigr]}
       \langle\Phi_h,\Phi\rangle
   &=-2h\int_{-1}^1\frac{\Phi_h\Phi}{\Psi_n'+c}\,ds ,
       \label{eq:directOmegaDifference}\\
 {\bigl[\lambda_{j,k}(c+h,\omega)-\lambda_{j,k}(c,\omega)\bigr]}
       \langle\Phi_h,\Phi\rangle
   &=h\int_{-1}^1\frac{Q_{\omega,n}'\Phi_h\Phi}
       {(\Psi_n'+c+h)(\Psi_n'+c)}\,ds .
       \label{eq:directMuDifference}
\end{align}
The denominators stay uniformly separated from zero. Division by \(h\)
and \eqref{eq:interiorEigenfunctionContinuity} yield the two derivatives,
with \(\partial_\omega{\lambda_{j,k}(c,\omega)}>0\) since \(\Psi_n'+c<0\).
\endgroup

\medskip
\noindent
\emph{Step 2: continuity at \(c=-M_n\).}

At $c=-M_n-\varepsilon$, $\varepsilon\ge0$, the potentials are
\begin{equation}
 V_{-M_n-\varepsilon,\omega}
   =\frac{A_\omega+\kappa_n\varepsilon}{d_n+\varepsilon},\qquad
 V_{-M_n,\omega}=\frac{A_\omega}{d_n}
 \quad(-1<s<1).
 \label{eq:endpointPotentialRepresentation}
\end{equation}
By \eqref{eq:endpointDenominatorBound}, uniformly for $0\le\omega\le\Omega_n$,
\begin{equation}
 0\le V_{-M_n-\varepsilon,\omega}\le A_\omega/d_n+\kappa_n\le C_n'/p .
 \label{eq:endpointPotentialDomination}
\end{equation}
The potentials converge pointwise in the open interval as the
parameters approach $(-M_n,\omega_0)$. Lemma~\ref{lem:dominated-modal-forms} gives
\begin{equation}\label{continuity-lambda-jk-M0}
 \lim_{\substack{c\to-M_n,\ c\le-M_n\\\omega\to\omega_0{,\ 0\le\omega\le\Omega_n}}}
 \lambda_{j,k}(c,\omega)=\lambda_{j,k}(-M_n,\omega_0),
 \qquad 0\le\omega_0\le\Omega_n .
\end{equation}

\medskip
\noindent
\emph{Step 3: the limit as \(c\to-\infty\).}

For \(c<-M_n\),
\begin{equation*}
  V_{c,\omega}(s)-\kappa_n
  =\frac{2\omega-\kappa_n\Psi_n'(s)}{\Psi_n'(s)+c}.
\end{equation*}
Since \(\abs{\Psi_n'}\leq M_n\) and
\(0\leq\omega\leq\Omega_n\),
\begin{equation}
  \sup_{\substack{s\in[-1,1]\\0\leq\omega\leq\Omega_n}}
  \abs{V_{c,\omega}(s)-\kappa_n}
  \leq\frac{2\Omega_n+\kappa_nM_n}{-c-M_n}
  \longrightarrow0\quad \text{as } {c\to-\infty}.
  \label{eq:potentialTailUniformBound}
\end{equation}
The $j$th level of $\Delta_k-\kappa_n$ is
$-\ell_{j,k}(\ell_{j,k}+1)-\kappa_n$. By \eqref{eq:branchFormDecomposition}
and max--min, \eqref{eq:potentialTailUniformBound} gives
\begin{equation}
 |\lambda_{j,k}(c,\omega)+\ell_{j,k}(\ell_{j,k}+1)+\kappa_n|
 \le\frac{2\Omega_n+\kappa_nM_n}{-c-M_n},
 \label{eq:eigenvalueTailUniformBound}
\end{equation}
which proves \eqref{eq:lambdaMinusInfinity}.
\medskip

\noindent
\emph{Step 4: the functions \(g_{j,k,+}\).}

\begingroup
The positive forms \(-\mathfrak r_{c,\omega}^k\) decrease as
\(\omega\) increases, including at the endpoint by
\eqref{eq:endpointPotentialRepresentation}. Thus max--min and then the
supremum preserve monotonicity in \(\omega\); the ordering in \(j\)
is inherited from the branches. Adjoin \(c=-\infty\) to the speed
interval and give the branch there the limiting value in
\eqref{eq:lambdaMinusInfinity}. The uniform bound
\eqref{eq:eigenvalueTailUniformBound} and Step~2 make the extended
branch jointly continuous on the compact product
\([-\infty,-M_n]\times[0,\Omega_n]\).
Its maximum over the compact speed interval is \(g_{j,k,+}\), and
uniform continuity makes this maximum continuous in \(\omega\).
\endgroup
\begingroup
At \((-M_n,\Omega_n)\) the endpoint potential vanishes. The free mode
of degree \(\ell_{n-k,k}=n-1\) therefore gives
\(g_{n-k,k,+}(\Omega_n)\ge-n(n-1)>-\kappa_n\).
At \(\omega=M_n\), write \(x=-c\ge M_n\). Since \(\Psi_n'\ge-M_n\),
\[
 V_{c,M_n}\ge\frac{\kappa_n x-2M_n}{x+M_n}
 \ge \frac{\kappa_n-2}{2}
 =2n+\delta_n,\qquad \delta_n=\frac{n^2-3n-2}{2}>0 .
\]
The middle bound follows by increasing \(x\) from \(M_n\).
Max--min gives \(\lambda_{n-k,k}(c,M_n)\le-n(n-1)-2n-\delta_n\)
at every speed, which proves \(g_{n-k,k,+}(M_n)<-\kappa_n\).
\endgroup
\end{proof}

\subsection{The singular endpoint and the critical level}
\label{subsec:singularEndpointCriticalLevel}

\begin{lemma}[Endpoint admissibility and one-sided
Feynman--Hellmann formula]
\label{lem:endpointFeynmanHellmann}
Let $n\geq4$ be even and \(M_n<\omega<\Omega_n\).  Suppose
\[
 \lambda_{j,k}(-M_n,\omega)=-\kappa_n
\]
and let \(\Phi_0\) be its real \(L^2\)-normalized eigenfunction.  Then
its vorticity \(\zeta_0=\Delta_k\Phi_0\) belongs to \(L^2(-1,1)\).
Hence \(\Phi_0\in D(A_k)\) and the contact defines a strong neutral mode.
The left derivative satisfies
\begin{equation}
 D_c^-\lambda_{j,k}(-M_n,\omega)
 =\int_{-1}^{1}
   \frac{Q_{\omega,n}'(s)}{(M_n-\Psi_n'(s))^2}
   |\Phi_0(s)|^2\,ds.
 \label{eq:endpointFeynmanHellmann}
\end{equation}
\end{lemma}

\begin{proof}
Write $d=d_n$ and $x=1+s$. Since $A_\omega>0$, the exponent in
\eqref{eq:endpointFrobenius} satisfies $\rho>k/2\ge1/2$. At contact,
\begin{equation}
 \Delta_k\Phi_0=-\frac{Q'_{\omega,n}}{d}\Phi_0=O(x^{\rho-1})
 \quad(x\downarrow0).
 \label{eq:endpointContactEquationElementary}
\end{equation}
The denominator stays positive at the opposite pole, so
$\Delta_k\Phi_0\in L^2(-1,1)$. Likewise
$|Q'_{\omega,n}|\,|\Phi_0|^2/d^2=O(x^{2\rho-2})$ near $-1$,
which gives absolute convergence in \eqref{eq:endpointFeynmanHellmann}.

It remains to compute the derivative. {Take real normalized
eigenfunctions \(\Phi_0\) and \(\Phi_\varepsilon\), the latter for
the \(j\)-th eigenvalue at \(c=-M_n-\varepsilon\). Uniform bounds
on the free energies give precompactness in \(L^2\).} Every strong $L^2$
subsequence limit satisfies the endpoint equation, first against compactly
supported tests by local convergence of the potentials, then on $\mathcal H_k$
by density and \eqref{eq:endpointPotentialDomination}.
{By simplicity every such limit is \(\pm\Phi_0\), so
\(\lvert\langle\Phi_\varepsilon,\Phi_0\rangle_{L^2}\rvert\to1\).
For all sufficiently small \(\varepsilon>0\) we can therefore choose
the sign to make this inner product positive.} The differential equation
gives local $H^2$ bounds. Consequently
\begin{equation}
 \Phi_\varepsilon\longrightarrow\Phi_0
 \quad\text{in }L^2(-1,1)
 \quad\text{and in }C^1_{\mathrm{loc}}(-1,1).
 \label{eq:endpointEigenfunctionConvergence}
\end{equation}

\begingroup
Write \(\lambda_\varepsilon=\lambda_{j,k}(-M_n-\varepsilon,\omega)\),
\(V_\varepsilon=(A_\omega+\kappa_n\varepsilon)/(d+\varepsilon)\),
and \(\mathscr T_\varepsilon=-\Delta_k+V_\varepsilon+\lambda_\varepsilon\).
Then \(\mathscr T_\varepsilon\Phi_\varepsilon=0\).
The positive degree-\(k\) harmonic \(w=p^{k/2}\) satisfies
\(-\Delta_k w=k(k+1)w\). Since \(A_\omega>0\) and
\(\lambda_\varepsilon\to-\kappa_n\), one can choose \(x_0,\varepsilon_0>0\)
so that \(V_\varepsilon+\lambda_\varepsilon>0\) throughout
\(0<x\le x_0\), \(0<\varepsilon<\varepsilon_0\).
In particular \(\mathscr T_\varepsilon w\ge0\) there. By
\eqref{eq:endpointEigenfunctionConvergence}, a fixed \(C\) bounds
\(|\Phi_\varepsilon|/w\) at \(x_0\). Both functions \(Cw\pm\Phi_\varepsilon\)
extend continuously by zero at the pole (finite-energy trace) and are
nonnegative at \(x_0\). A negative interior minimum would contradict
\(\mathscr T_\varepsilon(Cw\pm\Phi_\varepsilon)\ge0\), since the
zeroth-order coefficient is positive. Thus
\begin{equation}
 |\Phi_\varepsilon(-1+x)|\le C p(-1+x)^{k/2}\le C' x^{k/2}
       \qquad(0<x\le x_0).
 \label{eq:endpointUniformFrobeniusBound}
\end{equation}
\endgroup

\begingroup
To obtain the difference quotient at the singular speed, put
$\lambda_0=\lambda_{j,k}(-M_n,\omega)$ and $V_0=A_\omega/d$.
Both eigenfunctions belong to $\mathcal H_k$, and the bound
$V_\varepsilon,V_0\le C/p$ makes each mixed potential integral finite.
Test the endpoint form equation against $\Phi_\varepsilon$ and the
regular form equation against $\Phi_0$. The free energy terms cancel
by symmetry, leaving
\[
 (\lambda_0-\lambda_\varepsilon)
       \langle\Phi_\varepsilon,\Phi_0\rangle
 =\int_{-1}^1(V_\varepsilon-V_0)\Phi_\varepsilon\Phi_0\,ds,\qquad
 V_\varepsilon-V_0
 =\frac{\varepsilon(\kappa_n d-A_\omega)}{d(d+\varepsilon)} .
\]
Here $\kappa_n d-A_\omega=2\omega-\kappa_n\Psi_n'=Q'_{\omega,n}$.
Dividing by $\varepsilon$ gives
\endgroup{}
\begin{align*}
 &\frac{
 \lambda_{j,k}(-M_n,\omega)
 -\lambda_{j,k}(-M_n-\varepsilon,\omega)}
 {\varepsilon}
 \langle\Phi_\varepsilon,\Phi_0\rangle_{L^2}=
 \int_{-1}^{1}
 \frac{Q_{\omega,n}'}
 {d(d+\varepsilon)}
 \Phi_\varepsilon\Phi_0\,ds.
\end{align*}
\begingroup
By \eqref{eq:endpointFrobenius}, \eqref{eq:endpointUniformFrobeniusBound}
and \(d\asymp x\), the integrand is bounded near the pole by
\(C x^{\rho+k/2-2}\), which is integrable since
\(\rho>k/2\) and \(k\ge1\). Dominated convergence therefore applies
on the cap. Outside the cap, \(d\) is bounded away from zero, so the
integral converges by strong \(L^2\) convergence. The left inner
product tends to one, yielding \eqref{eq:endpointFeynmanHellmann}.
\endgroup
\end{proof}

To specify the first rate at which a branch reaches the neutral level,
let \(g\) be continuous and nondecreasing on \([M_n,\Omega_n]\)
and suppose that
\begin{equation*}
  g(M_n)<-\kappa_n<g(\Omega_n).
\end{equation*}
We define the leftmost level inverse by
\begin{equation}
  g^{-1}(-\kappa_n)
  :=
  \inf\{\omega\in[M_n,\Omega_n]:
  g(\omega)=-\kappa_n\}.
  \label{eq:generalizedLevelInverse}
\end{equation}
By the intermediate value theorem, the set in
\eqref{eq:generalizedLevelInverse} is nonempty. Continuity of \(g\)
makes it a closed subset of the compact interval \([M_n,\Omega_n]\),
so its infimum is attained.

For \(g_{n-k,k,+}\), these hypotheses follow from
Lemma~\ref{lem:gBranchProperties} (iii). Thus
\begin{equation*}
  \omega_k^+(n)
  :=g_{n-k,k,+}^{-1}(-\kappa_n)
  \in(M_n,\Omega_n),
\end{equation*}
and attainment of the infimum gives
\begin{equation}
  g_{n-k,k,+}(\omega_k^+(n))=-\kappa_n.
  \label{eq:criticalLevelEquality}
\end{equation}

\subsection{Transversality and the contact-count formula}
\label{subsec:contactTransversality}
{The contribution of a modified Rayleigh eigenvalue branch to
the Hamiltonian index depends on the direction in which it crosses
\(-\kappa_n\). The following endpoint estimate determines the sign of
the branch derivative at each contact.}
The estimate holds for Legendre jets of either parity.
\begin{lemma}[Sharp endpoint barrier for the jet velocity]
\label{lem:sharpVelocityBarrier}
Let \(n\ge4\) be even or odd. Put \(p(s)=1-s^2\),
\(U(s)=\Psi_n'(s)\) and \(M_n=\sqrt{2n+1}/2\). Then
\begin{equation}
 p(s)|U'(s)|\le2\bigl(M_n-|U(s)|\bigr)\le 2\bigl(M_n-U(s)\bigr),
 \qquad -1\leq s\leq1.
 \label{eq:sharpVelocityBarrier}
\end{equation}
\end{lemma}
\begin{proof}
\begingroup
The following bound holds for every integer $m\ge1$. Define the normalized
Chebyshev polynomial of the second kind by
$u_m(\cos\theta)=\sin(m\theta)/(m\sin\theta)$. We claim
\begin{equation}
 (1-x^2)|u_m'(x)|\le 2(1-|u_m(x)|),\qquad -1\le x\le1.
 \label{eq:chebyshevAbsoluteBarrier}
\end{equation}
The case $m=1$ is immediate. Since $u_m(-x)=(-1)^{m-1}u_m(x)$,
it suffices, by continuity, to set $x=\cos\theta$ with
$0<\theta\le\pi/2$. Differentiation gives
\[
 (1-x^2)u_m'(x)=x u_m(x)-\cos(m\theta).
\]
On $0<\theta<\pi/m$ we have $u_m(x)>0$. Substitution shows that
\eqref{eq:chebyshevAbsoluteBarrier} is equivalent to the two inequalities
\begin{equation}
 \frac{\sin(m\theta)}{2\pm\cos(m\theta)}
       \le m \frac{\sin\theta}{2\pm\cos\theta}.
 \label{eq:chebyshevEndpointBarrier-reduce}
\end{equation}
Indeed $f_\pm(t)/t$ decreases on $(0,\pi)$ for
$f_\pm(t)=\sin t/(2\pm\cos t)$: the numerator of $f_\pm-tf_\pm'$
after multiplication by $(2\pm\cos t)^2$ is
$2\int_0^t\sin r\,(r\mp\sin r)\,dr\ge0$. Hence
\begin{equation}
 f_\pm(z)\le m f_\pm(z/m),\qquad 0<z<\pi ,
 \label{eq:elementaryRatioEstimate}
\end{equation}
which gives \eqref{eq:chebyshevEndpointBarrier-reduce} at $z=m\theta$.

On $\pi/m\le\theta\le\pi/2$, concavity of sine gives
$m\sin\theta\ge m\sin(\pi/m)\ge2$. Also
$\sqrt3|\sin t|\le2-|\cos t|$, since the difference of the squares
is $(1-2|\cos t|)^2$. Consequently
$3|u_m(x)|\le2-|\cos(m\theta)|$, and
\[
 |x u_m(x)-\cos(m\theta)|
 \le |u_m(x)|+|\cos(m\theta)|\le2(1-|u_m(x)|).
\]
This proves \eqref{eq:chebyshevAbsoluteBarrier} and in particular
\begin{equation}
 (1-x^2)|u_m'(x)|\le 2(1+u_m(x)).
 \label{eq:chebyshevEndpointBarrier}
\end{equation}

To pass to Legendre polynomials, put $d_j=4^{-j}\binom{2j}{j}$.
Factoring the generating function as
$(1-ze^{i\theta})^{-1/2}(1-ze^{-i\theta})^{-1/2}$ and collecting
the coefficient of $z^n$ yields, for either parity,
\begin{equation}
 P_n(\cos\theta)=a_{0,n}+
   \sum_{\substack{1\le m\le n\\m\equiv n\pmod2}}
     a_{m,n}\cos(m\theta),\qquad
 a_{m,n}=2d_{(n-m)/2}d_{(n+m)/2}>0\quad(m>0).
 \label{eq:positiveLegendreCosineExpansion}
\end{equation}
Here $a_{0,n}=d_{n/2}^2$ for even $n$ and $0$ for odd $n$.
Differentiating in $x=\cos\theta$ and evaluating at $x=1$ gives
\begin{equation}
 K_n=P_n'(1)=\kappa_n/2=\sum_m a_{m,n}m^2,\qquad
 \frac{P_n'(x)}{K_n}=\sum_m \frac{a_{m,n}m^2}{K_n}u_m(x).
 \label{eq:legendreConvexChebyshev}
\end{equation}
The weights are positive and sum to one. Applying
\eqref{eq:chebyshevAbsoluteBarrier} term by term and using the
triangle inequality gives
\[
 (1-x^2)|P_n''(x)|
 \le 2\left(K_n-\sum_m a_{m,n}m^2|u_m(x)|\right)
 \le 2(K_n-|P_n'(x)|).
\]
Since \(U=-\sqrt{2n+1}\,P_n'/\kappa_n\) and
\(M_n=\sqrt{2n+1}\,K_n/\kappa_n\), this proves
\eqref{eq:sharpVelocityBarrier} for both parities.
\endgroup
\end{proof}

\begin{lemma}[Contact uniqueness, signature, and index count]
\label{lem:signatureCrossingCount}
Let $n\geq4$ be even.
Fix \(1\leq k\leq n-1\) and \(M_n<\omega<\Omega_n\).  For \(j\geq1\),
let
\begin{equation}
  \mathcal C_{j,k}(\omega)
  :=\left\{c\leq-M_n:
  \lambda_{j,k}(c,\omega)=-\kappa_n\right\}
  \label{eq:contactSet}
\end{equation}
be the contact set of the \(j\)-th branch. Then the following hold.
\begin{enumerate}
\item \emph{Existence and the contact parameter.}
The set \(\mathcal C_{j,k}(\omega)\) is nonempty if and only if
\(g_{j,k,+}(\omega)\geq-\kappa_n\).  Whenever it is nonempty, define
\begin{equation}
  c_{j,k}^{\mathrm cont}(\omega)
  :=\inf\mathcal C_{j,k}(\omega).
  \label{eq:contactParameter}
\end{equation}
The infimum is attained and
\begin{align}
  \lambda_{j,k}(c_{j,k}^{\mathrm cont},\omega)&=-\kappa_n,
  \label{eq:contactEquality}\\
  \lambda_{j,k}(c,\omega)&<-\kappa_n
  \quad\text{for every }c<c_{j,k}^{\mathrm cont}.
  \label{eq:contactLeftInequality}
\end{align}

\item \emph{Transversality at every contact.}
For every \(c_0\in\mathcal C_{j,k}(\omega)\), the left derivative
\begin{equation}
  D_c^-\lambda_{j,k}(c_0,\omega)
  :=\lim_{h\downarrow0}
  \frac{\lambda_{j,k}(c_0,\omega)
  -\lambda_{j,k}(c_0-h,\omega)}{h}
  >0.
  \label{eq:everyContactDerivative}
\end{equation}
If \(c_0<-M_n\), differentiability gives
\(D_c^-\lambda_{j,k}(c_0,\omega)
=\partial_c\lambda_{j,k}(c_0,\omega)\); at \(c_0=-M_n\),
\eqref{eq:everyContactDerivative} is the left-sided assertion.

\item \emph{Uniqueness of the contact.}
Each nonempty contact set is the singleton
\(\{c_{j,k}^{\mathrm cont}(\omega)\}\).

\item \emph{Signature of the unique contact.}
When \(\mathcal C_{j,k}(\omega)\ne\varnothing\), let
\(\Phi_{j,k}^{\mathrm c}\) be the $L^2$-normalized eigenfunction at
\(c_{j,k}^{\mathrm cont}\), and set
\(\zeta_{j,k}^{\mathrm c}=\Delta_k\Phi_{j,k}^{\mathrm c}\).  Then
\begin{equation}
  \left\langle
  \cL_{n,k}\zeta_{j,k}^{\mathrm c},
  \zeta_{j,k}^{\mathrm c}\right\rangle
  =\left(c_{j,k}^{\mathrm cont}
  -c_{\omega,n}^{\mathrm{rot}}\right)
  D_c^-\lambda_{j,k}
  (c_{j,k}^{\mathrm cont},\omega)
  <0.
  \label{eq:generalSignatureDerivative}
\end{equation}

\item \emph{Nonzero-imaginary index count.}
No branch with \(j\geq n-k+1\) has a contact:
\begin{equation*}
  \mathcal C_{j,k}(\omega)=\varnothing
  \qquad\text{for every }j\geq n-k+1.
\end{equation*}
Consequently,
\begin{align}
  k_i^{\leq0,k}
  &=\#\left\{1\leq j\leq n-k:
  \mathcal C_{j,k}(\omega)\ne\varnothing\right\}\notag\\
  &=\#\left\{1\leq j\leq n-k:
  g_{j,k,+}(\omega)\geq-\kappa_n\right\}.
  \label{eq:contactIndexCount}
\end{align}

\item \emph{Zero-eigenvalue index.}
One has
\begin{equation}
  k_0^{\leq0,k}=0.
  \label{eq:outsideZeroIndex}
\end{equation}
\end{enumerate}
\end{lemma}
\begin{proof}

\par\medskip
\noindent
\emph{Part (i): existence and the contact parameter.}
\begingroup
A contact implies $g_{j,k,+}(\omega)\ge-\kappa_n$ by definition.
Conversely, \eqref{eq:lambdaMinusInfinity} puts the branch uniformly
below $-\kappa_n-\delta$ for $c\le R$, for some $R<-M_n$ and
$\delta>0$. If the supremum reaches or exceeds $-\kappa_n$, continuity
on $[R,-M_n]$ gives a point of maximum and then a contact between $R$
and that point. The contact set is closed in $[R,-M_n]$, hence has a
first point. The branch is strictly below the level to its left by the
intermediate value theorem. This proves \eqref{eq:contactEquality} and
\eqref{eq:contactLeftInequality}.
\endgroup
\par\medskip
\noindent
\emph{Parts (ii) and (iv).}
Let \(\Phi_0\) be a real normalized eigenfunction at a contact \(c_0\).
By \eqref{eq:modifiedRayleighGeneral} and the definition of \(\cL_{n,k}\),
\begin{align}
 \zeta_0=\Delta_k\Phi_0
 &=\frac{Q_{\omega,n}'}{\Psi_n'+c_0}\Phi_0,
 \label{eq:contactVorticityIdentity}\\
 \cL_{n,k}\zeta_0
 &=\frac{c_0-c_{\omega,n}^{\mathrm{rot}}}{\Psi_n'+c_0}\Phi_0 .
 \label{eq:contactLAction}
\end{align}
The regular difference formula \eqref{eq:directMuDifference} and the
one-sided formula of Lemma~\ref{lem:endpointFeynmanHellmann} give
\[
 D_c^-\lambda_{j,k}(c_0,\omega)
 =\int_{-1}^1\frac{Q_{\omega,n}'}{(\Psi_n'+c_0)^2}|\Phi_0|^2\,ds .
\]
Pairing \eqref{eq:contactLAction} with \(\zeta_0\) gives the equality
in \eqref{eq:generalSignatureDerivative}.

Put $U=\Psi_n'$, $p=1-s^2$, $D=-U-c_0$ and $w=\Phi_0/\sqrt D$.
Since $\Delta_k\Phi_0=-Q_{\omega,n}'\Phi_0/D$, the derivative equals $\int(-\Delta_k\Phi_0)\Phi_0/D$. Integrate by parts
on truncated intervals and use the identity
\[
   (\sqrt D\,w)'(w/\sqrt D)'=|w'|^2-\frac{|D'|^2}{4D^2}|w|^2
\]
for the real eigenfunction. This gives
\begin{equation}
 D_c^-\lambda_{j,k}(c_0,\omega)
 =\int_{-1}^1\left[p|w'|^2+
   \left(\frac{k^2}{p}-\frac{p|U'|^2}{4D^2}\right)|w|^2\right]\,ds .
 \label{eq:allContactCoerciveIdentity}
\end{equation}
At a regular pole $D$ stays positive and $p\Phi_0'\Phi_0/D\to0$.
At the singular pole $s=-1$ when $c_0=-M_n$, put $x=1+s$.
By \eqref{eq:endpointFrobenius}, $D\asymp x$,
$\Phi_0=O(x^\rho)$, $\Phi_0'=O(x^{\rho-1})$, and $\rho>1/2$.
The boundary product is $O(x^{2\rho-1})$, and each energy density
is $O(x^{2\rho-2})$. This justifies the endpoint limit in the identity.

The sharp barrier \eqref{eq:sharpVelocityBarrier} gives
$p|U'|\le2(M_n-U)\le2D$, so
\begin{equation}
 D_c^-\lambda_{j,k}(c_0,\omega)
 \ge\int_{-1}^1\left[p|w'|^2+\frac{k^2-1}{p}|w|^2\right]ds>0 .
 \label{eq:allContactsStrictlyUpward}
\end{equation}
For $k\ge2$ the potential term is strictly positive.
For $k=1$ equality in the last inequality would make $w$ a nonzero
constant. At $s=1$, $D(1)=M_n-c_0>0$ and $\Phi_0(1)=0$, which
excludes this possibility.

Since \(c_0\le-M_n<-2\omega/\kappa_n=c_{\omega,n}^{\mathrm{rot}}\),
the positive derivative gives the strict negative sign in
\eqref{eq:generalSignatureDerivative}.

\smallskip\noindent\emph{Part (iii).}
A regular contact crosses the level upward by part~\textup{(ii)}.
If there were a later contact, continuity and the strict increase at
the first contact would give a first return to the level from above.
Its left derivative would be nonpositive, including at the endpoint.
This contradicts \eqref{eq:everyContactDerivative}.

\smallskip\noindent\emph{Part (v).}
By the neutral-speed reduction in Subsection~\ref{subsec:variationalBranches},
every contributing nonzero imaginary mode occurs at a contact.
Each contact speed \(c_j\) gives the nonzero eigenvalue
\(-ik(c_j-c_{\omega,n}^{\mathrm{rot}})\).
Sturm--Liouville simplicity gives a one-dimensional eigenspace and
precludes two labels at the same speed. Its energy is negative by
part~\textup{(iv)}, so Lemma~\ref{lem:definite-imaginary-mode} excludes
generalized vectors beyond this line. Thus \(k_i^{\leq0,k}\) counts
exactly the labels with \(g_{j,k,+}(\omega)\ge-\kappa_n\).
These labels form an initial segment since \(g_{j,k,+}\) decreases
weakly in \(j\). Its length is at most \(n-k\) by
\eqref{eq:complexIndexFormula}, proving \eqref{eq:contactIndexCount}.

\smallskip\noindent\emph{Part (vi).}
Here \(0<\omega<\Omega_n=\kappa_n M_n/2\), so the argument
following \eqref{eq:outerRootNonvanishing} gives a pole in
\(P_n^k/Q_{\omega,n}'\). Lemma~\ref{lem:zero-root-criterion} excludes
a generalized vector, proving \eqref{eq:outsideZeroIndex}.
\end{proof}
\subsection{The fixed-mode stability threshold}
\label{subsec:fixedModeThreshold}

The labels contributing to \eqref{eq:contactIndexCount} form an
initial segment. They account for all negative directions exactly
when the last possible label contributes. Thus the terminal branch
determines stability in the given Fourier block.

\begin{criticaltheorem}
\label{thm:fixedModePositiveTransition} Let $n\geq4$ be even,
 \(1\leq k\leq n-1\) and
\begin{equation*}
  \omega_k^+(n):=g_{n-k,k,+}^{-1}(-\kappa_n).
\end{equation*}
Then the  \(n\)-jet is spectrally stable in the
\(k\)-th Fourier mode for
\[
  \omega\in
  \left[
   \omega_k^+(n),\,
  \Omega_n
  \right),
\]
while the \(n\)-jet is linearly unstable in that mode for
\[
  \omega\in
  \left(M_n,\,
  \omega_k^+(n)\right).
\]
\end{criticaltheorem}

\begin{proof}
\begingroup
By \eqref{eq:contactIndexCount}, \eqref{eq:outsideZeroIndex}
and the index formula, the unstable count vanishes exactly when all
$n-k$ labels contribute, or equivalently when
$g_{n-k,k,+}(\omega)\ge-\kappa_n$. By continuity and monotonicity,
the rates with this property in the outer interval are
$[\omega_k^+(n),\Omega_n)$. Below $\omega_k^+(n)$ the positive
deficit gives a growing mode.
When the deficit vanishes, there is no eigenvalue in the open right
half-plane. The block is $i$ times a real operator, so its spectrum is
invariant under $\nu\mapsto-\overline\nu$. Its essential spectrum lies on
the imaginary axis by compactness of $\Delta_k^{-1}$, {so the jet is spectrally stable in this Fourier block.}
\endgroup
\end{proof}

\subsection{Global positive and negative transition rates}
\label{subsec:globalTransitionRates}

To obtain the positive threshold for the full perturbation space,
we take the largest of the modal thresholds,
\begin{equation}
  \omega_{\mathrm{cr}}^+(n)
  =
  \max_{1\leq k\leq n-1}
  g_{n-k,k,+}^{-1}\bigl(-\kappa_n\bigr).
  \label{eq:globalPositiveCriticalRate}
\end{equation}

\begin{theorem}[Exact positive transition rate]
\label{thm:globalPositiveThreshold}
Let \(n\geq4\) be even.
\begin{enumerate}
 \item For every \(\omega\geq\omega_{\mathrm{cr}}^+(n)\), the
  \(n\)-jet is spectrally stable on the full perturbation space.
 \item The \(n\)-jet is linearly unstable  for
       \(0\leq\omega<\omega_{\mathrm{cr}}^+(n)\).
\end{enumerate}
Thus \(\omega_{\mathrm{cr}}^+(n)\) is the exact positive
spectral-stability/linear-instability transition rate.
\end{theorem}

\begin{proof}
\begingroup
On $M_n<\omega<\Omega_n$, Theorem~\ref{thm:fixedModePositiveTransition}
gives stability in every block $1\le k<n$ exactly when
$\omega\ge\max_{k<n}\omega_k^+(n)$. {Below the maximum the jet is linearly unstable in a maximizing Fourier block.} For $k\ge n$ the energy has no negative
directions. Conjugacy covers negative orders, and
Lemma~\ref{lem:full-modal-spectrum} gives full-space spectral stability.
Theorem~\ref{omega-in-Ran-Psinderivative} covers the closed interval
$[0,M_n]$ by instability, and the Rayleigh criterion gives stability
for $\omega\ge\Omega_n$.
\endgroup
\end{proof}

For even \(n\), reflecting both longitude and latitude reverses the
sign of the rotation rate and preserves the spectrum. This symmetry
gives the negative threshold.

\begin{theorem}[Exact negative transition rate]
\label{thm:globalNegativeThreshold}
Let \(n\geq4\) be even, and define
\begin{equation}
 \omega_{\mathrm{cr}}^-(n)
 :=
 -\omega_{\mathrm{cr}}^+(n)
 =
 -\max_{1\leq k\leq n-1}
 g_{n-k,k,+}^{-1}(-\kappa_n).
 \label{eq:globalNegativeCriticalRate}
\end{equation}
Then the following statements hold.
\begin{enumerate}
 \item
 For every \(\omega\leq\omega_{\mathrm{cr}}^-(n)\), the
  \(n\)-jet is spectrally stable on the full perturbation space.

 \item The \(n\)-jet is linearly unstable  for
       \( \omega_{\mathrm{cr}}^-(n)<\omega\leq0\).
\end{enumerate}
Thus \(\omega_{\mathrm{cr}}^-(n)\) is the exact negative
stability--instability transition rate.
\end{theorem}

\begin{proof}
\begingroup
The unitary map $(\mathcal Sf)(\varphi,s)=f(-\varphi,-s)$ commutes with
$\Delta^{-1}$ and reverses $\partial_\varphi$. For even $n$, $\Psi_n'$
is odd and $Q_{-\omega,n}'(s)=-Q_{\omega,n}'(-s)$. Substitution in
\eqref{eq:labRelation} gives
\[
 \mathcal S\cA_{\omega,n}^{\mathrm{lab}}\mathcal S^{-1}
 =\cA_{-\omega,n}^{\mathrm{lab}} .
\]
Conjugation returns the reflected block to order $k$ with the same unstable
algebraic multiplicity. Latitude reflection also takes the Rayleigh pencil
at $(c,\omega)$ to that at $(-c,-\omega)$, including its endpoint form.
Thus $g_{j,k,-}(-\omega)=g_{j,k,+}(\omega)$, and
Theorem~\ref{thm:globalPositiveThreshold} gives both reflected intervals.
\endgroup
\end{proof}

\begin{remark}[Endpoint characterization of the modewise threshold]
\label{rem:marginalEndpointContact}
For even \(n\ge4\), fix \(1\le k<n\) and put \(N=n-k\).
{For \(M_n\le\omega<\omega+h\le\Omega_n\), the forms in
\eqref{eq:endpointModifiedRayleighForm} have common domain \(\mathcal H_k\).
Since \(0<M_n-\Psi_n'\le 2M_n\) in the interior,
\[
 \mathfrak r_{-M_n,\omega+h}^k[\Phi]-\mathfrak r_{-M_n,\omega}^k[\Phi]
 =2h\int_{-1}^1\frac{|\Phi|^2}{M_n-\Psi_n'}\,ds
 \ge \frac{h}{M_n}\|\Phi\|_2^2 .
\]
By \eqref{eq:modifiedRayleighMinMax},
\(\lambda_{j,k}(-M_n,\omega+h)-\lambda_{j,k}(-M_n,\omega)\ge h/M_n\).
Thus each label can meet the contact level at the endpoint for at
most one rotation rate.\par}
At \(\omega=\omega_k^+(n)\) the marginal supremum is \(-\kappa_n\).
An interior contact would cross upward and exceed this supremum by
Lemma~\ref{lem:signatureCrossingCount}, so
\begin{equation}
 c_{N,k}^{\mathrm{cont}}\bigl(\omega_k^+(n)\bigr)=-M_n .
 \label{eq:marginalEndpointContact}
\end{equation}
Simplicity gives \(\lambda_{j,k}(-M_n,\omega_k^+(n))>-\kappa_n\)
for \(j<N\), so their contacts are interior. Just above threshold the
marginal supremum also exceeds \(-\kappa_n\) and its contact is
interior. As \(\omega\downarrow\omega_k^+(n)\), the uniform tail
bound \eqref{eq:lambdaMinusInfinity} keeps its speed bounded.
By joint continuity every limit is a contact at threshold, hence
equals \(-M_n\) by uniqueness. The associated negative-signature
laboratory eigenvalue \(-ikc_{N,k}^{\mathrm{cont}}\) therefore reaches
the upper edge \(ikM_n\) of the block essential spectrum
\(i[-kM_n,kM_n]\). Reflection gives speed \(M_n\) and the lower edge
\(-ikM_n\) at the negative threshold.
\end{remark}

\begin{lemma}[Comparison of Fourier orders at a rotational endpoint]
\label{lem:rotational-endpoint-signs}
Let \(n\ge4\) be either even or odd, with the normalization
\eqref{eq:Psi-definition-full}.
Let $U=\Psi_n'$, $p=1-s^2$, and let $c=-\omega\ne0$ be a velocity
endpoint such that $U+c$ has the sign of $c$ on $(-1,1)$ and
$d=|U+c|\ge Cp$ for some $C>0$. For the endpoint Friedrichs eigenvalues,
\[
 \lambda_{1,1}(c,\omega)=-\kappa_n,\qquad
 \lambda_{1,k}(c,\omega)\le-\kappa_n-(k^2-1)\quad(k\ge2).
\]
All labels $j>1$ in order one lie strictly below $-\kappa_n$.
\end{lemma}
\begin{proof}
The rotational profile $f=\sqrt p\,d$ is a linear combination of
$P_n^1$ and $P_1^1$, hence belongs to $D(A_1)$. The differentiated
Legendre equation gives
$(\Delta_1+\kappa_n)f=(\kappa_n-2)c\,f/(U+c)$, whose right side
is a constant times $\sqrt p$. Thus $f$ is an endpoint eigenfunction
at $-\kappa_n$. Its strict positivity in the interior
identifies it as the simple first eigenfunction by Sturm oscillation.
Since the endpoint potential $(\kappa_n-2)c/(U+c)$ is nonnegative
and bounded by a constant times $1/p$, the form domain is the same
set for all $k\ge1$. The positive form for order $k$ exceeds that for
order one by $(k^2-1)\int_{-1}^1|\Phi|^2/p\,ds\ge(k^2-1)\|\Phi\|_2^2$.
The first-eigenvalue bound follows by min--max.
\end{proof}

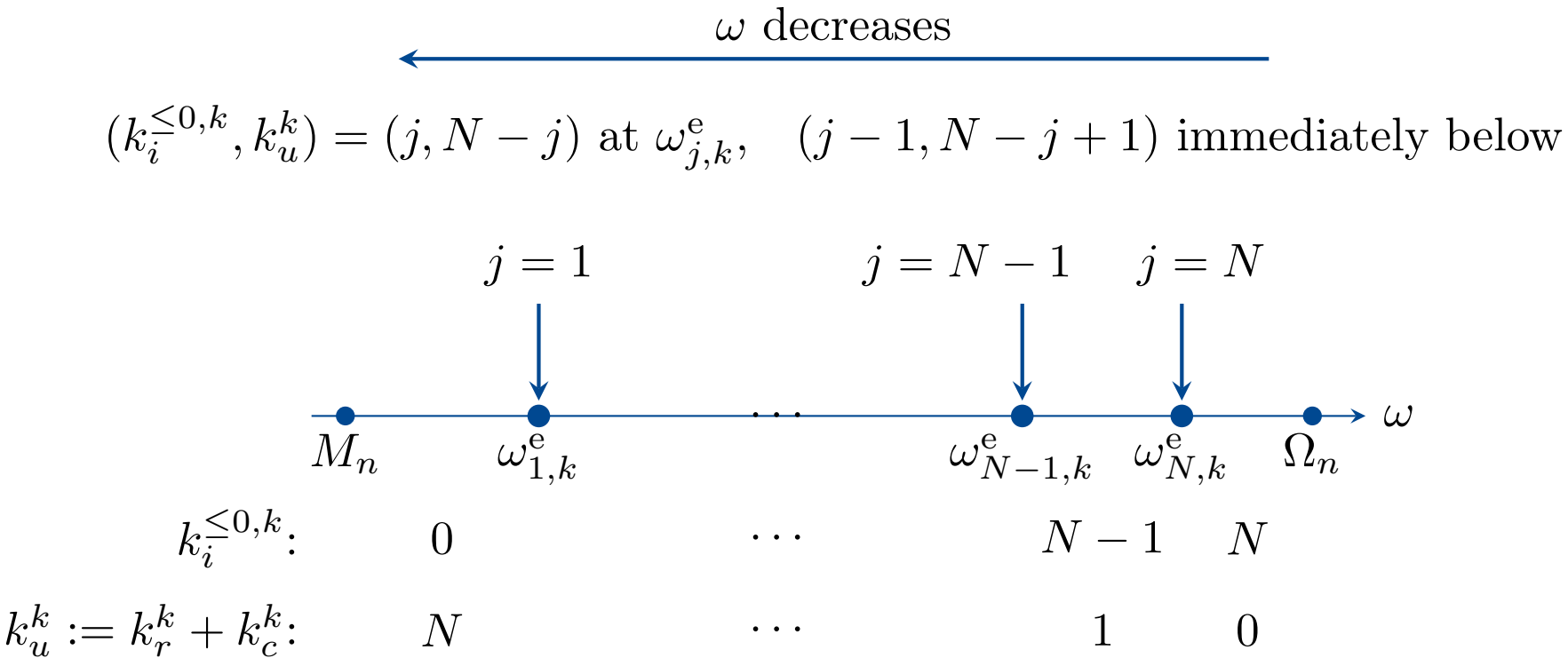
\begin{figure}[htbp]
\centering
\begin{tikzpicture}[
  x=0.72cm,y=0.76cm,>=stealth,
  every path/.style={draw=diagramblue},
  every node/.style={text=black,font=\small}]
  \draw[->] (2.65,2.35)--(13.55,2.35)
    node[right] {$\omega$};
  \fill[fill=diagramblue] (3.00,2.35) circle (1.8pt);
  \fill[fill=diagramblue] (5.00,2.35) circle (2.2pt);
  \fill[fill=diagramblue] (10.00,2.35) circle (2.2pt);
  \fill[fill=diagramblue] (11.65,2.35) circle (2.2pt);
  \fill[fill=diagramblue] (13.00,2.35) circle (1.8pt);

  \node[below] at (3.00,2.35) {$M_n$};
  \node[below] at (5.00,2.35) {$\omega^{\mathrm e}_{1,k}$};
  \node at (7.50,2.35) {$\cdots$};
  \node[below] at (10.00,2.35) {$\omega^{\mathrm e}_{N-1,k}$};
  \node[below] at (11.65,2.35) {$\omega^{\mathrm e}_{N,k}$};
  \node[below] at (13.00,2.35) {$\Omega_n$};

  \draw[->,thick] (12.55,5.85)--(3.55,5.85)
    node[midway,above] {$\omega\ \hbox{decreases}$};
  \node at (8.05,5.08)
    {$(k_i^{\leq0,k},k_u^k)=(j,N-j)$ at $\omega_{j,k}^{\mathrm e}$,\quad
     $(j-1,N-j+1)$ immediately below};

  \draw[->,thick] (11.65,3.45)--(11.65,2.50);
  \draw[->,thick] (10.00,3.45)--(10.00,2.50);
  \draw[->,thick] (5.00,3.45)--(5.00,2.50);
  \node[above right] at (11,3.45) {$j=N$};
  \node[above left] at (10.70,3.45) {$j=N-1$};
  \node[above] at (5.00,3.45) {$j=1$};

  \node[anchor=east] at (2.70,1.15)
    {$k_i^{\leq0,k}$:};
  \node[anchor=east] at (2.70,0.25)
    {$k_u^k:=k_r^k+k_c^k$:};

  \node at (4.00,1.15) {$0$};
  \node at (7.50,1.15) {$\cdots$};
  \node at (10.83,1.15) {$N-1$};
  \node at (12.33,1.15) {$N$};

  \node at (4.00,0.25) {$N$};
  \node at (7.50,0.25) {$\cdots$};
  \node at (10.83,0.25) {$1$};
  \node at (12.33,0.25) {$0$};
\end{tikzpicture}
\caption{Ordering of the endpoint rates for even \(n\ge4\) and \(2\le k<n\).
The diagram is schematic and shows the case \(N=n-k\ge3\).
For \(N=1\) only the first endpoint occurs, and for \(N=2\) only
the first two occur. Each edge mode contributes to the neutral index
at its endpoint rate. Immediately below that rate, the neutral index
decreases by one and the number of unstable eigenvalues, counted with
algebraic multiplicity, increases by one.}
\label{fig:successiveEndpointBranches}
\end{figure}

\begin{theorem}[Complete modewise instability count]
\label{thm:successiveEdgeCascade}
Let $n\geq4$ be even.
Fix \(1\leq k\leq n-1\), put \(N:=n-k\), and define
\begin{equation*}
  F_{j,k}(\omega):=\lambda_{j,k}(-M_n,\omega),
  \qquad 1\leq j\leq N.
\end{equation*}
Then the following statements hold.
\begin{enumerate}[label=\textup{(\roman*)},leftmargin=2.7em]
\item \emph{Endpoint rates and the modewise threshold.}
For each \(1\leq j\leq N\), there is a unique
\(\omega_{j,k}^{\mathrm e}\in[M_n,\Omega_n)\) such that
\begin{equation}
g_{j,k,+}\bigl(\omega_{j,k}^{\mathrm e}\bigr)
  =  F_{j,k}(\omega_{j,k}^{\mathrm e})=-\kappa_n.
  \label{eq:successiveEndpointEquation}
\end{equation}
Thus the supremum in \eqref{eq:gDefinition} is attained at
\(c=-M_n\) at $\omega=\omega_{j,k}^{\mathrm e}$.
They are ordered as follows:
\begin{equation}
  M_n\le\omega_{1,k}^{\mathrm e},\qquad
  \omega_{j,k}^{\mathrm e}<\omega_{j+1,k}^{\mathrm e}\quad(1\le j<N),
  \qquad \omega_{N,k}^{\mathrm e}<\Omega_n.
  \label{eq:successiveEndpointOrdering}
\end{equation}
The largest endpoint rate is exactly the modewise stability threshold,
\begin{equation}
  {\ \omega_k^+(n)=\omega_{N,k}^{\mathrm e} },
  \qquad N=n-k.
  \label{eq:modewiseThresholdLastEndpoint}
\end{equation}
Equality $\omega_{1,k}^{\mathrm e}=M_n$ occurs exactly for $k=1$.

\item \emph{The unstable count.}
For $M_n\le\omega<\Omega_n$,
\begin{equation}
 k_i^{\leq0,k}=m_k(\omega),\qquad k_r^k+k_c^k=N-m_k(\omega),\qquad
 m_k(\omega)=\#\{1\le j\le N:\omega_{j,k}^{\mathrm e}\le\omega\}.
 \label{eq:successiveCascadeCount}
\end{equation}
At $\omega=\omega_{j,k}^{\mathrm e}$ the $j$th contact still counts.
Immediately below an endpoint rate greater than $M_n$, the imaginary
index decreases by one and the unstable count increases by one.
Set $\omega_{0,k}^{\mathrm e}=M_n$ and $\omega_{N+1,k}^{\mathrm e}=\Omega_n$.
Together with \eqref{eq:computedUnstableIndex}, this gives the full
count for nonnegative rotation. In the table, \(j\) ranges from \(0\)
to \(N\) and empty intervals are omitted.
\[
\begin{array}{c|c|c}
 \text{rotation rate}& k=1 & k\ge2\\ \hline
 \omega\ge\Omega_n & 0 & 0\\
 M_n<\omega<\Omega_n,\quad
 \omega_{j,k}^{\mathrm e}\le\omega<\omega_{j+1,k}^{\mathrm e}
 & N-j & N-j\\
 0<\omega\le M_n & N-1-\#\mathcal D_{n,\omega} & N\\
 \omega=0 & N-1 & N
\end{array}
\]
\item \emph{Negative rotation rates.}
For every \(\omega<0\), the number of unstable eigenvalues in the
\(k\)-th mode equals the number given in part~\textup{(ii)} at the reflected
rate \(-\omega>0\).
\end{enumerate}
\end{theorem}
Figure~\ref{fig:successiveEndpointBranches} shows the ordering of the
endpoint rates for \(k\ge2\) and \(N\ge3\). In
Figure~\ref{fig:spectralEdgeCascade} and Table~\ref{tab:six-jet-cascade}
we illustrate how the counts change as the rotation rate decreases
for the six-jet in the \(k=2\) block.

\begin{proof}
\emph{Step 1: locate and order all endpoint contacts.}

By \eqref{eq:endpointDenominatorBound} the endpoint forms depend
affinely on $\omega$ on the common domain $\mathcal H_k$. The simple
eigenvalues therefore satisfy the form Feynman--Hellmann formula
\begin{equation}
  F_{j,k}'(\omega)
  =2\int_{-1}^{1}
   \frac{|\Phi_{j,k}^{-M_n,\omega}(s)|^2}
        {M_n-\Psi_n'(s)}\,ds>0.
  \label{eq:allEndpointOmegaDerivatives}
\end{equation}
Here the derivatives at the rate endpoints are one-sided. Indeed,
as the rate tends to $\omega$, the energy bound, compactness and
simplicity give weak convergence in $\mathcal H_k$ and strong convergence
in $L^2$ of the consistently signed normalized eigenfunctions. Testing
the two weak equations against each other's eigenfunctions and subtracting
gives \eqref{eq:allEndpointOmegaDerivatives} in the limit, since the form
with weight $(M_n-\Psi_n')^{-1}$ is bounded on $\mathcal H_k$.
Hence every \(F_{j,k}\) is strictly increasing.  Simplicity
of the endpoint Sturm--Liouville eigenvalues also gives
\begin{equation}
  F_{1,k}(\omega)>F_{2,k}(\omega)>\cdots.
  \label{eq:strictEndpointEigenvalueOrdering}
\end{equation}
At \(\omega=\Omega_n=\kappa_nM_n/2\), the endpoint potential vanishes.
Therefore, with \(\ell_{j,k}=k+j-1\),
\begin{equation}
  F_{j,k}(\Omega_n)
  =-\ell_{j,k}(\ell_{j,k}+1)>-\kappa_n,
  \qquad 1\leq j\leq N,
  \label{eq:upperEndpointBranchSigns}
\end{equation}
because \(\ell_{j,k}\leq n-1\).

At $(c,\omega)=(-M_n,M_n)$, the bound $M_n-\Psi_n'\ge C_np$ in
\eqref{eq:endpointDenominatorBound} permits Lemma~\ref{lem:rotational-endpoint-signs}.
It gives $F_{1,1}(M_n)=-\kappa_n$ and every other $F_{j,k}(M_n)<-\kappa_n$.
Together with \eqref{eq:upperEndpointBranchSigns} and strict increase
in $\omega$, this gives a unique endpoint root for each $1\le j\le N$.
At the root of $F_{j+1,k}+\kappa_n$, the strict ordering
\eqref{eq:strictEndpointEigenvalueOrdering} puts $F_{j,k}>-\kappa_n$,
so its root lies strictly earlier. This proves \eqref{eq:successiveEndpointOrdering}.
By \eqref{eq:marginalEndpointContact}, \(\omega_k^+(n)\) solves
\(F_{N,k}(\omega)=-\kappa_n\).  The uniqueness just proved therefore gives
\eqref{eq:modewiseThresholdLastEndpoint}.

\smallskip
\noindent
\emph{Step 2: determine which branches contribute contacts.}

\begingroup
For $M_n<\omega<\Omega_n$ Lemma~\ref{lem:signatureCrossingCount}
gives a strict upward crossing at every contact, with the branch
starting below $-\kappa_n$ at $-\infty$. Thus $F_{j,k}+\kappa_n>0$
gives one interior contact, equality gives only an endpoint contact,
and a negative value gives none. By the same lemma, in this last case
the supremum is strictly below level. At $\omega_{1,1}^{\mathrm e}=M_n$,
Lemma~\ref{prop:neutralSpeedScope} excludes regular exterior contacts
and Lemma~\ref{lem:rotational-endpoint-signs} gives the endpoint contact,
so here too the supremum equals the level. Strict increase of $F_{j,k}$ gives
\begin{equation}
 g_{j,k,+}(\omega)
 \begin{cases}
 <-\kappa_n,&M_n<\omega<\omega_{j,k}^{\mathrm e},\\
 =-\kappa_n,&\omega=\omega_{j,k}^{\mathrm e},\\
 >-\kappa_n,&\omega_{j,k}^{\mathrm e}<\omega<\Omega_n .
 \end{cases}
 \label{eq:successiveBranchSigns}
\end{equation}
\endgroup
As \(\omega\downarrow\omega_{j,k}^{\mathrm e}\), the same uniform
tail bound and limit-contact argument as in
Remark~\ref{rem:marginalEndpointContact} give
\(c_{j,k}^{\mathrm{cont}}(\omega)\to-M_n\). Thus the negative-signature
laboratory eigenvalue reaches \(ikM_n\) for each branch.

\smallskip\noindent
\emph{Step 3: convert the contact count into the unstable count.}
\begingroup
For $M_n<\omega<\Omega_n$, \eqref{eq:contactIndexCount} and
\eqref{eq:successiveBranchSigns} give $k_i^{\leq0,k}=m_k(\omega)$.
At $M_n$, $\mathcal D_{n,M_n}=\varnothing$ and
\eqref{eq:computedImaginaryIndex} gives $m_k(M_n)=\mathbf1_{\{k=1\}}$.
The zero index vanishes throughout $[M_n,\Omega_n)$, so the index
formula gives \eqref{eq:successiveCascadeCount}. The remaining rows
follow from \eqref{eq:computedUnstableIndex} and the Rayleigh criterion.
Theorem~\ref{thm:globalNegativeThreshold} gives the reflected count.
\endgroup
\end{proof}

At and above \(\Omega_n\), the regular exterior contacts of negative
signature account for the entire nonpositive imaginary index.
The next two propositions distinguish these contacts from the
removable zero mode. In both, let \(n\ge4\) be even, fix \(1\le k<n\),
and put \(N=n-k\). Write \(c_*=c_{\omega,n}^{\mathrm{rot}}=-2\omega/\kappa_n\).

\begin{proposition}[Contacts at the Rayleigh rotation rate]
\label{prop:contactsAtRayleighRate}
At \(\omega=\Omega_n\), each branch \(1\le j\le N\) has exactly
one contact in \(c<-M_n\). The only other contact is the endpoint
\(c_*=-M_n\) on branch \(N+1\), the removable zero mode.
Thus \(N+1\) branches meet the level, and
\begin{equation}
 k_i^{\leq0,k}=N=n-k .
 \label{eq:imaginaryIndexAtRayleighRate}
\end{equation}
\end{proposition}

\begin{proposition}[Contacts above the Rayleigh rotation rate]
\label{prop:branchesContributingToImaginaryIndex}
If \(\omega>\Omega_n\), then \(c_*<-M_n\). On the regular interval
\((-\infty,-M_n)\), each branch \(1\le j\le N\) has one contact to
the left of \(c_*\), of negative signature and index contribution one.
Branch \(N+1\) has its unique regular contact at \(c_*\), the removable
zero mode \(\Phi=P_n^k\). Each higher branch has at most one regular
contact, necessarily in \((c_*,-M_n)\) and of positive signature.
Any strong mode at a polar velocity endpoint also has positive signature. Thus
\begin{equation}
 k_i^{\leq0,k}=N=n-k .
 \label{eq:imaginaryIndexAboveRayleigh}
\end{equation}
\end{proposition}

\begin{proof}[Proof of Propositions~\ref{prop:contactsAtRayleighRate} and
 \ref{prop:branchesContributingToImaginaryIndex}]
For \(c<-M_n\) let \(W_\omega=|\Phi_{j,k}^{c,\omega}|^2/(\Psi_n'+c)^2\),
with normalized eigenfunction \(\Phi_{j,k}^{c,\omega}\).
{The regular-speed formula \eqref{eq:lambdaMuDerivative}
in Lemma~\ref{lem:gBranchProperties} applies for all real \(\omega\) and gives}
\begin{align}
 \partial_c\lambda_{j,k}(c,\Omega_n)
 &=\int_{-1}^1\kappa_n(M_n-\Psi_n')W_{\Omega_n}\,ds>0 ,
 \label{eq:strictMuMonotonicityAtRayleigh}\\
 \partial_c\lambda_{j,k}(c,\omega)
 &=\int_{-1}^1[2(\omega-\Omega_n)+\kappa_n(M_n-\Psi_n')]W_\omega\,ds>0
 \quad(\omega>\Omega_n).
 \label{eq:strictMuMonotonicityAboveRayleigh}
\end{align}
For \(\ell=k+j-1\) and each fixed \(\omega\ge\Omega_n\), the modified
potential tends uniformly to \(\kappa_n\) as \(c\to-\infty\), and it
vanishes at \(c_*\). At equality \(c_*=-M_n\) the latter assertion
uses the one-sided endpoint form. Consequently
\begin{align}
 \lim_{c\to-\infty}\lambda_{j,k}(c,\omega)
   &=-\ell(\ell+1)-\kappa_n<-\kappa_n ,
 \label{eq:minusInfinityAtRayleigh}\\
 \lambda_{j,k}(c_*,\omega)&=-\ell(\ell+1).
 \label{eq:branchesAtMinusInfinityAboveRayleigh}
\end{align}
By strict increase, the branches with \(\ell<n\) cross once to the
left of \(c_*\), and the branch with \(\ell=n\) meets the level only
at \(c_*\), with eigenfunction \(P_n^k\). For \(\ell>n\), any contact
in the stated speed range must lie to the right of \(c_*\), a region
available only for \(\omega>\Omega_n\).
The regular signature identity obtained from
\eqref{eq:contactVorticityIdentity}--\eqref{eq:contactLAction} has the
sign of \((c-c_*)\partial_c\lambda_{j,k}\). The \(N\) left contacts
therefore give \(N\) negative lines. They exhaust the negative index
by \eqref{eq:complexIndexFormula}. At \(c_*\) the zero root has no
Jordan extension. By Lemma~\ref{lem:zero-root-criterion}, whenever
\(P_n^k/Q'_{\omega,n}\in L^2\), its pairing with \(P_n^k\) is strictly
positive since \(Q'_{\omega,n}>0\) in \((-1,1)\).

For \(\omega>\Omega_n\), \(Q'_{\omega,n}\) is bounded away from zero.
At any real speed the vorticity equation gives
\[
 \langle\cL_{n,k}\zeta,\zeta\rangle
 =(c-c_*)\int_{-1}^1\frac{|\zeta|^2}{Q'_{\omega,n}}\,ds .
\]
This holds for strong modes at either polar endpoint, where
\(c=\pm M_n>c_*\). Their eigenspaces are positive definite, so
Lemma~\ref{lem:definite-imaginary-mode} excludes Jordan extensions there.
\end{proof}

\section{Internal neutral modes for the odd \texorpdfstring{\(n\)}{n}-jets}
\label{sec:internal-classification}
For odd \(n\ge5\), the angular velocity \(\Psi_n'\) is even.
At a noncentral
critical level, the two symmetric latitudes \(-a,a\) can therefore
form a pair of double layers. A neutral mode may then be supported
entirely between them. We classify internal neutral modes in the
strong Rayleigh domain \eqref{eq:stream-strong-space} on the full
Fourier blocks of
{Subsubsection~\ref{r3:fourier-spaces}}, including the degree-one harmonics
in \(X_{\pm1}\). Throughout this section \(n\ge5\) is odd.

\subsection{Fundamental properties of the odd \texorpdfstring{\(n\)}{n}-jet}
\label{subsec:odd-basic-properties}
We use the strong neutral equation \eqref{eq:generalRayleighEquation}
and the index formula \eqref{eq:complexIndexFormula}. As in
Lemma~\ref{lem:internal-weighted-equation}, put
\(p=1-s^2\), \(A=2\omega+\kappa_nc\), and \(A_0=(\kappa_n-2)c\).
We denote the spectral parameter of the component problem by \(\mu\),
the eigenvalues in the travelling and laboratory frames by
\(\nu,\lambda\), respectively, and the modified Rayleigh eigenvalues
by \(\lambda_{j,k}(c,\omega)\).

\begin{proposition}[Fundamental geometry of an odd \(n\)-jet]
\label{prop:odd-jet-geometry}
Let \(n\geq5\) be odd, and set
\[
 M_n:=\frac{\sqrt{2n+1}}2,
 \qquad b_n:=(\Psi_n')_{\max}.
\]
Then the following properties hold.
\begin{enumerate}[label=\textup{(\arabic*)}]
\item The function \(\Psi_n\) is odd and \(\Psi_n'\) is even.  Moreover,
\begin{equation}
 \Psi_n'(\pm1)=-M_n,\qquad
 \Ran(\Psi_n')=[-M_n,b_n],\qquad {0<b_n\le M_n/2.}
 \label{eq:odd-velocity-range}
\end{equation}
The minimum \(-M_n\) is attained only at the two poles.
{The maximum \(b_n\) is attained exactly at
\(\pm s_*\), where \(s_*\) is the largest zero of \(P_n''\).}

\item The differentiated Legendre equation and its Sonin identity are
\begin{align}
 (1-s^2)\Psi_n'''-4s\Psi_n''+(\kappa_n-2)\Psi_n'&=0,
 \label{eq:odd-differentiated-Legendre}\\
 \mathcal S_n(s):=(\Psi_n'(s))^2
 +\frac{1-s^2}{\kappa_n-2}(\Psi_n''(s))^2,
 \qquad
 \mathcal S_n'(s)&=\frac{6s}{\kappa_n-2}(\Psi_n''(s))^2.
 \label{eq:odd-Sonin-identity}
\end{align}
Consequently, the absolute values of the nonzero critical values of
\(\Psi_n'\) strictly increase as the corresponding critical points move
from the equator toward either pole.  Two interior critical points have
the same critical value only when they are the symmetric pair \(-a,a\).

\item For an internal speed \(c\in(-b_n,M_n)\), define
\[
 \mathcal D_c:=\{s\in(-1,1):
 \Psi_n'(s)+c=0,\ \Psi_n''(s)=0\}.
\]
Then \(\#\mathcal D_c\in\{0,1,2\}\).  More precisely, the degenerate
layers are either absent, consist only of the central layer
\(\mathcal D_c=\{0\}\), or form a noncentral symmetric pair
\(\mathcal D_c=\{-a,a\}\).

\item Suppose \(\mathcal D_{c_a}=\{-a,a\}\), where \(a>0\), and set
\[
 c_a:=-\Psi_n'(a),\qquad h_a:=\Psi_n'+c_a,
 \qquad A_{0,a}:=(\kappa_n-2)c_a.
\]
There is no zero of \(h_a\) in \((-a,a)\), so
\(\sigma_a:=\operatorname{sgn}h_a|_{(-a,a)}\) is well defined, and
\begin{equation}
 (1-a^2)\Psi_n'''(a)=A_{0,a},
 \qquad
 \sigma_a=\operatorname{sgn}A_{0,a}=\operatorname{sgn}c_a.
 \label{eq:odd-paired-layer-sign}
\end{equation}
If \(\mathcal A_n\) denotes the set of positive critical points producing
such noncentral paired internal levels, then
\begin{equation}
 \#\mathcal A_n=\frac{n-5}{2}.
 \label{eq:odd-paired-layer-count}
\end{equation}
\end{enumerate}
\end{proposition}

\begin{proof}
\begingroup
Write \(U=\Psi_n'\). Oddness of \(P_n\) makes \(U\) even, and
\(P_n'(1)=\kappa_n/2\) gives \(U(\pm1)=-M_n\).
The differentiated Legendre equation and the calculation of
\eqref{eq:Sonin-derivative-full} use no parity assumption. Applying them
to \(U\) gives \eqref{eq:odd-differentiated-Legendre} and
\eqref{eq:odd-Sonin-identity}. Thus \(\mathcal S_n\) strictly increases
on \([0,1]\), equals \(U^2\) at the critical points and at \(1\), and
dominates \(U^2\) everywhere. In particular \(|U(s)|<M_n\) in the
interior and the successive critical magnitudes on \([0,1)\) increase
strictly. Interlacing gives a sign change of \(U\), so \(b_n>0\).

{For the upper bound, telescope
\(P_{j+1}'-P_{j-1}'=(2j+1)P_j\) for even \(j\ge2\), using \(P_1'=P_0\).
This gives \(P_n'=\sum_{j<n,\ j\ {\rm even}}(2j+1)P_j\).
The spherical harmonic addition formula makes
\(P_n'(x\cdot y)\) a positive semidefinite kernel on the unit sphere.
For \(s\in[0,1]\) choose three unit vectors with common pairwise
inner product \(s\). Their Gram matrix has eigenvalues \(1+2s\)
and \(1-s\) (twice), so such vectors exist in \(\mathbb R^3\).
Testing the kernel matrix on the constant vector gives
\(\kappa_n/2+2P_n'(s)\ge0\). Evenness extends this to \([-1,1]\),
and \(U=-\sqrt{2n+1}\,P_n'/\kappa_n\) gives \(b_n\le M_n/2\).}

The \(n-2\) simple roots of \(P_n''\) consist of \(0\) and
\((n-3)/2\) reflected pairs. Strict ordering of the critical magnitudes
shows that any one critical level contains either the equator or one
such pair. {By interlacing and \(U(1)<0\), the
outermost critical point \(s_*\) in \((0,1)\) is a positive local
maximum. The strict ordering just proved gives \(U(s_*)=b_n\).
Since \(P_n^2(s)=(1-s^2)P_n''(s)\), the colatitude
\(\arccos s_*\) is the first positive zero of \(P_n^2(\cos\theta)\)
as a function of \(\theta\) (Appendix~\ref{v21:profile}).} Excluding this endpoint level leaves \((n-5)/2\) internal
pairs. At each such \(a\), \(U(s)^2\le \mathcal S_n(|s|)
<\mathcal S_n(a)=U(a)^2\) for \(|s|<a\), so \(h_a\) has no inner
zero. Evaluation of \eqref{eq:odd-differentiated-Legendre} at \(a\)
gives \(p(a)h_a''(a)=(\kappa_n-2)c_a\). The double-zero expansion
then gives \eqref{eq:odd-paired-layer-sign}.
\endgroup
\end{proof}

\begingroup
At a paired internal level, the double zeros at \(\pm a\) separate
the central interval from the simple zeros outside it. We first
determine which solutions on the central interval extend by zero
with \(L^2\) vorticity. We then show how these solutions enter the
classification of internal neutral modes.
\endgroup
\subsection{The trapped paired-layer mode}
\label{subsec:odd-trapped-paired-layer}
{We call a mode \emph{trapped} if it is supported on \([-a,a]\)
and its component eigenvalue \(\mu\) is positive. We allow either
reflection parity. For \(|k|=1\), a constant component with \(\mu=0\)
belongs to the rotational family even when it is supported on this
interval alone.}
{When the stream function and its first derivative vanish
at \(\pm a\), extension by zero introduces no point masses at the
interfaces. The vorticity inside the interval must also be square
integrable.}
{At a simple layer, by contrast, extension by zero would
require \(\Phi=\Phi'=0\) at the layer. These data force the solution
to vanish locally by Lemma~\ref{lem:internal-interface}\textup{(3)}
when \(A\ne0\) and by uniqueness for the free equation when \(A=0\).}
Fix \(a\in\mathcal A_n\) {and \(k\in\mathbb Z\setminus\{0\}\)}, and put \(p:=1-s^2\).  The formulas relating the stream function to the component
variable \(G\) and giving its reconstruction by zero extension are
\begin{equation}
 G(s)=\frac{\Phi(s)}{\sqrt{p(s)}\,h_a(s)}
 \quad (-a<s<a),
 \qquad
 \Phi_G(s):=\one_{(-a,a)}(s)\sqrt{p(s)}\,h_a(s)G(s).
 \label{eq:component-global-reconstruction}
\end{equation}

In the weighted Hilbert space
\[
 L^2\bigl((-a,a),(1-s^2)|h_a|\dd s\bigr)
\]
consider the closed nonnegative form
\[
 \mathfrak t_{a,k}[G]
 :=\int_{-a}^{a}\left(
 (1-s^2)^2h_a^2\abs{G'}^2+(k^2-1)h_a^2\abs G^2
 \right)\dd s,
\]
whose domain is the closure of \(C_c^\infty(-a,a)\) in the form norm.  We denote the associated Friedrichs operator by
\(\cT_{a,k}\). Its eigenvalue equation in the weighted space is
\begin{equation}
 -\bigl((1-s^2)^2h_a^2G'\bigr)'
 +(k^2-1)h_a^2G
 =\mu(1-s^2)|h_a|G.
 \label{eq:paired-component-problem}
\end{equation}

With \(A_a=2\omega+\kappa_n c_a\) and \(A_{0,a}=(\kappa_n-2)c_a\),
\eqref{eq:internal-weighted-equation} on \((-a,a)\) becomes
\eqref{eq:paired-component-problem} because \(h_a=\sigma_a|h_a|\) and
\begin{equation}
 \mu=-\sigma_a(A_a-A_{0,a})
     =-2\sigma_a(\omega+c_a),
 \qquad
 \omega=-c_a-\frac{\sigma_a}{2}\mu.
 \label{eq:component-mu-omega-relation}
\end{equation}
Conversely, suppose that \(G\) solves \eqref{eq:paired-component-problem}
and choose \(\omega\) by \eqref{eq:component-mu-omega-relation}.
Then the reconstructed stream function satisfies
\begin{equation}
 \mathcal R_k(c_a,\omega)\Phi_G=-\kappa_n\Phi_G
 \quad\text{on }(-a,a),
 \qquad
 \mathcal R_k(c,\omega)
 :=\Delta_k-\frac{2\omega+\kappa_nc}{\Psi_n'+c}.
 \label{eq:component-modified-Rayleigh-relation}
\end{equation}
{Here \(\mathcal R_k(c_a,\omega)\) denotes the differential
expression on the open interval only. For the profile to define a
global mode, its zero extension in \eqref{eq:component-global-reconstruction}
must belong to \(D(A_k)\). This condition imposes a cutoff strictly
below the bottom of the essential spectrum of the weighted operator.}
\begin{lemma}[Strong component spectrum]
\label{lem:strong-component-spectrum}
{Let \(n\ge5\) be odd and fix \(a\in\mathcal A_n\) and
\(k\ne0\).} Then the following statements hold.
\begin{enumerate}[label=\textup{(\arabic*)}]
\item The essential spectrum is
\[
 \sigma_{\rm ess}(\cT_{a,k})
 =\left[\frac98|A_{0,a}|,\infty\right),
\]
and there are no threshold or embedded eigenvalues:
\[
 \sigma_{\rm p}(\cT_{a,k})\cap
 \left[\frac98|A_{0,a}|,\infty\right)=\varnothing.
\]
\item Every component eigenvalue therefore belongs to
\([0,9|A_{0,a}|/8)\), is isolated, and is simple.
\item {Let \(G\in D(\cT_{a,k})\setminus\{0\}\) satisfy
\(\cT_{a,k}G=\mu G\), and let \(\Phi_G\) be the zero-extended
meridional profile defined in \eqref{eq:component-global-reconstruction}.
Then \(\Phi_G\) satisfies the strong global conditions}
\begin{equation}
 \Phi_G\in\mathcal H_k,
 \qquad
 \Delta_k\Phi_G\in L^2(-1,1)
 \label{eq:strong-global-domain-condition}
\end{equation}
if and only if
\begin{equation}
 0\leq\mu<\mu_a^{\rm str},
 \qquad
 \mu_a^{\rm str}:=\frac58|A_{0,a}|.
 \label{eq:strong-cutoff}
\end{equation}
\end{enumerate}
Consequently,
\[
 \Sigma_{a,k}^{\rm str}
 :=\sigma_{\rm p}(\cT_{a,k})\cap(0,\mu_a^{\rm str})
\]
is a finite set of simple eigenvalues.
\end{lemma}

\begin{proof}
Put
\[
 R_a(s):=(1-s^2)|h_a(s)|,
 \qquad
 E_a:=\frac98|A_{0,a}|.
\]
The quadratic form defining \(\cT_{a,k}\) is nonnegative, so every
eigenvalue satisfies \(\mu\geq0\).

\smallskip
\noindent\emph{Step 1: Liouville transformation and the essential edge.}
Set
\[
 t=\int_0^s\frac{\dd\tau}{\sqrt{R_a(\tau)}},
 \qquad
 u(t)=R_a(s)^{3/4}G(s).
\]
Since \(\dd t=\dd s/\sqrt{R_a(s)}\),
\[
 \int_{\mathbb R}|u(t)|^2\dd t
 =\int_{-a}^{a}R_a(s)|G(s)|^2\dd s.
\]
Thus this change of variables is unitary from the component space onto
\(L^2(\mathbb R)\).  \begingroup
To transform the differential expression, abbreviate $R=R_a$ and
write a dot for $\mathrm d/\mathrm dt$. Since $G=R^{-3/4}u$ and
$t'=R^{-1/2}$, the flux and its derivative are
\[
 R^2G'=R^{3/4}\dot u-\tfrac34R^{1/4}R'u,\qquad
 (R^2G')'=R^{1/4}\ddot u-\tfrac34(R^{1/4}R')'u .
\]
The two terms containing $\dot u$ cancel in the second identity.
Divide the component equation by $R^{1/4}$ and use
\[
 \tfrac34 R^{-1/4}(R^{1/4}R')'
   =\tfrac34 R''+\tfrac3{16}(R')^2/R,\qquad
 (k^2-1)h_a^2/R=(k^2-1)|h_a|/(1-s^2).
\]
Thus the unitary map takes the Friedrichs operator to
\endgroup{}
\[
 H_{a,k}:=-\frac{\dd^2}{\dd t^2}+V_{a,k}(t),
\]
where
\[
 V_{a,k}(t(s))
 =(k^2-1)\frac{|h_a|}{1-s^2}
 +\frac34R_a''+\frac3{16}\frac{(R_a')^2}{R_a}.
\]

To compute the two limits, put \(x=a-s\) at the right endpoint.  The
double-zero identity in \eqref{eq:odd-paired-layer-sign} gives
\[
 R_a(s)=\eta_a^2x^2(1+O(x)),
 \qquad
 \eta_a^2:=\frac{|A_{0,a}|}{2}.
\]
Hence \(t=-\eta_a^{-1}\log x+O(1)\) as \(s\uparrow a\).  The evenness of
\(h_a\) gives the corresponding expansion at \(-a\).  Substitution in
the displayed potential yields
\[
 V_{a,k}(t)=E_a+O(e^{-\eta_a|t|})
 \qquad (|t|\to\infty).
\]
In particular, \(W_{a,k}:=V_{a,k}-E_a\) is bounded and tends to zero.
{Let \(H_0=-\partial_t^2+E_a\) on \(L^2(\mathbb R)\). For
\(z\notin\mathbb R\), the operator \(W_{a,k}(H_0-z)^{-1}\) is
compact. Indeed, the resolvent maps bounded sets into bounded
subsets of \(H^2(\mathbb R)\). Truncating the multiplier to
\([-R,R]\) therefore gives a compact operator by the embedding
\(H^2(-R,R)\hookrightarrow L^2(-R,R)\). The norm of the omitted
part is at most
\(\sup_{|t|>R}|W_{a,k}(t)|/|\operatorname{Im}z|\), which tends to zero.} Weyl's
compact-perturbation theorem therefore gives
\[
 \sigma_{\rm ess}(\cT_{a,k})
 =\sigma_{\rm ess}(H_{a,k})
 =[E_a,\infty).
\]

\smallskip
\noindent\emph{Step 2: absence of eigenvalues in the essential spectrum.}
This conclusion does not follow from Weyl's theorem alone, so we verify
it directly at an endpoint.  For a local solution
\(G(s)=x^r(1+o(1))\), the leading part of
\eqref{eq:paired-component-problem} gives
\begin{equation}
 r(r+3)=-\frac{2\mu}{|A_{0,a}|}.
 \label{eq:component-indicial-equation}
\end{equation}
At the threshold \(\mu=E_a\), the root is repeated:
\[
 r=-\frac32.
\]
Frobenius theory gives the two local behaviors
\[
 x^{-3/2}(1+o(1)),
 \qquad
 x^{-3/2}\bigl(\log x+o(|\log x|)\bigr).
\]
Neither belongs to the component space, because
\[
 \int_0^\varepsilon R_a|G|^2\dd x
 \asymp\int_0^\varepsilon x^2|G|^2\dd x
\]
contains a nonzero multiple of \(\int_0^\varepsilon x^{-1}\dd x\), with
an additional logarithmic factor for the second solution.

If \(\mu>E_a\), write
\[
 \beta=\frac12
 \sqrt{\frac{8\mu}{|A_{0,a}|}-9}>0.
\]
Every nonzero local solution has the form
\[
 G(x)=x^{-3/2}
 \left(C_1\cos(\beta\log x)+C_2\sin(\beta\log x)+o(1)\right).
\]
After the substitution \(y=-\log x\), its weighted squared norm contains
\[
 \int^\infty
 |C_1\cos(\beta y)-C_2\sin(\beta y)+o(1)|^2\dd y,
\]
which diverges unless \(C_1=C_2=0\).  In that exceptional case local
uniqueness gives the zero solution.  Thus no nonzero solution at or above
\(E_a\) is square integrable even at one component endpoint.  This proves
\[
 \sigma_{\rm p}(\cT_{a,k})\cap[E_a,\infty)=\varnothing.
\]

\smallskip
\noindent\emph{Step 3: discreteness and simplicity below the edge.}
For \(0\leq\mu<E_a\), the two roots in
\eqref{eq:component-indicial-equation} are
\[
 r_\pm(\mu)
 =\frac{-3\pm\sqrt{9-8\mu/|A_{0,a}|}}2.
\]
Here
\[
 r_-<-\frac32<r_+.
\]
Since
\[
 \int_0^\varepsilon R_a|x^r|^2\dd x
 \asymp\int_0^\varepsilon x^{2r+2}\dd x,
\]
{only the \(r_+\)-branch belongs to the component Hilbert space.
Thus the component-space condition selects a one-dimensional local
solution space at each endpoint. The spectrum below \(E_a\) is
discrete by Step~1.}  If two eigenfunctions had the same
eigenvalue, their Liouville transforms would have a constant Wronskian.
Because \(V_{a,k}\) is bounded, an \(L^2\) eigenfunction satisfies
\(u''=(V_{a,k}-\mu)u\in L^2(\mathbb R)\), and hence
\(u\in H^2(\mathbb R)\).  Thus both transforms and their first derivatives
tend to zero at infinity, so that Wronskian is zero.  The two solutions
are therefore linearly dependent, proving simplicity.

\smallskip
\noindent\emph{Step 4: the exact global strong-domain cutoff.}
The coefficient of the \(r_+\)-branch is nonzero at either endpoint for
a nonzero eigenfunction; otherwise the component-space condition would
exclude the remaining branch and local uniqueness would give \(G=0\).
Since \(h_a=C_ax^2(1+O(x))\), with \(C_a\neq0\), reconstruction
\eqref{eq:component-global-reconstruction} gives
\begin{equation}
 \Phi_G=Cx^{r_++2}(1+O(x)),\qquad
 \Phi_G'=O(x^{r_++1}),\qquad
 \Phi_G''=O(x^{r_+})
 \label{eq:strong-reconstruction-asymptotics}
\end{equation}
at both \(s=\pm a\), with a nonzero leading coefficient in the first
relation.

Because \(r_+>-3/2\), the zero extension always belongs to
\(\mathcal H_k\): it vanishes near the poles, its trace at \(\pm a\) is
zero, and both \(\Phi_G\) and \(\Phi_G'\) are locally square integrable.
Since \(1-a^2>0\), the leading coefficient of \(\Delta_k\) is smooth and
nonzero near each interface.  Therefore, for
\(\Delta_k\Phi_G\) to belong to \(L^2(-1,1)\), the zero extension must
have no interface distribution and its interior second derivative must
be square integrable.  The asymptotics above show that both requirements
hold exactly when
\[
 r_+(\mu)>-\frac12.
\]
Indeed, when \(r_+\le-1/2\) and \(r_+\ne-1\), the leading term
of the interior second derivative is
\(C(r_++2)(r_++1)x^{r_+}\), which is not square integrable.
At \(r_+=-1/2\) the divergence is logarithmic. If \(r_+=-1\),
the coefficient of this term vanishes, but the first derivative
has a nonzero one-sided trace. Extension by zero then creates a
Dirac mass in the second derivative.
When \(r_+>-1/2\), both \(\Phi_G\) and \(\Phi_G'\) have zero traces and
\(\Phi_G''\in L^2\), so
\(\Delta_k\Phi_G\in L^2(-1,1)\).

\begingroup
To compare the two cutoffs in the same variables, set
$\delta_a=\sqrt{E_a-\mu}/\eta_a$ for $\mu<E_a$. The indicial equation gives
$r_+=\delta_a-3/2$. Thus $R_a|G|^2\asymp x^{2\delta_a-1}$, so the component
norm is finite for every $\delta_a>0$. The reconstructed stream profile,
however, has leading power $x^{\delta_a+1/2}$. The strong-domain condition
just proved becomes
\[
 r_+>-\tfrac12
 \quad\Longleftrightarrow\quad \delta_a>1
 \quad\Longleftrightarrow\quad
 \mu<E_a-\eta_a^2
 =\Bigl(\tfrac98-\tfrac12\Bigr)|A_{0,a}|=\tfrac58|A_{0,a}|.
\]
\endgroup{}
This proves the equivalence between
\eqref{eq:strong-global-domain-condition} and
\eqref{eq:strong-cutoff}.  The strong interval is separated from the
essential edge \(E_a=9|A_{0,a}|/8\); discreteness and simplicity below
that edge therefore imply that \(\Sigma_{a,k}^{\rm str}\) is finite and
simple.
\end{proof}

The strong cutoff tells us which bound states yield global modes.
To prove existence, we test the component form with a constant
function. This test already gives a trapped mode for the seven-jet,
the first odd jet with an internal pair.
\begin{proposition}[A variational existence test for trapped modes]
\label{prop:odd-trapped-existence}
Let $n\geq5$ be odd.
For \(a\in\mathcal A_n\) and \(k\geq2\), put
\[
 Q_{a,k}:=(k^2-1)
 \frac{\displaystyle\int_{-a}^a h_a^2\dd s}
      {\displaystyle\int_{-a}^a p|h_a|\dd s}.
\]
If \(Q_{a,k}<5|A_{0,a}|/8\), then
\(\Sigma_{a,k}^{\mathrm{str}}\neq\varnothing\), and its least
eigenvalue produces a trapped mode at the rotation rate in
\eqref{eq:trapped-reconstruction}.  In particular, trapped modes
exist for \(n=7\), \(k=2\).  No paired-layer family exists for
\(n=5\).
\end{proposition}
\begin{proof}
\begingroup
The constant \(1\) belongs to the component form domain. Indeed, cut
it off within distance \(2\varepsilon\) of either endpoint with a
smooth cutoff whose derivative is \(O(\varepsilon^{-1})\). For
\(x=a-|s|\) one has \(p|h_a|=O(x^2)\) and \(h_a^2=O(x^4)\).
The squared weighted norm of the error is \(O(\varepsilon^3)\), its
derivative energy is \(O(\varepsilon^{-2}\int_0^{2\varepsilon}x^4
\,\dd x)=O(\varepsilon^3)\), and its potential energy is
\(O(\varepsilon^5)\).

The Rayleigh quotient of \(1\) is \(Q_{a,k}\). By the hypothesis and
Lemma~\ref{lem:strong-component-spectrum},
\[
 0\le\mu_0:=\inf\sigma(\cT_{a,k})\le Q_{a,k}
 <5|A_{0,a}|/8<\inf\sigma_{\rm ess}(\cT_{a,k}).
\]
Thus \(\mu_0\) is an eigenvalue. It is positive because
\((k^2-1)h_a^2>0\) in \((-a,a)\) for \(k\ge2\).
By \eqref{eq:component-mu-omega-relation} and the strong cutoff in
Lemma~\ref{lem:strong-component-spectrum}, its eigenfunction
reconstructs an admissible global mode at
\(\omega=-c_a-\sigma_a\mu_0/2\).
\endgroup

For \(n=7\), direct differentiation of \(P_7\) gives the one
internal pair at
\[
 a^2=\frac{55-4\sqrt{55}}{143},\qquad
 d=c_a=\frac{5\sqrt{15}}{338}
          \left(\frac{6\sqrt{55}}{11}-1\right)>0.
\]
Since \(7<\sqrt{55}<8\), one has \(0<a^2<1/5\).
The strict critical-value ordering gives \(0<h_a<2d\) on
\((-a,a)\); also \(p>4/5\).  Thus
\[
 Q_{a,2}
 =3\frac{\int p h_a\,(h_a/p)\dd s}{\int p h_a\dd s}
 <\frac{15}{2}d<\frac58\,54d=\frac58|A_{0,a}|.
\]
This proves existence without numerical spectral calculations.
For \(n=5\), the set \(\mathcal A_n\) is empty by the critical
point count in the first subsection.
\end{proof}

\subsection{Complete classification of internal neutral modes}
\label{subsec:odd-complete-classification}

We now show that the trapped modes, together with the spherical-harmonic
modes and rotational modes, exhaust the internal neutral modes.
\begin{theorem}[Classification of internal resonant neutral modes for odd $n$]
\label{thm:complete-internal-classification}
Let \(n\geq5\) be odd and let \((c,k,\omega,\Phi)\) be an admissible
internal neutral mode {with \(k\geq1\)}.  Exactly one of the following alternatives holds,
apart from the overlap specified below.
\begin{enumerate}[label=\textup{(\arabic*)}]
\item \emph{Spherical-harmonic mode.}  One has
\[
 A=2\omega+\kappa_nc=0,
 \qquad 1\leq k\leq n,
 \qquad \Phi=C P_n^k.
\]
\item \emph{Rotational mode.}  One has
\[
 k=1,
 \qquad c=-\omega.
\]
If the points of \(\mathcal D_c\) divide \((-1,1)\) into the open intervals
\(I_r\), then
\[
 \Phi\in\Span\left\{
 \one_{I_r}\sqrt{1-s^2}\,(\Psi_n'+c):
 0\leq r\leq\#\mathcal D_c\right\},
\]
and this rotational space has dimension \(1+\#\mathcal D_c\).
\item \emph{Trapped paired-layer mode.}  There are
\(a\in\mathcal A_n\), \(\mu\in\Sigma_{a,k}^{\rm str}\), and a nonzero
\(G\in\Ker(\cT_{a,k}-\mu)\) such that
\begin{equation}
 c=c_a,
 \qquad \omega=-c_a-\frac{\sigma_a}{2}\mu,
 \qquad
 \Phi=C\one_{(-a,a)}\sqrt{1-s^2}\,h_aG.
 \label{eq:trapped-reconstruction}
\end{equation}
Necessarily \(1\leq k\leq n-1\).
\end{enumerate}
There are no other internal neutral modes.  The first two alternatives
overlap only when \(c=\omega=0\) and \(k=1\), in which case their common
profile is a nonzero multiple of \(P_n^1\).
\end{theorem}

\begin{proof}
\begingroup
Write \(h=\Psi_n'+c\). Its zero set is finite. If \(A=0\), the product
equation \(h(\Delta_k+\kappa_n)\Phi=0\) yields
\((\Delta_k+\kappa_n)\Phi=0\) almost everywhere, since this function
belongs to \(L^2\). The harmonic resolution gives
precisely family \textup{(1)}. Assume henceforth \(A\ne0\). Then
\(\Phi/h=(\kappa_n\Phi+\Delta_k\Phi)/A\in L^2\).

\smallskip\noindent\emph{Rotational solutions.}
If \(k=1\) and \(c=-\omega\), the weighted equation
\eqref{eq:internal-weighted-equation} says that \(p^2h^2G'\) is constant
on each component of \(\{h\ne0\}\), where \(G=\Phi/(\sqrt p\,h)\).
Each component borders an interior zero of \(h\), and the flux vanishes
there by Lemma~\ref{lem:internal-weighted-equation}. Hence
\(\Phi=C_J\sqrt p\,h\) on each component \(J\).
At a simple zero \(s_0\), continuity of \(\Phi'\) matches the adjacent
constants because \(\sqrt{p(s_0)}h'(s_0)\ne0\). At a double zero both
traces \(\Phi,\Phi'\) vanish, so the constants are independent.
Conversely these piecewise profiles have no interface distribution in
\(\Delta_1\Phi\); at each pole they are \(\sqrt p\) times a smooth
function. They solve the product equation and have \(L^2\) vorticity.
This gives family \textup{(2)} with the stated dimension.

\smallskip\noindent\emph{Localization at a paired level.}
In all remaining cases \(k\ge2\) or \(A-A_0=2(c+\omega)\ne0\).
The level is internal, so the even function \(h\) takes both signs on
\((0,1)\). By Proposition~\ref{prop:odd-jet-geometry}, every zero
is simple or double; thus at least one sign-changing simple zero
occurs on each half interval. When \(\mathcal D_c=\{-a,a\}\), these
simple zeros lie outside \([-a,a]\), since \(h\ne0\) on \((-a,a)\).
Lemma~\ref{lem:simple-layer-elimination} eliminates every component
of \((-1,1)\setminus\mathcal D_c\) containing a simple zero. This
excludes the regular and central levels entirely. At a paired level,
only \((-a,a)\) can support a solution.

\smallskip\noindent\emph{The component domain and reconstruction.}
On this interval \(G=\Phi/(\sqrt p\,h_a)\) solves
\eqref{eq:paired-component-problem} with
\(\mu=-2\sigma_a(\omega+c_a)\). Since \(p\ge1-a^2>0\), the strong
quotient condition gives \(G\in L^2(-a,a)\), and hence
\(G\in L^2(R_a\,\dd s)\), \(R_a=p|h_a|\).
Use the unitary Liouville transformation from
Lemma~\ref{lem:strong-component-spectrum}. The transform \(u\) lies in
\(L^2(\mathbb R)\) and solves \(-u''+V_{a,k}u=\mu u\) distributionally
on the whole line. As \(V_{a,k}\) is bounded, \(u''\in L^2\), so
\(u\in H^2(\mathbb R)\), the domain of that Schr\"odinger operator.
Consequently \(G\in D(\cT_{a,k})\) and \(\cT_{a,k}G=\mu G\).
The same lemma gives \(0\le\mu<5|A_{0,a}|/8\). At \(\mu=0\),
vanishing of the component form forces \(G\) constant and \(k=1\);
the resonance relation then gives \(c_a=-\omega\), already treated.

Conversely, every positive eigenvalue in the strong interval reconstructs
by the same lemma a zero-extended profile with \(\Phi\in\mathcal H_k\)
and \(\Delta_k\Phi\in L^2\). At the rate in
\eqref{eq:trapped-reconstruction}, \eqref{eq:component-modified-Rayleigh-relation}
gives the neutral equation on the support. Outside, the zero profile
solves it as well. On \((-a,a)\),
\[
 \frac{A}{h_a}=\frac{|A_{0,a}|-\mu}{|h_a|}>0.
\]
Testing \eqref{eq:component-modified-Rayleigh-relation} with \(\Phi\) therefore gives
\(\kappa_n\|\Phi\|_2^2>\langle-\Delta_k\Phi,\Phi\rangle
\ge k(k+1)\|\Phi\|_2^2\), so \(k<n\).
This proves \textup{(3)} in both directions.

Family \textup{(3)} has \(A\ne0\) and \(c_a+\omega\ne0\), so it is
disjoint from the first two. Simultaneous membership in \textup{(1)} and
\textup{(2)} requires \(k=1\), \(c=-\omega\) and
\((\kappa_n-2)c=0\). Thus \(c=\omega=0\); all zeros of \(P_n'\)
are simple, and \(\sqrt p\,\Psi_n'\) is a nonzero multiple of \(P_n^1\).
\endgroup
\end{proof}

\begin{corollary}[Exact trapped multiplicity for fixed \(n,k,\omega\)]
\label{cor:fixed-trapped-multiplicity}
For fixed odd \(n\geq5\), fixed \(k\geq1\), and fixed rotation rate \(\omega\),
put
\[
 \mu_a(\omega):=-2\sigma_a(\omega+c_a).
\]
The number of trapped paired-layer complex eigenlines in the positive
\(k\)-th Fourier block is
\begin{equation*}
 M_{n,k}^{\rm trap}(\omega)
 =\sum_{a\in\mathcal A_n}
 \one_{\{0<\mu_a(\omega)<\mu_a^{\rm str}\}}
 \dim_{\mathbb C}\Ker\bigl(\cT_{a,k}-\mu_a(\omega)\bigr).
\end{equation*}
Every summand is zero or one, and
\(M_{n,k}^{\rm trap}(\omega)=0\) for \(k\geq n\).
\end{corollary}

\begin{proof}
{For fixed \(a\) and \(\omega\), the resonance relation
\eqref{eq:trapped-reconstruction} determines the unique candidate
component eigenvalue \(\mu=\mu_a(\omega)\).
By Lemma~\ref{lem:strong-component-spectrum}, its eigenspace has
dimension at most one.}  The assertion for \(k\geq n\) was proved in
Theorem~\ref{thm:complete-internal-classification}.
\end{proof}

\begingroup
\begin{lemma}[Lower bound for the component eigenvalues]
\label{lem:trapped-lower}
Let \(n\ge5\) be odd, \(a\in\mathcal A_n\) and \(2\le k<n\).
Put \(p=1-s^2\), \(H=|h_a|\), \(d=|c_a|\), \(R=pH\), and
\(\|G\|_a^2=\int_{-a}^a R|G|^2\,\dd s\). On the closed form domain,
\begin{equation}\label{eq:trapped-lower-form}
 \mathfrak t_{a,k}[G]\ge(k^2-1)d\|G\|_a^2 .
\end{equation}
Consequently any trapped resonance at this pair satisfies
\begin{equation}\label{eq:trapped-lower-rate}
 |\omega|=d+\mu/2\ge\frac{k^2+1}{2}d .
\end{equation}
\end{lemma}
\begin{proof}
Write \(K=\kappa_n-2\) and \(\alpha=(k^2-1)/K\in(0,1)\).
By \eqref{eq:odd-paired-layer-sign}, \(H=d+\sigma_a\Psi_n'\) on
\((-a,a)\). Thus \eqref{eq:odd-differentiated-Legendre} gives
\[
 (p^2H')'=-Kp(H-d),\qquad
 (p^2HH')'=(pH')^2-KpH(H-d).
\]
For \(G\in C_c^\infty(-a,a)\), expand the square below and integrate
the cross term \(\alpha p^2HH'(|G|^2)'\) by parts. Since
\(\alpha K=k^2-1\) and \(1-p=s^2\), we obtain
\[
\begin{aligned}
 \mathfrak t_{a,k}[G]-(k^2-1)d\|G\|_a^2
 &=\int_{-a}^a R^2\left|G'+\alpha\frac{H'}{H}G\right|^2\,\dd s\\
 &\quad+\int_{-a}^a\left[\alpha(1-\alpha)(pH')^2
           +(k^2-1)s^2H^2\right]|G|^2\,\dd s .
\end{aligned}
\]
Both terms are nonnegative. Form density extends
\eqref{eq:trapped-lower-form} to the closed domain. Applying it to a
component eigenfunction gives \(\mu\ge(k^2-1)d\), and
\eqref{eq:trapped-reconstruction} gives
\(\omega=-\sigma_a(d+\mu/2)\).
\end{proof}
\par\endgroup

\paragraph{An internal mode with rotation below the velocity range.}
\label{par:seven-trapped-outer}
The exception in Theorem~\ref{thm:outsideRangeNonexistence}\textup{(ii)}
can occur even when \(\omega<-M_n\). To see this, take \(n=7\) and
\(k=5\), with \(a,d=c_a\) as in the proof of
Proposition~\ref{prop:odd-trapped-existence}.
Write \(M=M_7\), \(h=h_a>0\) on \((-a,a)\), and
\(\|G\|_a^2=\int_{-a}^a ph|G|^2\,ds\). We need the lowest spectral
value to be large enough to place the rotation rate below the velocity
range, yet small enough to satisfy the strong cutoff. We claim that
\[
 2(M-d)<\mu_0:=\inf\sigma(\cT_{a,5})<\tfrac{135}{4}d
             =\tfrac58|A_{0,a}|.
\]
{Lemma~\ref{lem:trapped-lower} with \(k=5\) gives
\(\mu_0\ge24d\).} Since
\(\rho=d/M=(30\sqrt{55}-55)/1859>1/13\), we have \(24d>2(M-d)\).

For the upper bound, set \(q=a^2\), \(z=s/a\), \(P=1-qz^2\),
and \(g(z)=1+z^2\). The cutoff argument used for the constant
trial function shows that \(G(s)=g(s/a)\) belongs to the form
domain. Since
\[
 H(z)=h(az)/M=\rho+(5-135qz^2+495q^2z^4-429q^3z^6)/64 ,
\]
integrating the even powers of \(z\) gives
\[
\begin{aligned}
 &\frac{(135/4)d\|G\|_a^2-\mathfrak t_{a,5}[G]}{2aM^2}\\
 &\quad=\int_0^1\left\{\tfrac{135}{4}\rho PHg^2
       -H^2\left(\tfrac{4z^2P^2}{q}+24g^2\right)\right\}dz\\
 &\quad=\frac{103654117100\sqrt{55}-745924980350}{14525755563319}>0 .
\end{aligned}
\]
The strict inequality follows from \(\sqrt{55}>73/10\).
Thus the bottom of the spectrum is positive and lies below both
the strong cutoff and the essential spectrum. By
Lemma~\ref{lem:strong-component-spectrum}, \(\mu_0\) belongs to
\(\Sigma_{a,5}^{\rm str}\). By \eqref{eq:trapped-reconstruction},
the phase speed \(c=d\) is internal even though the rotation rate
is \(\omega=-d-\mu_0/2<-M\), and \(A=54d-\mu_0>0\).

\section{\texorpdfstring{Instability in the velocity range for the odd $n$-jet}{Instability in the velocity range for the odd n-jet}}
\label{sec:internal-instability}

\begingroup
Throughout this section \(n\ge5\) is odd. We write
\(N_k=k_r^k+k_c^k\) for the total algebraic multiplicity of unstable
eigenvalues in the positive Fourier block \(k\). For the lower orders,
we bound the contribution of trapped modes to the index by counting
the \(L_n=\#\mathcal A_n=(n-5)/2\) internal pairs. For the higher
orders, Lemma~\ref{lem:trapped-lower} puts every trapped resonance
outside the velocity range.

\begin{theorem}[Instability in the velocity range]
\label{thm:internal-range-instability}
Let \(n=2m+1\ge5\) and \(\omega\in\Ran(\Psi_n')=[-M_n,b_n]\).
Then \(N_k>0\) for every \(1\le k<n\). More precisely,
\begin{equation}\label{eq:odd-internal-unstable-mode-range}
 \begin{aligned}
  N_1&\ge m-1,\\
  N_k&\ge n-k-(m-2) && (2\le k\le m+2),\\
  N_k&=n-k && (m+3\le k<n).
 \end{aligned}
\end{equation}
For each fixed \(2\le k<n\), the equality \(N_k=n-k\) holds
throughout \([-M_n,b_n]\) except possibly at finitely many rates.
\end{theorem}
\par\endgroup

We first show that each trapped eigenline is the entire root
space of its eigenvalue. The key is the singularity of the
vorticity at the two critical latitudes, which rules out a
Jordan chain even when the energy vanishes.
\begin{proposition}[Fixed-mode trapped signature count]
\label{prop:odd-k2-signature-count} {Let \(n\ge5\) be odd, let \(k\ge1\) be an integer, and fix
\(\omega\in\mathbb R\). Define the finite set of resonant labels by
\[
 \frT_{n,k}(\omega)
 :=\left\{(a,\mu):a\in\mathcal A_n,\;
       \mu\in\Sigma_{a,k}^{\rm str},\;
       \omega=-c_a-\frac{\sigma_a}{2}\mu\right\}.
\]
For each \(\tau=(a,\mu)\in\frT_{n,k}(\omega)\), choose a nonzero
vorticity profile \(\zeta_\tau\) on the corresponding trapped eigenline
and put}
\[
 \nu_\tau:=-ik(c_a-c_{\omega,n}^{\mathrm{rot}}),\qquad
 \cE_\tau:=\Span_{\mathbb C}\{\zeta_\tau\},\qquad
 \cR_\tau:=\bigcup_{r\geq1}\Ker(\cB_{\omega,n,k}-\nu_\tau I)^r.
\]
Then \(\nu_\tau\neq0\) and \(\cR_\tau=\cE_\tau\).  Distinct root spaces satisfy
\begin{equation}
 \langle\cL_{n,k}u,v\rangle=0\quad
 (u\in\cR_\tau,\ v\in\cR_{\tau'},\ \tau\neq\tau').
 \label{eq:odd-k2-root-space-orthogonality}
\end{equation}
If \(\iota_\tau\) is the nonpositive index on \(\cR_\tau\), then
\begin{equation}
 \iota_\tau=
 \begin{cases}0,&\langle\cL_{n,k}\zeta_\tau,\zeta_\tau\rangle>0,\\
               1,&\langle\cL_{n,k}\zeta_\tau,\zeta_\tau\rangle\leq0.
 \end{cases}
 \label{eq:odd-k2-individual-index-bound}
\end{equation}
In particular, with
\(M_{n,k}^{\mathrm{trap}}(\omega):=\#\frT_{n,k}(\omega)\) and
\(N_{n,k}^{\leq0,\mathrm{trap}}(\omega):=\sum_\tau\iota_\tau\),
\begin{equation}
 0\leq N_{n,k}^{\leq0,\mathrm{trap}}(\omega)
      \leq M_{n,k}^{\mathrm{trap}}(\omega).
 \label{eq:odd-k2-signature-count}
\end{equation}
\end{proposition}

\begin{proof}
\begingroup
Fix a trapped mode at \(c_a\) with component eigenvalue \(\mu>0\).
The strong cutoff and resonance relation give
\[
 A=\sigma_a(|A_{0,a}|-\mu)\ne0,\qquad
 c_a+\omega=-\sigma_a\mu/2\ne0 .
\]
By Theorem~\ref{thm:complete-internal-classification} its eigenspace
consists of this single trapped eigenline, and
\(\nu_\tau=-ik A/\kappa_n\ne0\).
At \(x=a-s\downarrow0\), the endpoint analysis in
Lemma~\ref{lem:strong-component-spectrum}, in particular
\eqref{eq:component-indicial-equation} and
\eqref{eq:strong-reconstruction-asymptotics}, gives
\(G(a-x)=C x^{r_+}(1+O(x))\), \(C\ne0\),
\(-1/2<r_+<0\). Since \(h_a=O(x^2)\),
\[
 \zeta_\tau=\Delta_k\Phi_\tau
 =(A-\kappa_n h_a)\sqrt p\,G
 = A\sqrt{p(a)}\,C x^{r_+}(1+O(x)).
\]
In particular \(\zeta_\tau\) diverges in modulus on the inner side of
the layer.

Suppose \((\cB_{\omega,n,k}-\nu_\tau)\zeta_1=\zeta_\tau\)
with \(\zeta_1\in X_k\). Then \(\Phi_1=\Delta_k^{-1}\zeta_1\) lies
in \(H^2_{\rm loc}(-1,1)\), and the block equation yields
\[
 h_a\zeta_1=Q'_{\omega,n}\Phi_1-\frac{i}{k}\zeta_\tau .
\]
The first term is bounded near \(a\). The asymptotic formula and the
double zero of \(h_a\) therefore force
\(|\zeta_1(a-x)|\ge c_1 x^{r_+-2}\) almost everywhere for small \(x>0\),
with \(c_1>0\). This contradicts \(\zeta_1\in L^2\). Any longer chain
would contain a first generalized vector, so \(\cR_\tau=\cE_\tau\).

At fixed \(\omega\) the resonance relation allows only one \(\mu\)
per layer, and distinct paired levels have distinct speeds. Hence the
trapped lines have distinct imaginary eigenvalues. The identity
\begin{equation}
 \cB_{\omega,n,k}^*\cL_{n,k}=-\cL_{n,k}\cB_{\omega,n,k}
 \label{eq:odd-k2-L-skew-adjointness}
\end{equation}
gives \((\nu_\tau+\overline{\nu_{\tau'}})
\langle\cL_{n,k}u,v\rangle=0\) for vectors on the respective lines.
For \(\tau\ne\tau'\) the coefficient is nonzero, giving
\eqref{eq:odd-k2-root-space-orthogonality}. On each line the form is
\(|z|^2\langle\cL_{n,k}\zeta_\tau,\zeta_\tau\rangle\).
Its nonpositive index is one exactly when this scalar coefficient is
nonpositive, including zero. Summing over the orthogonal lines gives
\eqref{eq:odd-k2-signature-count}.
\endgroup
\end{proof}

We can express the energy of a trapped mode directly in terms of
its component eigenfunction on $(-a,a)$. Recall that
\begin{equation}
  c_a=-\Psi_n'(a),
  \qquad
  d_a=|c_a|,
  \qquad
  h_a=\Psi_n'+c_a,
  \qquad
  \sigma_a=\operatorname{sgn}h_a|_{(-a,a)}.
\end{equation}
{If \(\mu\in\Sigma_{a,k}^{\rm str}\) is the associated component
eigenvalue, then}
\begin{equation}
 {
  0<\mu<\frac58(\kappa_n-2)d_a,
  \qquad
  B_{a,k}(\mu):=(\kappa_n-2)d_a-\mu>0.
 }
\end{equation}
Write
\begin{equation}
  \Phi=\one_{(-a,a)}\sqrt p\,h_aG,
  \qquad
  \zeta=\Delta_k\Phi,
\end{equation}
\begingroup
{and put \(B=B_{a,k}(\mu)\). Then
\(A_a=2\omega+\kappa_n c_a=\sigma_a B\)}
by the resonance relation. On the central interval the undivided
neutral equation gives $h_a(\Delta_k+\kappa_n)\Phi=A_a\Phi$, so
\[
 \zeta=\sigma_a\sqrt p\,(B-\kappa_n|h_a|)G,\qquad
 \cL_{n,k}\zeta=\kappa_n^{-1}\zeta+\Phi
              =\sigma_a\frac{B}{\kappa_n}\sqrt p\,G .
\]
By the strong cutoff, $\Phi$ and $\Phi'$ have zero traces at
both interfaces. Thus both expressions extend by zero to the
full interval. Taking their inner product and using $\sigma_a^2=1$
gives
\endgroup{}
\begin{equation}
 {
  \left\langle\cL_{n,k}\zeta,\zeta\right\rangle
  =\frac{B_{a,k}(\mu)}{\kappa_n}
  \left(
    B_{a,k}(\mu)\int_{-a}^{a}p|G|^2\dd s
    -\kappa_n\int_{-a}^{a}p|h_a||G|^2\dd s
  \right).
 }
  \label{eq:odd-k2-trapped-signature}
\end{equation}
Even if \eqref{eq:odd-k2-trapped-signature} vanishes, the
semisimplicity established in Proposition~\ref{prop:odd-k2-signature-count}
ensures that the root space contributes exactly one nonpositive direction.
By Corollary~\ref{cor:fixed-trapped-multiplicity} and
\eqref{eq:odd-paired-layer-count},
\begin{equation}
 M_{n,k}^{\mathrm{trap}}(\omega)\le L_n
 =\#\mathcal A_n=\frac{n-5}{2}.
 \label{eq:odd-k2-trapped-upper-bound}
\end{equation}

\begingroup
The neutral-speed bound includes both endpoints, but
Theorem~\ref{thm:complete-internal-classification} classifies
only speeds in the open interval. We therefore examine the two
endpoint speeds separately.
\endgroup
\begingroup
\begin{lemma}[Neutral modes at the two endpoints]
\label{lem:odd-k2-endpoint-exclusion}
Let \(n\ge5\) be odd, \(k\ge1\), \(\omega\in[-M_n,b_n]\) and
\(c_e\in\{M_n,-b_n\}\). An admissible neutral mode of speed \(c_e\)
exists exactly when \(k=1\) and \(c_e=-\omega\).
In this case the stream function is a multiple of
\(\sqrt{1-s^2}\,(\Psi_n'+c_e)\) on each component of
\(\{\Psi_n'+c_e\ne0\}\), with independent constants on the components.
\end{lemma}
\begin{proof}
Put \(p=1-s^2\), \(h_e=\Psi_n'+c_e\), \(\sigma_e=\sgn c_e\) and
\(A_e=2\omega+\kappa_n c_e\). By \eqref{eq:odd-velocity-range},
\(\sigma_e h_e=|h_e|\) and \(\sigma_e(c_e+\omega)\ge0\). Hence
\[
 \sigma_e A_e=(\kappa_n-2)|c_e|+2\sigma_e(c_e+\omega)>0.
\]
On each component \(I\) put \(G=\Phi/(\sqrt p\,h_e)\).
Lemma~\ref{lem:internal-weighted-equation} justifies testing
\eqref{eq:internal-weighted-equation} with \(\overline G\) up to
both endpoints, even when \(h_e\) vanishes at a pole. We obtain
\begin{equation}\label{eq:odd-k2-endpoint-weighted-equation}
 \int_I\left[p^2 h_e^2|G'|^2+(k^2-1)h_e^2|G|^2
          +2(c_e+\omega)p h_e |G|^2\right]\dd s=0.
\end{equation}
All terms are nonnegative. A nonzero solution requires \(k=1\) and
\(c_e=-\omega\), and \(G\) is constant on each component.
Conversely these profiles solve the equation on each component.
All interior zeros of \(h_e\) are double by
Proposition~\ref{prop:odd-jet-geometry}, so both Cauchy traces vanish
there. At a pole the profile is \(\sqrt p\) times a polynomial, with
finite energy and square-integrable \(\Delta_1\Phi\). Thus arbitrary
component constants give admissible profiles, with no interface
distribution.
\end{proof}
\par\endgroup

{We next determine the contribution of the zero eigenvalue in
the travelling frame after passing to the quotient by the metric
kernel.}
\begin{lemma}[The removable zero root for every rotation rate]
\label{lem:odd-general-zero-index}
Let \(n\geq5\) be odd and \(2\leq k\leq n\).  For every
\(\omega\in\mathbb R\),
\[
 \bigcup_{r\geq1}\ker((\cB_{\omega,n,k})^r)
 =\ker\cL_{n,k}=\operatorname{span}\{P_n^k\}.
\]
Consequently the complete zero root space, after quotienting by the
metric kernel, has index
\begin{equation}
 k_0^{\leq0,k}=0.
 \label{eq:odd-general-zero-index}
\end{equation}
{For \(k>n\), the zero root space is trivial. For \(k=1\) and
\(\omega\ne0\), one has
\[
 \bigcup_{r\ge1}\ker\bigl((\cB_{\omega,n,1})^r\bigr)
   =\ker\cL_{n,1}=\operatorname{span}\{P_n^1\}.
\]
Thus the zero root space again has index zero after quotienting by
the metric kernel. The case \(k=1,\ \omega=0\) is treated in the
remark below.}
\end{lemma}

\begin{proof}
Put \(U=\Psi_n'\), \(\kappa=\kappa_n\), \(S_n=\sqrt{2n+1}\) and
\(Q'=2\omega-\kappa U\). Lemma~\ref{lem:zero-root-criterion} gives
\(\ker\cB_{\omega,n,k}=\ker\cL_{n,k}\). A first generalized
vector for \(1\le k\le n\) requires \(P_n^k/Q'\in L^2\) orthogonal
to \(P_n^k\).
Write \(\sigma=2\omega/\kappa\).
If \(\sigma\notin(-M_n,b_n)\), the polynomial \(Q'\) has a strict
constant sign almost everywhere, including at the two limiting rates.
If the quotient is
not in \(L^2\), there is already a contradiction.  Otherwise
Cauchy--Schwarz makes the following integral finite, and its sign is
strict:
\[
 \int_{-1}^{1}\frac{|P_n^k|^2}{Q'}\,ds\ne0.
\]
This contradicts its necessary orthogonality to \(P_n^k\).
This argument does not assume bounded invertibility of multiplication
by \(Q'\) at a Rayleigh endpoint.

It remains to consider \(-M_n<\sigma<b_n\). Let \(a>0\) be
the largest zero of \(P_n''\).
The odd-profile geometry and interlacing give
\[
 U(a)=b_n,\qquad U(1)=-M_n,\qquad U'(s)<0\quad(a<s<1).
\]
Thus there is one \(r\in(a,1)\) with \(U(r)=\sigma\), and it is
a simple zero of \(Q'\).  All zeros of \(P_n''\) are real and in
\((-1,1)\); repeated Rolle separation shows that every zero of
\(P_n^{(k)}\), for \(k\geq2\), belongs to \([-a,a]\).
For \(k>2\), any such zero is strictly inside the extreme zeros
of \(P_n''\); a constant derivative has no zeros.  Therefore
\[
 P_n^k(r)=(-1)^k(1-r^2)^{k/2}P_n^{(k)}(r)\ne0.
\]
The quotient \(P_n^k/Q'\) has a
nonzero simple pole at \(r\) and is not in \(L^2\), again a
contradiction.

When \(k=1\) and \(\omega\ne0\), the same root satisfies
\(P_n'(r)=-\kappa\sigma/S_n\ne0\), so the same pole argument
applies.  A longer Jordan chain would contain a first generalized
vector, which has just been excluded.  For \(k>n\),
\(\ker\cL_{n,k}=\{0\}\), hence \(\ker\cB_{\omega,n,k}=\{0\}\)
and all its higher kernels are zero.  This proves every assertion.
\end{proof}

\begin{remark}[The exceptional zero mode]\label{rem:odd-rotation-zero}
At \(k=1,\ \omega=0\) the degree-one harmonic supplies a Jordan vector, since
\[
 \cB_{0,n,1}P_1^1
 =-i\sqrt{2n+1}\left(\frac1{\kappa_n}-\frac12\right)P_n^1\ne0,
 \qquad \cB_{0,n,1}P_n^1=0 .
\]

{Write \(B=\cB_{0,n,1}\), \(L=\cL_{n,1}\).
Since \(\ker B=\Span\{P_n^1\}\) by Lemma~\ref{lem:zero-root-criterion},
\(\ker B^2=\Span\{P_n^1,P_1^1\}\). If
\(Bz=\alpha P_1^1+\beta P_n^1\), then \(B^*L=-LB\) gives
\(\langle Bz,LP_1^1\rangle=-\langle z,LBP_1^1\rangle=0\).
The harmonics are orthogonal and \(L\) is strictly negative on
\(\Span\{P_1^1\}\), so \(\alpha=0\). Thus \(\ker B^3=\ker B^2\)
and the complete zero root space modulo \(\ker L\) contributes exactly
one negative direction.}
\end{remark}

\begin{proof}[Proof of Theorem~\ref{thm:internal-range-instability}]
{Set \(m=(n-1)/2\), so that \(L_n=m-2\).}

\noindent{\emph{Orders \(2\le k<n\).}}
Fix \(2\le k\le n-1\). Since \(\omega\in\Ran(\Psi_n')\), the
neutral-speed bound \eqref{eq:neutralSpeedScope} puts all neutral
speeds in \([-b_n,M_n]\). Lemma~\ref{lem:odd-k2-endpoint-exclusion}
excludes both endpoints. In the open interval,
Theorem~\ref{thm:complete-internal-classification} gives only the
removable harmonic at the travelling-frame eigenvalue zero and the
trapped modes, since rotation requires \(k=1\). By
Lemma~\ref{lem:odd-general-zero-index} the zero root has quotient index
zero. By Proposition~\ref{prop:odd-k2-signature-count} the nonzero
imaginary root contribution is exactly
\(N_{n,k}^{\leq0,\mathrm{trap}}(\omega)\).
{Using \eqref{eq:complexIndexFormula} and
\eqref{eq:odd-k2-trapped-upper-bound} gives}
\begin{equation}
 k_r^k+k_c^k
 =n-k-N_{n,k}^{\leq0,\mathrm{trap}}(\omega)
 \ge n-k-L_n .
 \label{eq:odd-general-internal-index-deficit}
\end{equation}
For \(k\le m+2\) the right side is at least one. For \(k\ge m+3\)
we show that there is no trapped mode. Indeed, for any \(a\in\mathcal A_n\),
strict Sonin monotonicity in \eqref{eq:odd-Sonin-identity} gives
\[
 \frac{|c_a|}{M_n}>\frac{|\Psi_n'(0)|}{M_n}
 =\frac{1}{m+1}\frac{\binom{2m}{m}}{4^m}
 \ge\frac{1}{2(m+1)\sqrt m}.
\]
The equality follows from the linear coefficient
\((-1)^m(2m+1)\binom{2m}{m}/4^m\) of \(P_{2m+1}\) and
\(P_n'(1)=\kappa_n/2\). For the last inequality, start at \(m=1\)
and use the successive ratio
\((2m+1)/(2m+2)\ge\sqrt{m/(m+1)}\) of the central binomial factors.
Now
\[
 k^2+1-4(m+1)\sqrt m
 \ge (m+3)^2+1-4(m+1)\sqrt m=(\sqrt m-1)^4+9>0 .
\]
By \eqref{eq:trapped-lower-rate} any resonance would require
\(|\omega|>M_n\), a contradiction. Hence
\eqref{eq:odd-general-internal-index-deficit} gives \(N_k=n-k\)
in this range. For any fixed \(2\le k<n\), the strong spectrum of
each pair is finite by Lemma~\ref{lem:strong-component-spectrum}.
Each eigenvalue fixes a single rate by \eqref{eq:trapped-reconstruction},
which proves the finite-exception assertion.

\noindent\emph{Order one.}
Let \(\mathcal D_{n,\omega}=\{s\in(-1,1):\Psi_n'(s)=\omega,\
\Psi_n''(s)=0\}\), as in the even-degree case.
Proposition~\ref{prop:odd-jet-geometry} gives
\(\#\mathcal D_{n,\omega}\le2\), including the two maxima at
\(\omega=b_n\). First assume \(\omega\ne0\).
By Lemma~\ref{lem:odd-general-zero-index} the zero root contributes
nothing after taking the quotient. The speed bound
\eqref{eq:neutralSpeedScope}, Theorem~\ref{thm:complete-internal-classification}
and Lemma~\ref{lem:odd-k2-endpoint-exclusion} leave only the trapped
lines and the rotational eigenspace at \(c=-\omega\).

For each interval \(I\) cut out by \(\mathcal D_{n,\omega}\), the
rotational stream function and vorticity are
\[
 \Phi_I=\one_I\sqrt p\,(\Psi_n'-\omega),\qquad
 \zeta_I=\Delta_1\Phi_I=\one_I\sqrt p\, Q'_{\omega,n},\qquad p=1-s^2.
\]
The two traces vanish at the interior cuts. As
\(Q'_{\omega,n}=2\omega-\kappa_n\Psi_n'\), we get
\(\cL_{n,1}\zeta_I=-(\kappa_n-2)\omega\,\one_I\sqrt p/\kappa_n\).
Integrating \((p^2\Psi_n'')'=-(\kappa_n-2)p\Psi_n'\) over \(I\)
gives \(\int_I p\Psi_n'\,\dd s=0\), since \(p^2\Psi_n''\) vanishes
at both ends. Disjointness therefore gives
\[
 \langle\cL_{n,1}\zeta_I,\zeta_J\rangle
 =-\delta_{IJ}\frac{2(\kappa_n-2)}{\kappa_n}\omega^2\int_I p\,\dd s .
\]
This form is negative definite, so Lemma~\ref{lem:definite-imaginary-mode}
excludes further generalized vectors. The rotational contribution
is \(1+\#\mathcal D_{n,\omega}\).

At \(\omega=0\), the zeros of \(P_n'\) are simple, so
\(\mathcal D_{n,0}=\varnothing\). No trapped resonance is possible
by \eqref{eq:trapped-reconstruction}. The rotational eigenline now
coincides with the degree-\(n\) kernel, and
Remark~\ref{rem:odd-rotation-zero} gives one direction in the quotient.
Thus in all cases Proposition~\ref{prop:odd-k2-signature-count} and
\eqref{eq:complexIndexFormula} give
\begin{equation}\label{eq:odd-order-one-count}
 N_1=n-2-\#\mathcal D_{n,\omega}
        -N_{n,1}^{\leq0,\mathrm{trap}}(\omega)
 \ge n-2-2-(m-2)=m-1 .
\end{equation}
In particular \(N_1(0)=n-2\). The shift \eqref{eq:spectralshift}
preserves all these counts.
\end{proof}

\begingroup
\begin{remark}
Ordering the internal pairs from the pole towards the equator, the
values \(c_a=-\Psi_n'(a)\) alternate in sign, starting with a positive
value after the global maximum of \(\Psi_n'\) is omitted
(Proposition~\ref{prop:odd-jet-geometry}). The resonance relation and
Corollary~\ref{cor:fixed-trapped-multiplicity} therefore bound the
number of trapped lines by \(\lceil L_n/2\rceil\) at negative rates
and \(\lfloor L_n/2\rfloor\) at positive rates. For \(n=9,\ k=7\),
this count alone gives \(N_7\ge1\), whereas
\eqref{eq:odd-internal-unstable-mode-range} gives \(N_7=2\) throughout
\([-M_9,b_9]\). For \(k\in\{n-2,n-1\}\),
Lemma~\ref{oddrev:starter} also locates growth in the sector \(E_k\)
throughout \(0\le\omega<\omega_k^+(n)\).
\end{remark}

\begingroup
\noindent The results for even and odd degrees now give instability in
each nonzero Fourier order below the jet degree throughout the
closed velocity range.

\begin{theorem}[Instability in every nonzero order below the jet degree]
\label{thm:all-orders-velocity}
Let \(n\ge4\) be an integer and let \(\omega\in\Ran U_n=[-M_n,b_n]\).
For every integer \(k\) with \(1\le |k|<n\), the linearized operator
in the \(k\)-th Fourier block has an eigenvalue with positive real part.
\end{theorem}
\par\endgroup
\begin{proof}
For positive orders the even-degree count in
Theorem~\ref{omega-in-Ran-Psinderivative} is positive since
\(\#\mathcal D_{n,\omega}\le1\) and \(n\ge4\). For odd degrees use
Theorem~\ref{thm:internal-range-instability}. Complex conjugation gives
the negative orders, and \eqref{eq:spectralshift} transfers the conclusion
to the laboratory frame.
\end{proof}
\par\endgroup

\section{The exact negative outer stability threshold for odd \texorpdfstring{\(n\)}{n}-jets}
\label{sec:odd-negative-threshold}
{Throughout this section \(n\ge5\) is odd. Since the range
\([-M_n,b_n]\) of \(\Psi_n'\) is asymmetric about zero, we cannot
deduce the negative threshold by the reflection argument of
Theorem~\ref{thm:globalNegativeThreshold}. A further difficulty is
that a trapped internal mode can occur even for \(\omega<-M_n\), as the
\hyperref[par:seven-trapped-outer]{seven-jet example} shows.}
Put \(\Omega_n^-=\kappa_nM_n/2\). {For rotation rates in \((-\Omega_n^-,-M_n)\), we use the behavior of the
velocity at its minimum, attained at both poles, to count exterior
contacts. We then compare the rotation rates of trapped modes
with the modal thresholds.} For \(\omega\le-\Omega_n^-\) the vorticity
gradient has one sign.
\subsection{The sharp lower-edge barrier}
\label{sec:lower-edge-barrier}

\begin{lemma}[Lower-edge barriers]
\label{lem:odd-Chebyshev-barrier}\label{lem:odd-velocity-barrier}
For odd \(m\ge1\), put \(u_m=\mathsf U_{m-1}/m\), {where
\(\mathsf U_{m-1}\) is the Chebyshev polynomial of the second kind,
given by \(\mathsf U_{m-1}(\cos\theta)=\sin(m\theta)/\sin\theta\)
for \(0<\theta<\pi\) and by continuity at the endpoints.} On \([-1,1]\),
\begin{equation}
 (1-s^2)|u_m'(s)|\le2(1-u_m(s)).
 \label{eq:odd-Chebyshev-barrier}
\end{equation}
For odd \(n\ge5\),
\begin{equation}
 (1-s^2)|\Psi_n''(s)|\le2(\Psi_n'(s)+M_n),
 \label{eq:odd-velocity-barrier}
\end{equation}
with strict inequality at each interior point.
\end{lemma}
\begin{proof}
The bound \eqref{eq:chebyshevAbsoluteBarrier} was proved for every
integer \(m\ge1\). It gives the first inequality since \(|u_m|\ge u_m\).
The expansion \eqref{eq:legendreConvexChebyshev}, valid for both
parities of \(n\), expresses \(P_n'/P_n'(1)\) as a convex combination of these odd-frequency
summands. Summing \eqref{eq:odd-Chebyshev-barrier} and restoring the
normalization gives \eqref{eq:odd-velocity-barrier}. The \(u_3\) coefficient
is positive, and for \(u_3=(4s^2-1)/3\) the first inequality reduces in
the interior to \(|s|\le1\), with strict inequality there.
\end{proof}

\begin{remark}[Comparison of the two barriers]
\label{rem:comparison-even-odd-edge-barriers}
Both \eqref{eq:sharpVelocityBarrier} and \eqref{eq:odd-velocity-barrier}
give \(p|D'|\le2D\) for \(D=|\Psi_n'+c|\) on the respective exterior
half-lines. The even upper edge occurs at one pole and the odd lower
edge at both. {At the odd upper edge, however,
\(D=b_n-\Psi_n'\) vanishes quadratically at \(s_*\) by
\eqref{eq:odd-differentiated-Legendre}, while \(p|D'|\) vanishes
only linearly there. Thus no bound \(p|D'|\le C D\) holds uniformly
as the exterior speed approaches this edge. Theorem~\ref{thm:midpoint}
uses a quadratic form at \(b_n\) instead.}
\end{remark}
\subsection{The global signed crossing count}
\label{sec:signed-crossing-count}
For \(c\geq M_n\) and \(-\Omega_n^-<\omega<-M_n\), we use the
notation of Subsection~\ref{subsec:variationalBranches} to write
the modified Rayleigh operator and its eigenvalues on the opposite
exterior half-line as
\begin{equation}
 \mathcal R_k(c,\omega)
 :=\Delta_k-\frac{\kappa_nc+2\omega}{\Psi_n'+c},\qquad
 \lambda_{1,k}(c,\omega)>\lambda_{2,k}(c,\omega)>\cdots.
 \label{eq:odd-modified-Rayleigh}
\end{equation}
{For \(c>M_n\) the operator domain is \(D(A_k)\).}
As in \eqref{eq:modifiedRayleighGeneral}, the contact level is
\(-\kappa_n\). {At \(c=M_n\) we take the Friedrichs realization
of \(-\mathcal R_k(M_n,\omega)\) with form domain \(\mathcal H_k\)
and then reverse its sign.} Put
\begin{equation}
 g_{j,k,-}(\omega):=\sup_{c\in[M_n,\infty)}
                       \lambda_{j,k}(c,\omega).
 \label{eq:g-minus-definition}
\end{equation}

\begin{lemma}[The negative outer variational family]
\label{lem:odd-outer-family}
Let $n\geq5$ be odd.
Every branch in \eqref{eq:odd-modified-Rayleigh} is simple and continuous
on \([M_n,\infty)\), and
\begin{equation}
 \lambda_{j,k}(c,\omega)\longrightarrow
 -(k+j-1)(k+j)-\kappa_n\quad(c\longrightarrow\infty),
 \label{eq:odd-large-c-limit}
\end{equation}
uniformly when \(\omega\) ranges over a compact interval.
The function \(g_{j,k,-}\) is continuous and nonincreasing in \(\omega\).
At the endpoint, \(\lambda_{j,k}(M_n,\omega)\) is strictly decreasing
in \(\omega\).
\end{lemma}
\begin{proof}
Put \(D=\Psi_n'+M_n\) and \(A_\omega=\kappa_nM_n+2\omega>0\). At both poles,
\begin{equation}
 \lim_{s\to\pm1}\frac{D(s)}{p(s)}=\frac{(\kappa_n-2)M_n}{8}>0 .
 \label{eq:odd-edge-D-over-p}
\end{equation}
Thus \(D/p\) extends to a positive continuous function. The endpoint
form of \(-\mathcal R_k\) adds \(A_\omega\int|\Phi|^2/D\) to the free
form, so its norm is equivalent to that of \(\mathcal H_k\).
The compact embedding into \(L^2\) gives compact resolvent. At each
pole the finite-energy solution is unique up to scale, so constancy
of the Wronskian gives simple eigenvalues.

Write $c=M_n+\varepsilon$, $\varepsilon\ge0$. The potentials
$(A_{\omega'}+\kappa_n\varepsilon)/(D+\varepsilon)$ converge pointwise
in the open interval as $(c,\omega')\to(M_n,\omega)$.
By \eqref{eq:odd-edge-D-over-p} they lie between zero and $C/p$
locally uniformly in the parameters, including the limit $A_\omega=0$
from above. Lemma~\ref{lem:dominated-modal-forms} therefore gives joint
continuity of each endpoint level. For \(c>M_n\) the potential varies in
\(L^\infty\), and
\[
 \|\mathcal R_k(c,\omega)-(\Delta_k-\kappa_n)\|
 \le(\kappa_nM_n+2|\omega|)/(c-M_n).
\]
This proves \eqref{eq:odd-large-c-limit}, locally uniformly in \(\omega\).
Adjoining \(c=\infty\) now gives continuity of the supremum. For
\(\omega_1<\omega_2\), min--max bounds the eigenvalue drop at each
finite \(c\ge M_n\) from below by \(2(\omega_2-\omega_1)/(c+b_n)>0\).
Taking suprema gives the claimed monotonicity.
\end{proof}

\begin{corollary}[Exclusion of the opposite endpoint]
\label{cor:opposite-endpoint-exclusion}
Let $n\geq5$ be odd and \(-\kappa_nM_n/2<\omega<-M_n\).  There is no neutral mode with
\(c=-b_n=\min\Ran(-\Psi_n')\).
\end{corollary}

\begin{proof}
Here \(h=\Psi_n'-b_n\le0\), \(c+\omega<0\), and \(A\ne0\), so
\(\Phi/h\in L^2\). Sum the weighted identity of
Lemma~\ref{lem:internal-weighted-equation} over the components of
\(\{h\ne0\}\). The same lemma gives vanishing boundary products at
the interior double zeros and the regular poles. All three terms are nonnegative, and
\(2(c+\omega)ph|G|^2\) is positive wherever \(hG\ne0\). Thus \(\Phi=0\).
\end{proof}

Proposition~\ref{prop:odd-k2-signature-count} gives the contribution
\(N_{n,k}^{\le0,\mathrm{trap}}\) of trapped modes to the index.
For exterior modes, the derivative of the Rayleigh eigenvalue at
a contact determines both the direction of crossing and the sign
of the energy. At the endpoint we use the right derivative.
\begin{lemma}[Strict transversality and signature of every outer contact]
\label{lem:negative-contact-transversality}
Let $n\geq5$ be odd.
Fix \(1\leq k\leq n-1\),
\(-\kappa_nM_n/2<\omega<-M_n\), and suppose
\[
  \lambda_{j,k}(c_0,\omega)=-\kappa_n
  \qquad\text{for some }c_0\geq M_n.
\]
Then the right derivative at \(c_0=M_n\), and the ordinary derivative when
\(c_0>M_n\), satisfy
\begin{equation}
  D_c^+\lambda_{j,k}(c_0,\omega)<0.
  \label{eq:negative-contact-derivative}
\end{equation}
Moreover, if \(\Phi_0\) is a real normalized contact eigenfunction and
\(\zeta_0=\Delta_k\Phi_0\), then
\begin{equation}
  \langle\cL_{n,k}\zeta_0,\zeta_0\rangle
  =\left(c_0+\frac{2\omega}{\kappa_n}\right)
  D_c^+\lambda_{j,k}(c_0,\omega)<0.
  \label{eq:negative-contact-signature}
\end{equation}
\end{lemma}

\begin{proof}
Put \(D=\Psi_n'+c_0\) and \(Q'=2\omega-\kappa_n\Psi_n'\). At \(c_0=M_n\)
use \(x=1\mp s\) at either pole. By \eqref{eq:odd-edge-D-over-p},
\(D=d_1x+O(x^2)\), \(d_1=(\kappa_n-2)M_n/4\). The finite-energy
Frobenius branch is \(\Phi_0=x^\rho(a_0+O(x))\), where
\[
 \rho^2=\frac{k^2}{4}+\frac{\kappa_nM_n+2\omega}{2d_1}
 >\frac{k^2}{4}.
\]
Consequently \(\Phi_0/D\in L^2\) at both poles, and the contact
equation \(\Delta_k\Phi_0=Q'\Phi_0/D\) gives strong admissibility.
Choose the signs of the normalized profiles \(\Phi_\varepsilon\) at
\(c=M_n+\varepsilon\) so that they converge to \(\Phi_0\) in \(L^2\)
and locally in \(C^1\), by compactness, simplicity and the interior
equation. Subtracting the two eigenvalue equations gives
\[
 \frac{\lambda_{j,k}(M_n+\varepsilon,\omega)-\lambda_{j,k}(M_n,\omega)}
      {\varepsilon}\langle\Phi_\varepsilon,\Phi_0\rangle
 =\int_{-1}^1\frac{Q'\Phi_\varepsilon\Phi_0}{D(D+\varepsilon)}\,\dd s .
\]
At each pole the potential is \((\kappa_nM_n+2\omega+\kappa_n\varepsilon)/
(D+\varepsilon)\) with positive limiting numerator.
On a sufficiently small cap at either pole this potential plus
\(\lambda_{j,k}(M_n+\varepsilon,\omega)\) is positive uniformly for
small \(\varepsilon\), since the eigenvalue remains bounded.
The comparison with \(p^{k/2}\) in the proof of
\eqref{eq:endpointUniformFrobeniusBound} therefore applies separately
at the two poles and gives \(|\Phi_\varepsilon|\le Cx^{k/2}\).
The integrand is dominated by
\(Cx^{\rho+k/2-2}\), which is integrable since \(\rho+k/2>1\).
Thus \(D_c^+{\lambda_{j,k}(c_0,\omega)}=\int Q'|\Phi_0|^2/D^2\), also the ordinary
Feynman--Hellmann formula for \(c_0>M_n\).

\begingroup
To determine the sign of the derivative, multiply
$\Delta_k\Phi_0=Q'\Phi_0/D$ by $\Phi_0/D$ on $[-1+\delta,1-\delta]$,
since $\Phi_0/D$ need not belong to $\mathcal H_k$ at a singular endpoint.
With $w=\Phi_0/\sqrt D$ the two factors in the derivative term are
\[
 \Phi_0'=\sqrt D\left(w'+\frac{D'}{2D}w\right),\qquad
 (\Phi_0/D)'=\frac1{\sqrt D}\left(w'-\frac{D'}{2D}w\right).
\]
As $\Phi_0$ is real, their product is
$|w'|^2-(D'/2D)^2|w|^2$. Integrating by parts and then letting
$\delta\downarrow0$ gives
\endgroup{}
\[
 D_c^+{\lambda_{j,k}(c_0,\omega)}=-\int_{-1}^1
 \left[p|w'|^2+\left(\frac{k^2}{p}-\frac{p|D'|^2}{4D^2}\right)|w|^2\right]\dd s .
\]
At each singular pole the boundary product is \(O(x^{2\rho-1})\) and the
densities are \(O(x^{2\rho-2})\). At a regular pole the usual
\(x^{k/2}\) branch suffices. By \eqref{eq:odd-velocity-barrier},
\(p|D'|<2D\) throughout the interior, so the integral is strictly
positive even for \(k=1\). Finally
\(\cL_{n,k}\zeta_0=(c_0+2\omega/\kappa_n)\Phi_0/D\).
Pairing with \(\zeta_0=\Delta_k\Phi_0\) proves
\eqref{eq:negative-contact-signature} since \(c_0+2\omega/\kappa_n>0\).
\end{proof}

\begin{theorem}[Global signed crossing-count theorem]
\label{thm:signed-crossing-count}
Let \(n\geq5\) be odd,
\(1\leq k\leq n-1\), and
\(-\kappa_nM_n/2<\omega<-M_n\).  For each \(j\geq1\), define
\[
  \mathcal C_{j,k}(\omega)
  :=\{c\in[M_n,\infty):
  \lambda_{j,k}(c,\omega)=-\kappa_n\}.
\]
Then the following statements hold.

\begin{enumerate}
\item Every set \(\mathcal C_{j,k}(\omega)\) contains at most one point.
It is nonempty exactly when \(g_{j,k,-}(\omega)\ge-\kappa_n\).
Moreover,
\[
 \operatorname{sgn}\bigl(g_{j,k,-}(\omega)+\kappa_n\bigr)
 =\operatorname{sgn}\bigl(\lambda_{j,k}(M_n,\omega)+\kappa_n\bigr).
\]

\item {Every outer contact at speed \(c_0\), including an endpoint
contact, gives the nonzero purely imaginary eigenvalue
\[
 \nu_0=-ik\left(c_0+\frac{2\omega}{\kappa_n}\right).
\]
Its full generalized eigenspace in this Fourier block is a single
line of strictly negative energy.}

\item All outer contacts and all trapped paired-layer root spaces,
including possible zero-signature trapped eigenlines, are accounted for by the
exact identity
\begin{equation}
  k_i^{\leq0,k}
  =K_{n,k}^{\mathrm{out}}(\omega)
  +N_{n,k}^{\leq0,\mathrm{trap}}(\omega),
  \label{eq:complete-signed-count}
\end{equation}
where
\begin{equation}
  K_{n,k}^{\mathrm{out}}(\omega)
  :=\#\left\{1\leq j\leq n-k:
  g_{j,k,-}(\omega)\geq-\kappa_n\right\}.
  \label{eq:outer-contact-count}
\end{equation}

\item The generalized zero-eigenspace contributes no quotient index:
\begin{equation}
  k_0^{\leq0,k}=0.
  \label{eq:zero-index-vanishes}
\end{equation}
Consequently,
\begin{equation}
  k_r^k+k_c^k
  =n-k-K_{n,k}^{\mathrm{out}}(\omega)
  -N_{n,k}^{\leq0,\mathrm{trap}}(\omega).
  \label{eq:exact-unstable-count}
\end{equation}
\end{enumerate}
\end{theorem}

\begin{proof}
Put \(F(c)=\lambda_{j,k}(c,\omega)+\kappa_n\). It is continuous
with a strictly negative limit at infinity by Lemma~\ref{lem:odd-outer-family}.
Every interior zero crosses downward, and at an endpoint zero the right
derivative is negative, by Lemma~\ref{lem:negative-contact-transversality}.
Thus a branch that is negative at any speed stays negative at all later
speeds, since a first zero reached from below would have nonnegative
left derivative. If \(F(M_n)>0\) there is exactly one interior zero.
If \(F(M_n)=0\) this is the sole contact, and if \(F(M_n)<0\) the
negative tail limit and continuity give \(\sup F<0\).
This proves the first assertion. For \(c\ge M_n\),
\((\kappa_nc+2\omega)/(\Psi_n'+c)\) is bounded below by the positive
constant \((\kappa_nc+2\omega)/(c+b_n)\). If \(j>n-k\), the free level
\(-(k+j-1)(k+j)\) is at most \(-\kappa_n\). Min--max makes the
corresponding Rayleigh level strictly smaller, giving the cutoff in
\eqref{eq:outer-contact-count}.

Each contact has a simple eigenline with negative energy by
\eqref{eq:negative-contact-signature}, hence is semisimple by
Lemma~\ref{lem:definite-imaginary-mode}. The identity
\(\cB_{\omega,n,k}^*\cL_{n,k}=-\cL_{n,k}\cB_{\omega,n,k}\) makes
eigenlines of distinct imaginary eigenvalues \(\cL_{n,k}\)-orthogonal.
By \eqref{eq:neutralSpeedScope}, Corollary~\ref{cor:opposite-endpoint-exclusion}
and Theorem~\ref{thm:complete-internal-classification}, the other nonzero
neutral root spaces are precisely the trapped lines of
Proposition~\ref{prop:odd-k2-signature-count}. The \(k=1\) rotational
speed \(c=-\omega\) already occurs among the exterior contacts.
Summing the nonpositive indices gives \eqref{eq:complete-signed-count}.
Since \(\omega<0\), Lemma~\ref{lem:odd-general-zero-index} gives
\eqref{eq:zero-index-vanishes}, and \eqref{eq:complexIndexFormula}
then gives \eqref{eq:exact-unstable-count}.
\end{proof}

{The crossing count reduces the determination of each modal
threshold to an endpoint calculation. We seek the rate at which
the terminal eigenvalue \(\lambda_{n-k,k}(M_n,\omega)\) reaches
\(-\kappa_n\) as \(\omega\) decreases from \(-M_n\) toward
\(-\Omega_n^-\).}
\begin{proposition}[Existence and endpoint characterization of the critical rates]
\label{prop:odd-threshold-existence}
Let $n\geq5$ be odd.
For \(1\leq k\leq n-1\), there is a unique
\(\omega_k^-(n)\in(-\Omega_n^-,-M_n)\) such that
\begin{equation}
 \lambda_{n-k,k}(M_n,\omega_k^-(n))=-\kappa_n.
 \label{eq:odd-threshold-endpoint}
\end{equation}
It is also the unique solution of
\(g_{n-k,k,-}(\omega)=-\kappa_n\).  Consequently, by the negative generalized inverse in
{Subsection~\ref{intro:threshold-equivalence},}
\begin{equation}
 \omega_k^-(n):=g_{n-k,k,-}^{-1}(-\kappa_n),\qquad
 \omega_{\mathrm{cr}}^-(n):=\min_{1\leq k\leq n-1}\omega_k^-(n),
 \label{eq:odd-negative-critical-rate}
\end{equation}
and
\begin{equation}
 \begin{cases}
 g_{n-k,k,-}(\omega)\geq-\kappa_n,&-\Omega_n^-<\omega\leq\omega_k^-(n),\\
 g_{n-k,k,-}(\omega)<-\kappa_n,&\omega_k^-(n)<\omega<-M_n.
 \end{cases}
 \label{eq:odd-threshold-signs}
\end{equation}
\end{proposition}
\begin{proof}
At \(\omega=-\Omega_n^-\), the endpoint numerator vanishes and the
endpoint form is exactly that of \(\Delta_k\).  Hence
\[
 \lambda_{n-k,k}(M_n,-\Omega_n^-)=-n(n-1)>-\kappa_n.
\]
The monotone form argument in Lemma~\ref{lem:odd-outer-family} also
gives continuity as \(A_\omega\downarrow0\).

At \(\omega=-M_n\), the speed \(c=M_n=-\omega\) is the
rotational endpoint, with \(\Psi_n'+M_n>0\) in the interior and
\(\Psi_n'+M_n\ge Cp\) by \eqref{eq:odd-edge-D-over-p}.
Lemma~\ref{lem:rotational-endpoint-signs} gives
\(\lambda_{1,k}(M_n,-M_n)<-\kappa_n\) for \(k\ge2\).
For \(k=1\) only the first label has equality, while the terminal
label is \(n-1>1\). Thus the terminal endpoint value is strictly
below \(-\kappa_n\) for every \(1\le k<n\).

Continuity and strict decrease in \(\omega\) give the unique root of
\eqref{eq:odd-threshold-endpoint}. The sign identity in
Theorem~\ref{thm:signed-crossing-count} transfers the endpoint signs
to \(g_{n-k,k,-}+\kappa_n\), proving \eqref{eq:odd-negative-critical-rate}
and \eqref{eq:odd-threshold-signs}.
\end{proof}

The absence of a terminal contact does not by itself imply
instability. A trapped mode of negative energy could combine
with the exterior modes {to exhaust the negative index of the Fourier block.}
We first exclude trapping in the highest order below the jet
degree. We then show that every trapped rate lies strictly above
the threshold for that order. Together, these facts allow us to
choose a block with an index deficit at each rate in the negative
outer interval above the global threshold.
\subsection{Exclusion and separation of trapped modes}
\label{sec:trapped-separation}
Let \(\mathcal A_n^+\) denote the set of positive critical points
corresponding to paired internal levels with \(c_a>0\). To bound
the magnitude of the negative rotation rates that admit trapped modes, set
\[
  d_n^*:=\max\bigl(\{c_a:a\in\mathcal A_n^+\}\cup\{0\}\bigr),
  \qquad
  C_n:=\frac{5\kappa_n+6}{16}.
\]
For a trapped mode at a negative rotation rate \(\omega\),
the strong-domain classification gives
\begin{equation*}
  c_a>0,
  \qquad
  \mu=-2(\omega+c_a),
  \qquad
  0<\mu<\frac58(\kappa_n-2)c_a.
\end{equation*}
Consequently,
\begin{equation}
  \omega>-C_nc_a\geq-C_nd_n^*.
  \label{eq:trapped-rate-bound}
\end{equation}

\begingroup
More generally, for either sign of rotation and any \(1\le k<n\),
\eqref{eq:trapped-reconstruction} and \eqref{eq:strong-cutoff} give
\[
 \omega=-\sgn(c_a)(|c_a|+\mu/2),\qquad
 |c_a|<|\omega|<C_n|c_a|.
\]
Lemma~\ref{aoStr:high-exclusions} also uses this bound for \(k=1\).
For \(k\ge2\), combining the lower bound on component eigenvalues
with the strong cutoff excludes trapping at sufficiently high
orders, independently of the rotation rate.

\begin{lemma}[Exclusion of trapping at high Fourier orders]
\label{lem:no-highest-trapped-mode}
Let \(n\ge5\) be odd and \(2\le k<n\). If
\(8k^2\ge5\kappa_n-2\), there is no trapped mode for any
\(\omega\in\mathbb R\). In particular, the order \(k=n-1\) is
free of trapped modes for every odd \(n\ge5\).
\end{lemma}
\begin{proof}
The hypothesis is equivalent to \(k^2-1\ge5(\kappa_n-2)/8\).
At any paired layer, Lemma~\ref{lem:trapped-lower} then gives
\[
 \mu\ge(k^2-1)|c_a|\ge\tfrac58(\kappa_n-2)|c_a|,
\]
contradicting the strict cutoff \eqref{eq:strong-cutoff}.
For \(k=n-1\) we have
\(8(n-1)^2-5\kappa_n+2=3n^2-21n+10>0\) when \(n\ge7\).
For \(n=5\) there is no internal pair by \eqref{eq:odd-paired-layer-count}.
\end{proof}
In each of these orders, the absence of trapped modes reduces
\eqref{eq:odd-general-internal-index-deficit} to \(N_k=n-k\)
throughout \([-M_n,b_n]\).
\par\endgroup

{For \(\omega_{\rm cr}^-(n)<\omega\le\omega_{n-1}^-(n)\),
we choose a Fourier order that minimizes the negative modal
threshold. This choice works because every trapped rate lies
strictly above \(\omega_{n-1}^-(n)\), as we now prove.}
\begin{lemma}[Separation of all trapped rates from the highest-mode threshold]
\label{lem:rate-separation}
For every odd \(n\geq5\),
\begin{equation}
  \omega_{n-1}^-(n)<-C_nd_n^*.
  \label{eq:rate-separation}
\end{equation}
In particular, if \(\omega\leq\omega_{n-1}^-(n)\), then no Fourier block
contains a trapped paired-layer mode.
\end{lemma}

\begin{proof}
\begingroup
Put \(\widehat\omega=-\kappa_nM_n/2+n(M_n+b_n)\). Since \(b_n<M_n\),
\[
 -\Omega_n^-<\widehat\omega
 =-\tfrac12 n(n-3)M_n-n(M_n-b_n)
 <-\tfrac12 n(n-3)M_n<-M_n .
\]
By Proposition~\ref{prop:odd-threshold-existence}, the threshold for
\(k=n-1\) is the unique root of the strictly decreasing endpoint
eigenvalue \(\lambda_{1,n-1}(M_n,\omega)+\kappa_n\).
It suffices to test that eigenvalue at \(\widehat\omega\).
Write \(D=M_n+\Psi_n'\), and use the form domain
\(\mathcal H_{n-1}\) from Lemma~\ref{lem:odd-outer-family}.
{Let \(\mathfrak q\) be the quadratic form of
\(-\mathcal R_{n-1}(M_n,\widehat\omega)-\kappa_n\).
Since \(\kappa_n=n(n-1)+2n\), for every \(\Phi\in\mathcal H_{n-1}\)
we have
\[
 \mathfrak q[\Phi]=\mathcal E_{n-1}[\Phi]-n(n-1)\|\Phi\|_2^2
 +2n\int_{-1}^1\frac{b_n-\Psi_n'}{M_n+\Psi_n'}|\Phi|^2\,\dd s .
\]
The difference of the first two terms is nonnegative by the lowest
free eigenvalue. The integral} is positive for \(\Phi\ne0\), since \(D>0\) in the interior
and the nonconstant polynomial \(\Psi_n'\) attains \(b_n\) only on a
finite set. Testing the top endpoint eigenfunction gives
\(\lambda_{1,n-1}(M_n,\widehat\omega)<-\kappa_n\). Strict monotonicity
therefore yields
\begin{equation}
 \omega_{n-1}^-(n)<\widehat\omega
 =-\frac{\kappa_nM_n-2n(M_n+b_n)}2
 <-\frac{n(n-3)}2M_n.
 \label{eq:highest-threshold-bound}
\end{equation}
\endgroup
{Every internal pair lies closer to the equator than the
maximizer \(s_*\). Thus Proposition~\ref{prop:odd-jet-geometry}
gives \(d_n^*\le b_n\le M_n/2\), also when the set of positive
paired levels is empty. Since
\[
 \frac{n(n-3)}2-\frac{C_n}2
   =\frac{11n^2-53n-6}{32}>0\qquad(n\ge5),
\]
\eqref{eq:highest-threshold-bound} implies
\(\omega_{n-1}^-(n)<-C_n M_n/2\le-C_nd_n^*\).
The last assertion follows from \eqref{eq:trapped-rate-bound}.}
\end{proof}

\subsection{Instability in the negative outer range and spectral stability}
\label{sec:negative-outer-instability-proof}

\begin{theorem}[Instability in the complete negative outer interval]
\label{thm:global-negative-instability}
Let \(n\geq5\) be odd.  Then the odd \(n\)-jet is
linearly unstable in the full perturbation space whenever
\[
  \omega\in
  \bigl(\omega_{\mathrm{cr}}^-(n),
  (\Psi_n')_{\min}\bigr)
  =\bigl(\omega_{\mathrm{cr}}^-(n),-M_n\bigr).
\]
It suffices at every such rotation rate to use one Fourier block.
\end{theorem}

\begin{proof}[Proof of Theorem~\ref{thm:global-negative-instability}]
\begingroup
Choose a minimizing order \(k_*\), and select
\[
 k=\begin{cases}
       n-1,&\omega_{n-1}^-(n)<\omega<-M_n,\\
       k_*,&\omega_{\rm cr}^-(n)<\omega\le\omega_{n-1}^-(n).
    \end{cases}
\]
The chosen block is free of trapped modes: the first row uses
Lemma~\ref{lem:no-highest-trapped-mode}, the second
Lemma~\ref{lem:rate-separation}, including its right endpoint. In
both rows \(\omega>\omega_k^-(n)\), so the terminal label is absent
by \eqref{eq:odd-threshold-signs}. Therefore
\(K_{n,k}^{\mathrm{out}}\le n-k-1\), and \eqref{eq:exact-unstable-count}
gives \(k_r^k+k_c^k\ge1\). A growing mode of this block is a growing
mode of the full jet.
\endgroup
\end{proof}

\begin{theorem}[Spectral stability below the negative critical rate]
\label{thm:global-negative-stability}
Let \(n\geq5\) be odd.  Then the odd \(n\)-jet is spectrally stable in
the full perturbation space whenever
\[
 \omega\leq\omega_{\mathrm{cr}}^-(n).
\]
Equivalently, the spectrum of the linearized Euler operator is contained
in the imaginary axis.
\end{theorem}

\begin{proof}[Proof of Theorem~\ref{thm:global-negative-stability}]
\begingroup
Let \(-\Omega_n^-<\omega\le\omega_{\rm cr}^-(n)\) and \(1\le k<n\).
Since \(\omega\le\omega_k^-(n)\), \eqref{eq:odd-threshold-signs}
gives \(g_{n-k,k,-}(\omega)\ge-\kappa_n\). The branches decrease
with their label, so every label \(1\le j\le n-k\) meets this level
by Theorem~\ref{thm:signed-crossing-count}. Thus
\(K_{n,k}^{\mathrm{out}}=n-k\), including at equality. Equation
\eqref{eq:exact-unstable-count} becomes
\[
 k_r^k+k_c^k+N_{n,k}^{\le0,\mathrm{trap}}(\omega)=0 .
\]
All three terms vanish. For \(k\ge n\) the negative index is already
zero by \eqref{eq:complexIndexFormula}. The block symmetry
\(\nu\mapsto-\overline\nu\), obtained by conjugating the real
coefficients in \(\cB_{\omega,n,k}=-ikQ_{\omega,n}'\cL_{n,k}\),
then excludes eigenvalues in both open half-planes.

For \(\omega\le-\Omega_n^-\), \(Q_{\omega,n}'=2\omega-\kappa_n\Psi_n'<0\)
almost everywhere, including at the limiting rate. For a nonreal
speed, divide \eqref{eq:generalRayleighEquation} by \(\Psi_n'+c\),
multiply by \(\overline\Phi\), and take the imaginary part after integration:
\[
 \Im c\int_{-1}^1\frac{Q_{\omega,n}'|\Phi|^2}{|\Psi_n'+c|^2}\,\dd s=0,
\]
which excludes every nonzero profile. Thus all positive blocks have
no off-axis eigenvalue in either range. Lemma~\ref{lem:full-modal-spectrum}
gives the same conclusion for the full generator in each frame.
\endgroup
\end{proof}

\paragraph{The negative phase diagram and the parity obstruction.}
Theorems~\ref{thm:internal-range-instability},
\ref{thm:global-negative-instability}, and
\ref{thm:global-negative-stability} give the following classification.
\[
 \begin{array}{c|c}
 \text{rotation interval}&\text{spectral conclusion}\\ \hline
 (-\infty,\omega_{\mathrm{cr}}^-(n)]&\text{spectrally stable},\\
 (\omega_{\mathrm{cr}}^-(n),-M_n)&\text{linearly unstable},\\
 \left[-M_n,b_n\right]&{\text{unstable in each order }1\le |k|<n.}
 \end{array}
\]
For odd degrees the lower edge occurs at the poles, whereas the upper
edge \(b_n\) occurs at two interior latitudes. {For positive rotation, we turn in Section~\ref{sec:odd-positive-outer}
to the count of neutral modes in the sector of even harmonic degrees.
Lemma~\ref{oddrev:starter} gives growth through \(B_n=n(n-1)b_n/2\).
Above \(B_n\) and below the threshold of a given order,
Lemma~\ref{aoStr:high-exclusions} leaves only regular exterior
contacts to consider. Choosing the order as in
Subsection~\ref{r3p:assembly} then gives growth up to, but excluding,
the global threshold.}

\section{The positive stability threshold for odd jets}
\label{sec:odd-positive-outer}
\subsection[The positive threshold and the choice of Fourier order]{The positive threshold and the choice of Fourier order}
\label{r3p:thresholds}
{Throughout this section \(n\ge5\) is odd, except in the
final proof of Theorem~\ref{thm:all-integer-global-threshold} and
the nonlinear conclusion, where \(n\ge4\) is arbitrary.
To prove stability on the full space \eqref{eq:fullspace}, we
must control every Fourier block. To prove instability, it suffices
to find a growing mode in a single block, which may depend on the
rotation rate.}
Write $U=\Psi_n'$, $p=1-s^2$,
$\kappa=\kappa_n=n(n+1)$, $S_n=\sqrt{2n+1}$, $b=b_n=\max U$ and
$M=M_n=-\min U=S_n/2$. The extrema are described in Proposition~\ref{prop:odd-jet-geometry}. {Throughout this section, \(c=-c_{\rm phys}\), where
\(c_{\rm phys}\) is the laboratory phase speed. On the positive
exterior branch,
\[
 \begin{aligned}
 c_{\rm phys}&=-c,\qquad c>b_n,\\
 \lambda_{\rm lab}&=ikc,\qquad
 \nu_{\rm tr}=ik\left(c-\frac{2\omega}{\kappa_n}\right),\\
 \widehat\lambda_{j,k}(c,\omega)&=\lambda_{j,k}(-c,\omega).
 \end{aligned}
\]
Thus \(c=|c_{\rm phys}|\) is the coordinate \(x\) of Step~5 in
Subsection~\ref{intro:strategy} and Figure~\ref{fig:oddInstabilityMechanisms}.
The hat indicates the change of speed variable and leaves the full
Sturm label \(j\) unchanged. For the edge estimates in
Subsection~\ref{ind:core}, we write
\[
 c=b(1+r),\qquad r=\frac{c-b}{b},\qquad
 \omega=B_n+bh,\qquad B_n=\frac{n(n-1)}{2}\,b .
\]
In these coordinates, \(r>0\) describes the exterior branch,
\(r=0\) the velocity maximum, and \(h=0\) the rate \(B_n\),
at which \(\kappa b-2B_n=2nb\).
In the fixed-speed formulas of Subsection~\ref{intro:threshold-equivalence}
and Appendix~\ref{app:numerical-thresholds}, the letter \(r\) denotes
the speed magnitude itself. The operator defining
\(\widehat\lambda_{j,k}\) is}
\begin{equation}\label{aoStr:modified}
 {\Phi\longmapsto\Delta_k\Phi-\frac{\kappa c-2\omega}{c-U}\Phi,
 \qquad c>b,\quad \Phi\in D(A_k).}
\end{equation}
{At \(c=b\) we use the one-sided limit of the Friedrichs
eigenvalues. Attainment of the neutral level in this limit need
not produce a neutral mode in the Euler domain. The positive level function of
Subsection~\ref{intro:threshold-equivalence} takes the form}
\begin{equation}\label{aoStr:g}
 \omega_R^+=\frac{\kappa_nb_n}{2},\quad
 g_{j,k,+}(\omega)=\sup_{c\ge b_n}\widehat\lambda_{j,k}(c,\omega),
 \qquad 0\le\omega\le\omega_R^+.
\end{equation}
{For \(1\le k<n\) the modal and global thresholds are given by}
\begin{equation}\label{aoStr:threshold-def}
 \omega_k^+(n)=\inf\{\omega\in[b_n,\omega_R^+]:
              g_{n-k,k,+}(\omega)\ge-\kappa_n\},\qquad
 \omega_{\rm cr}^+(n)=\max_{1\le k<n}\omega_k^+(n).
\end{equation}
\begin{theorem}[Positive stability threshold for odd degrees at least five]
\label{ao:global-theorem}
For every odd integer $n\ge5$, the rotating Legendre jet has an
exponentially growing perturbation if
$0\le\omega<\omega_{\rm cr}^+(n)$, and is spectrally stable in
$L^2_0(\mathbb S^2)$ if $\omega\ge\omega_{\rm cr}^+(n)$.
In particular, equality belongs to the stable side.
\end{theorem}

{At the threshold the conclusion concerns spectral stability.
Theorem~\ref{thm:odd-positive-critical-end-bifurcation} describes
the corresponding Jordan chain.} We normalize $\phi_{\ell,k}$ in $L^2(-1,1)$ as in
Section~\ref{sec:r3-hamiltonian}. On the northern hemisphere we multiply the restriction by
$\sqrt{2}$ to restore unit norm and preserve the normalized
expectations.

\paragraph{Two uses of the index formula.}
{Fix \(1\le k<n\). The threshold \(\omega_k^+\) is determined
by the terminal Sturm label \(n-k\). For stability we need a lower bound on the center contribution
to the index. For instability we need an upper bound.

\smallskip
\noindent\emph{A lower bound for stability.}
Let \(\omega_k^+<\omega<\omega_R^+\). For every \(1\le j\le n-k\),
the set \(\{c>b:\widehat\lambda_{j,k}(c,\omega)>-\kappa\}\)
has a rightmost boundary point. Each such exit contributes at least
one negative direction, even if the crossing is degenerate.
Together the \(n-k\) exits exhaust the negative index of the full
block. At equality \(\omega=\omega_k^+\), an isolated off-axis
eigenvalue would persist at slightly higher rates by continuity
of its Riesz projection. For \(\omega\ge\omega_R^+\) the vorticity
gradient has one sign. These arguments give
Theorem~\ref{aoStr:stable} without assuming semisimplicity at the
threshold.

\smallskip
\noindent\emph{An upper bound for instability.}
For \(0\le\omega<\omega_k^+\) the terminal branch has no contact
at any \(c>b\). This observation alone does not settle the index count. A lower
branch could meet the neutral level several times, and even one
multiple contact could account for several negative directions.
We therefore restrict the problem to the reducing sector
\(E_k=E_{n,k}\) of even harmonic degrees. It contains the
terminal harmonic of degree \(n-1\) and omits the degree-\(n\)
kernel of the energy form. In this sector the index identity reads
\[
 d=\left\lceil\frac{n-k}{2}\right\rceil,\qquad
 U_E+C_E=d
 \quad\text{by Lemma~\ref{r3p:restricted-index}},
\]
where \(U_E\) counts growing eigenvalues with algebraic multiplicity
and \(C_E\) is the center contribution. Our goal is \(C_E\le d-1\).
When \(d=1\), we must rule out every contribution to \(C_E\).
For larger \(d\), once nonregular modes have been excluded, it
suffices to bound the total contribution of each of the \(d-1\)
lower labels by one negative direction.

\paragraph{From a fixed rate to the whole interval.}
Write \(\Omega=\omega_{\rm cr}^+(n)\). A local expansion at a collision of two imaginary eigenvalues
describes growth just below a modal threshold. To cover the
entire interval \([0,\Omega)\), we proceed in three steps.
\begin{enumerate}[label=\textup{(\roman*)},leftmargin=2.5em]
\item \emph{Start at zero.} For \(k=n-2,n-1\) we have \(d=1\).
In each of these sectors there is exactly one simple growing eigenvalue
for \(0\le\omega<\omega_k^+\). The sign of the mean of \(U\) against
the squared terminal harmonic selects an order \(k_0\) for which
\(\omega_{k_0}^+>B_n\) (Lemma~\ref{oddrev:starter}).
\item \emph{Test for growth at a fixed rate.} For \(B_n\le\omega<\Omega\)
we seek \(k\) with \(\omega<\omega_k^+\) for which Lemma~\ref{oddrev:starter} applies or \eqref{eq:far} holds. In the latter case
Theorem~\ref{thm:midpoint} gives \(C_E\le d-1\) by testing
one quadratic form at the velocity maximum.
\item \emph{Choose the orders.} For \(n\ge7\) we prove
\(\omega_2^+<\omega_3^+\), so order two cannot maximize the
threshold. For \(n\ge19\) we use order four until the growth
estimates for all maximizing orders apply. We combine the
intervals in Subsection~\ref{r3p:assembly}.
\end{enumerate}
\par}
{\par\medskip
{\noindent\textbf{How to compare thresholds.}
Only the terminal label enters the comparison. In \(E_k\) the
largest of the \(d\) free degrees below \(n\) is \(n-1\).
It has label \(d\) in the sector and label \(n-k\) in the full
block. Since the simple Sturm eigenvalues retain their latitude
parities under continuation, the two labels identify the same
branch throughout.}

To see what is needed for a comparison, write \(A_k=-\Delta_k\) and
{\(K=((\kappa-A_k)|_{E_k})^{-1}\)}. The degree \(n\) is absent, so
this inverse is bounded. {Proposition~\ref{prop:odd-equivalent-thresholds}
gives}
\[
  {Y_k(t)=\sup\sigma(U+tK),\qquad
  W_k(t)=\frac{\kappa Y_k(t)-t}{2},\qquad
  \omega_k^+=\min_{t\ge0} W_k(t).}
\]
{For a trial rate \(b<\omega<\kappa b/2\), take
\(c\ge b\) and set \(t=\kappa c-2\omega\). Then
\[
       W_k(t)-\omega=\frac{\kappa}{2}\bigl(Y_k(t)-c\bigr).
\]
For an upper bound, one speed \(c>b\) with \(Y_k(t)<c\)
suffices to prove \(\omega_k^+<\omega\). For a lower bound,
the inequality \(Y_k(t)>c\) for every \(c\ge b\) implies
\(\omega_k^+>\omega\). Indeed, if \(W_k(t_*)\le\omega\) at a minimizer,
then \(c_*=(2\omega+t_*)/\kappa\ge Y_k(t_*)\ge b\), contradicting
the test at \(c_*\). This argument uses the bounded operator
\(U+tK\) even at \(c=b\).}

{For \(n\ge7\) we use a single regular speed for the
upper bound in order two. For the lower bound in order three, we
choose a unit vector \(\eta\) so that
\[
 \langle (U+(\kappa b-2\omega)K)\eta,\eta\rangle>b,\qquad
 \kappa\langle K\eta,\eta\rangle>1 .
\]
The expectation of \(U+(\kappa c-2\omega)K-cI\) is then positive at
\(b\) and strictly increasing in \(c\). For \(n\ge19\) another trial
vector gives the lower bound in order four.}

\smallskip
{\noindent\textbf{How to count the lower labels.}
Now fix a rate \(B_n\le\omega<\omega_k^+\). We have
\(B_n>C_nb\), where \(C_n=(5\kappa+6)/16\). Thus
Lemma~\ref{aoStr:high-exclusions} leaves only regular exterior
contacts in \(E_k\). A terminal contact would contradict the minimum formula by
giving \(W_k(t)=\omega<\min W_k\). It remains to bound \(C_E\)
by controlling the lower labels at \emph{every} regular
exterior speed.}

{Suppose now that some \(T\) satisfies \eqref{eq:far}
for this order and rate. In the proof of Theorem~\ref{thm:midpoint}, we assume that a
contact has nonnegative energy and decompose its vector into a
component along the degree-\((n-1)\) harmonic \(e\) and one
orthogonal to it. These components yield an upper bound}
on the distance to the edge. Up to that distance, the exterior form is nonnegative on
\(e^\perp\). The contact vector has a nonzero component along \(e\),
so together with the orthogonal complement it spans the sector.
Since this vector lies in the kernel, the form must be nonnegative on
the whole sector, contradicting \(\omega<\omega_k^+\).
The remaining contacts have negative energy, and their simple
crossings all have the same direction. Each lower label thus
contributes at most once, giving \(U_E\ge1\).

\smallskip
{\noindent\textbf{Example of a change of order.}
For \(n=19\) the starting order is \(18\). At \(\omega=B_{19}\)
we can pass to order four. Its eligible even degrees are
\(4,6,\ldots,18\), corresponding to full labels \(1,3,\ldots,15\).
The terminal label is therefore \(15\) in the full block and \(8\)
in the sector. The seven lower labels together contribute at most
seven directions on \([B_{19},\omega_4^+)\) by the criterion used
in Proposition~\ref{v21:large}. That proposition also gives
\[
 B_{19}< B_{19}+\tfrac75 b\,19^{2/3}<\omega_4^+\le\Omega .
\]
The strict middle inequality ensures that the two growth
intervals overlap. At \(B_{19}+\tfrac75 b\,19^{2/3}\), order
four still gives growth and the estimate for any maximizing
order already applies, even if that order is three.}

For the interval argument in Subsection~\ref{r3p:assembly},
\(U_E\ge1\) suffices. In specified ranges,
Appendix~\ref{int:counts} also establishes the existence of the
lower contacts and hence the exact count \(U_E=1\).
Appendix~\ref{r3p:modal-onset-appendix} determines the local growth
law and the Jordan chain at a modal threshold. The interval proof is independent of the local
expansion and the numerical comparisons in
Appendix~\ref{app:numerical-thresholds}.\par}
\subsection{Exterior contacts and the closed stable half-line}
\label{r3p:stable}
{To prove the stability assertion of Theorem~\ref{ao:global-theorem},
we first use the endpoint and large-speed limits of the Rayleigh
family to show that a supremum strictly above \(-\kappa\) in
\eqref{aoStr:g} gives a right-hand exit at a regular speed.
We then compute the index of the entire root space at the exit
from the order of vanishing of the analytic eigenvalue branch.
This calculation also applies to the tangency in
Appendix~\ref{r3p:modal-onset-appendix}.}

\paragraph{The operator at a regular speed.}
By Proposition~\ref{prop:stream-vorticity-domain}, a regular speed $c>b$
adds a bounded real potential to $A_k=-\Delta_k$ on $D(A_k)$.

{For each signed Fourier index \(k\ne0\), let \(T=T_k\) denote the bounded speed operator on \(X_k\).
In this subsection and the next, \(k\) denotes the positive order in Sturm labels, harmonic expansions and dimension counts.}
\begin{equation}\label{aoStr:T}
 T=\cT_{\omega,n,k}=U(I+\kappa\Delta_k^{-1})-2\omega\Delta_k^{-1},
 \qquad \cB_{\omega,n,k}=ik(T-2\omega/\kappa).
\end{equation}
For brevity, we write $L=\cL_{n,k}$.
{Set \(\mathcal D_{n,k}=\kappa L=I+\kappa\Delta_k^{-1}\).}
Direct multiplication gives
\begin{equation}\label{aoStr:metric}
 LT=T^*L,\qquad \mathcal D_{n,k}T=T^*\mathcal D_{n,k}.
\end{equation}
{For a regular exterior speed \(c>b\), let \(\Phi=\Phi_{j,k}\)
be an eigenfunction of \eqref{aoStr:modified} with its \(j\)th eigenvalue.
Multiplying its equation by \(c-U\) gives}
\begin{equation}\label{eq:odd-positive-contact-speed-equivalence}
 \widehat\lambda_{j,k}(c,\omega)=-\kappa
 \quad\Longleftrightarrow\quad T\zeta=c\zeta,
 \qquad \zeta=\Delta_k\Phi.
\end{equation}
The equivalence preserves the strong domain because $c-U$ is bounded
away from zero. By \eqref{eq:labRelation}, the laboratory generator acts as
$ikT_k$ for $k\ne0$ and as zero on $X_0$. Its full domain is
$\{\zeta\in X^{\mathbb C}:\sum_{k\ne0}\|kT_k\zeta_k\|_2^2<\infty\}$. Indeed, the laboratory
generator is a bounded perturbation of the maximal skew-adjoint
transport generator, since $|k|\|\Delta_k^{-1}\|\le1/(|k|+1)$.

{In order \(k=1\), the speed operator also gives the angular momentum
constraint directly. Put \(q(s)=\sqrt{1-s^2}\). The functions \(q\)
and \(Uq\) are proportional to the order-one harmonics of degrees
\(1\) and \(n\), respectively. Thus \(\Delta_1^{-1}q=-q/2\) and
\(\Delta_1^{-1}(Uq)=-Uq/\kappa\). Taking the adjoint in \eqref{aoStr:T}
gives
\[
 T^*q=(I+\kappa\Delta_1^{-1})(Uq)-2\omega\Delta_1^{-1}q=\omega q.
\]
Consequently every eigenvector of \(T\) with nonreal speed is
orthogonal to \(q\). In particular, every growing order-one mode
already satisfies the degree-one orthogonality condition.
\par}

\paragraph{Endpoint levels.}
At $c=b$ use the one-sided Friedrichs limit.
{Here \(\omega_R=\omega_R^+=\kappa b/2\).} Below $\omega_R$ its
form domain is $D(A_k^{1/2})\cap L^2((b-U)^{-1}ds)$.
At the corner $(b,\omega_R)$ the one-sided eigenvalue limit is that of
$\Delta_k$, which is the convention used in \eqref{aoStr:g}.

{We first prove continuity up to \(c=b\) below the corner.
We then establish continuity of the supremum \(g_{j,k,+}\) at
\(\omega_R\) without assuming joint continuity there. The
nonnegative potential is}
\[
 V_{c,\omega}=\frac{\kappa(c-b)+2(\omega_R-\omega)}{c-U}.
\]
\begingroup
Consider $(c_i,\omega_i)\to(b,\omega_0)$ with $\omega_0<\omega_R$.
Write $V_i=V_{c_i,\omega_i}$ and set $q_i[f]=
\|A_k^{1/2}f\|_2^2+\int V_i|f|^2\,ds$. Denote the limiting form by
$q_*$. In this argument we use the increasing eigenvalues $\Lambda_j(q_i)=-\widehat\lambda_{j,k}
(c_i,\omega_i)$. On the span $S_j$ of the first $j$
endpoint eigenfunctions, $0\le V_i\le\kappa+C/(b-U)$, so dominated
convergence gives convergence of every form-matrix entry. Min--max yields
\[
 \limsup_i\Lambda_j(q_i)
 \le\lim_i\max_{\substack{f\in S_j\\\|f\|_2=1}}q_i[f]
 =\Lambda_j(q_*).
\]
For the reverse inequality, take a subsequence realizing the
lower limit and choose orthonormal eigenvectors
$f_{i,1},\ldots,f_{i,j}$ for the first $j$ levels. The preceding
bound and $V_i\ge0$ give a uniform bound on their free form
energies.
Compactness of the free form domain in $L^2$ gives, after extraction,
strong $L^2$ and almost-everywhere limits $f_1,\ldots,f_j$, still
orthonormal. For $\sum_{m=1}^j|z_m|^2=1$, weak lower semicontinuity
of the free energy and Fatou's lemma give
\[
 q_*\!\left[\sum_{m=1}^j z_m f_m\right]
 \le\liminf_i q_i\!\left[\sum_{m=1}^j z_m f_{i,m}\right]
 \le\liminf_i\Lambda_j(q_i).
\]
In particular, the limiting span lies in the endpoint form
domain. Maximizing over unit vectors in this span and applying
the min--max principle gives the reverse inequality.
For $c>b$ continuity follows directly from convergence of the bounded
potentials in $L^\infty$.
\endgroup{} Uniformly in $\omega\in[0,\omega_R]$,
\begin{equation}\label{aoStr:infinity}
 \widehat\lambda_{j,k}(c,\omega)
 \longrightarrow-(k+j-1)(k+j)-\kappa\quad(c\longrightarrow\infty).
\end{equation}
Compactifying the speed interval at infinity therefore gives
continuity of $g$ below $\omega_R$.
At $\omega_R$, $V_{b+\delta,\omega_R}=\kappa\delta/(\delta+b-U)$
tends to zero almost everywhere and is bounded by $\kappa$.
\begingroup
Write $\Lambda_j^0=(k+j-1)(k+j)$ for the $j$th free eigenvalue.
Positivity of the potential gives $g_{j,k,+}(\omega)\le-\Lambda_j^0$.
On the first $j$ free harmonics the potential matrix tends to zero
as $\delta\downarrow0$. Min--max at the fixed rate $\omega_R$ gives
$\widehat\lambda_{j,k}(b+\delta,\omega_R)\to-\Lambda_j^0$, so the
supremum attains this value at the corner under the stated convention.
For each fixed $\delta>0$, continuity at the regular speed gives
\[
 \liminf_{\omega\uparrow\omega_R}g_{j,k,+}(\omega)
 \ge\widehat\lambda_{j,k}(b+\delta,\omega_R).
\]
Sending $\delta$ to zero and applying the free upper bound proves left
continuity of $g$ at $\omega_R$.
Alternatively, we obtain a direct lower bound along the regular
path \(c=b+\varepsilon\), \(\omega=\omega_R-\varepsilon\).
Along this path,
\[
 V=\frac{(\kappa+2)\varepsilon}{\varepsilon+b-U}
   \le\kappa+2,\qquad V\longrightarrow0\quad\hbox{almost everywhere}.
\]
Testing on the same free harmonics gives
\[
 -\Lambda_j^0-o(1)
 \le\widehat\lambda_{j,k}(b+\varepsilon,\omega_R-\varepsilon)
 \le g_{j,k,+}(\omega_R-\varepsilon)\le-\Lambda_j^0 .
\]
\endgroup{}

\paragraph{Monotonicity in the rate.}
For $c>b$ {the eigenvalue $\widehat\lambda_{j,k}(c,\omega)$} is simple by the separated one-dimensional
Sturm problem (equivalently its constant Wronskian and polar regularity),
and analytic in $(c,\omega)$. {Let $\Phi$ be its $L^2$-normalized
eigenfunction. Differentiating the quadratic form gives}
\begin{equation}\label{aoStr:derivatives}
 \begin{aligned}
 \partial_\omega{\widehat\lambda_{j,k}(c,\omega)}
    &=2\int\frac{|\Phi|^2}{c-U}\,ds>0,\\
 \partial_c{\widehat\lambda_{j,k}(c,\omega)}
    &=\int\frac{\kappa U-2\omega}{(c-U)^2}|\Phi|^2\,ds .
 \end{aligned}
\end{equation}
Consequently $g$ is nondecreasing. To see that the increase is
strict whenever the lower value is at least $-\kappa$, note
that \eqref{aoStr:infinity} confines the maximizing speeds to
$[b,C]$. Increasing the rate by $h>0$ raises the eigenvalue by
at least $2h/(C-\min U)$ on this interval, with endpoint maxima
obtained as limits from regular speeds. These facts make
\eqref{aoStr:threshold-def} a genuine continuous level inverse, with
its stated cutoff $b$, and imply $\omega_k^+<\omega_R$.

\paragraph{Algebraic contact count.}
{At a transverse crossing the sign of the derivative determines
the sign of the energy. At a multiple contact the eigenvector
has zero energy, so we must evaluate the form on the entire
Jordan chain. The next proposition treats both cases.}
\begin{proposition}\label{aoStr:contact-order}
{Suppose $c_*>b$ and $t_*:=\kappa c_*-2\omega>0$. Suppose also that
$F(c):=\widehat\lambda_{j,k}(c,\omega)+\kappa$ has a zero at $c_*$
of finite order $m\ge1$, and write
\[
 F(c)=a_m(c-c_*)^m+O((c-c_*)^{m+1}),\qquad a_m\ne0.
\]}
The speed root space at $c_*$ is one Jordan chain of length $m$. Its
nonpositive metric index is
\[
 \begin{cases}
 m/2,&m\text{ even},\\
 (m-1)/2,&m\text{ odd and }a_m>0,\\
 (m+1)/2,&m\text{ odd and }a_m<0.
 \end{cases}
\]
In particular, a simple downward contact is one negative eigenline;
a right-hand exit from $F>0$ contributes at least one.
\end{proposition}
\begingroup

\begin{proof}
Fix $\omega$ and write $\Phi_*=\Phi(c_*)$, where $\Phi(c)$ is a real,
$L^2$-normalized stream eigenfunction for $\widehat\lambda_{j,k}(c,\omega)$.
Such a choice is analytic near $c_*$ because the Sturm eigenvalue is
simple and the potential is a bounded analytic perturbation on the fixed
domain $D(A_k)$. Put $z(c)=\Delta_k\Phi(c)$. The stream equation reads
\[
 z(c)+\kappa\Phi(c)-\frac{\kappa c-2\omega}{c-U}\Phi(c)=F(c)\Phi(c).
\]
This also shows that $z(c)$ is analytic in $L^2$. Multiplying by $c-U$
and collecting the terms in $\Phi(c)$ gives
$(c-U)z(c)-(\kappa U-2\omega)\Phi(c)=F(c)(c-U)\Phi(c)$.
Since $\Delta_k^{-1}z(c)=\Phi(c)$, the definition of $T$ gives the
identity along the whole branch
\[
 (T-c)z(c)=-F(c)(c-U)\Phi(c).
\]

\smallskip\noindent
\emph{The Jordan chain.}
Write $h=c-c_*$, $A=T-c_*I$, and
$z(c)=\sum_{q\ge0}h^qz_q$, with $z_q=z^{(q)}(c_*)/q!$.
The coefficient of $h^q$ on the left is $Az_q-z_{q-1}$, with
$z_{-1}=0$. On the right the first nonzero term is
$-a_m h^m(c_*-U)\Phi_*$. Comparing coefficients through order $m$ gives
\[
 Az_0=0,\qquad Az_q=z_{q-1}\quad(1\le q<m),\qquad
 Az_m=z_{m-1}-a_m(c_*-U)\Phi_*.
\]
Here $z_0\ne0$ since $\Delta_k^{-1}z_0=\Phi_*$. Hence
$z_0,\ldots,z_{m-1}$ are linearly independent. Indeed, applying $A^r$
to a relation with highest nonzero coefficient at $z_r$ leaves that
coefficient times $z_0$.

To determine where the chain ends, use the coefficient of order $m$.
At $c_*$ the stream equation and $L=\kappa^{-1}I+\Delta_k^{-1}$ give
\[
 Lz_0=\kappa^{-1}z_0+\Phi_*
      =\frac{t_*}{\kappa(c_*-U)}\Phi_*.
\]
The metric identity $LA=A^*L$ gives $A^*Lz_0=LAz_0=0$, so
$\langle Lz_0,Aw\rangle=0$ for every $w$. In particular, pairing
the equation for $Az_m$ with $Lz_0$ yields
\[
 \gamma:=\langle Lz_0,z_{m-1}\rangle
 =a_m\langle Lz_0,(c_*-U)\Phi_*\rangle
 =\frac{t_*a_m}{\kappa}\|\Phi_*\|_2^2
 =\frac{t_*a_m}{\kappa}\ne0.
\]
Thus $z_{m-1}$ lies outside the range of $A$, and the chain cannot
extend. To see that it exhausts the root space, recall that $T$ is a
compact perturbation of multiplication by $U$, so its eigenvalue
$c_*>b$ is isolated and has finite algebraic multiplicity. The map
$z\mapsto\Delta_k^{-1}z$ identifies $\ker A$ with the simple Sturm
eigenspace at the contact. The nilpotent restriction of $A$ to its
root space therefore has a single Jordan block. In a block of length
greater than $m$, every vector killed by $A^m$ lies in the range of $A$.
Since $A^m z_{m-1}=0$ and $z_{m-1}$ is outside that range, the block
has length exactly $m$.

\smallskip\noindent
\emph{The metric on the chain.}
In this basis let $G_{pq}=\langle Lz_p,z_q\rangle$ for $0\le p,q<m$.
{Self-adjointness with respect to the energy form} allows us to move one application of $A$ from
one side of the pairing to the other. For $p\ge1$ and $q+1<m$ this gives
\[
 G_{pq}=\langle Lz_p,Az_{q+1}\rangle
       =\langle LAz_p,z_{q+1}\rangle=G_{p-1,q+1}.
\]
Thus $G_{pq}=G_{0,p+q}$ whenever $p+q\le m-1$. For $r<m-1$
we have $G_{0r}=\langle Lz_0,Az_{r+1}\rangle=0$, whereas
$G_{0,m-1}=\gamma$. The entries above the anti-diagonal vanish and
every entry on it equals $\gamma$.

For example, at a quadratic contact ($m=2$) we have $Az_1=z_0$ and
$a_2=F''(c_*)/2$. Writing $d=\langle Lz_1,z_1\rangle$, we obtain
\[
 G=\begin{pmatrix}0&\gamma\\ \gamma&d\end{pmatrix},
 \qquad \gamma=\frac{t_*}{2\kappa}F''(c_*),\qquad
 \det G=-\gamma^2<0.
\]
The eigenvector $z_0$ has zero energy. Its pairing with the generalized
eigenvector $z_1$ gives the two-dimensional root space one positive and
one negative direction, for either sign of $F''(c_*)$.

For general $m$, let $R_m$ reverse the order of the basis vectors.
To compute the inertia, multiply the entries below the anti-diagonal
by $\theta$, giving the symmetric matrices
$G(\theta)=\gamma R_m+\theta(G-\gamma R_m)$, $0\le\theta\le1$.
Reversing the columns of $G(\theta)$ gives a lower triangular matrix
with diagonal $\gamma$. Consequently
\[
 \det G(\theta)=(-1)^{m(m-1)/2}\gamma^m\ne0
 \qquad(0\le\theta\le1).
\]
No eigenvalue crosses zero along this path, so $G$ has the inertia of
$\gamma R_m$. Each reversed pair of coordinate vectors gives a symmetric
sum and an antisymmetric difference, with eigenvalues $\gamma$ and
$-\gamma$, respectively. For odd $m$ the middle coordinate gives one
additional eigenvalue $\gamma$. As $t_*/\kappa>0$, this last direction
is negative precisely when $a_m<0$. This yields the stated nonpositive
index. In particular, a simple downward crossing gives one negative
direction. At a right-hand exit, $F>0$ immediately to the left, so
$(-1)^m a_m>0$. Odd $m$ then gives $a_m<0$, and even $m\ge2$ already
gives at least one negative direction.
\end{proof}
\endgroup

\paragraph{Energy and orientation of a crossing.}
{At a regular contact on branch \((j,k)\), with
\(c>b\), \(t=\kappa c-2\omega\ne0\) and \(\|\Phi\|_2=1\),
one also obtains}
\begin{equation}\label{aoStr:contact-energy}
 \langle L\zeta,\zeta\rangle
 =\frac{t}{\kappa}\partial_c{\widehat\lambda_{j,k}},\qquad
 \partial_c{\widehat\lambda_{j,k}}
 =\frac1t\sum_{\ell\ge k}L_\ell(L_\ell-\kappa)|a_\ell|^2,
 \quad L_\ell=\ell(\ell+1),\quad
 \Phi=\sum a_\ell\phi_{\ell,k}.
\end{equation}
Indeed, substituting $L\zeta=t\Phi/(\kappa(c-U))$ and
$\zeta=t\Phi/(c-U)-\kappa\Phi$ into the energy pairing and
using \eqref{aoStr:derivatives} gives the first equality.
Expanding in harmonics gives the second.
Along a contact-rate graph {\(\omega=w(c)\)} of the same branch,
\begin{equation}\label{aoStr:rate-sign}
 {w'(c)}=-\frac{\partial_c{\widehat\lambda_{j,k}}}
                  {\partial_\omega{\widehat\lambda_{j,k}}}.
\end{equation}
Thus a positive slope of the rate graph corresponds to a
downward crossing of the eigenvalue branch as the speed
increases at fixed rotation rate.

{We now count one exit for each eligible label. Since stability
requires only a lower bound on the center index, we need not
exclude additional contacts.}

\begin{theorem}[Closed full-space stable side]\label{aoStr:stable}
For every odd $n\ge5$, {the $n$-jet is spectrally stable in each eligible Fourier block $1\le k<n$ for}
$\omega\ge\omega_k^+(n)$, and the full mean-zero generator is
spectrally stable for $\omega\ge\omega_{\rm cr}^+(n)$.
\end{theorem}
\begin{proof}
First let $\omega_k^+<\omega<\omega_R$. Every full label
$1\le j\le n-k$ has $g_{j,k,+}(\omega)>-\kappa$.
{Put
\[
 F_j(c)=\widehat\lambda_{j,k}(c,\omega)+\kappa,\qquad
 c_j=\sup\{c>b:F_j(c)>0\}.
\]
The strict inequality for $g_{j,k,+}$ and continuity from the exterior
give $F_j>0$ at some $c>b$. By \eqref{aoStr:infinity}, $F_j<0$
for all sufficiently large $c$. Thus $b<c_j<\infty$ and
$F_j(c_j)=0$. This zero is isolated since $F_j$ is analytic on
$(b,\infty)$ and takes both signs. Positive values approach $c_j$
from the left, and none occurs to its right. Isolation therefore
gives $F_j>0$ immediately to the left and $F_j<0$ immediately to
the right. The first nonzero Taylor term at $c_j$ has odd degree
and negative coefficient.} The speeds are distinct by Sturm
simplicity. {Since $t_j=\kappa c_j-2\omega>0$, a contact
of odd order $m_j$ with this sign contributes $(m_j+1)/2\ge1$ to
the center index by Proposition~\ref{aoStr:contact-order}. Summing
over the $n-k$ distinct speeds gives at least $n-k$ center directions.}
The full-block index \eqref{eq:complexIndexFormula} has right side $n-k$, so the
unstable index is zero. All off-axis spectrum is point spectrum since
$\cB_{\omega,n,k}$ is a compact perturbation of an imaginary multiplication
operator. Conjugation of the profile sends $\cB_{\omega,n,k}$ to
$-\cB_{\omega,n,k}$, so the spectrum in this same block is invariant
under $\nu\mapsto-\overline\nu$. Hence the block is spectrally stable.

For $\omega\ge\omega_R$, $Q'\ge0$. A nonreal speed in
$\Delta_k\Phi-Q'\Phi/(U-c)=0$ would, by taking the imaginary part
after integration against $\overline\Phi$, require
$\operatorname{Im}c\int Q'|\Phi|^2/|U-c|^2=0$, impossible.
At $\omega=\omega_k^+$ any hypothetical off-axis eigenvalue has a
nonzero isolated Riesz projection. Norm continuity in $\omega$ would
preserve its rank at slightly larger rates, contradicting the preceding
stability. This includes the threshold even if a Jordan chain is present.

For $k\ge n$ there are no negative directions, so the block index
and conjugation symmetry exclude off-axis eigenvalues. In fact for
$k\ge n+1$, $\bigl(1-\kappa/((n+1)(n+2))\bigr)I\le\mathcal D_{n,k}\le I$,
and conjugation by $\mathcal D_{n,k}^{1/2}$ makes the generators
skew-adjoint by \eqref{aoStr:metric}, with a uniform resolvent bound
$C/|\operatorname{Re} z|$ off the imaginary axis. At the global threshold
and above, Lemma~\ref{lem:full-modal-spectrum} now gives full-space
spectral stability.
\end{proof}

\subsection[The even-degree sector and the terminal branch]{The even-degree sector and the terminal branch}
\label{r3p:sectors}
{To prove instability, we restrict the energy form to a sector
that removes its kernel while retaining the last negative
direction, the harmonic of degree \(n-1\). For odd \(n\), the
sector of even \emph{degrees} has both properties. Its latitude
parity depends on \(k\). Any growing mode in this sector also
gives growth in the full phase space.}
Because $U$ is even, each latitude-parity space is reducing for $A_k$,
$J_k=-ikQ'$, and $\cL_{n,k}$. The top sector is
\begin{equation}\label{aoStr:sector}
 E_{n,k}=\overline{\operatorname{span}}
 \{\phi_{\ell,k}:\ell\ge k,\ \ell\text{ even}\}.
\end{equation}
It has latitude parity $(-1)^k$, since
$P_\ell^k(-s)=(-1)^{\ell+k}P_\ell^k(s)$. Put
$\ell_0=k+(k\bmod2)$ and
$d=\max\{0,\lceil(n-k)/2\rceil\}$; for the eligible orders
$1\le k<n$ this is $d=\lceil(n-k)/2\rceil$. Then
\begin{equation}\label{aoStr:indices}\begin{aligned}
 n^-(\cL_{n,k})=\max(n-k,0),\quad
 \ker \cL_{n,k}=\operatorname{span}\{\phi_{n,k}\}\ (k\le n),\\
 n^-(\cL_{n,k}|_{E_{n,k}})=d,\quad \ker(\cL_{n,k}|_{E_{n,k}})=0.
\end{aligned}\end{equation}
These identities follow from the diagonal entries
$1/\kappa-1/(\ell(\ell+1))$. On the positive subspace these
entries are bounded below by $1/\kappa-1/((n+1)(n+2))>0$. Thus the restriction to \(E_{n,k}\)
is boundedly invertible. It is indefinite for \(1\le k<n\) and
positive definite for \(k\ge n\).

\begin{lemma}[Restricted Hamiltonian index]\label{r3p:restricted-index}
Let \(n\ge5\) be odd and \(k\ge1\). On either reducing latitude sector the identity of
Subsection~\ref{subsec-Index formulae} holds in the form
\begin{equation}\label{aoStr:index}
 U_E(\omega)+C_E(\omega)=n^-(\cL_{n,k}|_E).
\end{equation}
Here $U_E=k_c^E+k_r^E$ counts the complete algebraic multiplicity in
the open right half-plane, and $C_E=k_i^{\le0,E}+k_0^{\le0,E}$
is the complete center contribution, with the zero root space taken
modulo $\ker(\cL_{n,k}|_E)$ as in \eqref{eq:complexIndexAbstract}.
For the top sector $E_{n,k}$ this kernel is zero and the right side is $d$.
\end{lemma}
\begin{proof}
The two factors in \eqref{eq:realPair} reduce each parity sector.
Their restrictions inherit skew-adjointness, {self-adjointness} and the
positive lower bound above. The kernel and negative index are finite
and the fixed-mode $\cJ$ is bounded. {The index formula
\cite[version~4, Theorem~2.3(iii)]{LinZeng}} and the same
real-to-complex conversion \eqref{eq:realComplexRelations} therefore
give \eqref{aoStr:index}, including embedded center root spaces.
\end{proof}
Root spaces of $T$ at distinct real speeds are $L$-orthogonal.
This follows from \eqref{aoStr:metric} first for eigenvectors,
then by induction on the sum of the orders of the generalized
eigenvectors. If $Tz=cz$ and
$\langle Lz,z\rangle<0$, a Jordan extension $(T-c)w=z$ would give
$\langle Lz,z\rangle=\langle Lw,(T-c)z\rangle=0$, a contradiction.

\paragraph{Which real speeds can contribute to the index?}
{We show that at sufficiently large positive rates every neutral
eigenfunction in \(E_{n,k}\) has a regular exterior speed
\(b<c<\omega\). Two possibilities require particular care. A
trapped mode could occur below the upper edge, and at the edge
itself we must distinguish a strong eigenfunction from a
solution of the limiting Rayleigh form. The same constant \(C_n\)
controls both possibilities.}
\begin{lemma}[High positive rates and the strong edge]\label{aoStr:high-exclusions}
Let \(n\ge5\) be odd, \(1\le k<n\), and put $C_n=(5\kappa+6)/16$. Every positive-rate trapped mode satisfies
$\omega<C_nb$. For
$C_nb\le\omega<\omega_R:=\kappa b/2$ the top sector has no internal,
strong upper-edge, opposite-edge, or opposite-exterior eigenvector.
Its only possible real-speed eigenvectors have $b<c<\omega$.
\end{lemma}
\begin{proof}
In \eqref{eq:component-mu-omega-relation} put $c=-c_a$ and
$\sigma=\operatorname{sgn}c=-\sigma_a$. The relation
$\omega=c+\sigma\mu/2$, with $0<\mu<5(\kappa-2)|c|/8$, forces
$c>0$ when $\omega>0$, and yields
$\omega<(1+5(\kappa-2)/16)c=C_nc<C_nb$.
The removable degree-$n$ harmonic is absent from the top sector.
At $\omega>b$ the rotational family is unsplit and even in latitude;
for $k=1$ the top sector is odd, so it is absent as well.

At $c=b$ the neutral equation has $t=\kappa b-2\omega>0$.
At each maximum $a$ the indicial exponents for $\Phi$ are
\[
 \rho_\pm=\frac{1\pm\sqrt{1+8t/((\kappa-2)b)}}2.
\]
The lower branch is inadmissible, and the upper branch belongs to
$D(A_k)$ only if $\rho_+>3/2$, or
$t>3(\kappa-2)b/8$. This is equivalent to $\omega<C_nb$.
At equality its second derivative is still not in $L^2$.
If neither coefficient is allowed at a maximum, uniqueness on every
adjacent ordinary component forces global vanishing.

For completeness, substituting $\Phi=\sqrt p(c-U)G$ into
Lemma~\ref{lem:internal-weighted-equation} and changing the signed speed
gives
\begin{equation}\label{r3p:gauge}
 \int p^2(c-U)^2|G'|^2+(k^2-1)(c-U)^2|G|^2
       +2(c-\omega)p(c-U)|G|^2\,\dd s=0.
\end{equation}
The trace estimates in Lemma~\ref{lem:internal-interface} and the
boundary products in Lemma~\ref{lem:internal-weighted-equation}
justify integration across interior interfaces. At regular exterior
speeds there is no such interface. For $c<-M$ or $c\ge\omega>b$,
all terms are nonnegative.
The only equality case is $k=1,c=\omega,G$ constant, already excluded.
At $c=-M$, write $x=1-|s|$ and
{$c-U=-M-U=-d_1x+O(x^2)$}, $d_1=(\kappa-2)M/4>0$. The admissible polar
exponent satisfies $\rho^2=k^2/4+|\kappa c-2\omega|/(2d_1)>k^2/4$,
so the weighted boundary product tends to zero. The same coercivity
therefore excludes that endpoint too.
\end{proof}

\paragraph{The sign of the terminal branch at a fixed speed.}
{The minimum in Proposition~\ref{prop:odd-equivalent-thresholds}
gives the threshold. To test the sign of the terminal Sturm
eigenvalue \emph{before} minimizing, we relate it at each fixed
speed to the top of the spectrum of a bounded {self-adjoint} operator.
We use this relation to compare thresholds and to estimate the
contribution of the lower contacts in Subsection~\ref{ind:core}.}
Fix $1\le k<n$ and use the even-degree sector $E_{n,k}$. Write
\[
 {K=\bigl((\kappa-A_k)|_{E_{n,k}}\bigr)^{-1}},\qquad
 Y_k(t)=\sup\sigma(U+tK),\qquad
 W_k(t)=\tfrac12\{\kappa Y_k(t)-t\},\qquad t\ge0 .
\]
For fixed $k$ write $Y=Y_k$ and $W=W_k$. The compact operator $K$
has $d=\lceil(n-k)/2\rceil$ positive eigenvalues, the largest being
$1/(2n)$ at $e=\phi_{n-1,k}$. The essential upper edge of $U+tK$
is $b$. Thus $Y\ge b=Y(0)$, $Y$ is convex and Lipschitz, and
$Y(t)=t/(2n)+O(1)$ as $t\to\infty$. In particular $W$ attains a
minimum $\mu_k$, and $\{t\ge0:Y(t)=b\}=[0,t_e]$ for some finite $t_e\ge0$.

\begin{lemma}[Sign of the terminal level]\label{oddrev:g-test}
For $c>b$ and $t>0$, {let \(\ell_j^E(c,t)\), \(j\ge1\), denote
the eigenvalues of \(A_k-\kappa+t/(c-U)\) on \(E_{n,k}\) in increasing
order.} Then
\[
 \operatorname{sgn}{\ell_d^E(c,t)}=\operatorname{sgn}(Y(t)-c).
\]
In particular, at {\(t=\kappa c-2\omega>0\)},
\begin{equation}\label{eq:terminal-level-sign}
 \operatorname{sgn}\bigl(\widehat\lambda_{n-k,k}(c,\omega)+\kappa\bigr)
  =\operatorname{sgn}\bigl(\omega-W(t)\bigr).
\end{equation}
\end{lemma}
\begin{proof}
Set $D=c-U$, $H=A_k-\kappa$ on $E_{n,k}$ and
$S=D^{1/2}HD^{1/2}$, defined by its closed form. It has compact
resolvent, $d$ negative eigenvalues and bounded inverse
$D^{-1/2}H^{-1}D^{-1/2}$. The congruences
\[
 H+tD^{-1}=D^{-1/2}(S+t)D^{-1/2},\qquad
 c-U-tK=D^{1/2}(I+tS^{-1})D^{1/2}
\]
preserve negative index and nullity. If $s_d<0$ is the largest
negative eigenvalue of $S$, the sign of \({\ell_d^E(c,t)}\) is that of
$s_d+t$. The bottom of $c-U-tK$ has the opposite sign, since
$1+t/s_d$ is the least spectral value of $I+tS^{-1}$.
The bottom of $c-U-tK$ is $c-Y(t)$.
Finally, full Sturm label $n-k$ has free degree $n-1$ and latitude
parity $(-1)^k$. An even potential preserves the alternating full
Sturm parities by simplicity, so this is label $d$ on $E_{n,k}$.
{For \(\varsigma=+1\), \(r=c\) and \(a=\omega\ge0\) in
Subsection~\ref{intro:threshold-equivalence}, the sector operator at
\(t=\kappa c-2\omega>0\) is the restriction of \(-S_c(\omega)\) to
\(E_{n,k}\). Thus
\[
 \ell_d^E(c,\kappa_n c-2\omega)
 =-\ell_{n-k}(c,\omega)
 =-\bigl(\widehat\lambda_{n-k,k}(c,\omega)+\kappa_n\bigr).\qedhere
\]}
\end{proof}

\paragraph{A lower bound from the last negative direction.}
{The terminal harmonic is an eigenvector of \(K\) for its largest
eigenvalue. Its Rayleigh quotient for \(U+tK\) and the upper
edge \(b\) of the essential spectrum give two affine lower
bounds on \(W_k\). Their intersection explains the choice of
\(B_n\) and determines the starting order in
Subsection~\ref{oddrev:bridge}.}

\begin{lemma}[Terminal harmonic lower bounds]\label{lem:terminal-anchor-means}
Let $B_n=n(n-1)b/2$, $e=\phi_{n-1,k}$, and ${\bar U_k}=\langle Ue,e\rangle$.
For every $1\le k<n$,
\[
                 \mu_k>L_{n,k}:=B_n+n{\bar U_k} .
\]
If $n=2m+1$ and $r_m=(m)_m/(2m+3/2)_m$, the last two means are
\[
 {\bar U_{n-1}}=U(0)r_m,\qquad
 {\bar U_{n-2}}=-\frac{2m^2+m+1}{2m-1}U(0)r_m .
\]
Here $(x)_j$ denotes the rising factorial.
\end{lemma}
\begin{proof}
The essential edge and the trial vector $e$ give
$Y_k(t)\ge\max\{b,{\bar U_k}+t/(2n)\}$. The resulting two affine lower
bounds for $W_k$ meet at height $L_{n,k}$ for $t=2n(b-{\bar U_k})>0$,
and their maximum is strictly larger elsewhere. Equality there
would make $e$ a top eigenvector of $U+tK$, hence an eigenvector
of multiplication by $U$. Its level sets have measure zero.
Attainment of $\min W_k$ gives strictness.

The two normalized harmonic densities are proportional to $p^{n-1}$
and $s^2p^{n-2}$. Integrate the terminating Legendre expansion
\[
 \frac{U(s)}{U(0)}
 =\sum_{j=0}^m\frac{(-m)_j(m+3/2)_j}{(1/2)_j\,j!}s^{2j}
\]
against each, using $\int_{-1}^1s^{2j}p^q\,ds=\mathrm B(j+1/2,q+1)$.
The results are $F(1)$ and $F(1)+2F'(1)$, respectively, where
$F(z)={}_2F_1(-m,m+3/2;2m+3/2;z)$. The second density contributes
the factor $(3/2)_j/(1/2)_j=2j+1$. Expanding $(1-x)^m$ in the beta
integral gives $\,{}_2F_1(-m,h;l;1)=(l-h)_m/(l)_m$ for $l>h>0$.
Applied to $F$ and $F'$, this gives $F(1)=r_m$ and
$F'(1)/F(1)=-m(m+3/2)/(2m-1)$, as asserted.
\end{proof}

{By Proposition~\ref{prop:odd-equivalent-thresholds} the
minimum \(\mu_k\) of \(W_k\) is exactly \(\omega_k^+(n)\).
We now determine when the minimizer gives a regular exterior speed.}
\paragraph{Location and curvature of the minimum.}
{We use the curvature of the minimum in the local bifurcation
analysis of Appendix~\ref{r3p:modal-onset-appendix}. The
argument for instability on the full interval, which begins in
Subsection~\ref{oddrev:bridge}, uses the minimum value and the
preceding sign test, independently of the curvature calculation.}
For regular $c>b$, direct multiplication gives the eigenvector correspondence
\begin{equation}\label{aoStr:auxiliary}
 (U+tK)\eta=c\eta
 \quad\Longleftrightarrow\quad
 \left(A_k+\frac{t}{c-U}\right)\Phi=\kappa\Phi,\qquad \Phi=K\eta .
\end{equation}
When $Y(t)>b$, the sign lemma and Sturm simplicity make $Y(t)$ a
simple isolated eigenvalue on the terminal branch. For its unit
eigenvector $\eta$, analytic perturbation gives
\begin{equation}\label{aoStr:Y-convex}
 Y'=\langle K\eta,\eta\rangle,\qquad
 Y''=2\langle(Y-U-tK)^{-1}_{\eta^\perp}(K-Y')\eta,
                                      (K-Y')\eta\rangle>0 .
\end{equation}
The reduced inverse is positive. Equality would make $\eta$ a
common eigenvector of $K$ and multiplication by $U$, which is
impossible because the level sets of $U$ have measure zero.

If the minimum exceeds $C_nb$, it occurs at $t_*>t_e$.
Indeed, the only possible minimizer in $[0,t_e]$ is $t_e$,
since $W$ decreases on this interval. \begingroup At such a minimum $W'(t_e+)\ge0$, so
$Y'(t_e+)\ge1/\kappa$. Take $t_j\downarrow t_e$ with $t_j>t_e$ and let
$\eta_j$ be unit top eigenvectors at $t_j$. After passage to a subsequence
$\eta_j\rightharpoonup\eta_0$. Compactness of $K$ gives
$K\eta_j\to K\eta_0$ in norm. Hence, by the derivative formula above
and convexity of $Y$,
\[
 \langle K\eta_0,\eta_0\rangle
 =\lim_j\langle K\eta_j,\eta_j\rangle
 =\lim_j Y'(t_j)=Y'(t_e+)\ge1/\kappa .
\]
In particular $\eta_0\ne0$. Passing to the weak limit in
$(U+t_jK)\eta_j=Y(t_j)\eta_j$ gives $(b-U)\eta_0=t_eK\eta_0$,
since $Y(t_e)=b$. If $t_e=0$, this would give an eigenvector of
multiplication by $U$. If $t_e>0$, set $\Phi=K\eta_0\in D(A_k)$.
Then $\Phi\ne0$ and $(b-U)(\kappa-A_k)\Phi=t_e\Phi$.
This undivided equation gives a strong edge mode at the minimizing
rate $W(t_e)=(\kappa b-t_e)/2>C_nb$, contrary to
Lemma~\ref{aoStr:high-exclusions}.\endgroup{}
{Strict convexity gives uniqueness of the interior
minimizer. At \(t_*\), \(Y'=1/\kappa\), so the contact curve
\(w(Y(t))=W(t)\) has \(w'(c_*)=0\) and
\(w''(c_*)=\kappa^3Y''(t_*)/2>0\) at \(c_*=Y(t_*)\).
By \eqref{aoStr:rate-sign},
\(\partial_c^2\widehat\lambda_{n-k,k}
=-w''(c_*)\partial_\omega\widehat\lambda_{n-k,k}<0\)
there.} The corresponding local bifurcation and its growth-rate expansion
are given by Theorem~\ref{thm:odd-positive-critical-end-bifurcation}
in Appendix~\ref{r3p:modal-onset-appendix}. Proposition~\ref{prop:odd-positive-onset-separation}
there proves $\omega_k^+>C_nb>b$ for every eligible order. {Hence the minimum occurs at a regular exterior speed for every such order.}

\paragraph{A scalar test for a stationary contact.}
{For \(c>b\) and \(t>0\) the terminal contact admits a scalar test wherever}
$P_0=c-U-t(K-(e\otimes e)/(2n))$ is boundedly positive. Put
\[
 D(c,t)=1-\frac{t}{2n}\langle P_0^{-1}e,e\rangle .
\]
Conjugating $c-U-tK$ by $P_0^{-1/2}$ gives the identity minus one
positive rank-one operator. Thus $D=0$ is equivalent to $c=Y(t)$,
and at fixed $t>0$, $D_c=t\|P_0^{-1}e\|^2/(2n)>0$.
{Consider a zero \((c_0,t_0)\) of \(D\) with
\(t_0=\kappa c_0-2\omega>0\) and \(P_0(c_0,t_0)\) boundedly
positive. This positivity persists in a neighborhood of the zero.
Differentiating \(D(Y(t),t)=0\) at \(t=t_0\) gives
\(D_t(c_0,t_0)=-D_c(c_0,t_0)Y'(t_0)\). Hence at fixed \(\omega\),
\[
 \left.\frac{d}{dc}D(c,\kappa c-2\omega)\right|_{c=c_0}
 =D_c(c_0,t_0)\bigl(1-\kappa Y'(t_0)\bigr).
\]
Since \(D_c(c_0,t_0)>0\), the derivative vanishes precisely when
\(Y'(t_0)=1/\kappa\), equivalently \(W'(t_0)=0\).
Convexity then gives \(\omega=W(t_0)=\mu_k\).} {The level inverse and the proof of instability on the global
interval \(0\le\omega<\omega_{\rm cr}^+(n)\) in
Subsection~\ref{r3p:assembly} are both independent of this
rank-one positivity hypothesis.}

\subsection{A closed starting interval}\label{oddrev:bridge}\label{r3p:finite}
{Write \(E_k=E_{n,k}\) and \(d_k=d\). For \(k=n-2,n-1\)
the degrees in \(E_k\) are \(n-1,n+1,n+3,\ldots\), so \(d_k=1\).
Neither order has a lower label to count. To obtain growth in
one of these orders throughout \([0,B_n]\), we must show that
its threshold lies strictly above this interval and exclude
neutral modes at every nonnegative rate below the threshold, including
rates at which trapped modes may occur.}

\begin{lemma}[A closed starting interval]\label{oddrev:starter}
Let $n\ge5$ be odd. {For each \(k\in\{n-2,n-1\}\) one has
\(\omega_k^+>L_{n,k}\). For every \(0\le\omega<\omega_k^+\),
the restriction of \(\cB_{\omega,n,k}\) to \(E_k\) has exactly one
eigenvalue in the open right half-plane, and it is algebraically simple.
Choose \(k_0=n-2\) if \(n\equiv1\pmod4\), and \(k_0=n-1\) if
\(n\equiv3\pmod4\). Then \([0,L_*]\subset[0,\omega_{k_0}^+)\), where}
\[
 L_*:=L_{n,k_0}=\max_{k=n-2,n-1}L_{n,k}>B_n>C_nb,\qquad
 C_n=(5\kappa+6)/16,\qquad 1-2L_*/(\kappa b)<2/(n+1).
\]
\end{lemma}
\begin{proof}
{\emph{Choice of the starting order.}}
For $n=2m+1$, Rodrigues' formula gives $\operatorname{sgn}U(0)=(-1)^{m+1}$.
Of the two means in Lemma~\ref{lem:terminal-anchor-means}, only ${\bar U_{k_0}}$
is positive. Thus $L_*=B_n+n{\bar U_{k_0}}>B_n$. Since $3n^2-13n-6>0$,
$B_n>C_nb>b$, and $1-2B_n/(\kappa b)=2/(n+1)$. By that lemma and
\eqref{aoStr:top-formula}, {$\omega_k^+=\mu_k>L_{n,k}$.}
In particular $\omega_{k_0}^+=\mu_{k_0}>L_*$.
{Fix either order and \(0\le\omega<\mu_k\). We show that the
center contributes nothing to the index in \(E_k\).}

{\emph{Exterior speeds and endpoints.}}
At any $c\ge b$ we have $t=\kappa c-2\omega>0$, since $\mu_k<\omega_R$.
A strong mode would give $\eta=(\kappa-A_k)\Phi\ne0$ and
$(U+tK)\eta=c\eta$ by the undivided equation, including at $c=b$.
Every nonzero $v$ in the spectral subspace for $[b,\infty)$ satisfies
$t\langle Kv,v\rangle\ge\langle(b-U)v,v\rangle>0$.
As $K$ has only one positive eigenvalue, this subspace has dimension at
most one, so $c=Y_k(t)$. Then $W_k(t)=\omega<\mu_k$, a contradiction.
For $c\le-M$, $(c-\omega)(c-U)>0$ in the interior, and \eqref{r3p:gauge}
excludes a mode. At $c=-M$ the polar boundary term vanishes by the same
estimate following \eqref{r3p:gauge}, since $\kappa M+2\omega>0$.

{\emph{Internal speeds.}}
The degree-$n$ removable mode is absent and $k\ge3$ excludes rotation.
At $\omega=0$ the trapped-mode resonance \eqref{eq:component-mu-omega-relation}
would require $\mu=-2|c_a|<0$, whereas the component form is nonnegative.
For $\omega>0$, Theorem~\ref{thm:complete-internal-classification} places
a trapped mode on $(-a,a)$ at a noncentral positive internal critical level
$r=U(a)$. {Proposition~\ref{prop:odd-jet-geometry}
gives \(|U|<r\) on \((-a,a)\), so \(0<r-U<2r\).} The strong cutoff gives
$t=\kappa r-2\omega>3(\kappa-2)r/8$. The zero-extended profile belongs
to $E_k$ with lowest degree $n-1$, so its neutral Rayleigh quotient exceeds
\[
 n(n-1)+3(\kappa-2)/16=\kappa+(3n^2-29n-6)/16 .
\]
This exceeds $\kappa$ for $n\ge11$. For $n=5,7$, every positive
noncentral maximum is global by Proposition~\ref{prop:odd-jet-geometry}
and interlacing. At $n=9$ only the first northern critical latitude
can be an internal positive maximum. Its square is less than $1/9$,
since the critical polynomial $221y^3-273y^2+91y-7$ changes sign
between $0$ and $1/9$. Thus $p>8/9$ on $(0,a)$. The free quotient
there exceeds $64+2\pi^2$ for $k=8$ (Neumann--Dirichlet) and
$49+8\pi^2$ for $k=7$ (Dirichlet--Dirichlet). Adding
$t/(r-U)>33/2$ gives a quotient above $90$ in both cases.
Thus no real speed contributes to the sector index.
{By \eqref{aoStr:indices} and \eqref{aoStr:index},
\(C_{E_k}=0\) and \(U_{E_k}=1\). Since \(U_{E_k}\) counts algebraic
multiplicities in the open right half-plane, the unstable eigenvalue
is unique and algebraically simple in \(E_k\).}
\end{proof}

{Having covered the starting interval, we now quantify the
margin in the terminal harmonic bounds for the two highest
eligible orders.}

\begin{corollary}\label{aoStr:anchors-theorem}
For odd $n\ge11$ both orders $k=n-2,n-1$ satisfy
$\omega_k^+>L_{n,k}>C_nb>b$.
\end{corollary}
\begin{proof}
For $m\ge5$, $r_m<(2/3)^m$, the prefactor in ${\bar U_{n-2}}$ is less than
$m+2$, and $(m+2)(2/3)^m<1$ by its decreasing ratio. Since
$|U(0)|<b$ by critical-height ordering, both $|{\bar U_k}|<b$.
Consequently $L_{n,k}-C_nb>(3n^2-29n-6)b/16>0$.
\end{proof}

\begin{corollary}[A lower bound in order \(n-1\)]
\label{aoStr:anchor-overlap}
For every odd $n\ge11$,
\[
 \omega_{n-1}^+>L_{n,n-1}>
 \omega_H^+:=\omega_R^+-(n+1)b_n={B_n-b_n}.
\]
In fact $L_{n,n-1}-\omega_H^+>5b_n/27$.
\end{corollary}
\begin{proof}
The difference is $L_{n,n-1}-\omega_H^+=b+nU(0)r_m$.
In the product
$r_m=\prod_{i=0}^{m-1}(m+i)/(2m+3/2+i)$ the first two factors
are less than $1/2$, and the remaining factors are less than $2/3$.
For $m\ge5$ this gives
\[
 nr_m<\frac{2m+1}{4}\left(\frac23\right)^{m-2}
 \le\frac{22}{27}.
\]
The second inequality is equality at $m=5$ for its displayed majorant;
the majorant decreases because its successive ratio is
$2(2m+3)/(3(2m+1))<1$. Since $|U(0)|<b$, the difference is
strictly larger than $5b/27$.
\end{proof}

\subsection[An instability criterion at the upper velocity edge]{An instability criterion at the upper velocity edge}\label{ind:core}\label{r3p:criterion}

{When \(d>1\), several lower branches may meet the neutral level
even though the terminal branch does not. We first show why strict
negativity of the energy at every contact suffices for growth.
We then give a criterion for this sign condition at all regular
exterior speeds. Besides two scalar bounds, the criterion requires
a single quadratic form estimate at the velocity maximum on the
orthogonal complement of the terminal harmonic. We verify this
estimate using trial functions for a Sturm operator.}

Let \(n\ge5\) be odd and \(1\le k<n\). For the rest of this section
and the estimates in {Appendices~\ref{app:fixed-edge-moments}--\ref{int:counts}}, put
\[
 u=U/b,\qquad g=1-u,\qquad B=B_n=\tfrac12 n(n-1)b,\qquad
 h=\frac{\omega-B}{b},\qquad h_k=\frac{\omega_k^+(n)-B}{b}.
\]
{Thus \(h_k<n\), since \(\omega_k^+<\omega_R^+\).
The inequalities \(0\le h<h_k\) are equivalent to
\(B\le\omega<\omega_k^+\). Here \(g\) denotes a function of
latitude, distinct from the level functions \(g_{j,k,+}\).
The coordinate \(c=b(1+r)\) corresponds to the physical speed
\(-b(1+r)\), and \(r>0\) measures the distance from the edge in units of \(b\).}

\paragraph{The contact equation.}
We work on the northern half interval \(0<s<1\) with measure
\(ds\), restricting to the sector \(E_k\) in \eqref{aoStr:sector}.
{At the equator the parity condition becomes a Neumann
condition for even \(k\) and a Dirichlet condition for odd \(k\).}
Write \(A=A_k=-\Delta_k\), {\(K=((\kappa-A)|_{E_k})^{-1}\)} and
\[
 L_\ell=\ell(\ell+1),\qquad
 f_\ell(s)=\sqrt{\frac{(2\ell+1)(\ell-k)!}{(\ell+k)!}}\,P_\ell^k(s),
 \qquad e=f_{n-1}.
\]
The \(f_\ell\) for even \(\ell\ge k\) are orthonormal.
{Either sign of the real unit vector \(e\) gives the
same projection \(e\otimes e\).} There are
\(d=\lceil(n-k)/2\rceil\) such degrees below \(n\). The sector omits
degree \(n\), so \(K\) is well defined. {Putting
\(t=b\tau\) in \eqref{aoStr:top-formula} gives}
\begin{equation*}
 \frac{\omega_k^+}{b}
   ={\min_{\tau\ge0}\frac{\kappa\sup\sigma_{E_k}(u+\tau K)-\tau}{2}.}
\end{equation*}
{By the normalization on the half interval, the
terminal mean is \(a_k=\langle ue,e\rangle=\bar U_k/b\), with
\(\bar U_k\) as in Lemma~\ref{lem:terminal-anchor-means}.}
{At speed \(c=b(1+r)\), use
\[
 \tau_r=\frac{\kappa c-2\omega}{b}=2n-2h+\kappa r,\qquad
 D_r=g+r.
\]
For \(r>0\) we use two equivalent descriptions of a contact,
one in terms of a bounded operator on \(E_k\) and the other in
terms of a Sturm operator on \(D(A_k)\cap E_k\). Set
\[
 M(r)=D_r-\tau_r K,\qquad Q(r)=A-\kappa+\tau_r/D_r .
\]
Since \(M(r)\) depends affinely on \(r\), we can compare it
directly with \(M(0)\). The Sturm operator \(Q(r)\) identifies
the branch at each contact and thus lets us count crossings
label by label.}
In the contact argument assume
\(C_nb\le\omega<\omega_k^+\), so that \(h<h_k<n\) and \(\tau_r>0\). Also
\(B>(5\kappa+6)b/16\), since \(3n^2-13n-6>0\).
Lemma~\ref{aoStr:high-exclusions} leaves only regular exterior
contacts in the sector index. At any such contact,
\[
 Q(r)\Phi=0,\qquad \eta=(\kappa-A)\Phi,\qquad M(r)\eta=0.
\]
{The strict inequality \(\omega<\omega_k^+\) has two
consequences for \emph{every} \(r>0\). Evaluating the
variational expression at \(\tau_r\) gives
\[
  1+r=\frac{2\omega/b+\tau_r}{\kappa}
      <\sup\sigma_{E_k}(u+\tau_r K).
\]
Hence \(M(r)\) has a negative direction. On the other hand,
the \(d\)th eigenvalue of \(Q(r)\), in increasing order, is
strictly positive by Lemma~\ref{oddrev:g-test} and
Proposition~\ref{prop:odd-equivalent-thresholds}. Thus only
the first \(d-1\) labels can meet zero.}

\paragraph{Why negative energy suffices.}
\leavevmode{When \(d>1\), it remains to control repeated contacts of
a single lower branch. To bound its contribution to the
Hamiltonian index by one, we exclude exterior neutral modes
of nonnegative energy in \(E_k\). This fixes the direction of
every crossing.}

For a {self-adjoint} form write \(P[v]=\ip{Pv}{v}\). {The neutral mode
at a contact has nonnegative \(\cL_{n,k}\)-energy} precisely when
\[
 J[\eta]\ge0,\qquad J=I-\kappa K=M'(r).
\]
To check this, take \(\zeta=-A\Phi\). Then
\((I-\kappa A^{-1})\zeta=\eta\) and \(J\eta=\zeta\).
Consequently \(J[\eta]=\kappa\langle\cL_{n,k}\zeta,\zeta\rangle\).
Since \(\eta=\tau_r\Phi/D_r\), we can express the derivative of
the simple eigenvalue of \(Q\) at the contact in terms of the energy.
For a unit eigenfunction \(\Phi\), differentiation with respect to
the normalized distance from the edge gives
\[
 \int_0^1\left(\frac{\kappa}{D_r}-\frac{\tau_r}{D_r^2}\right)|\Phi|^2\,ds
 =-J[\eta]/\tau_r .
\]
{For {the \(i\)th sector branch} with full Sturm label \(j\), the
eigenvalue of \(Q(r)\) is
\[
 {\ell_i^E(b(1+r),b\tau_r)}
 \mathrel{=}
 -\widehat\lambda_{j,k}(b(1+r),\omega)-\kappa .
\]
An upward crossing for \(Q\) is therefore a downward crossing
for \(\widehat\lambda_{j,k}\) at \(-\kappa\).}

It therefore suffices to exclude \(J[\eta]\ge0\). Indeed,
if the derivative of each eigenvalue branch of \(Q\) is
strictly positive at every zero, continuity precludes two
zeros on the same branch. A negative-energy eigenline
cannot have a Jordan extension by \eqref{aoStr:metric}, as observed after
Lemma~\ref{r3p:restricted-index}. Only labels
\(1,\ldots,d-1\) can contribute. Their total center contribution is at
most \(d-1\), and \eqref{aoStr:index} gives \(U_E\ge1\).

\paragraph{How the edge estimate controls all regular speeds.}
{At \(r=0\) the multiplier \(g\) vanishes at the velocity
maximum, where we use only a quadratic form inequality.
Suppose a contact at \(r>0\) has nonnegative energy. We first
bound \(r\) in terms of the terminal mean \(a_k\). The gap
between the free eigenvalues for degrees \(n-1\) and \(n-3\) then
allows us to transfer the inequality to the contact speed on
\(e^\perp\). Since the kernel contains a vector outside
\(e^\perp\), the form \(M(r)\) must be nonnegative on the
whole sector, contradicting the negative direction found above.
In the following theorem \(T\) denotes a scalar coefficient.}

\begin{theorem}[Pointwise edge criterion]\label{thm:midpoint}
Let \(n\ge5\) be odd and \(1\le k<n\).
Suppose \(C_nb\le\omega<\omega_k^+\), where \(C_n=(5\kappa+6)/16\).
Set {\(a_e=a_k=\ip{ue}{e}\)}, \(R=6(n-1)\) and
\(\gamma_n=(n-3)/(n-1)+6/n\). If \(T\) satisfies
\begin{equation}\label{eq:far}
\begin{gathered}
 (g-TK)|_{e^\perp}\ge0,\qquad T\ge 2n-2h,\\
 T\ge 2n-\gamma_n h-\frac{\kappa-R}{n-1}a_e ,
\end{gathered}
\end{equation}
then all real-speed eigenvectors in \(E_k\) have strictly
negative energy and \(E_k\) contains a growing mode.
In particular the scalar bounds hold throughout \(0\le h<h_k\)
if \(T\ge2n+\kappa(-a_e)_+/(n-1)\).
\end{theorem}

\begin{proof}
{\emph{Step 1. Bound the speed of a hypothetical contact.}}
Suppose that \(M(r)\eta=0\) and \(J[\eta]\ge0\) for some \(r>0\)
and nonzero \(\eta\). Write \(\eta=v e+y\), \(y\perp e\), and
\(\beta=(n-1)/2\). We have \(Je=-\beta e\) and
\(M(0)[e]=h/n-a_e\). {Since \(0<2n-2h\le T\), the
compression of \(M(0)=g-(2n-2h)K\) to \(e^\perp\) is nonnegative
by interpolation between \(g\) and \(g-TK\).}
Taking real parts of the pairings of
\(M(0)\eta=-rJ\eta\) with \(v e\) and \(y\), then subtracting,
cancels the mixed term and gives
\[
 2\beta r|v|^2=(h/n-a_e)|v|^2-rJ[\eta]-M(0)[y].
\]
If \(v=0\), then \(M(0)[y]=0\). Nonnegativity of the compression
gives \(M(0)y\in\operatorname{span}\{e\}\), whereas \(Jy\perp e\).
Thus \(Jy=0\), impossible since \(J\) is invertible.
{Since \(v\ne0\), the preceding identity gives
\[
 r\le\frac{h/n-a_e}{n-1}.
\]
In particular, the right side must be positive. Using \(\kappa>R\)
and the last inequality of \eqref{eq:far}, we obtain
\[
 \tau_r-Rr
 \le 2n-2h+\frac{\kappa-R}{n-1}(h/n-a_e)
 =2n-\gamma_n h-\frac{\kappa-R}{n-1}a_e\le T .
\]}

{\emph{Step 2. Transfer the estimate from the edge to the contact.}}
If \(\tau_r\le T\), interpolation gives \(M(r)\ge rI\) on
\(e^\perp\). Otherwise, the next possible degree below \(n-1\)
is \(n-3\). {Since \(\kappa-(n-3)(n-2)=R\), we have
on \(e^\perp\)}
\[
 K\le\frac{I}{R},\qquad
 M(r)\ge\left(r-\frac{\tau_r-T}{R}\right)I\ge0.
\]
\par
{\emph{Step 3. Recover the full form.}
Because \(v\ne0\), each \(z\in E_k\) can be written as
\(z=\alpha\eta+y_0\) with \(y_0\perp e\). Since \(M(r)\eta=0\),
\[
 M(r)[z]=M(r)[y_0]\ge0.
\]
This contradicts the negative direction of \(M(r)\). Thus every
contact has strictly negative energy, and the crossing count above
gives \(U_E\ge1\).}
\end{proof}

\paragraph{Verifying the form inequality by trial functions.}
{The scalar bounds in \eqref{eq:far} involve only \(n\),
\(h\) and \(a_e\). The difficulty in the operator inequality
is the restriction to \(e^\perp\). The next lemma incorporates
this constraint into the operator by raising the eigenvalue
of \(e\) from \(-2n\) to zero. We can then choose trial
functions without imposing orthogonality to \(e\).}

\begin{lemma}[A criterion using a lifted Sturm operator]\label{lem:lifted}
Let \(n\ge5\) be odd, \(1\le k<n\) and \(T>0\). Suppose that \(D\)
is a bounded real multiplier with a positive lower bound. To prove
\((D-TK)|_{e^\perp}>0\) it suffices that
\begin{equation}\label{eq:regular-lift}
 A-\kappa+2n\,e\otimes e+T/D
 \quad\text{have \(d-1\) strictly negative directions.}\tag{L}
\end{equation}
For \(D=g\) the same hypothesis, on a trial space in the form domain
with \(\int_0^1 |f|^2/g\,ds<\infty\), gives
\((g-TK)|_{e^\perp}\ge0\).
\end{lemma}
\begin{proof}
{\emph{Elimination of the terminal component.}
Here \(e\otimes e\) denotes the orthogonal projection onto the
terminal harmonic.}
{Let \(P_\perp\) be the orthogonal projection onto \(e^\perp\) and
put \(D_\perp=P_\perp D|_{e^\perp}\). This compression has the same
positive lower bound as \(D\). For \(y\in D(A^{1/2})\cap e^\perp\),
\[
 \min_{\alpha\in\mathbb C}
 \big\langle D^{-1}(y+\alpha e),y+\alpha e\big\rangle
 =\big\langle D_\perp^{-1}y,y\big\rangle .
\]
Indeed, \(w=DD_\perp^{-1}y\) satisfies \(P_\perp w=y\) and
\(D^{-1}w\perp e\). Thus \(w\) belongs to the affine line
\(y+\mathbb C e\), and replacing \(w\) by \(w+\xi e\) increases
the quadratic form by \(|\xi|^2\langle D^{-1}e,e\rangle\).
The lifted free form vanishes on \(e\) and has no mixed term
between \(e\) and \(e^\perp\). Completing the square therefore
leaves \(A-\kappa+TD_\perp^{-1}\) on \(e^\perp\) and a positive
scalar term. In particular the negative index is unchanged by
this elimination.

{\emph{Inversion on \(e^\perp\).}}
With \(y=D_\perp^{1/2}z\) the remaining form becomes \(H+T\),
where \(H\) is defined by the form of \(A-\kappa\) evaluated at
\(D_\perp^{1/2}z\), on
\(\{z\in e^\perp:D_\perp^{1/2}z\in D(A^{1/2})\}\).
The change of variables is boundedly invertible, so \(H\) has
compact inverse
\[
 H^{-1}=-D_\perp^{-1/2}K D_\perp^{-1/2}
 \quad\text{on }e^\perp .
\]}
The operator \(A-\kappa\) has exactly \(d-1\) negative eigenvalues
on \(e^\perp\), so the same holds for \(H\). By \eqref{eq:regular-lift}
all these eigenvalues are below \(-T\). Thus \(I+TH^{-1}>0\), which
gives the claimed compression by congruence.

{\emph{Passage to the edge.}}
For \(D=g\) use the same
trial space for \(g+\epsilon\) with \(\epsilon>0\). The positive
potential only decreases. Taking \(\epsilon\downarrow0\) proves the
non-strict inequality.
\end{proof}

\subsection[Modal estimates for odd degrees at least nineteen]{Modal estimates for odd degrees at least nineteen}\label{rev:edge-bands}

{The edge criterion tests a single order at a fixed rotation
rate. To use it up to the global threshold, we must decide which
orders to test and where their growth intervals must begin. Two observations reduce the number of estimates.

First, \(h_2<h_3\) rules out order two as a maximizer, so we
need no growth estimate in that order. Second, if order four
gives growth up to and including \(h_0=\tfrac75 n^{2/3}\),
the estimate for order three need only start at \(h_0\).
This permits a smaller coefficient \(T\) in the edge
inequality. Accordingly, the level \(\tfrac74 n^{2/3}\)
separates the thresholds for orders two and three, while
\(\tfrac75 n^{2/3}\) is the normalized rate at which we can
pass from order four to order three.}

\begin{proposition}\label{v21:large}
Let \(n\ge19\) be odd and \(1\le k<n\).
The sector \(E_k\) has a growing mode whenever the order and rate satisfy
\[
\begin{array}{ll}
 0\le h<h_k & (k=1\ \text{or}\ 4\le k<n),\\[1mm]
 \tfrac75 n^{2/3}\le h<h_3 & (k=3).
\end{array}
\]
Moreover
\begin{equation}\label{v21:levels}
 h_2<\tfrac74 n^{2/3}<h_3,\qquad
 h_4>\tfrac75 n^{2/3}.
\end{equation}
\end{proposition}

\begin{proof}
{\emph{The form estimates.}
The table lists the coefficients in \eqref{eq:far} and the
corresponding lower endpoints for \(h\). In each row the upper
endpoint is \(h_k\), excluded. We give \(T_{\rm edge}\) before
the rescaling in Appendix~\ref{v21:growth} for orders one and four.
\[
\begin{array}{c|c|c|c}
 k & T_{\rm edge} & \text{lower endpoint} &\text{proof}\\\hline
 1 & \displaystyle 2n+\frac{8.41n}{n-1}
                  \left(1-\frac{6(n-1)}{\kappa}\right)
   &0&\text{Section~\ref{sec:one-direct}}\\[2mm]
 4 & 2n &0&\text{Section~\ref{sec:four-direct}}\\
 5 & 2n &0&\text{Section~\ref{sec:high-order-comparison}}\\
 6 & 2n+3 &0&\text{Section~\ref{sec:high-order-comparison}}\\
 7\le k<n & 2.45n &0&\text{Section~\ref{sec:high-order-comparison}}\\
 3 & 2n-\gamma_n h_0 &h_0&\text{Appendix~\ref{sec:green-three}}
\end{array}
\]
For the rows starting at zero we use Lemma~\ref{lem:lifted}.}
Appendix~\ref{v21:growth} proves the scalar and form inequalities
using the harmonic moments of Appendix~\ref{app:fixed-edge-moments}
and the profile bounds of Appendix~\ref{v21:profile}. For \(k\ge5\)
a change of independent variable allows comparison with the free
equation at a larger order. For \(k=4,1\) we estimate the change of
phase on the interval from the maximum to the equator. Order one
also uses a trial function between the pole and the maximum.

{\emph{The threshold comparisons.}}
For \eqref{v21:levels}, Appendix~\ref{v21:levels-proof} gives
\(d\) negative directions for \(Q(3/n^2)\) at \(h=\tfrac74n^{2/3}\)
in order two. By Lemma~\ref{oddrev:g-test} this puts the trial rate
strictly above \(\omega_2^+\). The same appendix obtains both lower
bounds by adding a localized function to a multiple of the terminal
harmonic and testing the variational formula at all speeds.

{\emph{The shifted interval for order three.}
The strict inequality \(h_4>h_0\) shows that the interval in
order four includes the lower endpoint of the last row.}
Appendix~\ref{sec:green-three} proves the compression in
\eqref{eq:far} with \(T=2n-\gamma_n\tfrac75 n^{2/3}\), using a
Green function with a Dirichlet condition at the maximum. Since
\(\gamma_n<2\) and \(a_3>0\) by Lemma~\ref{ind:terminal-moments},
both scalar inequalities hold in the second range.
Theorem~\ref{thm:midpoint} now gives the two asserted growth intervals.
\end{proof}

\subsection[Growth intervals for odd degrees from five to seventeen]{Growth intervals for odd degrees from five to seventeen}\label{ind:core-small}

{For these degrees every maximizing order gives growth from
\(h=0\) up to but excluding the threshold. For \(n=5\) we test all four
orders. For \(7\le n\le17\) we again rule out order two by
comparing terminal thresholds. The estimate for order three
now extends down to \(h=-1/2\), so we can pass directly from
the starting order to any maximizing order at \(h=0\).
Appendix~\ref{sec:small} provides the estimates used below.}

\begin{proposition}\label{v21:small}
For \(n=5\) every order \(1\le k<n\) gives growth in \(E_k\) for
\(0\le h<h_k\). Let \(7\le n\le17\) be odd. Then order one and
each order \(4\le k<n\) give growth in \(E_k\) for \(0\le h<h_k\).
Order three gives growth in \(E_3\) for \(-1/2\le h<h_3\).
Furthermore \(h_2<H<h_3\), where
\[
 \begin{array}{c|rrrrrr}
 n&7&9&11&13&15&17\\\hline
 H&5.8&7.3&8.75&10.15&11.5&12.8
 \end{array}
\]
\end{proposition}

\begin{proof}
{\emph{The sectors of index one and the case \(n=5\).}}
For \(d=1\) use Lemma~\ref{oddrev:starter}. At \(n=5\) the two
remaining orders both have \(d=2\). The single trial function
{\(gP_2^k\) in \eqref{eq:regular-lift} with \(T=12\)
suffices in each case. Subsection~\ref{v21:small-profile} evaluates
the form on its scalar multiple \(Y=(m-v)P_2^k=m gP_2^k\), where
\(v=-P_n'/\kappa\) and \(m=\max v\), and checks the scalar bounds.}

{\emph{The remaining sectors for \(7\le n\le17\).}}
For \(7\le n\le17\), Subsections~\ref{v21:small-14}
and~\ref{v21:small-high} verify \eqref{eq:far} for \(k=1\) and
\(4\le k<n\) when \(d>1\). For order three take \(T=2n+1\).
Subsection~\ref{sec:smallshift} constructs \(d-1\) trial functions
on disjoint intervals. Only the rank-one term in
\eqref{eq:regular-lift} couples the intervals, and a single
Cauchy--Schwarz estimate bounds that term. Since \(a_3>0\) and
\(B-b/2>C_nb\), the scalar tests hold even at \(h=-1/2\).
This proves the growth assertions by Theorem~\ref{thm:midpoint}.
Subsection~\ref{sec:small-anchor}
proves the inequalities involving \(H\) by testing the minimum in
\eqref{aoStr:top-formula} at one speed for order two and at all
speeds for order three.
\end{proof}

\subsection{The full rotation interval and its endpoints}\label{r3p:assembly}\label{ind:assembly}

\begin{proof}[Proof of Theorem~\ref{ao:global-theorem}]
{Theorem~\ref{aoStr:stable} gives spectral stability for
\(\omega\ge\Omega=\omega_{\rm cr}^+(n)\), including equality.
To prove growth below the threshold, fix any order \(k_*\)
attaining \(\Omega\). The normalized rate then satisfies
\[
 B\le\omega<\Omega\quad\Longleftrightarrow\quad 0\le h<h_{k_*}.
\]
For \(n\ge7\), Propositions~\ref{v21:large} and~\ref{v21:small}
give \(h_2<h_3\), and hence \(k_*\ne2\).
When \(n=5\) there is no need to exclude any order.

For \(n\ge19\) write \(h_0=\tfrac75 n^{2/3}\) and
\(\omega_{\rm join}=B+b h_0\).
Proposition~\ref{v21:large} gives
\[
 B<\omega_{\rm join}<\omega_4^+\le\Omega.
\]
The following choices give a growing mode at each rate.
\[
\begin{array}{c|c|c|l}
 \text{odd degree}&\text{rotation rate}&\text{order}&\text{growth estimate}\\\hline
 n\ge5&[0,B]& k_0 &\text{Lemma~\ref{oddrev:starter}}\\
 5\le n\le17&[B,\Omega)& k_* &\text{Proposition~\ref{v21:small}}\\
 n\ge19&[B,\omega_{\rm join}]&4&\text{Proposition~\ref{v21:large}},\ h_4>h_0\\
 n\ge19&[\omega_{\rm join},\Omega)&k_*&\text{Proposition~\ref{v21:large}},\ k_*\ne2
\end{array}
\]
For \(5\le n\le17\) the second row begins at \(h=0\).
For \(n\ge19\) the last row begins exactly at the lower endpoint
proved for order three. Every other possible maximizing order
already gives growth from \(B\). Thus the argument covers ties
between maximizing orders and all the joining points.}
\end{proof}

\begin{proof}[{Proof of Theorem~\ref{thm:all-integer-global-threshold}}]
{By Proposition~\ref{prop:odd-equivalent-thresholds}
in Subsection~\ref{intro:threshold-equivalence}, the two numbers
in \eqref{eq:intro-weighted-thresholds} are the generalized-inverse
thresholds used in the preceding proofs.}
{Theorem~\ref{thm:all-orders-velocity} gives instability on
\([-M_n,b_n]\) for either parity. For even \(n\ge4\),
Theorems~\ref{thm:globalPositiveThreshold} and
\ref{thm:globalNegativeThreshold} give the two outer ranges.
For odd \(n\), Theorem~\ref{ao:global-theorem} covers all nonnegative
rates, and Theorems~\ref{thm:global-negative-instability} and
\ref{thm:global-negative-stability} cover the rates below \(-M_n\).}
{Thus for every integer $n\ge4$ the $n$-jet has a growing eigenmode}
at every $\omega_{\rm cr}^-(n)<\omega<\omega_{\rm cr}^+(n)$ and full
mean-zero spectral stability at and beyond both endpoints.
\end{proof}
{The proof uses the estimates in
Appendices~\ref{app:fixed-edge-moments}--\ref{sec:small}.
It does not rely on the exact sector counts in
Appendix~\ref{int:counts}, the local bifurcation expansion in
Appendix~\ref{r3p:modal-onset-appendix} or the numerical
comparisons in Appendix~\ref{app:numerical-thresholds}.}

{\noindent\emph{Nonlinear instability in the open interval.}
For the planar Euler equations, Friedlander, Strauss and
Vishik~\cite{FSV1997} proved that linear instability implies nonlinear
instability for spatially periodic shear flows. Lin~\cite{Lin2004}
established this implication for a broad class of steady flows in
bounded domains.
Fix \(n\ge4\) and \(\omega_{\rm cr}^-(n)<\omega<\omega_{\rm cr}^+(n)\).
A growing vorticity eigenfunction \(\zeta\in L^2_0(\mathbb S^2)\)
gives a nonzero velocity eigenfunction
\(\nabla^\perp\Delta^{-1}\zeta\in H^1(T\mathbb S^2)\) with the
same laboratory eigenvalue. The base velocity
{\(\mathbf u_n(x)=-U_n(x_3)(-x_2,x_1,0)\)} is smooth and
zonal. Applying \cite[Corollary~1.4]{CGLZ} with all three exponents
equal to two gives \(\epsilon>0\) such that, for every sufficiently
small \(\delta>0\), there is an Euler solution \(u_\delta\) with
\(\|\operatorname{curl}(u_\delta(0)-{\mathbf u_n})\|_{H^1}\le\delta\) and
\(\|u_\delta(t_\delta)-{\mathbf u_n}\|_{L^2}\ge\epsilon\) at a time
\(t_\delta=O(|\log\delta|)\).
\par}

\clearpage\appendix

\section{Terminal harmonic moments}\label{app:fixed-edge-moments}
For each Fourier order, the scalar estimates in \eqref{eq:far}
involve the mean of \(U/b\) weighted by the square of the terminal
harmonic. A single cubic Legendre integral determines all these means. {The last three inequalities also use the peak bounds
proved independently in \eqref{eq:height-new} at the end of
Appendix~\ref{v21:profile}.}

\begin{lemma}[Terminal harmonic averages]\label{ind:terminal-moments}
Let \(n\ge5\) be odd. Put \(S=\sqrt{2n+1}\), \(M=b/S\) and
\(u=U/b\). {For \(1\le k<n\) set
\(e_k=P_{n-1}^k/\|P_{n-1}^k\|_{L^2(-1,1)}\).
Then \(a_k=\langle ue_k,e_k\rangle=a_e\) in Subsection~\ref{ind:core}
and \(b a_k=\bar U_k\) in Lemma~\ref{lem:terminal-anchor-means}.}
One has
$a_1<0$ and $\kappa a_3>8/3$. For odd $n\ge7$, $\kappa a_4>n/2$.
Under the peak bounds $.06613<M<27/400$, valid for odd $n\ge19$,
\[
 -(n+1)a_1<8.408,\qquad na_4>2,\qquad na_5>1 .
\]
\end{lemma}
\begin{proof}
Use full-interval integrals, since the densities are even. For
$n=2m+1$, $l=n-1$, $L=l(l+1)$, $p=1-s^2$, and $P=P_l$, the Legendre
product and zero-order Wigner formulas \cite[34.3.19 and 34.3.5]{DLMF} give
\[
 G:=\int_{-1}^1P^3
 =\frac{2((3m)!)^2((2m)!)^3}{(m!)^6(6m+1)!}
 =\frac{2}{6m+1}\frac{\binom{2m}{m}^3}{\binom{6m}{3m}} .
\]
Integration by parts in $-(pP')'=LP$ gives
$I:=\int pP(P')^2=LG/2$. Integrating $(p^2(P')^3)'$ gives
$\int sp(P')^3=3LI/2$. Consequently $P_n'=nP+sP'$ and
$\|P_l^1\|^2=2L/(2n-1)$ give
\[
 -Ma_1=\frac{f_m}{n+1},\quad
 f_m=\frac{(4m+1)(3m+1)}{2(6m+1)}
             \frac{\binom{2m}{m}^3}{\binom{6m}{3m}} .
\]
The ratio $f_{m+1}/f_m$ is
$\frac{(2m+1)^2(3m+2)(3m+4)(4m+5)}
 {(m+1)^2(4m+1)(6m+5)(6m+7)}<1$,
since the denominator exceeds the numerator by $12m^3+18m^2-5$.
The central-binomial limit gives $f_m\downarrow\sqrt3/\pi>11/20$.
For $m\ge9$, use $f_m\le f_9=15365378600/27636546469$
and $M>.06613$ to obtain the asserted upper bound for $-a_1$.

For $1\le k<l=n-1$ the averages satisfy
\[
 (k+1)d_k a_{k+1}
 =k(2L-\kappa-2k^2)a_k-(k-1)d_{k-1}a_{k-1},
 \qquad d_k=L-k(k+1).
\]
At $k=1$ the last term is omitted. Write $h=P_n'$, $z=P^{(k)}$,
$I_k=\int p^khz^2$ and $J_k=\int sp^kh'z^2$.
{
Testing $(p^{k+1}z')'=-d_k p^kz$ against $hz$ brings down one
derivative of $h$. Integrating that term once more gives
\[
 \begin{aligned}
 I_{k+1}
 &=d_k I_k-\int p^{k+1}h'zz'
  =d_k I_k+\tfrac12\int(p^{k+1}h')'z^2\\
 &=\bigl(d_k-(\kappa-2)/2\bigr)I_k-(k-1)J_k .
 \end{aligned}
\]
Here $(p^{k+1}h')'=p^k[(2-2k)sh'-(\kappa-2)h]$ follows from
$p'=-2s$ and $ph''-4sh'+(\kappa-2)h=0$.
For $k\ge2$ put $w=P^{(k-1)}$, so $w'=z$, and let
$H=\int p^kh'wz$. Testing $(p^kz)'=-d_{k-1}p^{k-1}w$
against $hw$ yields $H+I_k=d_{k-1}I_{k-1}$.
The same equation gives $pz'=2ksz-d_{k-1}w$. Consequently
\[
 \begin{aligned}
 0&=\int(p^{k+1}h'z^2)'\\
  &= (2-2k)J_k-(\kappa-2)I_k
       +2\int p^kh'z(2ksz-d_{k-1}w)\\
  &=2(k+1)J_k-(\kappa-2)I_k-2d_{k-1}H .
 \end{aligned}
\]
All integrations have zero boundary terms because the polynomial
factors are bounded and the differentiated products carry a positive
power of $p$. Eliminating $J_k$ and $H$ now gives
\[
 (k+1)I_{k+1}=k(2L-\kappa-2k^2)I_k-(k-1)d_{k-1}^2 I_{k-1},
\]
where the same identity for $k=1$ follows from the first display.
{Finally \(\mathcal N_{l,k}=\|P_l^k\|^2\) satisfies
\(\mathcal N_{l,k+1}=d_k\mathcal N_{l,k}\) and
\(a_k=-I_k/(\kappa M\mathcal N_{l,k})\).
Dividing by \(-\kappa M\mathcal N_{l,k}\) produces}
the factors $d_k$ on the left and $d_{k-1}$ in the last term
of the claimed recurrence.
} Substitution gives
\[
 \frac{a_3}{-a_1}=\frac{2(2n+1)}{3(n-2)(n+1)},\qquad
 \frac{a_j}{-a_1}=\frac{N_j}{jD}\quad(4\le j\le\min\{5,n-1\}),
\]
where $D=(n-4)(n-2)(n+1)(n+3)$,
$N_4=n^4-15n^2-58n-24$, and $N_5=n^4-6n^3-27n^2-64n-24$.
{By \eqref{eq:odd-velocity-range}, \(M=b_n/S\le M_n/(2S)=1/4\).}
Thus $-a_1>2/(n+1)$,
and the formula for $a_3$ yields $\kappa a_3>8/3$.
For $n\ge7$, $N_4-D=2(n^3-n^2-36n-24)>0$. Substitution of $n=7+x$
proves this directly and gives $\kappa a_4>n/2$.
Finally, when $n\ge19$, $f_m/M>(11/20)/(27/400)>81/10$.
For $n\ge19$, the identities
\[
 nN_4-(n+1)D=n^4-59n^2-62n-24>0,\qquad
 3N_5-2D=n^3(n-14)-55n^2-220n-120>0
\]
follow by expansion. The latter is at least $40n^2-220n-120$.
Thus $na_4>81/40>2$ and $na_5>(81/50)(2/3)(19/20)>1$.
\end{proof}

\section{The velocity profile near and beyond the maximum}\label{v21:profile}

Let \(n\ge7\) be odd, \(\kappa=n(n+1)\), \(\nu=n+1/2\) and
\(N=\sqrt{\kappa-2}\). Write \(u=U/b\), \(g=1-u\), and let \(a\)
{be the colatitude of the northern maximum. From this appendix
onward, we use the colatitude \(\theta\) in angular estimates.
Thus \(s=\cos\theta\), and the latitude in the Introduction is
\(\pi/2-\theta\).
On \(0\le\theta\le\pi/2\), we view \(u,g\) as functions of either
\(\theta\) or the rescaled coordinate \(z=N(\theta-a)\).} By Proposition~\ref{prop:odd-jet-geometry},
\(a\) is the first zero of \(P_n^2(\cos\theta)\) in \(0<\theta<\pi/2\).
In angular coordinates \eqref{eq:odd-differentiated-Legendre} gives
\[
 u_{\theta\theta}+3\cot\theta\,u_\theta+N^2u=0,\qquad 0<\theta\le\pi/2 .
\]
To obtain \(3.14159<\pi<3.14160\), we use
\(\pi/4=4\arctan(1/5)-\arctan(1/239)\), truncating each alternating
series at degree nine and bounding the remainder by the first omitted term.

\paragraph{Location of the maximum.}
For \(n\ge19\) we have
\begin{equation}\label{v21:peak-window}
 \frac{5.13}{\nu}<a<\frac{5.14}{\sqrt{\nu^2-21/16}}
                         <\frac{5.14}{N}.
\end{equation}
To compare the Legendre and Bessel equations, first note that
\(D(\theta)=\csc^2\theta-\theta^{-2}\) increases on
\((0,\pi/2]\). Its derivative has the sign of
\[
 \left(\frac{\sin\theta}{\theta}\right)^3-\cos\theta
 \ge (1-\theta^2/6)^3-(1-\theta^2/2+\theta^4/24)
 =\theta^4(9-\theta^2)/216>0 .
\]
In particular, the cubic lower bound for the sine at \(.4\) gives
\begin{equation}\label{v21:csc}
 0<D(\theta)\le D(.4)\le1850/5329<7/20
                  \qquad (0<\theta\le .4).
\end{equation}
The first positive zero of \(J_2\) lies in \((5.13,5.14)\).
In fact the alternating series
\[
 \frac{8J_2(x)}{x^2}
   =\sum_{j\ge0}\frac{2(-x^2/4)^j}{j!(j+2)!}
\]
has partial sums through \(j=7\) at \(5.13\) and through \(j=8\)
at \(5.14\). The former exceeds \(.0005\) and the latter is below \(-.0004\).
{The alternating-series remainder bounds give
\(J_2(5.13)>0>J_2(5.14)\).
Consecutive zeros of the regular solution \(\sqrt{x}J_2(x)\),
including its zero at the singular endpoint \(x=0\), are more
than \(\pi\) apart by the Dirichlet Poincar\'e inequality,
since the coefficient in its equation is \(1-15/(4x^2)\).
As \(5.14<2\pi\), the zero in \((5.13,5.14)\) is the first
positive zero.}
The coefficient in the equation for
\(\sqrt{\sin\theta}\,P_n^2(\cos\theta)\) is
\(\nu^2-15/(4\sin^2\theta)\). By \eqref{v21:csc} this lies between
the Bessel coefficients \(\lambda^2-15/(4\theta^2)\) for
\(\lambda^2=\nu^2-21/16,\nu^2\), up to \(\theta=.4\).
Both comparison zeros lie in this interval. Sturm comparison gives
\eqref{v21:peak-window}, since the regular solutions are
\(O(\theta^{5/2})\) with vanishing Wronskian at the pole.

For \(n\ge19\) it follows that
\begin{equation}\label{v21:peak-geometry}
 Na>5.1,\qquad \nu a<5.15,\qquad \nu\sin a>5.07,\qquad
 .1895<\frac{\cot a}{\nu}<.195 .
\end{equation}
Indeed \(N/\nu>.997\) and
\(\nu\sin a>5.13-5.13^3/(6\cdot19.5^2)>5.07\).
For the last bounds use \(1-.34a^2<a\cot a<1\), since
\(\sin a-a\cos a=\int_0^a t\sin t\,dt<a^3/3\) and \(a<.27\).
{In particular, \(\nu a<5.15\) and \(\nu\ge19.5\) give
\[
 \frac{\cot a}{\nu}>
 \frac{1-.34(5.15/19.5)^2}{5.15}>.1895 .
\]}

\paragraph{Estimates on the first lobe.}
The local comparison requires only \(Na>5\). We can therefore use
it for smaller degrees once we verify this inequality.
Consecutive interior zeros of \(u_\theta\) are separated by more
than \(\pi/\nu\), by the order-two equation above. As
\(2<\pi N/\nu\), the function \(g\) increases with distance from
the maximum on both halves of \(|z|\le2\). For \(t=|z|\le2\) we claim
\begin{equation}\label{v21:cap-lower}
 g(z)\ge F(t):=\frac{20t^2}{t^3+4t^2+8t+40},
 \qquad g(2)>F(2)=1 .
\end{equation}
Put \(W_x=((x+g)^{-1}-1)_+\) for \(x+g>0\) and \(W=W_0\)
away from \(z=0\). The value of \(W\) at the peak is immaterial
for the weighted integrals. Then
\begin{equation}\label{v21:cap-weight}
 W_x(z)\le\frac{2+.4t-.8t^2+.05t^3}{t^2+2x}
 \qquad (x\ge0,\ x+t^2>0,\ t\le2).
\end{equation}
In particular,
\begin{equation}\label{v21:cap-integrals}
 \int_0^1 z^2W\,dz\le\frac{467}{240},\qquad
 \int_1^2 W\,dz<.56,\qquad
 \int_0^2 z^2W\,dz\le\frac{43}{15}.
\end{equation}

To prove \eqref{v21:cap-lower}, write \(v(t)=g(\pm t)\).
In \(v''+c_\pm v'+v=1\), the equatorward coefficient is at most
\(3\cot a/N<3/5\), and the poleward coefficient is negative.
Thus \(v''+(3/5)v'+v\ge1\). The positive sine kernel gives
\(v\ge G\), where \(G''+(3/5)G'+G=1\) with zero initial data.
Direct differentiation gives
\[
 1-F''-(3/5)F'-F
 =\frac{t^2P(t)}{(t^3+4t^2+8t+40)^3},
\]
\[
 P(t)=t^7-8t^6-76t^5-256t^4-1344t^3-2976t^2+8064t+2560.
\]
Since \(P''<0\) on \([0,2]\) and \(P(0)>0>P(2)\), the polynomial
changes sign exactly once. With \(h=e^{3t/10}(G-F)\) and
\(w=\sin(\sqrt{91}\,t/10)\) we have
\[
 (h'w-hw')'=e^{3t/10}(1-F''-(3/5)F'-F)w .
\]
The Wronskian starts at zero and first increases, then decreases.
Thus \(h/w\) increases from zero and can change monotonicity at most
once. Its value at the right endpoint is positive because
\[
 G(2)=1-e^{-3/5}\left(
 \cos(\sqrt{91}/5)+\frac3{\sqrt{91}}\sin(\sqrt{91}/5)\right)>1 .
\]
Indeed, the Taylor polynomial of degree eight for the cosine gives
an upper bound below \(-8/25\), while \(3/\sqrt{91}<8/25\).
This proves \eqref{v21:cap-lower}. Writing \(F=t^2/(2B)\) with
\(B=1+t/5+t^2/10+t^3/40\), use \(B\ge1\) and
\(B-t^2/2=(2-t)(-t^2+14t+20)/40\ge0\) to obtain
\[
 W_x\le\frac{((1-x)B-t^2/2)_+}{xB+t^2/2}
 \le\frac{B-t^2/2}{x+t^2/2}.
\]
This is \eqref{v21:cap-weight}. Integration at \(x=0\) gives
\eqref{v21:cap-integrals}, using \(\log 2<.7\) in the middle bound.

\paragraph{The poleward side.}
For \(n\ge19\) we have
\begin{equation}\label{v21:polar-support}
 W_x(z)=0\qquad(-Na\le z\le-1.35,\ x\ge0),
\end{equation}
and
\begin{equation}\label{v21:polar-lower}
 g(-t)\ge\min\{1,t^2/2\}\qquad(0\le t\le Na).
\end{equation}
Indeed \(v(t)=g(-t)\) has \(v'\ge0\) towards the pole and satisfies
\[
 v''+v=1+\frac3N\cot(a-t/N)v',\qquad 0\le t<Na .
\]
The coefficient on the right exceeds \(3\cot a/N>.55\) for \(0<t<Na\)
by \eqref{v21:peak-geometry}. Compare with
\(V''-2\alpha V'+V=1\), \(\alpha=.275\), with zero initial data.
For \(\gamma=\sqrt{1-\alpha^2}\) the sine kernel is positive up to
\(t=1.35\), so
\[
 v(t)\ge V(t)=1-e^{\alpha t}
       \big(\cos(\gamma t)-(\alpha/\gamma)\sin(\gamma t)\big).
\]
The first point where \(V=1\) is \(\arccos(\alpha)/\gamma<1.35\),
since \(\arccos(\alpha)<\pi/2-\alpha-\alpha^3/6\).
Monotonicity of \(v\) proves \eqref{v21:polar-support}.

\begingroup
The quadratic bound \eqref{v21:polar-lower} requires only
\(3\cot a/N>.48\). For \(0\le t<Na\) and \(t\le\sqrt2<\pi/2\),
we differentiate the sine integral for \(v''+v\). The nonnegative
cosine kernel gives \(v'(t)\ge\sin t\). Substituting this lower
bound into the sine integral yields
\[
 \begin{aligned}
 v(t)&\ge 1-\cos t+.48\int_0^t\sin(t-r)\sin r\,\dd r\\
     &= 1-\cos t+.24(\sin t-t\cos t)\\
     &\ge t^2/2+t^3(.08-t/24-.008t^2)\ge t^2/2 .
 \end{aligned}
\]
Here \(1-\cos t\ge t^2/2-t^4/24\) and
\(\sin t-t\cos t=\int_0^t r\sin r\,\dd r\ge t^3/3-t^5/30\).
The last bracket is at least \(.08-\sqrt2/24-.016>0\).
If \(Na>\sqrt2\), monotonicity gives \(v(t)\ge v(\sqrt2)\ge1\)
for all remaining \(t\). In both cases the estimate extends to
the pole by continuity.
\par\endgroup

\paragraph{The later positive lobes.}
For \(n\ge19\), put \(w=(\sin\theta)^{3/2}u\). Then
\(w''+Qw=0\), \(Q=\nu^2-3/(4\sin^2\theta)\), with derivatives
in \(\theta\). On \([a,\pi/2]\) we have \(Q>0\) and \(Q'\ge0\),
so \(\mathscr S=w^2+w'^2/Q\) satisfies
\(\mathscr S'=-Q'w'^2/Q^2\le0\). As \(u(a)=1,\ u_\theta(a)=0\),
\begin{equation}\label{v21:sonin}
 n^3\mathscr S(\theta)\le n^3\mathscr S(a)
 <5.14^3\left(1+\frac{9/4}{5.07^2-3/4}\right)<(61/5)^2
 \qquad(a\le\theta\le\pi/2)
\end{equation}
by \eqref{v21:peak-window} and \eqref{v21:peak-geometry}.
In particular,
\begin{equation}\label{v21:later-lobes}
 u_+<.36,\qquad
 n^{3/2}\sin^{3/2}\theta\,u_+\le61/5\qquad (|z|\ge2).
\end{equation}
The poleward assertion follows from \eqref{v21:polar-support}.
On the equatorward side, \eqref{v21:cap-lower} shows that the
first positive lobe ends before \(z=2\). The spacing of critical
points places every subsequent positive maximum beyond
\(a+2\pi/\nu>11.41/\nu\). This includes any positive maximum at
the equator, since \(P_n''(0)=0\).
The sine cubic gives
\[
 n\sin(11.41/\nu)\ge\frac{38}{39}
 \left(11.41-\frac{11.41^3}{6\cdot19.5^2}\right)>10.48 .
\]
Now \eqref{v21:sonin} bounds each such maximum by
\((61/5)/(10.48)^{3/2}<.36\), as required.

\paragraph{{Height of the maximum.}}
{For odd \(n\ge19\) set \(M=b/\sqrt{2n+1}=\max_{[-1,1]}(-P_n'/\kappa)\).
We derive the peak bounds in Lemma~\ref{ind:terminal-moments}
from the Legendre polynomial and the location of \(a\).
For the lower bound, evaluate \(-P_n'/\kappa\) at \(1-13.2/\kappa\)
and set \(z_0=380/\kappa\le1\). Truncating the differentiated
Legendre series after the term of degree eight and using the
decreasing alternating tail gives
\[
 M\ge -\frac12\sum_{i=0}^8\frac{(-6.6)^i}{i!(i+1)!}
 \prod_{p=1}^i\left(1-\frac{p(p+1)}{380}z_0\right)>.06613 .
\]
Indeed the constant term exceeds \(.066131\), the first three
nonconstant coefficients are positive, and each of the remaining
five coefficients is greater than \(-10^{-7}\), by expansion.
For later use, the linear coefficient exceeds \(.00115\).
At the same test point, truncation after the term of degree nine
gives an upper bound. The sum of the absolute values of its
coefficients is less than \(.06730\).
Let \(\theta_0=2\arcsin\sqrt{6.6/\kappa}\) denote this point in
angular coordinates. By \eqref{v21:peak-window} and \(x\le\arcsin x\le x+.18x^3\)
for \(0\le x\le.14\),
\[
 \nu|\theta_0-a|<.03.
\]
Indeed \(5.13<\nu a<5.14/\sqrt{1-21/(16\nu^2)}\).
On \(|t|=|\nu(\theta-a)|\le.422\) one has
\(g_{tt}+3(\cot\theta/\nu)g_t\le1\) and
\(0\le3\cot\theta/\nu<.65\).
Integrating twice from zero and estimating the exponential series
gives \(g\le t^2/[2(1-.65|t|/3)]\le.56t^2\).
This controls the difference between the value at the test point and
the maximum. We conclude
\begin{equation}\label{eq:height-new}
 .06613+.35/n^2<M<.06730/(1-.56(.03)^2)<.0675.
\end{equation}
For the lower bound we retain the constant and linear terms in the
expansion above and use the inequality \(.00115(380)n/(n+1)>.35\).
\par}

\section{Growth in order one and all orders from four onwards}\label{v21:growth}

We use \(s=\cos\theta\) and denote the colatitude of the northern
maximum by \(a\). Set \(N=\sqrt{\kappa-2}\), \(\nu=n+1/2\)
and, unless otherwise indicated, \(z=N(\theta-a)\). In order \(k\),
the terminal mean is \(a_k\). All decimal bounds are rational.
In angular formulas, \(u(\theta), g(\theta)\) stand for
\(u(\cos\theta),g(\cos\theta)\). {We write \(t=T_{\rm edge}\) for the coefficient \(T\) in
\eqref{eq:far} to distinguish it from the rescaled coefficient
below. The edge inequality reads \((g-tK)|_{e^\perp}\ge0\). When we use
\(2n\,e\otimes e\le 2A_k/(n-1)\) and divide the resulting form
by \((n+1)/(n-1)\), the coefficient of \(1/g\) becomes
\[
 T_{\rm form}=\frac{n-1}{n+1}T_{\rm edge}.
\]
In the corresponding differential equations, \(T\) denotes this
rescaled coefficient. We specify any further upper bound separately.\par}

\subsection{Orders five and higher}
\label{sec:high-order-comparison}

Let \(n\ge19\) be odd,
\(5\le k<n\), \(d=\lceil(n-k)/2\rceil\), and set
\[
 \kappa=n(n+1),\qquad u=U/b,\qquad g=1-u,\qquad B=n(n-1)b/2.
\]
Write \(e\) for the unit degree-\((n-1)\) harmonic in the northern
sector \(E_k\), and \(K=(\kappa-A_k)^{-1}\) on that sector.
For each order we choose a coefficient that satisfies both
sufficient conditions for \eqref{eq:far}, namely
\[
 (g-tK)|_{e^\perp}\ge0,\qquad
 t\ge2n+\frac{\kappa}{n-1}(-\langle ue,e\rangle)_+ .
\]
Theorem~\ref{thm:midpoint} then gives growth in \(E_k\) throughout
\(B\le\omega<\omega_k^+(n)\). The comparison uses the peak and
profile bounds in Appendix~\ref{v21:profile} and the terminal
harmonic moments in Appendix~\ref{app:fixed-edge-moments}.
It requires no upper bound on the thresholds in orders five and higher.

\paragraph{Choice of parameters.}
Let \(a\) be the colatitude of the northern maximum,
\(\nu=n+1/2\), \(N=\sqrt{\kappa-2}\), \(z=N(\theta-a)\),
\(Y=n\sin\theta\), and \(W=(g^{-1}-1)_+\).
{In this comparison we retain the full coefficient \(t=T_{\rm edge}\)
of the lifted form. The last column bounds \(t/n\).}
\[
\begin{array}{c|ccc}
 k&t&\delta&{q_0}\\ \hline
 5&2n&.93&2\\
 6&2n+3&.84&2.16\\
 \ge7&2.45n&.69&2.45
\end{array}
\qquad
 \Lambda=\kappa-2n-t .
\]
Direct expansion gives
\begin{equation}\label{eq:highroom}
 \delta(2k+\delta)>10,\qquad
 \Lambda>(n-3+\delta)(n-2+\delta).
\end{equation}
For example, the difference in the second inequality for \(k\ge7\)
is \(.17n-3.0261>0\).

{For the scalar condition write \(M=b/\sqrt{2n+1}\).
Lemma~\ref{ind:terminal-moments} and the peak bounds
\eqref{eq:height-new} give \(a_5>0\) and \(-(n+1)a_1<8.408\).}

The recurrence of Lemma~\ref{ind:terminal-moments}, with \(d_j=n(n-1)-j(j+1)\),
gives \(6d_5a_6\ge-4d_4a_4\) since \(n^2-3n-50>0\).
Here \(d_4/d_5<1.04\) and \(4a_4/|a_1|=N_4/D<1.5\) by the explicit
polynomials in that lemma. These bounds give
\(\kappa(-a_6)_+/(n-1)<3\).

For \(k\ge7\), the scalar condition rests on the bound
\(\sin^2\theta\,|u|\le12.2n^{-3/2}\). For \(\theta\ge a\) it follows
from \eqref{v21:sonin}. For \(\theta<a\) we distinguish two cases.
If \(Y<2\), we use \(|u|\le1/(2M)<25/3\).
When \(2\le Y<5.14\), put \(w=\sin^{3/2}\theta\,u\) and
\(Q=\nu^2-3/(4\sin^2\theta)\).
The equation \(w''+Qw=0\) gives
\((w'^2+Qw^2)'=Q'w^2\ge0\). Applying \eqref{v21:sonin} at \(a\) and using
\(Q\ge(13/16)\nu^2\) gives
\[
 n^{3/2}|w|\le12.2\sqrt{16/13},\qquad
 \sqrt{\sin\theta}\le \sqrt{5.14/19}<\sqrt{13/16}.
\]
The mean of \(\csc^2\theta\) weighted by the square of the harmonic
\(e\) is \((n-1/2)/k\). To see this, consider real orders \(m\)
near \(k\). The free eigenfunction
\((\sin\theta)^m C_j^{m+1/2}(\cos\theta)\), \(j=n-1-k\),
has fixed equatorial parity and eigenvalue \((m+j)(m+j+1)\).
Here \(C_j^\lambda\) denotes the Gegenbauer polynomial. Since the
form domain is common to these orders, we can differentiate the
eigenvalue with respect to \(m\) at \(k\) to obtain the stated mean.
It follows that
\[
 \frac{\kappa}{n-1}(-a_k)_+
 \le \frac{12.2(n+1)\sqrt n}{(n-1)k}<.45 n
\]
by checking \(n=19,\ k=7\) after dividing by \(n\).

\paragraph{Opening the interval at the maximum.}
We turn to the form inequality. By \eqref{eq:regular-lift}, it
suffices to find \(d-1\) negative directions for
\(A_k-\kappa+t/g+2n\,e\otimes e\) with zero trace at \(a\).
We use \(2n\,e\otimes e\le2nI\), restrict to \(a<\theta<\pi/2\),
and extend by zero. {Here the coefficient of \(1/g\) remains
\(t=T_{\rm edge}\).} {Set
\[
 y=\operatorname{arctanh}(\cos\theta),\qquad
 y_a=\operatorname{arctanh}(\cos a),\qquad
 p(y)=\operatorname{sech}^2y.
\]}
The form to be tested is bounded above by
\[
 \int_0^{{y_a}}\left\{|f'|^2+
       \big[k^2-\Lambda p(y)+tWp(y)\big]|f|^2\right\}\,dy .
\]
To compare this form with the free problem on the half-line,
we make the change of variable
\[
 q=e^{6(y-{y_a})},\quad r=e^{-6(y+{y_a})},\qquad
 \tau=y+\tfrac16\log\frac{1-r}{1-q},\qquad
 l=\frac1{\tau'}=\frac{(1-q)(1-r)}{1-qr}.
\]
It maps \([0,{y_a})\) onto \([0,\infty)\), with \(\tau\ge y\) and
\(l'(0)=0\). Direct differentiation gives
\[
 \frac{(l')^2}{4}-\frac{ll''}{2}=9(1-l^2).
\]
Substituting \(f(y)=\sqrt{l(y)}F(\tau(y))\) and integrating the
mixed term by parts, we obtain the upper bound
\[
 \int_0^\infty\left\{|F'|^2+
 \big[k^2-\Lambda p(\tau)+D(y)\big]|F|^2\right\}\,d\tau ,
\]
\begin{equation}\label{eq:higherror}
 D(y)=(\Lambda p(y)-k^2+9)(1-l^2)
        -\Lambda\big(p(y)-p(\tau)\big)+tWp(y)l^2 .
\end{equation}
If \(D\le10\), then \eqref{eq:highroom} bounds this form from
above by the free form of order \(m=k+\delta\) with spectral
parameter \(\Lambda\). We therefore take
\[
 F_j(\tau)=(\operatorname{sech}\tau)^m
 C_j^{m+1/2}(\tanh\tau),\qquad
 0\le j\le n-3-k,\qquad j\equiv k\pmod 2 .
\]
These \(d-1\) functions satisfy the required equatorial condition
and are orthogonal with respect to the weight \(p(\tau)\). Their
free eigenvalues satisfy \((m+j)(m+j+1)<\Lambda\), so the form
is strictly negative on their span. The substitution is legitimate since
\(l\) vanishes linearly at \({y_a}\) and
\(f=O(({y_a}-y)^{1/2+m/6})\), with derivative
\(O(({y_a}-y)^{-1/2+m/6})\). This gives finite derivative energy and
finite potential energy at the quadratic zero of \(g\). The mixed
boundary term \([l'|F|^2/2]_0^\infty\) vanishes.

\paragraph{The uniform bound on \(D\).}
Write \(v=e^{2(y-{y_a})}\), so \(q=v^3\), and \(m_0=k^2-9\).
The bounds \eqref{v21:peak-window} and \eqref{v21:peak-geometry} give \(Na<5.14\),
\(N\sin a>5\) and \(e^{-{y_a}}=\tan(a/2)<2.7/n\).
In particular
\[
 \Lambda\sin^2 a<26.5(1-3.5/n),\quad
 p(y)\le\sin^2a/v,\quad
 (1-q)(1-r)\le l\le1-q,\quad
 2.3n^2r<.01 .
\]
For the first inequality use \(\Lambda\le n^2-3n\),
\(\sin a<5.14/N\) and \(n\ge19\).

First let \(Y\le9.38\). Since \(\tanh y=\cos\theta>.84\),
integration of \((\log p)'=-2\tanh y\) gives
\[
 \frac{p(\tau)}{p(y)}
 \le\left(\frac{1-q}{1-r}\right)^{.28}
 \le1-.28(q-r).
\]
In this region \(W=0\) whenever \(z\ge2\). In fact,
\eqref{v21:cap-lower} and its proof give \(g(2)>1\), and the next
positive lobe of \(u\) begins beyond \(\theta=10.10/\nu\).
Indeed, \(w(a)>0\),
\(w'(a)/w(a)=1.5\cot a\), and \(Q<\nu^2\), so comparison with
frequency \(\nu\) puts the second zero after \(a\) beyond
\[
 a+\frac{3\pi/2+\arctan(1.5\cot a/\nu)}{\nu}
 >10.10/\nu
\]
by \eqref{v21:peak-window} and \(\cot a/\nu>.189\).
The sine cubic gives \(n\sin(10.10/\nu)>9.38\).

For \(0<z\le2\), \eqref{v21:cap-lower} gives
\(z^2W\le2+.4z-.8z^2+.05z^3<2.06\).
Moreover
\[
 \sqrt v=\frac{\tan(a/2)}{\tan(\theta/2)},\qquad
 \sin\theta\,(1-\sqrt v)\le\theta-a .
\]
Thus \(v\ge1/2\) there, since \(N\sin\theta\ge5+.92z\) on this cap
by \(\theta\le7.14/N\).
Using \(l\le1-v^3\) and Cauchy--Schwarz,
\[
 tWp(y)l^2\le\frac{2.06t}{N^2}
 \left(\sum_{j=0}^5v^{j/2}\right)^2
 \le\frac{12.36{q_0}}{n}\sum_{j=0}^5v^j .
\]
{To bound \(D\) in \eqref{eq:higherror}, we use
\((1-q)(1-r)\le l\le 1-q\), which gives
\[
 q(2-q)\le 1-l^2\le q(2-q)+2r .
\]
We apply the upper bound to the term with coefficient \(\Lambda p(y)\)
and the lower bound to the one with coefficient \(-m_0\).
Since \(p(\tau)/p(y)\le1-.28(q-r)\), this yields
\[
 D\le \Lambda p(y)\bigl\{q(1.72-q)+2.28r\bigr\}
      -m_0q(2-q)+tWp(y)l^2 .
\]
Here \(2.28\Lambda p(y)r\le2.3n^2r<.01\).
Substituting \(q=v^3\) and \(p(y)\le\sin^2 a/v\), we obtain} \(D\le .01+P(v)\), where
\[
 P(v)=26.5(1-3.5/n)v^2(1.72-v^3)
       -m_0(2v^3-v^6)+\frac{12.36{q_0}}{n}\sum_{j=0}^5v^j .
\]
For \(v<1/2\) the last term can be omitted since \(W=0\).
Replacing \(m_0\) by \(16\) and \(1-3.5/n\) by \(1\) gives an upper
bound. Since \(-26.5v^5+16v^6\le0\), the remaining expression is at
most \(26.5(1.72)v^2-32v^3<7.5\).
For \(1/2\le v\le1\), bound \(P\) from above by using
\((m_0,{q_0})=(16,2)\) for \(k=5\) and \((27,2.45)\) for \(k\ge6\).
The following coefficient estimate bounds the polynomial uniformly.
At \(s=1/n=0,1/19\), respectively, the largest coefficient of
\((1+x)^6P((1/2+x)/(1+x))\), after division of the coefficient of
\(x^j\) by \(\binom6j\), is below \(9.51,9.91\) for the first pair and
\(4.5,5.5\) for the second. These bounds follow by expansion, or by
taking the maximum over \(0\le j\le6\) of
\[
 \sum_{i=0}^j\frac{\binom ji}{\binom6i}
         \frac{P^{(i)}(1/2)}{2^i i!}.
\]
All coefficients are affine in \(s\), so \(P(v)<9.91\) throughout.

Finally let \(Y\ge9.38\). From \eqref{v21:later-lobes},
\[
 Y^2 W\le
 \min\left(.6Y^2,\frac{12.2\sqrt Y}{1-12.2Y^{-3/2}}\right)
 \le62.5\max(1,Y/19).
\]
The two upper bounds coincide at \(Y=(12.2\cdot8/3)^{2/3}\).
Between this point and \(19\) the second function attains a
minimum but has no interior maximum. Beyond this interval its ratio to \(Y\) decreases.
Set \(m_1=\min(k,7)^2-9\).
Dropping the nonpositive difference in \eqref{eq:higherror} and using
\(\sqrt v\le5.14/Y\) gives
\[
 D\le .01+2(5.14/Y)^6\big[(1-3/n)Y^2-m_1\big]_+
       +\frac{62.5{q_0}}{n}\max(1,Y/19).
\]
The middle term decreases for \(Y\ge9.38\) since
\(4(1-3/n)9.38^2>6m_1\).
For \(Y\le19\) put \(Y=9.38\) in that term and check the resulting
affine function at \(1/n=0,1/19\). In order \(5\), order \(6\)
and orders \(k\ge7\) its respective upper bounds, including the
other two terms, are \(9.74,9.67,9.92\). For \(Y\ge19\), use
\(Y\le n\) to get \(D\le .01+2(5.14)^6/19^4+62.5(2.45)/19<8.5\).
This proves \(D<10\), completing the comparison.

\paragraph{A short bound for the returning lobes.}
In the notation of the preceding comparison, for \(n\ge19\),
\begin{equation}\label{eq:tail-linear}
 n\int_{a+2/N}^{\pi/2}W\,d\theta
  <L(n):=2.53+.035(n-19).
\end{equation}
Write \(A_0=10.10\), \(t=A_0/\nu\), \(v=\sin t\), \(C=12.2\) and
\(\sigma=.991\). As shown above, the next positive lobe begins
after \(t\). Starting at its first zero, we write
\(w=R\sin\phi,\ w'=\nu R\cos\phi\) with initial angle \(\phi=0\).
By \eqref{v21:sonin}, \(R<Cn^{-3/2}\). Since \(\nu v>9.64\) by the sine cubic,
\[
 \sigma\nu<\phi'=\nu-\frac{3\sin^2\phi}{4\nu\sin^2\theta}\le\nu,
 \qquad \theta\ge t+\phi/\nu .
\]
Also \(u_+<.36\) on these lobes, by \eqref{v21:later-lobes}.
Hence \(W\le u_++u_+^2/.64\).

Let \(I_j=n\int_{a+2/N}^{\pi/2}u_+^j\,d\theta\).
The antiderivatives of
\((\sin\phi)_+-1/\pi\) and \((\sin\phi)_+^2-1/4\) that vanish at
zero are bounded above by \(17/16\) and \(7/8\), respectively,
as we see by maximizing over one period. Integrating by parts against
the decreasing weights \(\sin^{-3j/2}(t+\phi/\nu)\)
and enlarging the phase interval to \([0,\nu(\pi/2-t)]\) gives
\[
\begin{aligned}
 I_1&\le\frac C{\sigma\sqrt n}
 \left(\frac{17}{16\nu v^{3/2}}
 +\frac1\pi\left[\frac{2\cos t}{\sqrt v}-J\right]\right),\\
 I_2&\le\frac{C^2}{\sigma n^2}
 \left(\frac7{8\nu v^3}
 +\frac{\cos t}{8v^2}+\frac18\log\cot(t/2)\right),\qquad
 J=\int_t^{\pi/2}\sqrt{\sin\theta}\,d\theta .
\end{aligned}
\]
Here the integrals of \(\sin^{-3/2}\theta\) and
\(\sin^{-3}\theta\) were evaluated by parts.

For \(q=t^2<.27\) the Taylor bounds
\(v/t\ge1-q/6,\ \cos t\le1-q/2+q^2/24\) give
\(\cos t\le(v/t)^2\) and
\(\cos t/\sqrt{v/t}\le1-.4q\) by squaring.
Also \(J\ge 1.5-\pi/8-.75q\) by
\(\sqrt x\ge(3x-x^2)/2\) on \([0,1]\).
Using \(\log\cot(t/2)\le\log(2/t)\) and the decrease of
\(\nu^{-2}\log(2\nu/A_0)\), we get
\[
 I_2\le\frac{C^2}{\sigma}\left(\frac{39}{38}\right)^2
 \left(\frac7{8(9.64)^3}+\frac1{8A_0^2}+\frac{1.36}{8(19.5)^2}\right)
 <.42 .
\]
Likewise,
\[
\begin{aligned}
 I_1&\le\frac C\sigma\left[
 \sqrt{\frac{39}{38}}\left(\frac{17}{16(9.64)^{3/2}}
      +\frac2{\pi\sqrt{A_0}}\right)
 -\frac{1.5-\pi/8}{\pi\sqrt n}
 -\left(\frac{.8}{\pi\sqrt{A_0}}-\frac{.75}{\pi\sqrt{19}}\right)
       \left(\frac{38A_0}{39n}\right)^2\right]\\
 &<2.942-4.33/\sqrt n-30/n^2 .
\end{aligned}
\]
{Combining the two estimates gives
\begin{equation}\label{eq:tail-sharp}
 n\int_{a+2/N}^{\pi/2} W\,d\theta
 \le I_1+I_2/.64 <3.60-4.33/\sqrt n-30/n^2 .
\end{equation}
}
The right side is less than \(2.53\) at \(19\), with derivative
less than \(.035\) thereafter. This proves \eqref{eq:tail-linear}.

\subsection{Order four by a direct phase comparison}
\label{sec:four-direct}

For odd \(n\ge19\) and \(k=4\), retain the notation of Subsection~\ref{sec:high-order-comparison}.
We prove \eqref{eq:far} with {\(t=T_{\rm edge}=2n\)}.
Lemma~\ref{ind:terminal-moments} gives \(a_4>0\).
On the full northern sector,
\[
 2n\,e\otimes e\le\frac{2}{n-1}A_4
\]
by orthogonality and \(A_4e=n(n-1)e\). Thus, after division by
\((n+1)/(n-1)\), the lifted form (L) is bounded above by
\(A_4-n(n-1)+T/g\), where
{\(T=T_{\rm form}=2n(n-1)/(n+1)\).}
Restrict to \(a<\theta<\pi/2\) with zero trace at \(a\), and
extend by zero. The substitution \(y=\sqrt{\sin\theta}\,f\)
bounds the resulting form by
\[
 \int_a^{\pi/2}\big\{|y'|^2+(TW-P^2)|y|^2\big\}\,d\theta,
 \qquad P=\sqrt{\mu^2-H\csc^2\theta},
\]
where \(H=63/4\) and \(\mu^2=(n-3/2)^2-2+4n/(n+1)\).
The equatorial condition is Neumann. Here \(P\) is positive and
increasing since \(\mu\sin a>4.55>\sqrt H\) by \eqref{v21:peak-geometry}.
To obtain \(d-1=(n-5)/2\) negative directions, we first bound
the free phase from below and then estimate the phase loss due to
the variable frequency and the potential.

\paragraph{Free action.}
We claim that
\begin{equation}\label{eq:four-action}
 \int_a^{\pi/2}P\,d\theta>\frac{n-6}{2}\pi+.30+\frac{6.7}{n}.
\end{equation}
Set \(U_*=\mu\sin a\), \(c=\sqrt H\) and
\(J(v)=\sqrt{v^2-c^2}-c\arccos(c/v)\).
The integral from \(\arcsin(c/\mu)\) to \(\pi/2\) is
\(\pi(\mu-c)/2\), by the substitution
\(\cos\theta=\sqrt{1-c^2/\mu^2}\sin t\).
The contribution from the turning point to the maximum is
\[
 \int_c^{U_*}\frac{\sqrt{1-c^2/v^2}}{\sqrt{1-v^2/\mu^2}}\,dv
 \le(1+17/n^2)J(U_*),
\]
since \(U_*<5.14\) and \(\mu/n>17.5/19\).
The location estimate \eqref{v21:peak-window} gives
\[
 U_*<5.14-\frac{9.4}{n}-\frac{17}{n^2}.
\]
Indeed \(Na<5.14\) and \(5.13/\nu<a<.27\) imply
\[
\begin{aligned}
 n(1-\mu/N)&\ge n(4n-6.25)/[(n+.5)(2n-.9)]>9.4/5.14,\\
 n^2\mu(a-\sin a)&\ge n^2\mu(5.13/\nu)^3(1/6-.27^2/120)>17 .
\end{aligned}
\]
Since \(J\) is convex, its secant on \([4.55,5.14]\) gives
\[
 J(U_*)\le J(5.14)-.569(5.14-U_*),\qquad
 J(5.14)<.534,\qquad
 \tfrac{\pi}{2}(4.5-c)-J(5.14)>.301 .
\]
These fixed inequalities follow, for instance, by writing
\(\arccos(c/v)=2\arctan(\sqrt{v^2-c^2}/(v+c))\) and using the
alternating series through degree \(15\) with its first omitted term.
Now \(\mu>n-1.5+.9/n\), and
\(.9\pi/2+.569(9.4)>6.7\). This proves \eqref{eq:four-action}.

\paragraph{Phase loss.}
{For each \(M_{\rm cut}>0\), set
\(V_{M_{\rm cut}}=\min\{TW,M_{\rm cut}\}\) and consider
\[
 y''+(P^2-V_{M_{\rm cut}})y=0,\qquad y(a)=0,\qquad y'(a)=1.
\]}
The lifted angle \(\beta=\arg(y'+iPy)\), starting at zero, obeys
\[
 \beta'=P+\frac{P'}{2P}\sin(2\beta)-\frac{{V_{M_{\rm cut}}}}{P}\sin^2\beta .
\]
For each endpoint \(\theta\), comparison on \([a,\theta]\) with
the constant frequency \(P(\theta)\) gives
\(0\le\beta(\theta)\le P(\theta)(\theta-a)\).
Indeed the angle defined with that constant frequency has derivative
at most \(P(\theta)\), and agrees with \(\beta\) at the endpoint.
Thus the middle term is nonnegative up to
\(\theta_*=a+\pi/(2\mu)\), and its total negative part is bounded by
\[
 \frac12\log\frac{P(\pi/2)}{P(\theta_*)}
 \le-\frac14\log(1-H/36)<.145.
\]
Here \(\mu\sin\theta_*>6\) follows from
\(w=\mu a+\pi/2>5.13(17.5/19.5)+\pi/2>6.17\) and
\(\mu\sin\theta_*\ge w-w^3/(6\mu^2)\), since \(\mu>17.5\)
and \(w<6.72\).

On \(0\le z=N(\theta-a)\le1\) we have
\(\sin^2\beta/P\le P z^2/N^2\). On \(1\le z\le2\) and on the
later positive lobes, we bound the same quantity by \(1/P\).
More precisely, setting \(P_1=P(a+1/N)\), we have
\[
 \frac{nP_1}{N^2}\le.77(1-2/n),\qquad
 \frac n{P_1}<1.61,\qquad \frac nP<1.23
 \quad\text{on later positive lobes}.
\]
For the first bound use \(\mu\sin(a+1/N)<6.14\) and
\(n\mu/N^2\le1-2/n\). For the next two use
\(n\sin(a+1/N)>5.87\) by the sine cubic, \(Y\ge9.38\) on later
positive lobes, and \(\mu/n>17.5/19\).
The profile bounds \eqref{v21:cap-integrals}, \eqref{v21:cap-weight} and \eqref{eq:tail-linear} give
\[
 \int_0^1 z^2W\,dz\le467/240,\qquad
 \int_1^2 W\,dz<.56,\qquad
 n\int_{a+2/N}^{\pi/2} W\,d\theta < L(n) .
\]
Consequently
\[
 \int_a^{\pi/2}\frac{{V_{M_{\rm cut}}}}{P}\sin^2\beta\,d\theta
 \le\frac{2(n-1)}{n(n+1)}B_*(n)<.155+\frac{6.7}{n},
\]
where
\[
 B_*(n)=.77(1-2/n)\frac{467}{240}+.56(1.61)
                   +1.23L(n).
\]
For the last strict bound compare \(B_*(n)\) with
\((.155n+6.7)(n+1)/(2(n-1))\). At \(19\) the former is less
than \(5.355\) and the latter exceeds \(5.358\).
The derivative of \(B_*\) is at most
\(1.54(467/240)/19^2+1.23(.035)<.052\),
while that of the latter function is at least
\(.155/2-6.855/18^2>.056\).
Together with \eqref{eq:four-action} this yields
{\(\beta(\pi/2)>(n-6)\pi/2\). For each fixed truncation \({M_{\rm cut}}\),
the Dirichlet condition at \(a\) fixes the initial angle at zero.
The \(j\)th Dirichlet--Neumann level corresponds to the terminal
angle \((j-\tfrac12)\pi\), \(j\ge1\), since \(P(\pi/2)>0\).
As
\[
 \frac{n-6}{2}\pi=\bigl((d-1)-\tfrac12\bigr)\pi ,
\]
Sturm oscillation gives at least \(d-1=(n-5)/2\) strictly negative
eigenvalues. For fixed \(n\) the strict margin is independent of
\({M_{\rm cut}}\). By continuity of the comparison bounds we can decrease
\(\mu^2\) slightly, keeping \(T\) and \(W\) fixed, and retain this
count for every \({M_{\rm cut}}\).}

{To pass to the singular potential, let \({q_{M_{\rm cut}}}\) denote the comparison
form with \(TW\) replaced by \({\min\{TW,M_{\rm cut}\}}\), on
\(\{y\in H^1(a,\pi/2):y(a)=0\}\). Decreasing \(\mu^2\) by
\(\varepsilon>0\) adds \(\varepsilon\|y\|_2^2\) to this form. Thus
for some \(\varepsilon\) independent of \({M_{\rm cut}}\) the first
\(d-1=(n-5)/2\) eigenvalues of \({q_{M_{\rm cut}}}\) are at most \(-\varepsilon\).
The corresponding orthonormal eigenfunctions \({y_{j,M_{\rm cut}}}\) are bounded
in \(H^1\), since \({q_{M_{\rm cut}}}[y]\ge\|y'\|_2^2-\mu^2\|y\|_2^2\).
Along a common subsequence they converge weakly in \(H^1\) and
strongly in \(L^2\) to orthonormal functions \(y_j\) with \(y_j(a)=0\).
For \(y=\sum_j c_jy_j\), \({y_{M_{\rm cut}}}=\sum_j c_j{y_{j,M_{\rm cut}}}\) and any fixed
cutoff \(m\), lower semicontinuity gives
\[
 q_m[y]\le\liminf_{{M_{\rm cut}}\to\infty}q_m[{y_{M_{\rm cut}}}]
 \le\liminf_{{M_{\rm cut}}\to\infty}{q_{M_{\rm cut}}}[{y_{M_{\rm cut}}}]\le-\varepsilon\sum_j |c_j|^2 .
\]
Letting \(m\to\infty\) by monotone convergence proves
\(\int_a^{\pi/2}W|y|^2\,d\theta<\infty\) and preserves the strict
negative bound on every nonzero vector in the limiting span.}
The lift and Theorem~\ref{thm:midpoint} give growth for \(B\le\omega<\omega_4^+(n)\).

\subsection{Order one and the polar interval}
\label{sec:one-direct}

Let \(n\ge19\) be odd and \(k=1\). To prove growth throughout
\(B\le\omega<\omega_1^+(n)\), we combine the phase estimate on the
central interval with a single trial function on the polar interval.
Set
\[
 t=2n+\frac{8.41n}{n-1}\left(1-\frac{6(n-1)}{\kappa}\right).
\]
It suffices to show \((g-tK)|_{e^\perp}\ge0\).
Indeed use Theorem~\ref{thm:midpoint} with
{\(T=T_{\rm edge}=t\)} and \(R=6(n-1)\).
Then \(t>2n\) and
\[
 2n-\frac{\kappa-R}{n-1}a_1<t
\]
since \(-(n+1)a_1<8.408\) by Lemma~\ref{ind:terminal-moments}.

\paragraph{The central interval.}
As in order four, we use \(2n\,e\otimes e\le2A_1/(n-1)\).
It suffices to find \(d-1\) negative directions for
\(A_1-n(n-1)+T/g\), where {\(T=T_{\rm form}=t(n-1)/(n+1)\)}
and \(d=(n-1)/2\). The equatorial condition is now Dirichlet.
We apply the preceding phase calculation with
\[
 H=3/4,\quad
 \mu^2=n(n-1)+1/4-T=(n-1.5)^2-D,\quad
 D=6.41-\frac{4.41}{n+1}-\frac{50.46(n-1)}{(n+1)^2}.
\]
From \(3.9<D<6.41-47/n\) we have
\(T/n=2+(D-2)/n<2+4.41/n-47/n^2<2.11\),
\(\mu>n-1.7\), and
\[
 \frac{1.95}{n}<n-1.5-\mu
 =\frac{D}{n-1.5+\mu}
 <\frac{3.205}{n}-\frac{18.37}{n^2}.
\]
The upper bound uses \((6.41-47/n)/(2n-3.2)\).
Moreover \(N>\nu-1.2/n\), so
\(n(1-\mu/N)>1.98\), and \(\nu/\mu<1+2.42/n\).
By \eqref{v21:peak-geometry}, \(\mu\sin a>4.49\). Thus the frequency
\(P=(\mu^2-H\csc^2\theta)^{1/2}\) obeys
\(P\ge\mu-.38\csc^2\theta/\mu\) for \(\theta\ge a\).
Since \(Na<5.14\) and \(\cot a<.195\nu\), we obtain
\[
\begin{aligned}
 \int_a^{\pi/2}P\,d\theta-\frac{n-5}{2}\pi
 &\ge\frac{\pi}{2}(\mu-n+5)-\mu a-\frac{.38\cot a}{\mu}\\
 &>.283+\frac{4.95}{n}+\frac{28.8}{n^2}.
\end{aligned}
\]
The logarithmic term in the angle equation costs at most
\(\tfrac12\log(P(\pi/2)/P(a))<.01\).
On the first unit interval in \(z=N(\theta-a)\), we use
\(\sin^2\beta/P\le Pz^2/N^2\) and \(P<n\).
Farther from the maximum, \(n/P<1.12\) since \(n\sin(a+1/N)>5.87\).
The same three profile integrals as in order four now bound the
loss due to \(V\) by
\[
 \frac{2.11}{n}\left\{\frac{467}{240}
             +1.12\left(.56+L(n)\right)\right\}
 <.273+\frac{4.95}{n}+\frac{28.8}{n^2}.
\]
After multiplication by \(n\) the inequality holds at \(19\),
and the derivative of the left side is at most
\(2.11(1.12)(.035)<.083\), while that of the right side is
at least \(.273-28.8/19^2>.19\).
{Thus \(\beta(\pi/2)>(n-5)\pi/2=(d-2)\pi\).
Here the equatorial condition is Dirichlet, so the successive
terminal angles are \(j\pi\), \(j\ge1\). Sturm oscillation gives
at least \(d-2\) strictly negative eigenvalues for every truncation.
The same uniform argument as in Subsection~\ref{sec:four-direct}
preserves these \(d-2\) negative directions in the singular limit.
The remaining direction will be supported on the polar interval.}

\paragraph{One polar direction.}
On \(0<\theta<a\) take the Liouville trial
\(y=\theta^{3/2}(a-\theta)^{5/4}\).
By \eqref{v21:polar-lower}, \(T/g\le T+2T/[N^2(a-\theta)^2]\),
where \(2T/N^2<5/16\). Using \(\csc^2\theta\le1+\theta^{-2}\)
and beta integration, the quotient is at most
\[
 \frac{143}{8a^2}+\frac34-n(n-1)+T
 <.68\nu^2+\frac34-n(n-1)+2.11n<0.
\]
Here \(143/8\) is \(15/4\) times the mean of \(1/[x(1-x)]\)
for the density proportional to \(x^3(1-x)^{5/2}\) on \((0,1)\),
as follows by differentiating the trial function twice.
The first strict inequality uses \(a>5.13/\nu\).
The polar trial has support disjoint from the central interval
up to their common endpoint. It supplies the last negative direction,
so the lift and the criterion above give the order-one assertion.

\section{Comparing the thresholds in orders two, three and four}\label{v21:levels-proof}

\subsection{A direct upper bound in order two}\label{sec:two-direct}
For every odd \(n\ge19\) we prove
\[
                         h_2<\tfrac74 n^{2/3}.
\]
We compare the phase delay caused by the potential with the
surplus phase of the free solution at the equator. Up to the first
zero of the perturbed solution, we integrate a differential
inequality for an arctangent of the delay. Beyond that zero, the
distance from the first free zero bounds the sine of the phase
directly.

Set \(h=\tfrac74 n^{2/3}\), \(x=3/n^2\), \(T=\tau_x\),
\(\mu^2=\nu^2-T\), \(\rho=T/N^2\), \(W_x=[(x+g)^{-1}-1]_+\).
Here \(0<T<2n\). By \eqref{aoStr:top-formula} and Lemma~\ref{oddrev:g-test}
it suffices to find \(d=(n-1)/2\) strictly negative directions for
\(Q(x)\). In Liouville coordinates it is bounded above by
\[
 -\partial_\theta^2-\mu^2+\tfrac{15}4\csc^2\theta+T W_x ,
\]
with the regular pole condition and Neumann condition at the equator.

\paragraph{The free zero and the free surplus.}
Write \(H=15/4\), \(m=n-1/2\) and \(z=N(\theta-a)\).
Let \(z_0=N(\theta_0-a)\) denote the first interior zero of the
solution regular at the pole for frequency \(\mu\) with \(TW_x\) omitted.
At frequency \(\nu\) the first zero is \(a\). Put
\(r^2=(\mu^2-H)/(\nu^2-H)\). Since \(r\cot(r\theta)\ge\cot\theta\),
\[
 r^2(\nu^2-H\csc^2(r\theta))\le\mu^2-H\csc^2\theta .
\]
Sturm comparison with the dilated solution gives
\(a<\theta_0\le a/r\). As \(\sqrt{\mu^2-H}>m\),
\(\sqrt{\nu^2-H}>n\), and \(Na<5.14\), it follows that
\[
 nz_0\le nNa(r^{-1}-1)
 <\frac{2.57\,T/n}{(1-.5/n)(1-.25/n)} .
\]

For \(t=n/19\) the scalar bounds needed below are
\[
 T/n<.856\,t^{1/2},\qquad n\rho<.82\,t^{1/2},
 \qquad nz_0<2.30\,t^{1/3}.
\]
Indeed put \(y=n^{-1/3}\) and \(f=T/n=2-3.5y+3y^3+3y^6\).
The function \(yf\) increases for \(0<y\le3/8\) since
\(2-7y+12y^3>0\) there. Also \(n\rho\le f/(1+.89y^3)\)
and \(y^{3/2}f/(1+.89y^3)\) increases on this interval.
Multiplying its derivative by \(2(1+.89y^3)^2/\sqrt y\)
gives at least \(6-17.5y+21y^3>0\).
Thus the bounds follow by evaluation at \(n=19\).

Let \(p^2=(\mu^2-H\csc^2\theta)/N^2\). With \(Y=N\theta\),
\(p\) increases and \(.60<p<1\) for \(Y\ge2.7\).
In fact \(\mu^2/N^2>.90\), \(T>9/4\), and at \(Y=2.7\)
we can use \(\csc^2\theta<\theta^{-2}+.35\).
Normalize each regular free solution \(w\) at frequency \(\lambda=m,\mu\)
to be positive near the pole. For \(Y\ge2.7\) take the continuous angle
\(\beta_\lambda=\arg(w_z+i p w)\) starting in \((0,\pi/2)\) at \(Y=2.7\).
Both solutions are still positive and increasing there.
Indeed up to \(Y_*=\sqrt H\) they are convex, hence
\(w(Y_*)\le Y_* w_Y(Y_*)\). On the rest of the segment the
squared frequency in \(Y\) is at most \(1-H/(2.7)^2<1/2\).
Comparison with the constant frequency \(1/\sqrt2\) gives the claim,
since \(Y_*\tan((2.7-Y_*)/\sqrt2)<\sqrt2\).

With primes denoting \(z\)-derivatives,
\[
 \beta_\lambda'=p+\frac{p'}{2p}\sin(2\beta_\lambda)
 -\frac{\mu^2-\lambda^2}{N^2 p}\sin^2\beta_\lambda .
\]
In particular \(\beta_m'\le1\), because
\(p'/(2p)\le(1-p^2)/(2Yp^2)\le1-p\).
Sturm comparison gives \(\beta_\mu\ge\beta_m\), so
\[
 [p(\beta_\mu-\beta_m)]'
 \ge \frac{\mu^2-m^2}{N^2}\sin^2\beta_m .
\]
The equatorial angle \(\beta_m\) is \((d-1/2)\pi\).
Thus \(\int_{Y\ge2.7}\sin^2\beta_m\,dz\ge(d-1)\pi/2\)
by inserting the factor \(\beta_m'\le1\) and integrating.
As \(p<1\), the free equatorial surplus \(\Delta=\beta_\mu-\beta_m\)
satisfies
\[
 \frac{\Delta}{\rho}>
 \frac{\pi}{4}\frac{(n-3)(\mu^2-m^2)}{T}
 \ge\frac{\pi}{4}\frac{16}{19}
 \frac{3.5n^{2/3}-3-3/n}{.856\,t^{1/2}}>16.8 .
\]

\paragraph{A phase estimate through the first zero.}
By \eqref{v21:polar-support} we can start at \(z=-1.35\), since
\(W_x=0\) farther poleward. There \(Y\ge Na-1.35>3.75\)
and \(p>.79\). Similarly \(p_0^2:=p(z_0)^2>.75\) and
\(p^2>.81\) for \(z\ge2\), using \(Na>5.10\) and
\(\csc^2\theta<\theta^{-2}+.35\) at the cutoffs \(Y=5.10,7.10\).

Let \(\beta=\arg(w_z+i p w)\) denote the continuous angle for the
perturbed regular solution and \(\beta_0=\beta_\mu\) the free angle,
with \(\beta_0(z_0)=\pi\). The two angles agree initially, and
comparison gives \(\beta\le\beta_0\).
With primes denoting \(z\)-derivatives,
\[
 \beta'=p+\frac{p'}{2p}\sin(2\beta)-\frac{\rho W_x}{p}\sin^2\beta,
 \qquad E:=\frac{\beta_0-\beta}{\rho p},\qquad
 E'\le W_x\frac{\sin^2\beta}{p^2}.
\]
The inequality follows from \(p'\ge0\) and the Lipschitz bound for
the sine. For \(z\le z_0\), writing \(v=z_0-z<1.5\), we have
\[
 \pi-p_0 v\le\beta_0\le\pi,\qquad
 \frac{\sin\beta_0}{p}\le1.02 v .
\]
In fact on the last quadrant \(\beta_0'\le p_0\), and
\(p_0v<\pi/2\). Since \(\csc^2\theta-\theta^{-2}\) increases,
\[
 \frac{p_0}{p}-1
 \le\frac{15v}{8(.79)^2}
       \frac{1/3.75+1/5.10}{3.75\cdot5.10}<.074v
 \quad(v>0).
\]
Also \(\sin(p_0v)/(p_0v)\le1-.11v^2\) by the sine series, and
\((1+.074v)(1-.11v^2)<1.02\).

As long as \(\beta\le\pi\), it follows that
\[
 |\sin\beta|/p\le 1.02(z_0-z)_++\rho E .
\]
For \(z\ge z_0\) this uses \(\beta_0\ge\pi\).
By Cauchy--Schwarz,
\[
 \big[4\arctan(E/4)\big]'
 \le W_x\big[1.02^2(z_0-z)_+^2+16\rho^2\big].
\]
Once \(\beta\) reaches \(\pi\), it cannot cross that level downwards.
From then on, \(0\le(\beta-\pi)/p\le(\beta_0-\pi)/p\le z-z_0\),
since the derivative of the last quotient is at most one.
Thus on \([-1.35,2]\) the delay satisfies
\[
 E\le 4\tan\big(I/4+4J\big)+\int_0^2W_x z^2\,dz,\qquad
 I=1.02^2\int_{-1.35}^{2} W_x(z_0-z)_+^2\,dz,\quad
 J=\rho^2\int_{-1.35}^2 W_x\,dz ,
\]
provided the tangent argument is below \(\pi/2\).

\paragraph{Three elementary moments.}
On \(0<z\le2\), \eqref{v21:cap-lower} gives
\[
 W_x\le\frac{2+.4z}{z^2+2x},\qquad W_x z^2\le 2+.4z-.7z^2 .
\]
On \(0\le v\le1.35\), \eqref{v21:polar-lower} gives \(W_x(-v)\le2/(v^2+2x)-1\).
Hence \(\int_0^2W_x z^2\,dz<2.94\), and
\[
 J<\frac{.82^2}{19}
   \left(\frac{2\pi}{\sqrt6}+\frac{.4\log n}{n}\right)<.094 .
\]
For \(i=0,1,2\) put \(J_i=\int_0^{1.35}v^i W_x(-v)\,dv\).
Integrating the poleward bound gives
\begin{align*}
 J_0&\le\pi n/\sqrt6,\\
 J_1&\le\log(1+1.35^2 n^2/6)-1.35^2/2<3.80+2\log t ,\\
 J_2&\le1.88-\frac{\pi\sqrt6}{n}+\frac{12}{1.35 n^2}
 <1.88-.38/t .
\end{align*}
Using \(W_x\le1/x\) on \(0\le z\le z_0\),
\begin{align*}
 I/1.02^2
 &\le J_2+2z_0 J_1+z_0^2 J_0+z_0^3/(3x)\\
 &<1.88-.38/t+(.920+.485\log t)t^{-2/3}
       +.358 t^{-1/3}+.072 <3.01 .
\end{align*}
Indeed, the term containing the logarithm decreases as a whole,
and \(.358s-.38s^3<.134\) for \(0\le s\le1\).
Thus \(I<3.14\) and \(4\tan(I/4+4J)<9.3\).
{Finally \(W_x\le W\) and \(dz=N\,d\theta\), so the
returning-lobe estimate \eqref{eq:tail-sharp} gives}
\[
 \int_{z\ge2} W_x\,dz
 <\frac Nn(3.60-4.33/\sqrt n-30/n^2)<3.60,
\]
since \(N/n<1+1/(2n)\).
Integrating \(E'\le W_x/p^2\) there yields
\[
 E\big(N(\pi/2-a)\big)<9.3+2.94+\frac{3.60}{.81}<16.7 .
\]
Since \(p<1\), the phase loss at the equator is less than
\(16.7\rho<\Delta\). The terminal angle therefore exceeds the
Neumann level of degree \(n-1\), and Sturm oscillation gives
all \(d\) strictly negative directions.

\subsection{Order three with a tent function}
\label{sec:single-lower-trial}
In order three we prove the following lower bound at the same scale.
\begin{equation}\label{eq:single-lower-trial}
 \omega_3^+(n)>B+\tfrac74 b n^{2/3}\qquad(n\ge19,\ n\ {\rm odd}).
\end{equation}
The constants below are rational except for the indicated radicals.
Under the unitary change to angular coordinates on the northern
hemisphere, $e$ becomes $\psi(\theta)=\sqrt{\sin\theta}\,e(\cos\theta)$,
which has unit norm in $d\theta$. Write $C=2nK$ in order three, $\nu=n+1/2$,
$\sigma=n^{-1/3}<3/8$, $b_0=1-7\sigma/4$, and $z=\nu(\theta-a)$.
For every speed and degree, we use a tent function centered at the
maximum and add a multiple of the terminal harmonic. Specifically, we take
\[
 w=3\sigma^2,\quad
 f=\sqrt{\frac{3\nu}{2w}}\,(1-|z|/w)_+,\quad
 \beta=\sqrt2-\tfrac{15}8\sigma,\qquad
 \eta=f+\frac{\beta}{\sqrt n}\psi ,
 \qquad \psi(a)>0 .
\]
Here $f$ has unit norm. It suffices to show
\begin{equation}\label{eq:single-lower-goal}
 (n+1)\langle C\eta,\eta\rangle>2\|\eta\|^2,\qquad
 b_0\langle C\eta,\eta\rangle>\langle g\eta,\eta\rangle.
\end{equation}
Indeed at the rate on the right of \eqref{eq:single-lower-trial},
the form of $(b_0+(n+1)r/2)C-(g+r)$ is then positive on $\eta$
for every normalized speed gap $r\ge0$. If the minimum defining \(\omega_3^+/b\) were at or below
the proposed rate in normalized units, a minimizer \({\tau}\ge0\)
would give \(1+r=(2(B/b+\tfrac74n^{2/3})+{\tau})/\kappa
\ge\sup\operatorname{spec}(u+{\tau} K)\ge1\) by the essential spectrum. Then
\({\tau}/(2n)=b_0+(n+1)r/2\), contradicting the trial.

\paragraph{Peak and harmonic bounds.}
Put $s_0=\cos a$, $p_0=\sin^2a$, and $m=b/\sqrt{2n+1}$.
{Here \(m\) is the quantity \(M\) in \eqref{eq:height-new}.
The peak window \eqref{v21:peak-window}, the height bound
\eqref{eq:height-new} and the quadratic estimate immediately
preceding it give}
\[
 5.13<\nu a<5.15,\quad m>.06613,\quad
 g(\cos\theta)\le .56z^2\quad(|z|\le .422).
\]
The Legendre degree recurrences at $P_n''(s_0)=0$ give
$P_{n-1}^3(s_0)=s_0 P_n^3(s_0)$ and
$P_n^3(s_0)=(\kappa-2)\sqrt{p_0}P_n'(s_0)$. Thus
\[
 \psi(a)^2
 =\frac{(2n-1)(n-1)n(n+1)(n+2)}{(n-2)(n-3)}
    p_0^{3/2}s_0^2 m^2,\qquad
 \frac{\psi_z(0)}{\psi(a)}
 =\frac{-5/2+(n-1/2)p_0}{\nu s_0\sqrt{p_0}} .
\]
Here and below a subscript $z$ uses $z$ as independent variable.
The last ratio has absolute value below one. With $y=1/n$,
$\sin a\ge(5.1/\nu)(1-5.1^2/(6\nu^2))$ gives
\[
 \frac{n\psi(a)^2}{\nu}>
 2(5.1)^3(.0649)^2
 \frac{(1+6y)(1-42y^2)}{(1+y/2)^4}>1.11.
\]
Indeed $(2-y)(1-y^2)(1+2y)>2(1-2y)(1-3y)(1+6y)$,
and $(1+6y)(1-42y^2)>(1+y/2)^4$ for $0<y\le1/19$.

The inequality \(\langle u\psi,\psi\rangle>0\) follows from
Lemma~\ref{ind:terminal-moments}.

\paragraph{The free Green kernel on the cap.}
Write $q_k=\nu^2-(k^2-1/4)\csc^2\theta$.
Let $X$ solve $X''+q_2 X=0$ regularly at the pole,
and let $Y$ be a nonzero solution with $Y'(\pi/2)=0$.
Then $X(a)=X(\pi/2)=0$. For $R=Y'(a)/Y(a)$ we claim that
\[
 |R|\le
 \frac{q_2(\pi/2)-q_2(a)}{2\sqrt{q_2(\pi/2)}}<.073\nu .
\]
Indeed $q=q_2$ increases on $[a,\pi/2]$.
For every solution $v$, the energy $v'^2+qv^2$ increases and its
ratio to $q$ decreases. Hence the matrix $H=T^{\mathsf T}T$ of the
transfer $T$ in coordinates $(\sqrt q\,v,v')$ satisfies
$I\le H\le M I$, $M=q(\pi/2)/q(a)$.
The two terminal vectors are orthogonal, so
$R=-\sqrt{q(a)}H_{12}/H_{22}$.
From $(H-I)(MI-H)\ge0$,
$H_{12}^2\le(H_{22}-1)(M-H_{22})$, proving the claim by maximizing
after division by $H_{22}^2$. Use $\cot a<\nu/5.1$ for the numerical bound.

Apply $\partial_\theta-(5/2)\cot\theta$ to $X,Y$ to obtain the two
order-three solutions $X_3,Y_3$ with regular and equatorial Dirichlet
conditions, respectively. Put $d=(5/2)\cot a$, $D=d-R$. At $a$
their logarithmic derivatives are $-d$ and $(\kappa-6)/D-d$.
Since $.183<\cot a/\nu<.197$, $D>.384\nu$. Both logarithmic
derivatives have absolute value below $2.16\nu$. The Green kernel
of $K$, with derivative jump $+1$, therefore has
\[
 G(a,a)=D/(\kappa-6)>.37/n.
\]
In fact $n\nu/(\kappa-6)>.98$. The two solution factors retain their
signs on $|z|\le w<.422$ by the lower comparison
$\cos z-2.16\sin |z|>0$, since $q_3/\nu^2\le1$.
Thus $G$ is positive when both arguments lie in the cap.
In each variable $G_{zz}+G\ge0$, including the positive jump.
The same comparison gives $\psi>0$ and $\psi_{zz}+\psi\ge0$
there. For any such function $v$ the sine integral formula gives
$v(z)+v(-z)\ge2v(0)\cos z$, with $v(0)$ evaluated at the cap center.
Applying this twice to the positive kernel yields
\[
 \langle K f,f\rangle\ge G(a,a)\Bigl(\int f\cos z\,d\theta\Bigr)^2 .
\]

\paragraph{Two scalar inequalities.}
The averages of $z^2$ with weights $f$ and $f^2$ are $w^2/6$ and
$w^2/10$, respectively, and $\int f\,d\theta=\sqrt{3w/(2\nu)}$.
Thus
\[
 \sqrt n\,\langle \psi,f\rangle\ge 2.2\sigma,\qquad
 n\langle Cf,f\rangle\ge3.1\sigma^2,\qquad
 n\langle gf,f\rangle\le .504\sigma .
\]
Indeed $\sqrt{(9/2)1.11}(1-.422^2/12)>2.2$ and
$9(.37)(38/39)(1-.422^2/12)^2>3.1$.
Moreover $b_0-.56z^2$ is positive on the cap. It decreases together
with $\cos z$ as $|z|$ increases. Using their nonnegative covariance
under weight $f$ in the symmetric comparison gives
\[
 \sqrt n\,\langle (b_0-g)\psi,f\rangle
 \ge 2.2\sigma(b_0-.56w^2/6).
\]
Set $T=\beta^2+4.4\sigma\beta+3.1\sigma^2
=2+.65\sqrt2\,\sigma-1.634375\sigma^2$.
As $C\psi=\psi$, $n\langle C\eta,\eta\rangle\ge T$ and
$n\|\eta\|^2\le n+n\langle C\eta,\eta\rangle$.
The first inequality of \eqref{eq:single-lower-goal} follows from
$(1-\sigma^3)T>(1-\sigma^3)(2+.30\sigma)>2$.
For the second, the difference of its two sides multiplied by $n/\sigma$
is at least
\[
 4.4\beta+3.1\sigma-\tfrac74 T-.504-3.696\beta\sigma^4 .
\]
This expression decreases on $[0,3/8]$ because $T'>-.31$ and
$\beta\sigma^4$ increases. Its value at $3/8$ exceeds $.03$, which
proves the lower bound~\eqref{eq:single-lower-trial}.

\subsection{Order four with a squared tent function}\label{sec:four-lower}
For all odd $n\ge19$ we prove
\begin{equation}\label{eq:four-lower-new}
 \omega_4^+(n)> B+\tfrac75 b n^{2/3}.
\end{equation}
We keep $\nu,\sigma,a,z,s_0,p_0,m$ from
Subsection~\ref{sec:single-lower-trial}. Now $C=2nK$ and $\psi$ refer
to order four, with $\psi(a)>0$. In \eqref{eq:single-lower-goal} take
\[
 b_0=1-\tfrac75\sigma,\qquad
 w=\tfrac83\sigma^2,\quad
 f=\sqrt{\frac{5\nu}{2w}}(1-|z|/w)_+^2,\quad
 \beta=\sqrt2-\sigma,\quad
 \eta=f+\frac{\beta}{\sqrt n}\psi .
\]
In order four the Green kernel is negative at the peak.
We compensate for this sign by retaining the positive contribution
of the derivative jump in the lower bound.

\paragraph{Terminal harmonic.}
By \eqref{eq:height-new} and Lemma~\ref{ind:terminal-moments},
\(n\langle u\psi,\psi\rangle>2\).
We need $n\psi(a)^2/\nu>1.35$. Raising the order of the degree-$(n-1)$
harmonic multiplies the squared peak value in order three by
\[
 \frac{(6-(n+3)p_0)^2}{s_0^2p_0(n-4)(n+3)} .
\]
To check the lower bound, put $y=1/n$. Use
$\nu\sin a\ge5.13(1-4.39y^2)$, $m\ge.066+.35y^2$ and
\[
 (n+3)p_0\le (5.15)^2y\,\frac{1+3y}{(1+y/2)^2}(1-8y^2)
           \le 26.53y(1+2y-10y^2).
\]
The first inequality uses $\sin t\le t(1-.165t^2)$ for $0\le t\le.3$,
and the second uses $(1+3y)/(1+y/2)^2\le1+2y-2y^2$.
Consequently the required quantity is at least
\[
 P(y)=
 \frac{5.13(2-y)(1-y^2)(1+2y)(1-4.39y^2)(.066+.35y^2)^2}
 {(1-2y)(1-3y)(1-4y)(1+3y)(1+y/2)^2}
 [6-26.53y(1+2y-10y^2)]^2 .
\]
It decreases for $0\le y\le1/19$ and $P(1/19)>1.35$.
Indeed the logarithmic derivative of the fraction is at most $6.5+67y$
by $c/(1-cy)\le c+c^2y/(1-c/19)$ for $c=2,3,4$.
The negative logarithmic derivative of the squared bracket is at least
\[
 \frac{53.06}{6}\left(1+(4-30/19)y\right)(1+26.53y/6)>8.84+60y .
\]
The harmonic is positive on $|z|\le w\le3/8$.
Indeed, with the sign chosen so that the regular solution is positive
near the pole, it increases up to $\theta=\sqrt{63/4}/\nu$ because
the coefficient in the equation is nonpositive on this interval.
The next zero lies at least $\pi/(2\nu)$ farther on by comparison with
the constant coefficient $\nu^2$, and $\sqrt{63/4}+\pi/2>5.525$.
Thus the symmetric cosine comparison used above applies.

\paragraph{A sign for the order-two logarithmic derivative.}
In the notation of Subsection~\ref{sec:single-lower-trial}, normalize $X'(a)=Y(a)=1$.
Put $q=q_2$, $Z=XY$, $H=X'Y'+qXY$ and $\lambda=q'/(4q^{3/2})$.
Since $H'=q'Z$ and $Z''=2H-4qZ$,
$(H/\sqrt q)'=-\lambda Z''$. Twice integrating by parts gives
\[
 \frac{R}{\sqrt{q(a)}}=-\lambda(a)
          +\int_a^{\pi/2}\lambda'' Z\,d\theta .
\]
Here $Z$ vanishes at both ends, $Z'(a)=1$ and $\lambda(\pi/2)=0$.
Since $q'>0,\ q''<0,\ q'''>0$ on the open interval,
$\lambda''\ge0$ and $\int\lambda''\le-\lambda'(a)$.
The energy estimate above gives
$\|Z\|_\infty\le q(a)^{-1/2}\sqrt{1+R^2/q(a)}<1.1/\nu$.
Also $q(a)>.85\nu^2$ and
\[
 -\lambda'(a)/\lambda(a)
 =\tan a+3\cot a+\tfrac32 q'(a)/q(a)<.74\nu .
\]
Hence $R<0$.

\paragraph{The derivative jump.}
Write $\gamma=\cot a$, $D=5\gamma/2-R$ and
$V=(\kappa-6)/D-6\gamma$. Raising the order once more with
$\partial_\theta-(7/2)\cot\theta$ gives the two factors of the Green
kernel in order four. One is regular at the pole and the other satisfies
the Neumann condition at the equator. Their logarithmic derivatives
at $a$ are
\[
 -7\gamma/2+(\kappa-12)/(6\gamma),\qquad
 -7\gamma/2-(\kappa-12)/V .
\]
We have $.1895<\gamma/\nu<.195$ by
$t\cot t\ge1-.34t^2$ on $0<t\le.3$, which follows from the
sine and cosine Taylor bounds. Therefore $D<.561\nu$ and $V>.58\nu$.
Both logarithmic derivatives have magnitude below $2.42\nu$.
Since $D\ge5\gamma/2$, the diagonal satisfies
\[
 0>nG(a,a)
 =-\frac{6n\gamma}{\kappa-12}\left(1-\frac{6\gamma D}{\kappa-6}\right)
 >-.53 .
\]
Indeed $n\nu/(\kappa-12)\le1.007$ and
$6t(1-15t^2)$ decreases for $t\ge.1895$.
As $\cos(3/8)-2.42\sin(3/8)>0$, the kernel is negative on the
cap square. There $q_4>0$, so $G(\theta,\varphi)-|\theta-\varphi|/2$
is separately convex. Its second derivative away from the diagonal is
$-q_4 G\ge0$, and the unit derivative jump is canceled exactly.
Jensen's inequality in both variables now gives
\[
 \langle Kf,f\rangle
 \ge \left(G(a,a)+\frac{5w}{28\nu}\right)
              \left(\int f\,d\theta\right)^2 .
\]
Indeed under the probability measure proportional to $f\,d\theta$,
the mean absolute difference of two independent $z$ coordinates is
$5w/14$. This follows by integrating $2F(1-F)$ for the distribution
function $F$, with $1-F(z)=(1-z/w)^3/2$ on $[0,w]$.

\paragraph{The two inequalities.}
We have $\int f\,d\theta=\sqrt{10w/(9\nu)}$ and the averages of $z^2$
under weights $f,f^2$ are $w^2/10,w^2/21$, respectively. Hence
\[
 \sqrt n\,\langle\psi,f\rangle\ge1.985\sigma,\qquad
 n\langle Cf,f\rangle\ge D_0:=-3.15\sigma^2+2.68\sigma^4,\qquad
 n\langle gf,f\rangle\le.19\sigma .
\]
For the first use $\sqrt{1.35(80/27)}(1-(3/8)^2/20)>1.985$.
For the second use $(160/27)\sigma^2(-.53+.17w)\ge D_0$.
As before the symmetric comparison and covariance give
$\sqrt n\langle (b_0-g)\psi,f\rangle
\ge1.985\sigma(b_0-.4\sigma^4)$.
Put
\[
 T=\beta^2+3.97\beta\sigma+D_0
   =2+1.97\sqrt2\,\sigma-6.12\sigma^2+2.68\sigma^4 .
\]
The first inequality in \eqref{eq:single-lower-goal} follows from
$(1-\sigma^3)T+2\sigma^3D_0>2$.
After subtracting two and dividing by $\sigma$ a lower bound is
$2.78-6.12\sigma-2\sigma^2-.11\sigma^3-.18\sigma^4>0$.
For the second it suffices to show
\[
 \frac{(1-1.4\sigma)T-(1-2\sigma^3)\beta^2-.19\sigma
                  -1.588\beta\sigma^5}{\sigma}>0 .
\]
This polynomial decreases on $[0,3/8]$ since its derivative is at most
$-11+25.136\sigma+7.94\sigma^4<0$.
Its value at $3/8$ exceeds $.03$, proving \eqref{eq:four-lower-new}.

\section{A Green function estimate in order three}\label{sec:green-three}
Let \(n\ge19\) be odd throughout this appendix. We prove growth for
\[
 h_0=\tfrac75 n^{2/3}\le h<h_3 .
\]
The growth interval in order four extends strictly beyond \(h_0\).
The two intervals therefore overlap, and this shifted estimate
suffices for the threshold theorem. The shift lets us treat all
degrees in the stated range at once.

Set \(\rho=2n\) and
\[
 \lambda=1-\frac{h_0}{2n}\left(\frac{n-3}{n-1}+\frac6n\right).
\]
It suffices to prove \(g-\lambda\rho K\ge0\) on \(e^\perp\).
Indeed apply Theorem~\ref{thm:midpoint} with \(R=6(n-1)\)
and {\(T=T_{\rm edge}=\lambda\rho\)}. As \(h\ge h_0\) and \(a_3>0\), we have
\[
 \tau_0\le2n-2h_0<T,\qquad
 2n-\left(\frac{n-3}{n-1}+\frac6n\right)h
 -\frac{\kappa-R}{n-1}a_3<T .
\]

For the kernel calculation, we use the frequency \(s=n-1/2\)
and the equatorial frequency \(h_{\rm e}=\sqrt{Q(L)}\).
In angular Liouville coordinates on \(0<\theta<L=\pi/2\), set
\[
 \zeta=35/4,\qquad Q=s^2-\zeta\csc^2\theta,\qquad H=-\partial_\theta^2-Q .
\]
Here \(e\) denotes the terminal harmonic in Liouville coordinates,
with \(e(a)>0\), \(He=0\), \(e(L)=0\), and \(\int_0^L e^2=1\).

\paragraph{The signed kernel.}
{Impose a Dirichlet condition at \(a\) and let \(G\) denote the
inverse of the direct sum of the resulting two realizations of \(H\).
On each interval, every solution of the homogeneous equation satisfying
the outer boundary condition is a multiple of \(e\). Since \(e(a)\ne0\),
the added Dirichlet condition forces this multiple to vanish, so the
inverse exists.
Since the leading term of \(H\) is \(-\partial_\theta^2\), its
Green kernel satisfies
\[
 \partial_\theta G(t^+,t)-\partial_\theta G(t^-,t)=-1
\]
for \(t\) in the interior of either component.} Put
\[
 P=e\otimes e,\qquad Y=\rho Ge,\qquad D=1+\langle Y,e\rangle .
\]
On \(e^\perp\), \(I-\lambda\rho K\) is strictly positive.
Write its inverse, extended by zero on \(e\), as \(I+\mathcal G\).
For \(d_\ell=n(n-1)-L_\ell\), \(\ell\ne n-1\), one has
\[
 \frac{\lambda\rho}{d_\ell+(1-\lambda)\rho}
       \le\frac{\lambda\rho}{d_\ell},
\]
{since \(0<\lambda\le1\), \(\rho=2n\), and the even degrees
different from \(n-1\) have either \(d_\ell>0\) or
\(d_\ell\le-(4n+2)\). Thus the two denominators have the same sign.
Let \(H^\dagger\) be the reduced inverse, extended by zero on \(e\).
For \(f\perp e\), put \(v=H^\dagger f\). The function
\(v-v(a)e/e(a)\) vanishes at the cut, satisfies the outer boundary
conditions and is a solution of \(Hw=f\) on each side. Uniqueness
for the cut problem therefore gives \(Gf=v-v(a)e/e(a)\). Hence
\((I-P)G(I-P)=H^\dagger\), whose multiplier on each remaining
harmonic is \(-1/d_\ell\). It follows that}
\[
\begin{aligned}
 \mathcal G&\le-P-\lambda\rho(I-P)G(I-P)\\
 &= -\lambda\rho G+\lambda(e\otimes Y+Y\otimes e)
                    -(1-\lambda+\lambda D)P\\
 &\le -\lambda\rho G+\frac{\lambda^2Y\otimes Y}{1-\lambda+\lambda D}
 \quad\text{if }1-\lambda+\lambda D>0 .
\end{aligned}
\]
For \(W_j=\min(j,W)\), \(W=(g^{-1}-1)_+\), it suffices to prove \(1-\lambda+\lambda D>0\) together with
\begin{equation}\label{eq:green-test}
\begin{gathered}
 -\rho\sqrt{W_j}G\sqrt{W_j}\le(b_*/n)I,\qquad
 n\int W Y^2\le A_*,\\
 \frac{\lambda b_*}n+
 \frac{\lambda^2 A_*}{n(1-\lambda+\lambda D)}<1 .
\end{gathered}
\end{equation}
{Indeed, \eqref{eq:green-test} and the preceding bound on
\(\mathcal G\) give \(\sqrt{W_j}\mathcal G\sqrt{W_j}\le I\).
Set \(u_j=W_j/(1+W_j)\). The identity
\[
 I-\sqrt{W_j}\mathcal G\sqrt{W_j}
 =(I+W_j)^{1/2}
 \bigl[I-\sqrt{u_j}(I+\mathcal G)\sqrt{u_j}\bigr](I+W_j)^{1/2}
\]
shows that \(\|\sqrt{u_j}(I+\mathcal G)^{1/2}\|\le1\).
Write \(\mathcal A=(I-\lambda\rho K)|_{e^\perp}\).
Since \(I+\mathcal G\) is \(\mathcal A^{-1}\) on \(e^\perp\)
and zero on \(e\), applying the norm bound to
\(\mathcal A^{1/2}v\), \(v\perp e\), gives
\[
 \langle u_j v,v\rangle\le\langle\mathcal A v,v\rangle .
\]
Letting \(j\to\infty\) and using \(u_j\uparrow u_+\ge u\)
gives \(\langle(g-\lambda\rho K)v,v\rangle\ge0\).}

\paragraph{Free solutions.}
Set \(C=|e'(L)|/h_{\rm e}\), \(p=e/C\). Let \(Z\) solve \(HZ=0\) with
\(Z'(L)=0,\ p'Z-pZ'=h_{\rm e}\). The following bounds use \(y=1/n\), \(d_0:=-e'(a)/(s e(a))=(5/2-s\sin^2 a)/(s\sin a\cos a)\),
and \(M=\int_a^L e^2\).
\[
\begin{gathered}
 1.272<C^2<1.291,\quad a_*:=1.18(1+3.3y)<e(a)^2,\quad
 .486-4.8y<d_0<.488-4.1y,\\
 .621<Q(a)/s^2<.669,\quad Q(a)>.588n^2,\quad
 h_{\rm e}>.961n,\qquad 1-4.8y<M<M_*:=1-2.4y .
\end{gathered}
\]
To bound the normalization constant, put \(m=n-1=2j\),
\(b_i=\binom{2i}i/4^i\).
The equatorial derivative gives
\(C^2=2s(m^2-9)b_{j-2}b_{j+1}/h_{\rm e}^2\).
Use \(1/(\pi(i+.3))<b_i^2<1/(\pi(i+.25))\) for \(i\ge1\)
by the monotonicities of \((i+.3)b_i^2,(i+.25)b_i^2\)
and the Wallis limit. For the peak value use the formula in
Subsection~\ref{sec:single-lower-trial}, which gives the lower bound
\[
 2(5.13)^3(.06613)^2
 \frac{(1+y)(2-y)(1-y)(1+2y)(1-13.2y^2)(1-26.42y^2)}
 {2(1-2y)(1-3y)(1+y/2)^3}.
\]
Use \(5.13-6.1y<s\sin a<5.14(1-.93y)\) from \eqref{v21:peak-window} and
the sine cubic, with \(\cos a>1-13.21y^2\). For the upper bound use
\(\sin a<a<5.14/\sqrt{\nu^2-21/16}\) and \(s/\sqrt{\nu^2-21/16}<1-.93y\).
These scalar bounds follow on clearing positive denominators and expanding in \(n-19\), with \(3.14159<\pi<3.14160\).
To estimate the polar mass we use, for \(0<\theta\le a\),
\[
 [\theta(e'^2+Qe^2)-ee']'=(2Q+\theta Q')e^2,\qquad
 2(s^2-\zeta)<2Q+\theta Q'<2s^2.
\]
For the latter bounds use
\(0<\sin\theta-\theta\cos\theta<\sin^3\theta\).
The boundary term at \(a\) is
\(s e(a)^2[sa(d_0^2+Q(a)/s^2)+d_0]\).
For the lower bound on the polar mass, we use \(sa>5.13(1-y)\)
and \(e(a)^2>a_*\). The upper bound on \(1-M\) uses
\(e(a)^2<1.27(1.291)\), which follows from the independent
comparison below.

\paragraph{A comparison for the two quadratures.}
{For \(\theta\ge a\), set
\[
 d\xi=\sqrt Q\,d\theta,\qquad
 U=\frac{Q^{1/4}}{\sqrt{h_{\rm e}}}(p,Z),\qquad
 V=\frac{dU}{d\xi}.
\]
Then}
\[
 U_{\xi\xi}+(1+\epsilon)U=0,\qquad
 \epsilon=\frac{5Q'^2-4QQ''}{16Q^3},\qquad
 \tau=\frac{Q'}{4Q^{3/2}} .
\]
Both \(\epsilon,\tau\) decrease and are nonnegative.
At \(a\), \(\epsilon<.096,\ \tau<.081\), by
\(Q'=2\zeta\cos\theta/\sin^3\theta\) and
\(-Q''\le6\zeta/\sin^4\theta\). Let \(\Xi=1+\epsilon\).
For every constant unit vector \(c\),
\((c\cdot U)^2+(c\cdot V)^2/\Xi\) increases towards \(L\)
where it is at most one. In particular
\[
 |U|\le1,\quad |V|\le\sqrt\Xi,\qquad
 r^2:=p^2+Z^2\le h_{\rm e}/\sqrt Q.
\]
This gives \(r(a)^2<1.27\), \(r^2<1.18\) on \(z=N(\theta-a)\ge1\)
and \(r^2<1.06\) on the returning lobes, using the sine cubic
at \(6.13/\nu,10.10/\nu\).

At \(a\) set \(v=|U|^2\), \(\ell=-V_1/U_1\),
\(j_0=-Z(a)/p(a)\). The determinant of the rows \(U,V\)
is \(-1\). The matrix inequality above gives
\((U\cdot V)^2\le(1-v)(\Xi v-1)\).
Consequently
\[
 j_0=\ell v+U\cdot V
 \le \ell+\frac{\epsilon}{2(\sqrt{\Xi+\ell^2}+\ell)}
 \le \ell+\frac{\epsilon}{2(\sqrt{1+\ell^2}+\ell)} .
\]
The first bound is the maximum over \(1/\Xi\le v\le1\).
Since \(.046<Q'(a)/(4sQ(a))<.064\), one has
\[
 .2<\ell=\frac{sd_0-Q'(a)/(4Q(a))}{\sqrt{Q(a)}}
 <\frac{.488-.046-4.1y}{\sqrt{.621}},\qquad
 0<j_0<J_0:=.60-5.2y .
\]
Positivity follows from \(v\ge1/\Xi\) and
\(|U\cdot V|\le\epsilon/(2\sqrt\Xi)\).
For the upper bound insert \(\epsilon=.096,\ \ell=.2\) in
the first correction, which increases in
\(\epsilon\) and decreases in \(\ell\).

\paragraph{The mixed integral and the sign of the scalar.}
Put \(F=pZ,\ E=p'Z'+QpZ,\ I(t)=\int_t^L e^2\).
We claim
\[
 n\left|\int_a^t F\right|<1.21\quad(a\le t\le L),\qquad
 n\int_a^L FI<.53.
\]
Indeed \(F''=2E-4QF\). We have \(|F'|\le1.13h_{\rm e}\) by
\((p',Z')=\sqrt{h_{\rm e}} Q^{1/4}(V-\tau U)\), and
\[
 |E|/(h_{\rm e}\sqrt Q)\le\epsilon+1.05\tau+\tau^2/2 .
\]
For the last estimate, consider the Gram matrix of the columns
of the matrix with rows \(U,V\). The energy bound and determinant
identity place its eigenvalues in \([1/\Xi,\Xi]\), so its off-diagonal
entry has modulus at most \((\Xi-1/\Xi)/2\le\epsilon\).
Expanding the product of the derivative coordinates gives the claim.
Since \(\epsilon(\theta)\le.096(\sin a/\sin\theta)^4\),
\[
 n\int_a^L\epsilon<.201,\qquad
 n\int_a^L\tau=\tfrac n2(Q(a)^{-1/2}-1/h_{\rm e})<.14,\qquad
 n\int_a^L\frac{|E|}{2Q}<.232 .
\]
For the first bound use
\(\int_a^L\csc^4\theta\,d\theta=\cot a+\cot^3a/3\).
For the middle bound use \(n(1/\sqrt{.621}-1)/(2s)<.14\).
Integrating \(F=E/(2Q)-F''/(4Q)\) gives the first claim
since the boundary terms and total variation of \(1/Q\) cost at most
\(1.13h_{\rm e}/(2Q(a))\), and \(.232+1.13/(2\cdot.588)<1.21\).

For the second, \(F'(a)/h_{\rm e}=-1+2(d_0s/h_{\rm e})j_0p(a)^2<-.445\)
by \(p(a)^2=r(a)^2/(1+j_0^2)\), \(s/h_{\rm e}<1.014\) and \(j_0<.6\).
Also \(2p^2F'=(p^3Z)'-h_{\rm e}p^2\), and \(|p^3 Z|\le.525\)
since \(r^2<1.27\). Hence
\[
 -\int_a^L\frac{e^2 F'}{Q}\le
 \frac{h_{\rm e}}{2Q(a)}+\frac{.525C^2}2\left(\frac1{Q(a)}-\frac1{h_{\rm e}^2}\right)
\]
by parts and \(p(a)^3Z(a)<0\). {For the mixed integral we use
\(I'=-e^2\), \(I(L)=0\) and \(I(a)=M\). Integration by parts gives
\[
 \int_a^L FI
 =\int_a^L\frac{EI}{2Q}
 +\frac{MF'(a)}{4Q(a)}
 -\frac14\int_a^L\frac{e^2F'}{Q}
 +\frac14\int_a^L IF'\left(\frac1Q\right)' .
\]
In the third term the contribution of the preceding difference
of reciprocals, after multiplication by \(n\), is bounded by
\[
 \frac{.525 C^2 n}{8}
 \left(\frac1{Q(a)}-\frac1{h_{\rm e}^2}\right)
 <\frac{.525(1.291)}{8\cdot19}\left(\frac1{.588}-1\right)<.004 ,
\]
since \(Q(a)>.588n^2\) and \(h_{\rm e}<n\). For the last term we
use \(0\le I\le1\), \(|F'|\le1.13h_{\rm e}\) and the monotonicity
of \(1/Q\). Combining these estimates yields}
\[
 n\int_a^L FI
 \le .232-\frac{.445(.961)(.74)}{4(.669)}
       +\frac1{8(.588)}+.004+\frac{1.13}4(1/.588-1)<.53 .
\]

Let \(S_x\) solve \(HS_x=0,\ S_x(x)=0,\ S_x'(x)=1\).
For \(a\le t\le v\le L\),
\[
 G(t,v)=S_a(t)e(v)/e(a),\qquad
 S_a(t)=[p(t)Z(a)-Z(t)p(a)]/h_{\rm e} .
\]
The inverse on the polar interval is positive. Indeed, the first
Dirichlet eigenvalue on the polar cap in order two is \(\kappa\),
and raising the order from two to three adds \(5\csc^2\theta\).
Integrating the central kernel yields
\[
 nD\ge n-\frac{2n^2}{h_{\rm e} C^2}j_0 M^2
             -\frac{4n^2}{h_{\rm e}}\int_a^L FI
\]
and therefore
\[
 D>D_*:=1-\frac{2J_0 M_*^2}{.961(1.272)}
                 -\frac{4(.53)y}{.961}.
\]

\paragraph{The weighted kernel.}
Put \(x=(19/n)^{1/3}\). {By \eqref{eq:tail-sharp},}
\[
 n\int_{a+2/N}^L W\,d\theta
 <3.60-4.33\sqrt y-30y^2
 \le L_*:=3.60-.993x^2-.083x^6.
\]
Also \(1/\sqrt{a_*}\le f:=.921-.070x^3\) by convexity in \(x^3\).
On \(0\le z\le1\) one has \(e>0\) by comparison with
\(e(a)(\cos z-.5\sin z)\). {Put \(a_+=a+1/N\). On \([a,a_+]^2\) reduction of order gives
\(G(t,v)=e(t)e(v)\int_a^{\min(t,v)}e(x)^{-2}\,dx\).
For \(\xi\in L^2(a,a_+)\) extended by zero, Fubini's theorem gives
\[
 \langle G\xi,\xi\rangle
 =\int_a^{a_+}\frac{1}{e(x)^2}
   \left|\int_x^{a_+} e(t)\xi(t)\,dt\right|^2\,dx\ge0 .
\]
Thus the compression to this interval is nonnegative. The same
identity applies to \(\sqrt{W_j}\xi\) for each finite \(j\).}
Also \(0\le S_a\le z/N\) there. Set
\[
 R_*=.56(1.18)+1.06L_*,\qquad
 c_*^2=4(467/240)(1.291)R_*/a_*,\quad
 b_0=2(1.281)f R_*/.961 .
\]
Then \(n\int_{z\ge1}Wr^2\,d\theta\le R_*\).
We split the kernel of \(\rho G\), weighted on both sides by
\(\sqrt{W_j}\), at \(z=1\). The off-diagonal block has a
separated kernel of norm at most \(c_*/n\) by \eqref{v21:cap-integrals}.
The block with both arguments in \(z\ge1\) has norm at most \(b_0/n\)
by \(|S_a(t)|\le r(a)r(t)/h_{\rm e}\). Combining these bounds with
the nonnegativity of the other diagonal block proves the first inequality
in \eqref{eq:green-test} with \(b_*=(b_0+\sqrt{b_0^2+4c_*^2})/2\).
Here \(1.281^2>1.27(1.291)\).

\paragraph{The forced solution.}
On the polar side \(Y'(a-)=-\rho(1-M)/e(a)\).
On the central side \(Y'(a+)=\rho M/e(a)\).
Where \(W>0\) on the polar side we have \(-1.35<z<0\),
\(z^2W\le2\) by \eqref{v21:polar-lower}, \(|e|<2.28\) by the addition theorem,
and \(0<Q<N^2\). Thus
\[
 |Y|\le (9.6f+3.1)|z|/n
\]
by variation of constants and \(|S_x(t)|\le |t-x|\) on this
short interval.

On \(0\le z\le2\) the equation gives
\[
 Y(t)=\rho M S_a(t)/e(a)-\rho\int_a^t S_x(t)e(x)\,dx.
\]
Since \(.74^2N^2<Q<N^2\), comparison gives
\(0\le S_x(t)\le\sin(.74N(t-x))/(.74N)\) for \(a\le x\le t\).
{Since \(|e|^2\le C^2r^2<1.291(1.27)<1.3^2\) and \(N\ge n\),
the integral term, including its prefactor, has modulus at most
\(1.3z^2/n\). Its positive part is at most \(1.3(z-1)_+^2/n\),
since \(e>0\) on \(0\le z\le1\). Put \(D_0(z)=\sin(.74z)/.74\).
Concavity gives \(D_0(z)\ge z\sin(1.48)/1.48\ge z/2\).
Using \((z-1)_+^2\le z/2\), \(z^2\le2z\) and
\(0\le\rho M S_a(t)/e(a)\le 2M_*fD_0(z)\), we obtain
\[
 -Y(t)\le(5.2/n)D_0(z),\qquad
 Y(t)\le (2M_* f+1.3/n)D_0(z).
\]
Since \(5.2/n<1<2M_* f\), we may use the common bound}
\[
 |Y(t)|\le \left(2M_* f+1.7/n\right)\sin(.74z)/.74 .
\]
By \eqref{v21:cap-weight}, with \(x_0=.74z\),
\[
 \int_0^2 W\frac{\sin^2(.74z)}{.74^2}\,dz
 \le\int_0^2(2+.4z-.8z^2+.05z^3)
              (1-x_0^2/3+2x_0^4/45)\,dz<2.55 .
\]
Finally, integrating the separated kernel gives
\[
 Y(t)=\frac{\rho}{h_{\rm e} C}
 \left[p(t)\left(-j_0 M-C^2\int_a^t F\right)-Z(t)I(t)\right].
\]
Applying Cauchy--Schwarz to the two coordinates and adding the
contributions from the polar interval, the cap on the equatorward
side and the remaining lobes, we may take
\[
\begin{aligned}
 A_*={}&2.7y^2(9.6f+3.1)^2+2.55(2M_*f+1.7y)^2\\
 &+\frac{4(1.06)L_*}{.961^2(1.272)}
   \{M_*^2+(M_*J_0+1.291(1.21)y)^2\}.
\end{aligned}
\]

\paragraph{{Polynomial estimates uniform in the degree.}}
Since \(.7/19^{1/3}>.262\) and \(6-2/(1-y)>3.88\), we have
\[
 \lambda<l:=1-.262x(1+3.88y),\qquad y=x^3/19 .
\]
Put \(B_0=14-3.8x^2\). The following two polynomials are positive
on \(0\le x\le1\),
\[
 a_*(B_0^2-b_0B_0-c_*^2),\qquad
 (1-ylB_0)(1-l+lD_*)-l^2 A_*y .
\]
For an explicit check, if \(P=\sum_i p_i x^i\) has degree \(d\),
the coefficient of \(t^j\) in \((1+t)^dP(t/(1+t))\), divided by
\(\binom dj\), is \(\sum_{i\le j}p_i\binom ji/\binom di\).
{Treating the terminating decimals as rationals, substitution
in this formula gives the following minima over \(0\le j\le d\).
\[
 \begin{array}{c|rr|c}
 &d&j&\text{least normalized coefficient}\\ \hline
 \text{first}&14&10&6835386416480627/8843835000000000>.77\\
 \text{second}&29&0&933/50933>.018
 \end{array}
\]
Thus both polynomials are positive on the entire interval, including
\(x=1\) by the coefficient with \(j=d\).} Hence \(b_*<B_0\) and, since \(ylB_0<1\),
\(1-l+lD_*>0\). The left-hand side of the scalar inequality in \eqref{eq:green-test}
is increasing in the coupling up to \(l\) for fixed \(D_*\).
Thus \eqref{eq:green-test} holds, proving growth throughout the
shifted interval.

\section{The seven odd degrees below nineteen}\label{sec:small}

For \(n=5\), the trial functions for orders one and two differ only
in the associated Legendre factor. For \(n=7,9,\ldots,17\),
we prove growth on \(0\le h<h_k\) for every \(k\ne2\) with
\(1\le k<n\). In order three the argument extends down to \(h=-1/2\).
To rule out order two as a maximizing order, we then show that
\(h_2<H<h_3\) for the six values of \(H\) listed in
Subsection~\ref{sec:small-anchor}.
{Since \(d=\lceil(n-k)/2\rceil\), we have \(d=1\)
precisely for the orders \(n-2,n-1\). Lemma~\ref{oddrev:starter}
covers both orders.}
We treat each decimal in the scalar estimates below as an exact
rational bound. For angles in \([0,\pi/2]\), we may use \(3.14159<\pi<3.14160\)
and truncate the sine and cosine series at degrees eleven and
twelve, respectively. In each case the first omitted term bounds
the error.

\subsection{Degree five and common profile estimates}\label{v21:small-profile}
Put \(p=1-s^2,\ v=-P_n'/\kappa,\ m=\max v\), so that
\(u=v/m\). For \(n=5\), \(v=-(21s^4-14s^2+1)/16\),
\(m=1/12\). We take \(R=24,\ T=12\) in Theorem~\ref{thm:midpoint}
for \(k=1,2\). The trial function
\(Y=(m-v)P_2^k\) vanishes quadratically at the peak and gives
the following exact values.
\[
\begin{array}{c|cc}
 k&1&2\\\hline
 -\kappa a_k/(n-1)&1215/143&270/143\\
 \displaystyle
 \frac{\langle (A_k-\kappa+2n\,e\otimes e+12/g)Y,Y\rangle}
      {\int_0^1(P_2^k)^2\,ds}
 &-313/18876&-1069/18876
\end{array}
\]
To obtain these values, substitute \(P_2^1=-3s\sqrt p,\ P_2^2=3p\) and
integrate each monomial using \(\int_0^1s^j\,ds=1/(j+1)\).
The quadratic form is understood as in \eqref{eq:regular-lift}. Since
\(10+(1-24/30)(1215/143)<12\), the scalar conditions hold.
The lifting argument and the theorem now give growth throughout \(0\le h<h_k\).

For the remainder of Appendix~\ref{sec:small}, let \(n=7,9,\ldots,17\).
Denote the colatitude of the northern maximum by \(a\) and set \(s_0=\cos a\),
\(N=\sqrt{\kappa-2}\) and \(\nu=n+1/2\). We use the local coordinate \(z=N(\theta-a)\)
except in the trial functions, where the scale is \(\nu\).

\paragraph{Peak bounds.}
Write \(V(y)=v(1-y/\kappa)\). In increasing order of degree, the values of
\(10^5 M=\lfloor10^5V(13)\rfloor\) are
\(7462,7124,6955,6858,6797,6756\). We have
\[
  12.9<\kappa(1-s_0)<13.14,\qquad M\le m<1.001M .
\]
Indeed \(V'(12.9)>0>V'(13.14)\), \(|V'(13)|<.0004\), and
\(P_n^{(j)}(1-14/\kappa)>0\) for \(3\le j\le n\), by substitution
in the expansion
\[
 2^jP_j(s)=\sum_{i=0}^{\lfloor j/2\rfloor}
 (-1)^i\binom ji\binom{2j-2i}j s^{j-2i}.
\] Taylor expansion at
\(1-14/\kappa\) gives \(V''<0\) throughout \([0,14]\). Hence the bracket
contains the first critical point. This point is a global maximum
because \(v^2+v_\theta^2/(\kappa-2)\) decreases up to the equator. Thus
\(m-M\le .14\cdot.0004+10^{-5}<.001M\).
Put \(s_-=1-13.14/\kappa,\ s_+=1-12.9/\kappa\).
Comparing cosines at the endpoints of the bracket gives \(5.07<\nu a<5.2,\ 5<Na<5.14\).
Here we also use \(\kappa(1-s_0)<12.92\) for \(n=7\), which follows from \(V'(12.92)<0\).

\paragraph{The first cap and the returning lobes.}
Put \(W=(g^{-1}-1)_+\).
On the equatorward side of the cap, the proof of \eqref{v21:cap-lower}--\eqref{v21:cap-integrals}
applies without change. The damping coefficient satisfies \(3\cot\theta/N<.6\),
and Sturm comparison in order two places the next critical point
at a distance of at least \(\pi/\nu>2/N\). In particular
\[
 z^2W\le 2+.4z-.8z^2+.05z^3\quad(0<z\le2),
 \qquad g(2)>1
\]
where we evaluate \(g(2)\) in the local coordinate \(z\).

We next bound the contribution of the remaining positive lobes.
Write \(w=\sin^{3/2}\theta\,u\), \(Q=\nu^2-\tfrac34\csc^2\theta\).
The first returning lobe starts after \(10/\nu\) by the same
constant-frequency comparison as before, since
\(\nu a+3\pi/2+\arctan(1.5\cot a/\nu)>10\).
Successive positive lobes begin at least \(2\pi/\nu\) apart.
Set \(J=(n-7)/2\), \(\sigma=.985\), and for even \(0\le j\le J\) put
\[
 t_j=(10+j\pi)/\nu,\quad
 A_j=\frac{|P_n'(0)|}{.0675\kappa\sqrt{\sigma}\sin^{3/2}t_j},\quad
 \ell_j=2-{\bf1}_{j=J}.
\]
To justify this indexing, note that \(P_n'\) has \((n-1)/2\) northern zeros.
The first precedes \(a\) and the second marks the end of the first positive lobe.
On each returning positive lobe use
\(w=R_0\sin\phi,\ w'=\nu R_0\cos\phi\), choosing \(\phi=0\) at
the initial zero of the lobe. Throughout the lobe, \(Q\ge\sigma\nu^2\), so
\(\phi'\ge\sigma\nu\). Since \(w'^2+Qw^2\) increases up to the
equator, where \(w'=0\), we have \(u\le A_j\sin\phi\).
The phase increases by \(\pi\) on each lobe, except when \(j=J\),
in which case it reaches \(\pi/2\) at the equator. Since \(A_j<.62\),
\(W\le u+u^2/(1-A_j)\) gives
\[
 n\int_{a+2/N}^{\pi/2}W\,d\theta
 \le \mathcal{I}_n=\frac{n}{\sigma\nu}\sum_{\substack{0\le j\le J\\ j\ {\rm even}}}
 \ell_j\left(A_j+\frac{\pi A_j^2}{4(1-A_j)}\right).
\]

For the six odd degrees in increasing order, the corresponding upper
bounds on \(\mathcal{I}_n\) are
\(1.281,1.744,1.893,2.029,2.116,2.195\), respectively.

These bounds use the lower Taylor polynomial for the sine specified above.

\paragraph{Terminal means.}
A single scalar recurrence determines all the terminal means.
In the notation of Lemma~\ref{ind:terminal-moments}, set \(i=(n-1)/2\) and
\[
 c_0=0,\qquad c_1=\frac{(4i+1)(3i+1)}{2(n+1)(6i+1)}
             \frac{\binom{2i}i^3}{\binom{6i}{3i}},
 \qquad d_j=n(n-1)-j(j+1).
\]
Then \(c_j=-ma_j\) for \(1\le j<n\). For \(1\le j\le n-2\) the recurrence reads
\[
 (j+1)d_j c_{j+1}=j(n^2-3n-2j^2)c_j-(j-1)d_{j-1}c_{j-1}.
\]
Substituting \(M\le m<1.001M\) gives
\[
 -(n+1)a_1<8.25,\qquad n^2a_3>11,\qquad
 a_4>
 \begin{cases}
 .24& n=7,\\
 .22& n=9,\\
 .12&11\le n\le17 .
 \end{cases}
\]
For \(n=9,11,13,15,17\), respectively, the maximum of \(c_j\)
over \(5\le j\le n-3\) occurs at \(6,6,6,7,7\).
With \(R=6(n-1)\), the five values of
\(400(\kappa-R)\max c_j/[27(n-1)]\) are below
\(1.04,.98,.86,.91,1\), respectively. This last estimate uses
\(m>27/400\) when converting \(c_j\) to \(-a_j\).

\subsection{Orders one and four from the starting level}\label{v21:small-14}
\paragraph{Order one.}
We adapt the argument of
Subsection~\ref{sec:one-direct}, retaining its {\(t=T_{\rm edge}\)}
and \(R=6(n-1)\). The bound on \(a_1\) verifies the same scalar criterion. {After division by \((n+1)/(n-1)\) the exact coefficient
is \(T_{\rm form}=t(n-1)/(n+1)<2.11n\). Since \(g>0\) almost
everywhere, replacing this coefficient by \(T=2.11n\) increases
the form. It therefore suffices to find \(d-1\) negative directions
for \(A_1-n(n-1)+T/g\) with this larger coefficient.}

Take \(\mu^2=(n-\tfrac12)^2-T\) and
\(P^2=\mu^2-\tfrac34\csc^2\theta\). As \(\mu\sin a>3.25\),
\(P>.96\mu\) and \(P\ge\mu-.39\csc^2\theta/\mu\).
The same phase inequality as in Subsection~\ref{sec:one-direct} therefore
bounds the excess over \((n-5)\pi/2\) from below by
\[
 \mu\Big(\frac\pi2-\frac{5.2}\nu\Big)
 -\frac{.08\nu}{\mu}-.021-\frac{(n-5)\pi}2
 -T\left[\frac{467\mu}{240N^3}
       +\frac{.56/N+\mathcal{I}_n/n}{.96\mu}\right]>.02 .
\]
For fixed \(n\) this margin is uniform in \(M_{\rm cut}\) when \(TW\)
is replaced by \(\min\{TW,M_{\rm cut}\}\). It persists if we decrease
\(\mu^2\) by some \(\varepsilon>0\) independent of the cutoff, keeping
\(T\) fixed. Thus the first \(d-2\) Dirichlet eigenvalues are at most
\(-\varepsilon\) before this decrease. The limiting argument of
Subsection~\ref{sec:four-direct} preserves this bound on the central interval.
We construct the remaining direction on the polar cap.

\paragraph{A polar trial.}
Write \(c=1-\cos a,\ x=(s-\cos a)/c\), and \(p=1-s^2\).
Set \(F=\sqrt p\,x^2\) for \(s\ge\cos a\) and extend it by zero elsewhere.
The derivative signs in the peak estimate show that the terms
of degree two and higher in the Taylor expansion of \(g\) in \(x\)
have positive coefficients. Differentiating the Legendre equation
gives the quadratic and cubic coefficients. Thus
\[
 g\ge A(c)x^2(1+.86x),\qquad
 A(c)=\frac{(\kappa-2)c}{2(2-c)},\qquad
 \frac{[x^3]g}{[x^2]g}=\frac{2\cos a}{1+\cos a}>.86 .
\]
Consequently, for \(0<x\le1\), the secant inequality gives
\(1/g\le(1-.46x)/(A(c)x^2)\).
For \(H_c=(1-x)(2-c(1-x))\) put
\(I_j(c)=\int_0^1 x^jH_c\,dx,\ L(c)=\int_0^1 x^2H_c^2\,dx\).
On this cap, \(\sqrt p\) satisfies \(A_1\sqrt p=2\sqrt p\).
Integrating by parts and using \(p=cH_c\), we bound the form
on \(F\), divided by \(c^2\), from above by
\[
 (2-n(n-1))I_4(c_+)+4L(c_-)/c_-
       +\frac{T}{A(c_-)}\big(I_2(c_-)-.46I_3(c_-)\big)<-.03 ,
 \quad c_-=\frac{12.9}{\kappa},\quad c_+=\frac{13.14}{\kappa}.
\]
Here \(H_c\) decreases with \(c\), and the last scalar check uses
\(I_j(c)=(2-2c/(j+3))/((j+1)(j+2))\),
\(L(c)=2/15-c/15+c^2/105\).
The polar trial and the central trials have disjoint supports, so
their span supplies all the required negative directions.

\paragraph{Order four.} We use the reduction of
Subsection~\ref{sec:four-direct} with
\[
  {t=T_{\rm edge}}=\begin{cases}
 2n,& n=7,9,11,\\
 2n+1.6,& n=13,15,17,
 \end{cases}
  \qquad {T=T_{\rm form}=\frac{t(n-1)}{n+1}}.
\]
The larger coefficient also allows us to start at the lower rates
listed in Appendix~\ref{int:counts}. Since \(a_4>0\) and \(\gamma_n<2\),
both scalar tests hold whenever \(h\ge(2n-t)/2\).
Put \(\mu^2=(n-\tfrac12)^2-T\), \(c=\sqrt{63/4}\) and
\(P(\theta)=\sqrt{\mu^2-c^2\csc^2\theta}\).
To accommodate a turning point, we start the Dirichlet comparison at
\[
 \alpha=\max\{a,\arcsin(c/\mu)\}+\varepsilon,
 \qquad \varepsilon>0,
\]
and extend the trials by zero to its left. Write
\(A=\arccos s_-\), \(B_*=\arccos s_+\) and \(U=(\mu\sin A-c)_+\).
The same change of variable \(v=\mu\sin\theta\) gives
\[
 \lim_{\varepsilon\downarrow0}\int_\alpha^{\pi/2}P\,d\theta
 \ \ge\ \frac{\pi}{2}(\mu-c)
      -\frac{2\sqrt{2/c}}{3\cos A}\,U^{3/2}.
\]
Indeed \(a<A\) and
\(\sqrt{1-c^2/v^2}\le\sqrt{2(v-c)/c}\) for \(v\ge c\).

For the phase starting at \(\alpha\), the logarithmic loss is at most
\(\tfrac12\log(P(\pi/2)/P(B_*+\pi/(2\mu)))<\delta\).
For \(n=7,9,11\) the ratio is below \(1.37\) and we take
\(\delta=.16\). For \(n=13,15,17\) it is below \(1.32\) and
we take \(\delta=.14\).
{For \(\theta\ge\alpha\) with \(0\le z=N(\theta-a)\le2\),
we have \(0\le\theta-\alpha\le z/N\) and \(\theta\le A+2/N\).
Since \(P\) is increasing,
\[
 \frac{\sin^2\beta}{P(\theta)}
 \le P(\theta)(\theta-\alpha)^2
 \le P(A+2/N)\frac{z^2}{N^2}.
\]}
By \eqref{v21:cap-weight},
\(\int_0^2z^2W\,dz\le43/15\).
The returning lobes begin beyond \(10/\nu\), so the estimate for
\(\mathcal{I}_n\) used in order one also bounds the remaining loss.
The limiting excess over \((n-6)\pi/2\) is therefore at least
\[
 \frac{\pi}{2}(\mu-c-n+6)-\frac{2\sqrt{2/c}}{3\cos A}\,U^{3/2}
 -\delta-\frac{43T}{15N^3}P(A+2/N)-\frac{T\mathcal{I}_n}{nP(10/\nu)} .
\]
For the six degrees in increasing order, the lower bound exceeds
\(.16,.13,.13,.012,.017,.020\), respectively, by the stated estimates for \(\mathcal{I}_n\).
At the shifted angles we estimate the sines using the addition
formula and the Taylor bounds in
{the opening paragraph of Appendix~\ref{sec:small}.}
For sufficiently small \(\varepsilon>0\), this gives the required \(d-1\)
strictly negative directions on a regular interval. The lifting
argument then gives growth.

\subsection{Orders five and higher}\label{v21:small-high}
Let \(9\le n\le17\) be odd and \(5\le k\le n-3\).
We apply Theorem~\ref{thm:midpoint} with \(R=6(n-1)\)
and comparison coefficient {\(t=T_{\rm edge}=2n+1.05\)}.
Throughout this argument we use the peak bounds
\[
 12.9<\kappa(1-\cos a)<13.14,\qquad m=b/\sqrt{2n+1}>27/400.
\]
{For \(0\le h<h_k\) we have \(2n-2h\le2n<t\).
For the second scalar bound in \eqref{eq:far}, we keep
the factor \(\kappa-R\). Since \(c_k=-ma_k\), the estimates for the terminal
means in Subsection~\ref{v21:small-profile} yield
\[
 \frac{\kappa-R}{n-1}(-a_k)_+
 \le\frac{400(\kappa-R)}{27(n-1)}
       \max_{5\le j\le n-3}(c_j)_+ <1.04 .
\]
It follows that
\(2n-\gamma_n h-(\kappa-R)a_k/(n-1)<2n+1.04<t\).
Both tests use the coefficient \(t=T_{\rm edge}\) before rescaling.}

As in order four, we use \(2n e\otimes e\le2A_k/(n-1)\) in the lifted
form and divide by \((n+1)/(n-1)\). The change of variable in
Subsection~\ref{sec:high-order-comparison} then applies with
potential coefficient {\(T=T_{\rm form}=t(n-1)/(n+1)\)} and
\(\Lambda=n(n-1)-T\). Since
\[
 \Lambda>(n-1.98)(n-.98),\qquad 1.02(2k+1.02)>11.24,
\]
it suffices to bound the comparison error by \(11.24\).
Set \(b_0=\operatorname{arctanh}(\cos a)\),
\(v=e^{2(y-b_0)}\), \(q=v^3\) and \(r=e^{-6(y+b_0)}\),
and retain the earlier notation for \(p,l,\tau,W\). The error to be estimated is
\[
 D=(\Lambda p-k^2+9)(1-l^2)-\Lambda(p-p(\tau))+TWpl^2 .
\]
The peak bounds give
\[
\begin{gathered}
 5<Na<5.2,\qquad N\sin a>4.8,\qquad e^{-b_0}<2.53/n,\\
 \Lambda\sin^2a<U_*:=26.5(1-3.7/n),\qquad T/N^2<1.75/n.
\end{gathered}
\]
For the fourth bound, substitute
\(\sin^2a<26.28(1-6.57/\kappa)/\kappa\) and expand in \(n-9\).
In particular \(2.2\Lambda r<.09\).

\paragraph{The first lobe.}
For \({0<z=N(\theta-a)\le2}\), the proof of \eqref{v21:cap-lower} applies since
\(3\cot a/N<.6\) and \(2<\pi N/\nu\).
Here \(\cos\theta>.7\), so \(N\sin\theta>4.8+.7z\) and
\(v>.4\) by \(\sin\theta(1-\sqrt v)\le\theta-a\).
As before \(p(\tau)/p\le1-.2(q-r)\), \(z^2W<2.06\).
The bounds \(2q-q^2\le1-l^2\le2q-q^2+2r\) and \(p\le\sin^2a/v\)
therefore give
\[
 D\le.09+U_*v^2(1.8-v^3)-16v^3(2-v^3)
          +\frac{21.63}{n}\sum_{i=0}^5v^i .
\]
Denote the polynomial after \(.09\) by \(P\). The largest normalized coefficients
of \((1+x)^6P((.4+x)/(1+x))\) are below \(10.91,10.20\) for \(n=9,17\), respectively,
by the expansion in Subsection~\ref{sec:high-order-comparison}.
Since the coefficients are affine in \(1/n\), we obtain \(D<11\) throughout the cap.

\paragraph{The remaining interval.}
We have \(W=0\) from \(z=2\) to \(\theta=10/\nu\).
Indeed, as before, the second zero of \(u\) after \(a\) lies beyond
\(a+(3\pi/2+\arctan(1.5\cot a/\nu))/\nu\),
and \(\nu a>5.07,\ \cot a/\nu>.16\).
Here \(\sqrt v\le a/\theta\le5.2/7.2\), hence \(v<.53\).
Using \(2q-q^2\le1-l^2\le2q-q^2+2r\) and \(p(\tau)\le p\) gives
\(D\le.09+v^2(U_*-16v)(2-v^3)\). Since \(U_*>16v\), we obtain
\(D\le.09+2v^2(U_*-16v)<8\).

For \(\theta\ge10/\nu\),
\[
 D\le.09+2q(\Lambda\sin^2\theta-16)+TW\sin^2\theta.
\]
The middle term decreases since \(\Lambda\sin^2(10/\nu)>24\).
At \(10/\nu\), \(q<.0185\) follows from
\[
 \nu\tan(a/2)\le\nu\sqrt{13.14/(2\kappa-13.14)}
 <2.57(1+25/(3\nu^2)),\quad
 \nu\tan(5/\nu)\ge5(1+25/(3\nu^2)).
\]
We also have \(\Lambda\sin^2(10/\nu)<43\) at \(n=9\) and a strict upper bound of \(71\)
for \(11\le n\le17\). The fifth-order sine bound at the respective upper
endpoints suffices, since \(\Lambda/\nu^2=\frac{n-1}{n+1}(1-(2n+1.3)/\nu^2)\) increases.

To estimate the last term, set \(X=\nu\sin\theta\) and \(X_a=\nu\sin a\).
The decreasing energy quotient in the proof of \eqref{v21:sonin} yields
\[
 |u|\le C X^{-3/2},\qquad
 C^2=X_a^3\left(1+\frac{2.25\cos^2a}{X_a^2-.75}\right).
\]
Every returning positive maximum lies beyond
\(a+2\pi/\nu>11.35/\nu\). Thus
\(u_+\le C\max(X,X_0)^{-3/2}\) with
\(X_0=\nu\sin(11.35/\nu)\).
At \(n=9\) use \(C<11.38,\ X_0>8.83\), and for \(11\le n\le17\)
use \(C<11.90,\ X_0>9.59\).
Indeed, we bound \(X_a^2\) from above by
\(26.28(1+.25/\kappa)(1-6.57/\kappa)\) and \(\cos a\) by
\(1-12.9/\kappa\). Both bounds increase with the degree, so we evaluate
them at the upper endpoint. For \(X_0\) we use the seventh-order
lower bound for the sine at the lower endpoint.

Where its denominator is positive, the function \(X^2 C/(X^{3/2}-C)\)
has no interior maximum. Hence, for either pair
\((C_*,X_*)\) of bounds above,
\[
 TW\sin^2\theta\le
 \frac{T}{\nu^2}
 \max_{X=X_*,\,\nu}\frac{X^2 C_*}{X^{3/2}-C_*}
 <\begin{cases}
 10.10& n=9,\\
 8.94& 11\le n\le17.
 \end{cases}
\]
Both endpoint bounds decrease with \(n\) at fixed \(C_*,X_*\)
since \(T/\nu^{3/2}=(2+.05/\nu)(n-1)/((n+1)\sqrt\nu)\) decreases.
Consequently \(D<.09+.037(43-16)+10.10<11.24\) at \(n=9\),
and \(D<.09+.037(71-16)+8.94<11.24\) thereafter.
This proves the required growth throughout \(0\le h<h_k\).

\subsection{Order three by disjoint trials}\label{sec:smallshift}
For \(n=7,9,\ldots,17\), take {\(t=T_{\rm edge}=2n+1\)}. The inequalities
\(a_3>0\) and \(\gamma_n<2\) give both scalar bounds in
\eqref{eq:far} throughout \(-1/2\le h<h_3\).
We also have \(B-b/2>C_nb\) for \(n\ge7\). To verify the form inequality,
we choose \(d-1\) trial functions supported on intervals with disjoint
interiors. This eliminates all mixed terms in the differential form.
Only the projection in \eqref{eq:regular-lift} couples the intervals.

The first interval begins at zero. Divide the entries in the second
column by \(1000\) to obtain the successive right endpoints.
The last three columns give the bounds used below.
\[
\begin{array}{c|l|rrr}
 n&1000\text{ times the successive right endpoints}&
 \delta_n&\sigma_n&q_n\\ \hline
 7 &760&33&12.81&.158\\
 9 &480,\ 850&26&10.08&.345\\
 11&340,\ 660,\ 899&6&12.15&.513\\
 13&290,\ 545,\ 765,\ 925&32&6.68&.561\\
 15&240,\ 465,\ 660,\ 825,\ 943&32&5.79&.667\\
 17&207,\ 403,\ 584,\ 736,\ 863,\ 955&42&9.80&.744
\end{array}
\]
On each interval \(I=[l,r]\) put
\[
 x=\frac{s-l}{r-l},\qquad p(s)=1-s^2,\qquad
 Y=x(1-x)p(l+r-s),\qquad F_I=\sqrt{p(s)}\,Y ,
\]
and extend \(F_I\) by zero. The function \(F_I\) has zero trace
at both endpoints of \(I\).
With \(v,m,M\) as in Subsection~\ref{v21:small-profile}, put
\(V=v/M\). For \(0\le x<1\) we claim that
\[
 \frac1g\le\frac{1.001}{1-V}
 \le W_I:=1.001\left[1+V+
       \left(2.1+\frac{.06}{(1-x)^2}\right)V^2\right].
\]
To prove the second inequality, set \(D(x)=(2.1(1-x)^2+.06)(1-V)-(1-x)^2\).
Substituting the Legendre polynomial gives a positive lower bound
for every coefficient of \((1+y)^{n+1}D(y/(1+y))\).
More precisely, if \(D(x)=\sum_j d_jx^j\), then the third column of
the table gives
\[
 \sum_{j=0}^i\binom{n+1-j}{i-j}d_j>10^{-5}\delta_n
 \qquad (0\le i\le n+1,\ \text{each } I).
\]
Thus \(D>0\) on \([0,1]\), so \(1-V>0\) and
\((1-V)^{-1}\le2.1+.06/(1-x)^2\). The claim follows from
\(M\le m<1.001M\) and
\((1-V)^{-1}=1+V+V^2/(1-V)\). In particular all trials vanish
near the peak.

With the derivative taken in \(s\), set
\[
 D_I=\int_I\big[(\kappa p-9)Y^2-(pY'-sY)^2
                    -t pW_IY^2\big]\,ds .
\]
The integrand is a polynomial. Direct integration yields
\[
 \min_I\frac{D_I}{\int_I F_I^2\,ds}>\sigma_n,\qquad
 2n\sum_I\frac{|\langle e,F_I\rangle|^2}{D_I}
    <q_n<1.
\]
Indeed, \(Y^2\) cancels the only denominator in \(W_I\).
To evaluate the inner products in the second bound, use
\(P_{n-1}^3=-p^{3/2}P_{n-1}^{(3)}\) and
\(\|P_{n-1}^3\|^2_{L^2(0,1)}=(n+2)!/((2n-1)(n-4)!)\).
Only polynomial integrals remain. After expanding on each interval,
replace each \(x^j\) by \((r-l)/(j+1)\) to integrate over \(I\).
Since the supports have disjoint interiors, the unlifted form on \(\sum_I b_I F_I\)
is at most \(-\sum_I D_I|b_I|^2\). By Cauchy--Schwarz,
\[
 2n\left|\sum_I b_I\langle F_I,e\rangle\right|^2
 \le \left(2n\sum_I\frac{|\langle F_I,e\rangle|^2}{D_I}\right)
       \sum_I D_I|b_I|^2
 \le q_n\sum_I D_I|b_I|^2 .
\]
Thus the projection term preserves strict negativity on the trial
space of dimension \(d-1=(n-5)/2\). Lemma~\ref{lem:lifted} and
Theorem~\ref{thm:midpoint} give growth for \(-1/2\le h<h_3\).

\subsection{Separating orders two and three}\label{sec:small-anchor}

\paragraph{The sign of the logarithmic derivative.}
For the trial functions below, we return to the scale \(z=\nu(\theta-a)\).
{For \(|z|\le .48\), the bounds \(5.07<\nu a<5.2\) from
Subsection~\ref{v21:small-profile} give \(4.59<\nu\theta<5.68\).
Since \(7.5\le\nu\le17.5\), we have \(0<\theta<\pi/2\) and
\[
 0<\frac{3\cot\theta}{\nu}
 \le\frac{3}{\nu\theta}-\frac{\nu\theta}{\nu^2}
 <\frac{3}{4.59}-\frac{4.59}{17.5^2}<.65 .
\]
Indeed, \(\sin\theta-\theta\cos\theta-\theta^2\sin\theta/3\)
vanishes at zero and has nonnegative derivative
\(\theta(\sin\theta-\theta\cos\theta)/3\).
For either sign set \(\theta_\pm(t)=a\pm t/\nu\) and
\(w_\pm(t)=g(\cos\theta_\pm(t))\) for \(0\le t\le .48\).
Then \(w_\pm(0)=w_\pm'(0)=0\). Since \(w_\pm\ge0\), the profile
equation in Appendix~\ref{v21:profile} gives
\[
 w_\pm''\pm\frac{3\cot\theta_\pm}{\nu}w_\pm'
 =\left(1-\frac{9}{4\nu^2}\right)(1-w_\pm)\le1 .
\]
An integrating factor gives
\(w_\pm'(t)\le\int_0^t e^{.65(t-s)}\,ds\).
Integrating again and bounding the ratio of consecutive terms
by \(.65t/3\), we obtain
\[
 w_\pm(t)\le\sum_{j=0}^{\infty}\frac{.65^j t^{j+2}}{(j+2)!}
 \le\frac{t^2}{2(1-.65t/3)}\le .56t^2 .
\]
Thus \(g(\cos\theta)\le .56z^2\) throughout \(|z|\le .48\).}
For the free solutions \(X,Y\) of order two in
Subsection~\ref{sec:single-lower-trial}, set \(R=Y'(a)/Y(a)\).
The sign argument of Subsection~\ref{sec:four-lower} applies because
the bounds on the peak location give
\[
 .158<\cot a/\nu<.191,\qquad
 \tan a/\nu<.12,\qquad q_2(a)>.83\nu^2 .
\]
Thus the same energy estimate gives \(|R|<.08\nu\) and
\(\|XY\|_\infty<1.11/\nu\), with \(X'(a)=Y(a)=1\).
Also \(-\lambda'(a)/\lambda(a)<.83\nu\)
by \(.12+3(.191)(1+.17/.83)<.83\).
The two integrations by parts in that argument now give \(R<0\).

\paragraph{A stronger tent estimate in order three.}
{For each of the six degrees, we choose a rational value of \(H\)
and prove \(h_2<H<h_3\). In the table, \(H\) and \(\beta\) are fixed
parameters. The entries \(A_*\) and \(B_*\) are rational lower
bounds for the quantities specified below.}
\[
\begin{array}{c|rrrrrr}
 n&7&9&11&13&15&17\\\hline
 H&5.8&7.3&8.75&10.15&11.5&12.8\\
 \beta&.556&.532&.522&.518&.515&.514\\
 A_*&1.038&1.033&1.020&1.008&.997&.987\\
 B_*&.657&.699&.723&.739&.750&.758
\end{array}
\]
We use the linear tent function of Subsection~\ref{sec:single-lower-trial}
with \(w=.48\), \(b_0=1-H/n\) and \(z=\nu(\theta-a)\).
The sign \(R<0\) established above enters the estimate of the kernel.
Write \(D_0=(5/2)s_-/\sqrt{1-s_-^2}\).
The diagonal value satisfies \(G(a,a)>D_0/(\kappa-6)\).
At the center, the logarithmic derivatives of both order-three
factors with respect to \(z\) have magnitude less than \(1.85\), since
\(((\kappa-6)/D_0-D_0)/\nu<1.85\) and \((5/2)\cot a/\nu<.48\).
The corresponding bound for \(\psi\) is \(.25\) by its formula above.
Since \(\cos w-1.85\sin w>0\), both \(G\) and \(\psi\) are positive
on the cap. Also \(g\le.56z^2\) there as before, using
\(3\cot\theta/\nu<.65\) on this cap by the peak bracket.

We sharpen the comparison for the positive kernel by retaining
the contribution of the derivative jump. In either variable, the function
\[
 G(\theta,\varphi)-\frac{\sin|z-z'|}{2\nu},
 \qquad z'=\nu(\varphi-a),
\]
has nonnegative image under \(\partial_z^2+1\) or
\(\partial_{z'}^2+1\), respectively, since the derivative jumps cancel.
Its symmetric average therefore satisfies the same cosine lower
bound as \(G\) above. Under the probability density proportional to \(f\),
the mean of \(|z-z'|\) for two independent draws is \(7w/15\),
by integrating \(2F(1-F)\) with \(1-F(z)=(1-z/w)^2/2\) on
\([0,w]\) and using symmetry. Since
\(\sin t\ge t(1-2w^2/3)\) on \([0,2w]\), this proves
\[
\begin{aligned}
 \sqrt n\,\langle\psi,f\rangle
 &\ge\sqrt{\frac{3wn}{2\nu}}\,\psi(a)(1-w^2/12)>A_* ,\\
 n\langle Cf,f\rangle
 &\ge\frac{3wn}{\nu}\left[
 \frac{nD_0}{\kappa-6}(1-w^2/12)^2
 +\frac{7wn}{30\nu}(1-2w^2/3)\right]>B_* .
\end{aligned}
\]
To verify the bound in the first row, substitute \(s_-\), \(1-s_+^2\) and \(M\)
for \(s_0,p_0,m\) in the formula for \(\psi(a)^2\).
The bound \(a_3>11/n^2\) was proved above.

Put \(S=\beta^2+2A_*\beta+B_*\).
The two sufficient scalar inequalities are
\[
 S-\frac{2(n-B_*)}{n-1}>.004,\quad
 b_0 S-(1-11/n^2)\beta^2-.56 w^2(n/10+A_*\beta/3)>.007 .
\]
Both follow by direct substitution from the table.
To apply the first inequality, use \(n\|\eta\|^2\le n+n\langle C\eta,\eta\rangle-B_*\).
For the second, use the preceding covariance estimate together
with \(b_0-.56z^2>0\). This proves \(H<h_3\).

\paragraph{A free basis centered on the first zero in order two.}
{At \(h=H\) use the single regular gap \({q=.02}\),
corresponding to \(c=b(1+q)\). The coefficient in \(Q(q)\) is
\(T=\tau_q=2n-2H+\kappa q\).} Put \(\mu^2=\nu^2-T\),
\(\rho=T/N^2\), and now \(z=N(\theta-a)\), \(Z=N(\pi/2-a)\).
As in Subsection~\ref{sec:two-direct}, it suffices to retain all
\(d=(n-1)/2\) negative directions in the Sturm comparison
\[
 y''+(p^2-\rho W_q)y=0,\qquad
 p^2=(\mu^2-\tfrac{15}4\csc^2\theta)/N^2,\qquad
 W_q=((g+q)^{-1}-1)_+ ,
\]
with regular pole condition and Neumann condition at \(Z\).
Primes here denote \(z\)-derivatives.

For the free pole solution put
\[
 H_0=15/4,\quad r^2=\frac{\mu^2-H_0/3}{(n-1/2)^2-H_0/3}>1,
 \quad d_0=\tfrac\pi2(1-1/r),\qquad b_1=\sqrt{\mu^2-H_0}.
\]
Since \(\csc^2\theta-\theta^{-2}\) increases from \(1/3\),
on \(0<\theta\le\pi/(2r)\) one has
\[
 r^2\big((n-1/2)^2-H_0\csc^2(r\theta)\big)
 \le \mu^2-H_0\csc^2\theta .
\]
Comparison with the dilated harmonic shows that at \(\pi/(2r)\) the free
phase has reached at least the Neumann level of degree \(n-1\).
On the remaining interval, use the angle \(\arg(y_\theta+i b_1 y)\).
Its derivative is at least \(b_1-H_0\cot^2\theta/b_1\), so
the surplus at the equator is at least
\[
 \Delta=b_1d_0-H_0(\tan d_0-d_0)/b_1 .
\]

Let \(z_0\) be the first zero of the free pole solution in the
\(z\) coordinate. The dilation comparison in
Subsection~\ref{sec:two-direct} gives
\[
 0<z_0\le Na\left(\sqrt{\frac{\nu^2-H_0}{\mu^2-H_0}}-1\right)<.182,
\]
using \(Na<5.14\). On \([-1.4,Z]\) the frequency \(p\) increases,
with
\[
 .8<p<1,\qquad p(z_0)^2>.8,\qquad p(2)^2>.87 .
\]
To check the endpoint bounds, use \(a>\arccos s_+\).
For a purely algebraic verification, bound
\(\sin(a+z/N)\) from below at \(z=-1.4,0,2\) by substituting
\(a=\arccos s_+\) in the sine addition formula.

We next bound the perturbation near the peak. On \([-1.4,2]\),
\[
 W_q(z)\le {\mathcal U(z)}=
 \begin{cases}
 (1.96-z^2)/(z^2+.04), & z\le0,\\
 (2+.4z-.8z^2+.05z^3)/(z^2+.04),&{z>0}.
 \end{cases}
\]
Farther toward the pole, \(W_q=0\). Indeed, on the polar side
\(g(-t)\ge1-\cos t+.24(\sin t-t\cos t)\ge t^2/2\)
up to \(t=1.4\) by the proof of \eqref{v21:polar-lower}, since \(3\cot a/N>.48\).
For the last inequality use
\(.08-t/24-.008t^2>0\).
On the equatorward side, the proof of \eqref{v21:cap-weight} applies
because \(3\cot a/N<.6\) and the spacing of consecutive order-two
zeros ensures monotonicity up to \(z=2\).

Let \(S,C\) solve the free equation with
\((S,S')(z_0)=(0,1)\), \((C,C')(z_0)=(1,0)\).
Normalize the perturbed pole solution to agree with \(S\)
to the left of \(-1.4\), where the perturbation vanishes.
Lift the two solution angles with the same sign at the pole so
that their initial difference is zero. In the free basis, the
perturbed solution takes the form
\[
 (y,y')=R_1\left((S,S')\cos\phi-\tfrac13(C,C')\sin\phi\right),
 \qquad \phi(-1.4)=0 .
\]
The Wronskian identity gives
\[
 0\le\phi'=3\rho W_q(S\cos\phi-C\sin\phi/3)^2
              \le3\rho W_q(S^2+C^2/9).
\]
For \(z\in[-1.4,2]\), put \(t=|z-z_0|\le2\). Then
\[
 S^2\le t^2(1-.15t^2),\qquad C^2\le1-.2t^2 .
\]
Indeed \(S\) has no further zero there, and
\(|S|\le\sin(.8t)/.8\) by comparison on each side.
The squared bound follows from the cosine series for
\(2\sin^2 x=1-\cos(2x)\) through degree ten at \(x=.8t\).
{On either side of \(z_0\), up to the first zero of \(C\) if one
occurs, comparison gives \(0\le C\le\cos(.8t)\). The second bound
then follows from concavity of \(\sin x\) on \([0,1.6]\).
Comparison with frequency one places any such zero at distance
at least \(\pi/2\) from \(z_0\).
To control \(C\) beyond it, put \(E_C=(C')^2+p^2C^2\).
On \([-1.4,2]\), differentiation with respect to \(z\) gives
\[
 E_C'=2pp'C^2\ge0,\qquad
 (E_C/p^2)'=-2p'(C')^2/p^3\le0 .
\]
Since \(E_C(z_0)=p(z_0)^2\), we have \(E_C(z)\le p(z_0)^2\)
to the left and \(E_C(z)\le p(z)^2\) to the right.
Thus \(|C'|\le1\) throughout the interval. Beyond a first zero,
\(C^2\le(2-\pi/2)^2<1/5\le1-.2t^2\).}

Consequently \(\phi(2)<\Phi:=3\rho(6.68)\).
To verify the constant in this estimate, set \(m_i=\int_{-1.4}^2 z^i{\mathcal U(z)}\,dz\).
The first five moments, each to within \(.0001\), are
\[
 27.25406,\quad .96917,\quad 3.60584,\quad1.18750,\quad2.91953.
\]
They follow by polynomial division using
\(\int_0^b dz/(z^2+.04)=5\arctan(5b)\) and
\(\int_0^b z\,dz/(z^2+.04)=\tfrac12\log(1+25b^2)\).
For a direct rational check, reduce the arctangents by
\(\arctan t=\pi/2-\arctan(1/t)\). For each logarithm extract
powers of \(2\) and use
\(\log u=2\sum_{j\ge0}[(u-1)/(u+1)]^{2j+1}/(2j+1)\)
on \(1\le u\le2\). Ten terms with the geometric remainder suffice.
These moments show that the integral of
\({\mathcal U(z)}[1/9+(44/45)(z-x)^2-.15(z-x)^4]\)
is convex for \(0\le x\le.182\) and less than
\(6.68\) at both endpoints.

\paragraph{Conversion to the equatorial angle.}
We first continue the solution beyond \(z=2\) using the free equation.
In the coordinates \((y',py)\), the transfer matrix from \(z_0\) to \(Z\)
has columns \(\mathbf a=(S',pS)\) and \(\mathbf b=(C',pC)/p(z_0)\) evaluated at \(Z\).
Its determinant is \(p(Z)/p(z_0)\), and its Gram matrix lies
between \(I\) and \(1.25 I\) by the energy and energy ratio bounds.
Hence \(|\mathbf a\cdot\mathbf b|\le1/8\).
The phase delay is the angle from
\(\mathbf a-p(z_0)\tan(\phi(2))\mathbf b/3\) to \(\mathbf a\).
The determinant and scalar product give the upper bound
\[
 \delta=\arctan\!\left(\frac{1}{3\cot\Phi-1/8}\right).
\]
Indeed \(p(z_0)\det(\mathbf a,\mathbf b)=p(Z)<1\) and
\(|\mathbf a|^2\ge1\). Replace \(W_q\) on \([-1.4,2]\) by
\(\sigma W_q\), \(0\le\sigma\le1\). The same estimate gives
\(0\le\phi_\sigma(2)\le\Phi<1.31\) throughout, so the scalar product
is at least \(1-\tan\Phi/24>0\). The delay varies continuously from
zero and stays on the principal arctangent branch. Thus the bound
holds for the lifted angle.

Restoring the potential on \(z\ge2\) increases the phase delay by at most
\(\rho\int_2^Z W_q\,dz/.87\), by the phase difference estimate in
Subsection~\ref{sec:two-direct}. Since \(W_q\le W\), the estimate for the returning
lobes in Appendix~\ref{sec:small} gives \(\int_2^Z W_q\,dz\le N\mathcal{I}_n/n\).
The loss on this interval is therefore at most
\(\rho N\mathcal{I}_n/(.87n)<.13\). For the last comparison it suffices
to group the six degrees as follows.
\[
\begin{array}{c|ccc}
 n&\Phi< &\delta< &\Delta>\\\hline
 7 &1.307&.98&1.18\\
 9,11,13,15,17 &1.185&.76&.90
\end{array}
\]
For instance an upper bound
\(d_*\) on \(\delta\) follows by checking
\((3\cos\Phi-\sin\Phi/8)\sin d_*>\sin\Phi\cos d_*\).
In both rows, \(\delta+.13<\Delta\). Thus the total phase loss is smaller
than the surplus of the free phase, and the equatorial angle exceeds
the Neumann level of degree \(n-1\). This gives \(d\) strictly negative
directions, so the inertia identity yields \(h_2<H\).

\section{The exterior neutral branches below the modal threshold}\label{int:counts}
\subsection{The count on the intervals of growth}

To prove instability in Theorem~\ref{ao:global-theorem}, it suffices to
show that the neutral modes leave at least one negative direction
unaccounted for. We now identify exactly which exterior neutral
branches coexist with the growing mode. We retain the normalization
of Subsection~\ref{ind:core} and write \(c=b(1+r)\) for the positive
exterior speed. {All counts in this appendix refer to \(E_k\).
The complementary latitude parity may contribute further
eigenvalues to the full Fourier block.}

\begin{theorem}\label{int:count-theorem}
Let \(n\ge5\) be odd and \(1\le k<n\). Assume \(\omega<\omega_k^+(n)\)
and suppose \(h\) meets the lower bound in the appropriate row.
\[
\begin{array}{c|c|c}
 n&k&\text{lower bound on }h\\\hline
 5&1\le k\le4&0\\
 n\ge7&1\text{ or }5\le k<n&0\\
 7,9,11\ \text{or }n\ge19&4&0\\
  7\le n\le17&3&-1/2\\
  13,15,17&4&-.8\\
 n\ge19&3&\tfrac75 n^{2/3}.
\end{array}
\]
List the even degrees in $[k,n-1]$ as
$\ell_1<\cdots<\ell_d$, $d=\lceil(n-k)/2\rceil$. Each full label
$j_i=\ell_i-k+1$, $i<d$, has exactly one regular exterior contact.
Every such contact has $\partial_c\widehat\lambda_{j_i,k}<0$ and
its full root space in this sector is a one-dimensional negative-energy
line. The terminal and all higher sector labels have no contact.
Thus in \(E_k\) the center accounts for precisely \(d-1\) negative
directions. There is exactly one eigenvalue in the open right
half-plane in this sector, counted with algebraic multiplicity.
\end{theorem}

\begin{proof}
In all rows \(\omega\ge C_nb\). For \(d=1\),
Lemma~\ref{aoStr:high-exclusions} and the absence of a terminal or
higher contact already give the assertion. For \(d>1\),
Theorem~\ref{thm:midpoint} applies by the proofs of
Propositions~\ref{v21:large} and~\ref{v21:small}, including the
extended order-four estimate in Subsection~\ref{v21:small-14}.
We know that the
\(d\)-th eigenvalue of \(Q(r)\) is positive and every contact crosses
strictly upwards for \(Q\). It remains to show that the first
\(d-1\) eigenvalues are negative for all sufficiently small \(r>0\).

{Throughout this argument \(T=T_{\rm edge}\) is the coefficient
of \(K\) in \eqref{eq:far}.} First suppose \(\tau_0<T\).
For all sufficiently small \(r>0\) we have \(\tau_r<T\), so interpolation gives
\(M(r)|_{e^\perp}\ge rI\). Since \(M(r)\) has a negative direction,
its negative index is exactly one and its kernel is trivial.
Indeed, a negative direction together with a kernel vector would
give a nonpositive plane meeting \(e^\perp\). Set
\(S=D_r^{1/2}(A-\kappa)D_r^{1/2}\) by form congruence.
As in Lemma~\ref{oddrev:g-test}, \(S\) has \(d\) negative eigenvalues,
and \(M(r)\) and \(Q(r)\) are congruent to \(I+\tau_rS^{-1}\) and
\(S+\tau_r\), respectively. Exactly one negative eigenvalue of \(S\)
lies in \((-\tau_r,0)\), and none equals \(-\tau_r\).
This gives the required \(d-1\) negative directions. {In particular,
the Green function argument for \(k=3\), \(n\ge19\), in
Appendix~\ref{sec:green-three} always falls in this case. Indeed,
with \(h_0=\tfrac75n^{2/3}\) and \(h\ge h_0\),
\[
 T-\tau_0=2h-\gamma_n h_0\ge(2-\gamma_n)h_0>0 .
\]}

{Now suppose \(\tau_0=T\). A nonnegative compression at the edge
alone would not give strict negativity of the first \(d-1\)
Sturm eigenvalues. For \(d>1\), substituting \(\tau_0=2n-2h\)
and the coefficients \(T=T_{\rm edge}\) chosen in the proofs of
Propositions~\ref{v21:large} and~\ref{v21:small} gives exactly the
following equality cases within the stated ranges. The last column
locates the strict trial spaces for \eqref{eq:regular-lift} at \(D=g\).
\[
\begin{array}{c|c|c|c|l}
 n & k & h & T_{\rm edge} & \text{Trial space}\\ \hline
 n\ge19 & 4 & 0 & 2n & \text{Subsection~\ref{sec:four-direct}}\\
 n\ge19 & 5 & 0 & 2n & \text{Subsection~\ref{sec:high-order-comparison}}\\
 7\le n\le17 & 3 & -1/2 & 2n+1 & \text{Subsection~\ref{sec:smallshift}}\\
 7,9,11 & 4 & 0 & 2n & \text{Subsection~\ref{v21:small-14}}\\
 13,15,17 & 4 & -4/5 & 2n+8/5 & \text{Subsection~\ref{v21:small-14}}
\end{array}
\]
In each row the lifted form is strictly negative on a
\((d-1)\)-dimensional space.} Dropping the nonnegative
projection term gives strict negativity of \(A-\kappa+\tau_0/g\)
on the same space of dimension \(d-1\). The entries of \(Q(r)\)
on this space converge to those of the edge form by dominated
convergence, since each trial function has finite \(g^{-1}\)-weighted norm. Strict
negativity therefore persists for small \(r>0\).

Finally \(\tau_r/D_r\to\kappa\) uniformly as \(r\to\infty\),
so \(Q(r)\) is eventually positive. Each of the first \(d-1\)
labels must cross zero exactly once. The full labels follow by
parity, and \(\widehat\lambda_{j_i,k}+\kappa\) is the negative of
the corresponding eigenvalue of \(Q\). The energy and simplicity
assertions follow from Subsection~\ref{ind:core}.
Hence \(C_E=d-1\) and \eqref{aoStr:index} yields \(U_E=1\).
\end{proof}

\subsection{Extensions to lower rates}\label{v21:extensions}
We extend the count in the even-degree sector to lower rotation
rates for several orders. The proof of the global threshold in
Subsection~\ref{r3p:assembly} does not use these extensions.

\begin{corollary}\label{v21:earlier}
Let \(n\ge19\) be odd. The conclusions of Theorem~\ref{int:count-theorem}
hold for \(h_{\min}\le h<h_k\) in each row of the table below.
{The last column gives \(t=T_{\rm edge}\), the value of \(T\)
in \eqref{eq:far} before any rescaling of the differential form.}
\[
\begin{array}{c|c|c|c}
 n&k& h_{\min} & t\\\hline
 n\ge19&5&-1/50&2n+1/20\\
 n\ge513&1&-1&2n+10\\
 n\ge513&3,4&-1&2n+5/2
\end{array}
\]
\end{corollary}

\begin{proof}
In each row \(B+bh_{\min}>C_nb\) and \(\tau_0<t\).
For orders three, four and five use \(a_3,a_4,a_5>0\) in the
respective ranges, by Lemma~\ref{ind:terminal-moments}.
For order one use \(-(n+1)a_1<8.408\) and
\[
 \gamma_n+\frac{8.408n}{n-1}<10\qquad(n\ge513).
\]
These bounds give the second scalar inequality of \eqref{eq:far}.
Since \(\tau_0<t\), the first case of the proof of
Theorem~\ref{int:count-theorem} applies as soon as we establish
the compression.

\smallskip
\noindent\emph{Order five for \(n\ge19\).}
In Subsection~\ref{sec:high-order-comparison} retain the order increment
\(.93\) and take \({q_0}=2.003\). The second difference in
\eqref{eq:highroom} is now \(.14n-2.2649>0\).
The near and remote majorants for \(D\) increase by at most
\(12.36(.003)6/19<.012\) and \(62.5(.003)/19<.010\),
respectively, so both remain below ten.

\smallskip
\noindent\emph{Orders one and four for \(n\ge513\).}
Repeat the phase comparisons of
Subsections~\ref{sec:one-direct} and~\ref{sec:four-direct}, with
{\(T=T_{\rm form}=t(n-1)/(n+1)\)}, \(\mu^2=(n-1/2)^2-T\) and
\(P^2=\mu^2-(k^2-1/4)\csc^2\theta\).
Since \(n\ge513\), we have \(\mu>n-1.52\), \(\mu a<5.14\),
\(\mu\sin a>5.04\) and \(n/P<1.65\) on \([a,\pi/2]\).
The excesses of the free actions above \((n-5)\pi/2\) and
\((n-6)\pi/2\), respectively, exceed
\[
 \frac{\pi}2(3.48)-5.14-\frac{.38}{5.04}>.25,\qquad
 \frac{\pi}2(4.48-\sqrt{63/4})-(1+17/n^2)(.534)>.26 .
\]
The logarithmic loss is below \(.145\) in either case, using
\(\mu\sin(a+\pi/(2\mu))>6\). The potential loss is at most
\[
 \frac{2n+10}{n^2}
 \left\{\frac{467}{240}+1.65(.56+3.60)\right\}<.035
\]
by the same profile integrals. In order one the polar trial still
has negative quotient since \(2T/N^2<5/16\) and
\(.68\nu^2+3/4-n(n-1)+2n+10<0\). This proves both compressions.

\smallskip
\noindent\emph{Order three for \(n\ge513\).}
In Appendix~\ref{sec:green-three} take \(\lambda=1\) and use the
weight
\[
 V=(1+\gamma)W+\gamma,\qquad \gamma=\frac5{4n}.
\]
The test \eqref{eq:green-test} with \(V\) in place of \(W\) gives
\((1+V)^{-1}-2nK\ge0\) on \(e^\perp\), as is seen by truncating
\(V\) in the same argument. This suffices since
\((1+\gamma)/(1+V)=\min(1,g)\).

Here \(h_{\rm e}>.998n\) and \(Q(a)/s^2>.665\) by
\(s\sin a>5.13-6.1/n\). Hence
\(\ell<(.488-.046)/\sqrt{.665}<.543\).
The bound for \(j_0\) is increasing in \(\ell\), so
\[
 j_0<.543+\frac{.096}{2(\sqrt{1.096+.543^2}+.543)}<.572,\qquad
 D>1-\frac{2(.572)}{.998(1.272)}-\frac{4(.53)}{.998n}>.09 .
\]
In the forced-solution bound take \(M_*\le1,\ f\le.921,\ J_0\le.60\),
\(L_*\le3.60\) and \(y\le1/513\), giving \(n\int W Y^2<27\).
On the central interval the same formula gives
\[
 |Y|\le\frac{2\sqrt{1.27}}{.961\sqrt{1.272}}
       \sqrt{1+(.60+1.291(1.21)/513)^2}<2.5 .
\]
On the polar interval \(H\ge2n\), so there \(\|Y\|_2\le1\).
Thus \(\|Y\|_2^2<11\) overall and \(n\int VY^2<41\).
The two moments replacing \(467/240\) and \(R_*\) are bounded by
\[
 (1+\gamma)\frac{467}{240}+\frac{\gamma}3<1.96,\qquad
 (1+\gamma)\big[.56(1.18)+1.06(3.60)\big]
             +\frac54(1.27)\frac\pi2<7 .
\]
The polar and near blocks retain their signs for the new weight.
Using \(a_*>1.18,\ f\le.921\) in the two-block bound gives
\(b_*<21\). The last test follows from
\(21/n+41/(.09n)<1\), completing the count.
\end{proof}

\section[Regular modal folds and exact separation estimates]{Regular modal folds and {exact separation estimates}}
\label{r3p:modal-onset-appendix}
{For odd $n\ge5$, we study each Fourier block $1\le k<n$ at its own
positive threshold, including orders that do not attain the global
maximum. We first show that each modal threshold lies strictly above
$C_nb_n$. The variational characterization in Subsection~\ref{r3p:sectors}
then places the terminal contact at a regular exterior speed.
The curvature at this contact determines the leading growth rate
just below the threshold and yields a Jordan chain of length two
at equality. This local argument is independent of the interval
covering in Subsection~\ref{r3p:assembly}.\par}
\begin{theorem}[Local onset at every modewise threshold]
\label{thm:odd-positive-critical-end-bifurcation}
Let \({n\geq5}\) be odd and \(1\leq k\leq n-1\).  There is a number
\[
 0<\delta_{n,k}\leq\omega_k^+(n)
\]
{such that the $n$-jet is linearly unstable in the Fourier block of
order $k$ whenever}
\[
 \omega_k^+(n)-\delta_{n,k}<\omega<\omega_k^+(n).
\]
{There is a unique critical contact}
\(c_{n,k}^*>b_n\) on the last eligible branch, and it is a regular
quadratic fold:
\begin{equation}
 \widehat\lambda_{n-k,k}
   (c_{n,k}^*,\omega_k^+(n))=-\kappa_n,\qquad
 \partial_c\widehat\lambda_{n-k,k}
   (c_{n,k}^*,\omega_k^+(n))=0,
 \qquad
 \partial_c^2\widehat\lambda_{n-k,k}
   (c_{n,k}^*,\omega_k^+(n))<0.
 \label{eq:odd-positive-regular-critical-fold}
\end{equation}
{As \(\omega\uparrow\omega_k^+(n)\), the two resulting speed
eigenvalues satisfy}
\begin{equation}
 c_\pm(\omega)
 =c_{n,k}^*\mathbin{\pm}i\gamma_{n,k}
      \sqrt{\omega_k^+(n)-\omega}
   +O\bigl(\omega_k^+(n)-\omega\bigr),
 \qquad
 \gamma_{n,k}^2
 =\frac{
  2\partial_\omega\widehat\lambda_{n-k,k}
    (c_{n,k}^*,\omega_k^+(n))}
 {-\,\partial_c^2\widehat\lambda_{n-k,k}
    (c_{n,k}^*,\omega_k^+(n))}>0.
 \label{eq:odd-positive-critical-pair}
\end{equation}
At \(\omega=\omega_k^+(n)\) the contact has a Jordan chain of
length two. If this order attains the global threshold, the
linearized evolution therefore has a solution growing linearly
in time at the spectrally stable rate \(\omega_{\rm cr}^+(n)\).
\end{theorem}

\subsection{Uniform separation from the singular edge}
{On \(E_{n,k}\), we use the operator \(K=((\kappa_n-A_k)|_{E_{n,k}})^{-1}\)
and the curves \(Y_k,W_k\) from Subsection~\ref{r3p:sectors}.
Write \(S_n=\sqrt{2n+1}\), \(\beta_n=b_n/S_n\) and
\(e_k=P_{n-1}^k/\|P_{n-1}^k\|_{L^2(-1,1)}\).}

\begin{proposition}[Every {modal} threshold is above the cutoff]
\label{prop:odd-positive-onset-separation}
For every odd \({n\geq5}\) and \(1\leq k\leq n-1\),
\begin{equation}
 \omega_k^+(n)>C_nb_n,
 \qquad C_n=\frac{5\kappa_n+6}{16}{.}
 \label{eq:odd-positive-onset-all-separation}
\end{equation}
\end{proposition}

\begin{proof}
{Set \(m_k=\langle\Psi_n'e_k,e_k\rangle/S_n
=\bar U_k/S_n=\beta_n a_k\), with \(a_k\) as in
Appendix~\ref{app:fixed-edge-moments}.}
Lemma~\ref{lem:terminal-anchor-means} gives
\(\omega_k^+>L_{n,k}:=n(n-1)b_n/2+nS_nm_k\), with
\begin{equation}
 (L_{n,k}-C_nb_n)/S_n=\frac{3n^2-13n-6}{16}\,\beta_n+nm_k .
 \label{eq:odd-positive-onset-Ldifference}
\end{equation}
The peak estimates give \(\beta_n\ge27/400\) for \(7\le n\le17\)
and \(\beta_n>.06613\) for \(n\ge19\)
(Subsection~\ref{v21:small-profile} and \eqref{eq:height-new}).
For \(n=5\), \(\beta_5=1/12\). In particular \(\beta_n>1/16\) in all degrees.

For \(n\ge19\), the spherical harmonic addition theorem, applied to
degree \(n-1\) and to the two equal squared moduli of orders \(\pm k\),
gives \(\|e_k\|_\infty^2\le(2n-1)/4\). By
\(P_n'=\sum_{j=n-1,n-3,\ldots}(2j+1)P_j\) and orthogonality,
\(\|P_n'\|_2^2=\kappa_n\). Thus
\[
 n|m_k|\le(n/\sqrt{\kappa_n})\|e_k^2\|_2
 \le\sqrt{\frac{n(2n-1)}{4(n+1)}}<\sqrt{n/2}.
\]
Now \((3n^2-13n-6)/256>\sqrt{n/2}\) at \(n=19\) and the ratio
of the two sides increases thereafter. Hence \eqref{eq:odd-positive-onset-Ldifference}
is positive for every \(k\).

For \(7\le n\le17\), Appendix~\ref{app:fixed-edge-moments} gives
\(m_1=-f_{(n-1)/2}/(n+1)<0\). Its order recurrence with initial
values \(r_0=0,r_1=1\) gives \(r_k=m_k/m_1\) and the following maxima:
\[
\begin{array}{c|rrrrrr}
n&7&9&11&13&15&17\\ \hline
\max_{2\le k<n}r_k&13/40&13/35&43/108&32/77&89/208&59/135 .
\end{array}
\]

{In each column the maximum occurs at \(k=2\).
The first step gives \(r_2=(n^2-3n-2)/(2(n-2)(n+1))\).
For \(3\le k<n\) the largest ratios in the remaining recurrence
steps occur at \(k=5,6,6,6,7,7\), respectively, and equal
\[
 121/500,\quad 5/21,\quad 12421/63504,\quad
 109/693,\quad 181/1144,\quad 6995/42471,
\]
all less than \(1/4\).\par}

Thus \(m_k\ge m_1\). Since \(f_j\) decreases, at \(9\le n\le17\)
we have \(m_k\ge -49/874\), the value of \(m_1\) at \(n=9\).
In particular \(m_k\ge-1555848/33393355>-1/20\) for \(11\le n\le17\).
The ratio \((3n^2-13n-6)/n\) increases, so the sign in
\eqref{eq:odd-positive-onset-Ldifference} follows already at \(n=9\) from
\[
 \frac{15}{2}\frac{27}{400}-9\frac{49}{874}
 =\frac{117}{69920}>0 .
\]
At \(n=7\), \(m_1=-250/3553\), giving \(m_k\ge-325/14212\) for \(k\ge2\).
Here \((50/16)(27/400)-7(325/14212)>0\).

It remains to test the four orders at \(n=5\) and order one at \(n=7\).
For a trial vector \(\eta\) set \(q=\langle K\eta,\eta\rangle/\|\eta\|^2\),
\(m_\eta=\langle\Psi_n'\eta,\eta\rangle/(S_n\|\eta\|^2)\),
and \(D=3(\kappa_n-2)q/8-1\).
For \(c\ge b_n\) and \(t=\kappa_n c-2C_nb_n\) the trial expectation gives
\[
 Y_k(t)-c\ge S_n(m_\eta+\beta_nD)+(\kappa_nq-1)(c-b_n).
\]
Thus \(q>1/\kappa_n\) and \(m_\eta+\beta_nD>0\) suffice for
{\(\omega_k^+>C_nb_n\). Indeed, \(Y_k(\kappa_n c-2C_nb_n)>c\)
for every \(c\ge b_n\), so \(W_k(t)>C_nb_n\) for
\(t\ge\kappa_n b_n-2C_nb_n\). For smaller \(t\) use
\(Y_k(t)\ge b_n\), and recall that \(W_k\) attains its minimum.
Both inequalities hold in the table,}
where
the last column uses \({\underline{\beta}_n}=\beta_5=1/12\) or
\({\underline{\beta}_n}=1/16<\beta_7\) (in the latter row \(D=5/58>0\)).
\[
\begin{array}{cc|l|c|c|c}
n&k&\eta&m_\eta&q&m_\eta+{\underline{\beta}_n}D\\ \hline
5&1&P_2^1-\tfrac12P_4^1&885/22594&19/316&9161/1084512\\
5&2&P_2^2+\tfrac12P_4^2-\tfrac1{10}P_6^2&4197/97801&71/1046&89069/4694448\\
5&3&P_4^3&1/26&1/10&133/3120\\
5&4&P_4^4+\tfrac1{20}P_6^4&5217/419254&389/4484&101003/20124192\\
7&1&P_4^1-P_6^1&-5/9367&14/261&1455/299744
\end{array}
\]
Indeed, for \(\eta=\sum c_\ell P_\ell^k\) put \(p_k=\sum c_\ell P_\ell^{(k)}\),
\(N_{\ell k}=2(\ell+k)!/[(2\ell+1)(\ell-k)!]\) and \(N=\sum c_\ell^2N_{\ell k}\).
With \(I(F)=2\sum_{j\ge0}[s^{2j}]F/(2j+1)\), direct integration gives
\[
 m_\eta=-\frac{I(P_n'(s)(1-s^2)^k p_k(s)^2)}{\kappa_n N},\qquad
 q=\frac1N\sum_\ell\frac{c_\ell^2N_{\ell k}}{\kappa_n-\ell(\ell+1)} .
\]
In particular both terms of degree six at \(n=5\) have a negative
denominator in \(q\).
\end{proof}

\subsection{The growing pair}
\begin{proof}[Proof of Theorem~\ref{thm:odd-positive-critical-end-bifurcation}]
Put $\omega_*=\omega_k^+(n)$, $c_*=c_{n,k}^*$ and
$F=\widehat\lambda_{n-k,k}+\kappa_n$. Proposition~\ref{prop:odd-positive-onset-separation}
places $\omega_*>C_nb_n>b_n$. By \eqref{aoStr:top-formula} it equals
$\min W_k$. The singular-edge exclusion following \eqref{aoStr:Y-convex}
places the unique minimizer at $t_*>t_e$, with $c_*=Y_k(t_*)>b_n$
and $Y_k'(t_*)=1/\kappa_n$. Lemma~\ref{oddrev:g-test} gives all regular terminal contacts. At the edge,
$t_b=\kappa_n b_n-2\omega_*>t_e$ since $W_k(t_e)>\omega_*$. For
$t_e<t'<t_b$ one has $Y_k(t')>b_n$. \begingroup
For $b_n<c<Y_k(t')$, the sign lemma gives \({\ell_d^E(c,t')}>0\).
Increasing the numerator in the potential from $t'$ to
$t(c)=\kappa_n c-2\omega_*$ adds the multiplication operator
\[
 \frac{t(c)-t'}{c-U}\ \ge\ \frac{t_b-t'}{c+M_n}I .
\]
Here $t(c)\ge t_b$ and $U\ge-M_n$. By min--max the $d$th
eigenvalue increases by at least this lower bound. Its one-sided
limit at $b_n$ is therefore at least $(t_b-t')/(b_n+M_n)>0$,
which excludes a second terminal contact at the singular edge.

At the interior minimum $Y_k'(t_*)=1/\kappa_n>0$, so
$c=Y_k(t)$ is a local coordinate. {Write the rotation
rate on the contact curve as \(w(Y_k(t))=W_k(t)\). Then
\[
 w'Y_k'=W_k',\qquad w''(Y_k')^2+w'Y_k''=W_k''.
\]
At \(t_*\) one has \(W_k'=0\) and \(W_k''=\kappa_n Y_k''/2>0\),
so \(w'(c_*)=0\) and \(w''(c_*)=W_k''(t_*)/Y_k'(t_*)^2>0\).
Differentiating \(F(c,w(c))=0\) at \(c_*\) gives
\(F_c=0\) and \(F_{cc}+F_\omega w''=0\).
Since \(F_\omega>0\) by \eqref{aoStr:derivatives}, we have \(F_{cc}<0\).}
\endgroup{}
{Put \(a_*=-F_{cc}/2\) and \(\beta_*=F_\omega\)
there. For small \(\varepsilon=\omega-\omega_*>0\), the two nearby
real roots are \(c_*\pm\gamma_{n,k}\sqrt{\varepsilon}+O(\varepsilon)\),
where \(\gamma_{n,k}=\sqrt{\beta_*/a_*}\). Indeed, substituting
\(c=c_*+\sqrt{\varepsilon}\,z\) and dividing by \(\varepsilon\)
gives the limiting equation \(\beta_*-a_*z^2=0\), whose roots are simple.
Thus \(F_c\) is positive at the smaller root and negative at the
larger one. The energy identity \eqref{aoStr:contact-energy} gives
the signs in Figure~\ref{fig:oddInstabilityMechanisms}(b).}
The exterior Rayleigh operator is holomorphic on {the common domain \(D(A_k)\)} near
$(c_*,\omega_*)$, so its simple Sturm eigenvalue continues holomorphically.
With $\rho=\sqrt{\omega_*-\omega}$, Taylor expansion gives
\[
 \rho^{-2}F(c_*+\rho z,\omega_*-\rho^2)
 =-\beta_*-{a_*}z^2+O(\rho).
\]
The left side extends holomorphically through $\rho=0$. Its limiting
zeros $\pm i\sqrt{\beta_*/{a_*}}$ are simple, so each continues as
$z_\pm(\rho)=\pm i\sqrt{\beta_*/{a_*}}+O(\rho)$ by the implicit-function
theorem. Reality gives conjugate roots for real $\rho$, proving
\eqref{eq:odd-positive-critical-pair}. At each root,
\eqref{eq:odd-positive-contact-speed-equivalence} yields a speed
eigenvector $\zeta=\Delta_k\Phi$. The travelling-frame shift is purely
imaginary, so one time eigenvalue has positive real part
$k\gamma_{n,k}\sqrt{\omega_*-\omega}+O(\omega_*-\omega)$
throughout a sufficiently small left neighborhood.

At $\omega=\omega_*$, the nonzero second derivative $F_{cc}$
makes the contact quadratic. Proposition~\ref{aoStr:contact-order}
therefore gives a speed Jordan chain $(T-c_*)z_1=z_0$,
$(T-c_*)z_0=0$, $z_0\ne0$. In the laboratory frame the generator
is $ikT$, so $e^{iktT}z_1=e^{ikc_*t}(z_1+iktz_0)$.
{For a maximizing order the rate is
\(\omega_*=\omega_{\rm cr}^+(n)\). Theorem~\ref{aoStr:stable}
places the spectrum on the imaginary axis at this rate, while
the displayed solution grows linearly in norm. Thus spectral
stability at the positive threshold does not imply uniform
boundedness of the linearized evolution. Adding the conjugate
Fourier mode gives real initial data with the same linear growth.}
\end{proof}

\clearpage
\section{Numerical comparison with shooting results}
\label{app:numerical-thresholds}
To evaluate \eqref{eq:intro-weighted-thresholds}, {fix
\(n\ge4\), \(1\le k<n\), \(V=\pm U_n\) and \(r>\max V\).}
Let \(\gamma_{n,k,\pm}(r)\) be the smallest positive
eigenvalue of \((\kappa_n-A_k)\Phi=\gamma(r-V)^{-1}\Phi\)
{with \(\Phi\in D(A_k)\)}.
Since the weight is positive, the pencil has \(n-k\) positive
eigenvalues, just as \(\kappa_n-A_k\) does. Hence
\(\gamma_{n,k,\pm}\) is the \((n-k)\)th eigenvalue in decreasing order.
Substituting \(\Phi=\sqrt{1-s^2}\,(r-V)w\) in
\eqref{eq:intro-weighted-rotation} gives
\(\gamma_{n,k,\pm}(r)=\kappa_n r-2\mu_{n-k,k}(r;V)\). Hence
\begin{align}
 \omega_k^+(n)&=\inf_{r>b_n}
         \frac{\kappa_n r-\gamma_{n,k,+}(r)}2 ,
         \label{eq:numerical-positive-pencil}\\
 \omega_k^-(n)&=\sup_{r>M_n}
         \frac{\gamma_{n,k,-}(r)-\kappa_n r}2 .
         \label{eq:numerical-negative-pencil}
\end{align}

We expanded in associated Legendre functions of order \(k\) and
compared the results at successively higher truncation degrees.
For even \(n\) and for negative rotation with odd \(n\), we
evaluated the limiting matrix at the polar edge \(r=M_n\). {For positive
rotation with odd \(n\), the terminal branch with label \(n-k\) has
free degree \(n-1\) and lies in \(E_{n,k}\) by Lemma~\ref{oddrev:g-test}.
We therefore restricted the banded matrix of multiplication by \(U_n\)
to the even degrees and minimized over \(-28\le\log(r-b_n)\le2\).}
For \((n,k)=(7,6),(9,7),(9,8)\), the search approached the lower
endpoint of this interval even at truncation degree \(131072\).
In these three cases the computation did not resolve the gap
\(c_{n,k}^*-b_n\). Theorem~\ref{thm:odd-positive-critical-end-bifurcation}
shows that the gap is strictly positive. We use the rounded
thresholds only for comparison. The proof of
Theorem~\ref{thm:all-integer-global-threshold} is independent of these values.

\begin{table}[htbp]
\centering\small\setlength{\tabcolsep}{1.9pt}
\begin{tabular}{cc|rrrrrrrr}
\hline
$n$ & sign & $k=1$ & $2$ & $3$ & $4$ & $5$ & $6$ & $7$ & $8$\\ \hline
4 & $+$ & 9.770057 & 9.186509 & 9.047880 &  &  &  &  &  \\
5 & $+$ & 3.660562 & 3.787523 & 4.021437 & 3.050465 &  &  &  &  \\
5 & $-$ & $-19.222048$ & $-17.215454$ & $-16.016842$ & $-16.804016$ &  &  &  &  \\
6 & $+$ & 28.389865 & 27.313466 & 27.210035 & 27.092772 & 27.077053 &  &  &  \\
7 & $+$ & 7.422759 & 7.394046 & 7.892941 & 7.326438 & 5.984106 & 6.426215 &  &  \\
7 & $-$ & $-44.445274$ & $-41.705726$ & $-40.349472$ & $-40.237094$ & $-41.163592$ & $-40.593801$ &  &  \\
8 & $+$ & 59.618114 & 58.108906 & 57.911617 & 57.801658 & 57.797504 & 57.751887 & 57.750554 &  \\
9 & $+$ & 13.046105 & 12.803832 & 13.665933 & 13.011415 & 11.818831 & 10.992089 & 11.703181 & 11.297907 \\
9 & $-$ & $-83.340365$ & $-79.847558$ & $-78.259467$ & $-77.906205$ & $-78.589718$ & $-79.016119$ & $-78.153564$ & $-78.547285$ \\
\hline
\end{tabular}
\caption{{Computed values of the modal thresholds} \(\omega_k^\pm(n)\) from the fixed-speed pencils.
For even \(n\), reflection gives \(\omega_k^-=-\omega_k^+\).}
\label{tab:modal-threshold-evaluations}
\end{table}

From Table~\ref{tab:modal-threshold-evaluations} we take the maximum in
each positive row and the minimum in each negative row, as in
\eqref{eq:intro-weighted-thresholds}. Using reflection for even
degrees, we obtain the global thresholds in Table~\ref{tab:numerical-threshold-comparison}.
{For all six degrees, the pair of critical orders agrees with
the pair reported by Sasaki~\cite[Table~2.1]{Sasaki2013} using the shooting
method of Sasaki, Takehiro and Yamada~\cite{SasakiTakehiroYamada2012}.}
At the displayed precision, the absolute differences between
the two positive threshold estimates are \(0.000563\) for \(n=5\)
and \(0.000933\) for \(n=9\).

\clearpage
\section*{Acknowledgments and declarations}

\noindent\textbf{Funding.}\quad
A.~C.\ was supported by the Austrian Science Fund (FWF) [grant number \mbox{Z 387-N}].
Z.~L.\ was supported in part by the National Natural Science Foundation of
China (Grant No.~12494544).
H.~Z.\ was supported in part by the National Natural Science Foundation of
China (Grant Nos.~12471229 and 12622117) and the Natural Science Foundation
of Jiangsu Province, China (Grant No.~BK20250169).

\medskip
\noindent\textbf{Data availability.}\quad
No external datasets were used. Appendix~\ref{app:numerical-thresholds}
describes how we computed the modal thresholds reported in
Table~\ref{tab:modal-threshold-evaluations}.

\medskip
\noindent\textbf{Computational assistance.}\quad
The main theorem was first conjectured by the authors on the basis of
their intuition and understanding of the problem. The authors used OpenAI's
ChatGPT and Codex to revise the structure and exposition, locate primary sources,
check citations, develop and examine mathematical arguments, perform
numerical and symbolic checks, and prepare the  LaTeX files. The authors take responsibility for the final
statements, proofs, computations, references and exposition.

\end{document}